\documentclass[12equipped]{article}

\usepackage{}
\usepackage{amssymb}
\usepackage{amsfonts}

\usepackage{amssymb,amsmath,tikz}
\usepackage{graphicx}
\usepackage[plainpages,backref]{hyperref}
\usepackage{enumerate}
\usepackage{verbatim}
\usepackage{mathrsfs}
\usepackage{latexsym}
\usepackage{nicematrix}
\usepackage{amsthm}

\usepackage [autostyle, english = american]{csquotes}

\input epsf.tex

\usepackage[all]{xy}\usepackage{}

\usepackage{tikz}
\usetikzlibrary{automata,positioning, calc}

\usepackage[top=1.5in, bottom=1.5in, left=1.5in, right=1.5in]{geometry}

\usetikzlibrary{shapes,shadows}

\usetikzlibrary{arrows,calc}
\tikzset{
>=stealth',
help lines/.style={dashed, thick},
axis/.style={<->},
important line/.style={thick},
connection/.style={thick, dotted},
}
\usetikzlibrary{patterns}
\newlength{\hatchspread}
\newlength{\hatchthickness}
\tikzset{hatchspread/.code={\setlength{\hatchspread}{#1}},
         hatchthickness/.code={\setlength{\hatchthickness}{#1}}}
\tikzset{hatchspread=3pt,
         hatchthickness=0.4pt}
\pgfdeclarepatternformonly[\hatchspread,\hatchthickness]%
   {custom north west lines}%
   {\pgfqpoint{-2\hatchthickness}{-2\hatchthickness}}%
   {\pgfqpoint{\dimexpr\hatchspread+2\hatchthickness}{\dimexpr\hatchspread+2\hatchthickness}}%
   {\pgfqpoint{\hatchspread}{\hatchspread}}%
   {%
    \pgfsetlinewidth{\hatchthickness}
    \pgfpathmoveto{\pgfqpoint{0pt}{\hatchspread}}
    \pgfpathlineto{\pgfqpoint{\dimexpr\hatchspread+0.15pt}{-0.15pt}}
    \pgfusepath{stroke}
   }

 \usepackage{tikz-cd}
\usepackage{comment} 

\newcommand{\nc}{\newcommand}
\nc{\rnc}{\renewcommand}
\nc{\bb}[1]{{\mathbb #1}}
\nc{\bbA}{\bb{A}}\nc{\bbB}{\bb{B}}
\nc{\bbD}{\bb{D}}
\nc{\bbE}{\bb{E}}\nc{\bbF}{\bb{F}}\nc{\bbG}{\bb{G}}\nc{\bbH}{\bb{H}}
\nc{\bbI}{\bb{I}}\nc{\bbJ}{\bb{J}}\nc{\bbK}{\bb{K}}\nc{\bbL}{\bb{L}}
\nc{\bbM}{\bb{M}}\nc{\bbN}{{\bf N}}\nc{\bbO}{\bb{O}}
\nc{\bbQ}{{\bf Q}}\nc{\bbR}{\bb{R}}\nc{\bbS}{\bb{S}}\nc{\bbT}{\bb{T}}
\nc{\bbU}{\bb{U}}\nc{\bbV}{\bb{V}}\nc{\bbW}{\bb{W}}\nc{\bbX}{\bb{X}}
\nc{\bbY}{\bb{Y}}\nc{\bbZ}{\bb{Z}}
\nc{\bbP}{\mathbf{P}}
\nc{\mbf}[1]{{\mathbf #1}}
\nc{\bfA}{\mbf{A}}\nc{\bfB}{\mbf{B}}\nc{\bfC}{\mbf{C}}\nc{\bfD}{\mbf{D}}
\nc{\bfE}{\mbf{E}}\nc{\bfF}{\mbf{F}}\nc{\bfG}{\mbf{G}}\nc{\bfH}{\mbf{H}}
\nc{\bfI}{\mbf{I}}\nc{\bfJ}{\mbf{J}}\nc{\bfK}{\mbf{K}}\nc{\bfL}{\mbf{L}}
\nc{\bfM}{\mbf{M}}\nc{\bfN}{\mbf{N}}\nc{\bfO}{\mbf{O}}\nc{\bfP}{\mbf{P}}
\nc{\bfQ}{\mbf{Q}}\nc{\bfR}{\mbf{R}}\nc{\bfS}{\mbf{S}}\nc{\bfT}{\mbf{T}}
\nc{\bfU}{\mbf{U}}\nc{\bfV}{\mbf{V}}\nc{\bfW}{\mbf{W}}\nc{\bfX}{\mbf{X}}
\nc{\bfY}{\mbf{Y}}\nc{\bfZ}{\mbf{Z}}
\nc{\bfa}{\mbf{a}}\nc{\bfb}{\mbf{b}}\nc{\bfc}{\mbf{c}}\nc{\bfd}{\mbf{d}}
\nc{\bfe}{\mbf{e}}\nc{\bff}{\mbf{f}}\nc{\bfg}{\mbf{g}}\nc{\bfh}{\mbf{h}}
\nc{\bfi}{\mbf{i}}\nc{\bfj}{\mbf{j}}\nc{\bfk}{\mbf{k}}\nc{\bfl}{\mbf{l}}
\nc{\bfm}{\mbf{m}}\nc{\bfn}{\mbf{n}}\nc{\bfo}{\mbf{o}}\nc{\bfp}{\mbf{p}}
\nc{\bfq}{\mbf{q}}\nc{\bfr}{\mbf{r}}\nc{\bfs}{\mbf{s}}\nc{\bft}{\mbf{t}}
\nc{\bfu}{\mbf{u}}\nc{\bfv}{\mbf{v}}\nc{\bfw}{\mbf{w}}\nc{\bfx}{\mbf{x}}
\nc{\bfy}{\mbf{y}}\nc{\bfz}{\mbf{z}}

\newcommand{\G}{\mathbb{G}}

\nc{\mcal}[1]{{\mathcal #1}}
\nc{\calA}{\mcal{A}}\nc{\calB}{\mcal{B}}\nc{\calC}{\mcal{C}}\nc{\calD}{\mcal{D}}
\nc{\calE}{\mcal{E}} \nc{\calF}{\mcal{F}}\nc{\calG}{\mcal{G}}\nc{\calH}{\mcal{H}}
\nc{\calI}{\mcal{I}}\nc{\calJ}{\mcal{J}}\nc{\calK}{\mcal{K}}\nc{\calL}{\mcal{L}}
\nc{\calM}{\mcal{M}}\nc{\calN}{\mcal{N}}\nc{\calO}{\mcal{O}}\nc{\calP}{\mcal{P}}
\nc{\calQ}{\mcal{Q}}\nc{\calR}{\mcal{R}}\nc{\calS}{\mcal{S}}\nc{\calT}{\mcal{T}}
\nc{\calU}{\mcal{U}}\nc{\calV}{\mcal{V}}\nc{\calW}{\mcal{W}}\nc{\calX}{\mcal{X}}
\nc{\calY}{\mcal{Y}}\nc{\calZ}{\mcal{Z}}
\nc{\fA}{\frak{A}}\nc{\fB}{\frak{B}}\nc{\fC}{\frak{C}} \nc{\fD}{\frak{D}}
\nc{\fE}{\frak{E}}\nc{\fF}{\frak{F}}\nc{\fG}{\frak{G}}\nc{\fH}{\frak{H}}
\nc{\fI}{\frak{I}}\nc{\fJ}{\frak{J}}\nc{\fK}{\frak{K}}\nc{\fL}{\frak{L}}\nc{\fM}{\frak{M}}
\nc{\fN}{\frak{N}}\nc{\fO}{\frak{O}}\nc{\fP}{\frak{P}}
\nc{\fQ}{\frak{Q}}\nc{\fR}{\frak{R}}\nc{\fS}{\frak{S}}\nc{\fT}{\frak{T}}
\nc{\fU}{\frak{U}}\nc{\fV}{\frak{V}}\nc{\fW}{\frak{W}}\nc{\fX}{\frak{X}}
\nc{\fY}{\frak{Y}}\nc{\fZ}{\frak{Z}}
\nc{\fa}{\frak{a}}\nc{\fb}{\frak{b}}\nc{\fc}{\frak{c}} \nc{\fd}{\frak{d}}
\nc{\fe}{\frak{e}}\nc{\fFf}{\frak{f}}\nc{\fg}{\frak{g}}\nc{\fh}{\frak{h}}
\nc{\fri}{\frak{i}}\nc{\fj}{\frak{j}}\nc{\fk}{\frak{k}}\nc{\fl}{\frak{l}}
\nc{\fn}{\frak{n}}\nc{\fo}{\frak{o}}\nc{\fp}{\frak{p}}
\nc{\fq}{\frak{q}}\nc{\fr}{\frak{r}}\nc{\fs}{\frak{s}}\nc{\ft}{\frak{t}}
\nc{\fu}{\frak{u}}\nc{\fv}{\frak{v}}\nc{\fw}{\frak{w}}\nc{\fx}{\frak{x}}
\nc{\fy}{\frak{y}}\nc{\fz}{\frak{z}}

\DeclareMathOperator{\Vect}{Vect} 
\DeclareMathOperator{\PGL}{PGL} 
\DeclareMathOperator{\rank}{rank} 
 
\DeclareMathOperator{\Ad}{Ad}

\DeclareMathOperator{\Pic}{Pic} 
 
\DeclareMathOperator{\gr}{gr}

 \DeclareMathOperator{\id}{id}
 \DeclareMathOperator{\Sym}{Sym}
 \DeclareMathOperator{\supp}{supp}

 \DeclareMathOperator{\GL}{GL}

    \DeclareMathOperator{\aff}{aff}
  
\DeclareMathOperator{\Hom}{{Hom}} 
\DeclareMathOperator{\Ext}{{Ext}}
\DeclareMathOperator{\sHom}{{\mathscr{H}om}}

\DeclareMathOperator{\Hilb}{{Hilb}}
\DeclareMathOperator{\Tot}{{Tot}}

\DeclareMathOperator{\Spec}{{Spec}} \DeclareMathOperator{\tr}{tr}

\DeclareMathOperator{\Aut}{Aut}
\DeclareMathOperator{\nil}{nil}
 \DeclareMathOperator{\End}{End}

\DeclareMathOperator{\Coh}{Coh}

\DeclareMathOperator{\Gm}{\bbG_m}
 \DeclareMathOperator{\SL}{SL}

    \DeclareMathOperator{\Frac}{Frac}

   \DeclareMathOperator{\Can}{Can}

\DeclareMathOperator{\stab}{stab}

\DeclareMathOperator{\Crit}{Crit}

\DeclareMathOperator{\Gr}{Gr}

\DeclareMathOperator{\im}{im}

\DeclareMathOperator{\Stab}{Stab}

\DeclareMathOperator{\Rep}{R}

\newcommand{\surj}{\twoheadrightarrow}
\newcommand{\inj}{\hookrightarrow}
\newcommand{\isom}{\xrightarrow{\simeq}}

\newcommand{\pt}{\mathrm{pt}}

\newcommand{\Q}{\bbQ}
\newcommand{\N}{\bbN}

\DeclareMathOperator{\pr}{pr}

\DeclareMathOperator{\BM}{BM}

\newcount\cols
{\catcode`,=\active\catcode`|=\active
 \gdef\Young(#1){\hbox{$\vcenter
 {\mathcode`,="8000\mathcode`|="8000
  \def,{\global\advance\cols by 1 &}%
  \def|{\cr
        \multispan{\the\cols}\hrulefill\cr
        &\global\cols=2 }%
  \offinterlineskip\everycr{}\tabskip=0pt
  \dimen0=\ht\strutbox \advance\dimen0 by \dp\strutbox
  \halign
   {\vrule height \ht\strutbox depth \dp\strutbox##
    &&\hbox to \dimen0{\hss$##$\hss}\vrule\cr
    \noalign{\hrule}&\global\cols=2 #1\crcr
    \multispan{\the\cols}\hrulefill\cr%
   }
 }$}}
}

\newtheorem{thm}{Theorem}[subsection]
\newtheorem{theorem}{Theorem}[subsection]

\newtheorem{thmintro}{Theorem}

\newtheorem{defn}[thm]{Definition}
\newtheorem{definition}[thm]{Definition}

\newtheorem{lmm}[thm]{Lemma}
\newtheorem{lemma}[thm]{Lemma}

\newtheorem{rmk}[thm]{Remark}
\newtheorem{remark}[thm]{Remark}

\newtheorem{prp}[thm]{Proposition}
\newtheorem{proposition}[thm]{Proposition}
\newtheorem{prop}[thm]{Proposition}

\newtheorem{assumption}[thm]{Assumption}

\newtheorem{exa}[thm]{Example}
\newtheorem{example}[thm]{Example}

\newtheorem{cor}[thm]{Corollary}

\newcommand{\C}{{\bf C}}
\newcommand{\R}{{\bf R}}
\newcommand{\Z}{{\bf Z}}

\usepackage{mathtools}
\newcommand{\seq}{\coloneqq}

\title{Cohomological Hall algebras and categories of line operators
of $4d$ $\mathcal{N}=2$ gauge theories}

\author {Ryo Fujita, Yan Soibelman, Yaping Yang, Gufang Zhao}

\begin{document}
\maketitle

\begin{abstract}
 We study standard modules of the cohomological Hall algebra (COHA) associated with a quiver with potential. We establish a sufficient condition for these modules to be equivariantly formal, and obtain criteria under which the standard module is a highest weight module. We apply these results to construct a triangulated category, which we call the category of lines, and, under additional hypotheses, a tensor product on it. In the case of an ADE Dynkin quiver, we establish a monoidal equivalence, in the classical limit $\hbar=0$, between the category of lines and the category of (half) BPS line operators in $4\mathrm{d}\,\, \mathcal N=2$ pure gauge theory, as constructed by Braverman, Finkelberg, and Nakajima and further developed by Cautis and Williams.
\end{abstract}

\tableofcontents

\section{Introduction}

A (small) 3-dimensional Calabi-Yau category (3CY category for short) is a triangulated $A_\infty$-category with Serre duality in dimension 3. Geometrically such categories arise from dg-enhanced categories of coherent sheaves on 3-dimensional Calabi-Yau manifolds. Algebraically they arise from Quillen-smooth algebras (e.g. path algebras of quivers) endowed with a potential.\footnote{ A potential is a cyclically invariant polynomial in arrows of the quiver.} An important algebraic object associated with a 3CY category endowed with a t-structure is the Cohomological Hall algebra (COHA for short)  introduced and studied in \cite{KS}. In particular the factorization structure on COHA discovered in loc.\ cit. underlies many  applications of COHAs to representation theory and mathematical physics, e.g. to quantum groups and vertex operator algebras. The relation of COHAs to cluster algebras is based on the  wall-crossing formulas from \cite{KS}, \cite{KS08}. 

This paper is devoted to another interesting relation of COHA.  Namely, we will discuss its relation to the category of line operators in $4d\,\,  \mathcal{N}=2$ gauge theory.

\subsection{Category of line operators}\label{subsec:intro-lines}

Physicists suggest that with a  four-dimensional $\mathcal N=2$ quantum field theory  one can associate the category of half-BPS line operators (sometimes it is called the {\it  category of line operators} or simply  the {\it category of lines}). The latter is expected to be an abelian meromorphic tensor category in the sense of \cite{S97}, endowed with a factorization structure.

For pure gauge theory with gauge group $G$, the category of line
operators is modelled by equivariant coherent sheaves on the affine
Grassmannian $\Gr_G$, and its abelian version by the coherent Satake
category of perverse coherent sheaves on $\Gr_G$ \cite{BFM05,CW18}.
For a gauge theory with matter, given by a representation $N$ of $G$,
Cautis and Williams \cite{CW23} replace $\Gr_G$ by the space of triples
$\calR_{G,N}$ of Braverman, Finkelberg and Nakajima \cite{BFN18}.

In this paper we propose an approach to the category of line
operators based on the notion of a \emph{Calabi--Yau datum}.
The latter gives us a $3$-dimensional Calabi--Yau category with
a t-structure associated with a quiver with potential, together
with a pair of dual lattices which are used for coloring simple
objects of the category.

We propose a construction of the category of lines  using the graded duals of the
standard modules over COHA associated with a framed quiver with potential. More precisely, the construction uses the notion of critical COHA \cite{KS,D},
its action on the critical cohomology of the moduli of framed
representations of quivers, as well as the critical stable
envelopes of \cite{COZZ1}.
The equivariant parameter $\hbar$ in this story is the deformation
quantization parameter, so we can take the classical limit by setting $\hbar=0$.

\subsection{Expected properties of the category of lines}\label{subsec:intro-properties}

From the physics perspective, the category of line operators is
obtained by a holomorphic-topological twist of a supersymmetric
quantum field theory. Half-BPS line defects of the latter become
objects of the category of line operators in the twisted theory.

Before describing our construction, let us recall three properties
expected of the category of lines. These properties serve as a guide
for our approach.

\paragraph{The abelian heart.}
There should be a $t$-structure on the derived category of lines such
that the tensor product is exact. Its heart is the abelian category
of lines.

For pure gauge theory, Cautis and Williams
\cite[Theorems~2.2 and~2.3]{CW18} proposed the perverse coherent
$t$-structure on $\Gr_G$, whose heart is of finite length and closed
under convolution. Let $\omega_i^\vee$ be a fundamental coweight.
For $\ell\in\Z$, consider the shifted line bundle
\[
 \calE_{i,\ell}\seq\calO(\ell)|_{\overline{\Gr}{}^{\omega_i^\vee}}
 \bigl[\tfrac12\dim\Gr^{\omega_i^\vee}\bigr]
\]
on the fundamental Schubert variety, where half-integer shifts are
understood as in \cite[\S~2.1]{CW18}.

\paragraph{Factorization structure and meromorphic braiding.}
The category of lines is expected to carry compatible monoidal and
factorization structures. Together they should define a monoidal
structure on a chiral category in the sense of Raskin
\cite[Definition~6.2.1]{Ras14}. This is called a chiral
$E_1$-category in \cite[\S~1]{CW18}.

By an Eckmann--Hilton argument, this compatibility gives rise to a
meromorphic $R$-matrix. Cautis and Williams show that the leading
terms at the origin of the meromorphic $R$-matrices form a system of
renormalized $r$-matrices in the sense of Kang, Kashiwara, Kim and Oh
\cite{KKKO15,KKKO18}. For pure gauge theory see
\cite[Theorems~1.1 and~5.10]{CW18}, and for the case with matter see
\cite[Theorem~1.2]{CW23}. For the related formalism of meromorphic
tensor categories, see \cite{S97} and \cite[Example~4.5]{CW18}.

\paragraph{Cluster structure.}
Simple objects of the heart of the $t$-structure (simple lines) are
expected to endow the Grothendieck ring of the category of lines
with the structure of a quantum cluster algebra, whose exchange
quiver is the BPS quiver of the theory
(\cite{GMN}, see also \cite[\S~1.3]{CW23}).

For pure gauge theory with $G=\GL_n$, the coherent Satake category
is a monoidal categorification of a quantum cluster algebra
\cite[Theorem~1.3]{CW18}. The classes of the $\calE_{i,\ell}$ with
$\ell\in\{0,1\}$, up to a shift of the loop grading, form an initial
cluster \cite[Theorem~1.8]{CW18}, and the exchange quiver is the BPS
quiver of pure $\mathrm{SU}(n)$ gauge theory up to frozen vertices.
The analogous statement for all finite types is conjectured in
\cite[Conjecture~1.10]{CW18}.

\paragraph{Our approach.}
In the present paper, we construct a triangulated category of lines
from the standard modules of COHA. Critical stable envelopes give a
factorization of these modules after localization in the equivariant
parameters. Under additional hypotheses,
we construct an integral tensor product on the category of lines and
identify its classical limit with convolution on the
Beilinson--Drinfeld Grassmannian in type $ADE$.

\subsection{Calabi-Yau data and the category of lines}\label{subsec:intro-construction}

Our aim is to construct a category of lines from a three-dimensional
Calabi--Yau datum $\calC$. For the data of quiver type, the key is to vary
the framing. Each framing gives a standard module over the corresponding COHA.
Splitting the framing gives maps between these modules which, upon
dualizing, define the multiplication on the associated graded algebra. We use this
algebra for the definition of the category of lines.

\paragraph{Calabi--Yau data and framings.}
A Calabi--Yau datum consists of a $3$-dimensional Calabi--Yau category
with a $t$-structure, a pair of lattices $X_*$ and $X^*$ in perfect
duality, and a lattice coloring of the simple objects of the heart
(Definition~\ref{CY datum}). \footnote{The two lattices correspond to the
electric and magnetic charge lattices of a gauge theory.}

Let $(\mathsf{Q},\mathsf{W})$ be a symmetric quiver with potential,
with vertex set $I$, and let $D$ be a torus acting on $\C\mathsf{Q}$
and preserving the cyclic class of $\mathsf{W}$ (i.e. preserving the image of $\mathsf{W}$ in $\C\mathsf{Q}/[\C\mathsf{Q},\C\mathsf{Q}]$). The lattice coloring
is given by maps $f\colon I\to X_*$ and $g\colon I\to X^*$ satisfying
\[
 \langle f(i),g(j)\rangle=
 \begin{cases}
  -\#\{\text{arrows from $i$ to $j$}\}, & i\ne j,\\
  1+\#\{\text{loops at $i$}\}, & i=j.
 \end{cases}
\]
A basis $B$ of $X_*$ in which the $f(i)$ have nonnegative coordinates
determines a framed quiver $\mathsf{Q}^\heartsuit$ with framing vertices
indexed by the dual basis $B^*$. A framing $w\in\N[B^*]$ gives the
effective framing $\langle f(i),w\rangle$ at vertex $i$
(\S\ref{category of line operators}). We retain the label $w$ and
write $v\in\N^I$ for the gauge dimension vector.

\paragraph{Standard and costandard modules.}
Choose a framed potential $\mathsf{W}^\heartsuit_w=\mathsf{W}+\mathsf{f}_w$
extending $\mathsf{W}$. Throughout the paper, we write $\mathsf{W}$
both for the potential and for the function $\tr(\mathsf{W})$ it
induces on each representation space. We use the same convention for
$\mathsf{W}^\heartsuit_w$ and $\mathsf{f}_w$.
Let $\calM(v,w)$ be the moduli space of stable framed representations,
$\pi_{v,w}\colon\calM(v,w)\to\calM_0(v,w)$ the projective morphism
to the affine GIT quotient, and $\calL(v,w)=\pi_{v,w}^{-1}(0)$ its central
fiber. Write $G_w=G(w,\mathsf{f}_w)\subseteq\GL_w\times D$ for the chosen
subgroup preserving the potential and $R_{G_w}=H^*_{G_w}(\pt)$.

We define the \emph{costandard module} and the \emph{standard module},
respectively, by
\begin{equation}\label{eq:intro-std}
\begin{aligned}
 \check{\bfV}_w
 &=\bigoplus_{v\in\N^I}
 H^*_{c,G_w}\bigl(\calM(v,w),\varphi_{\mathsf{W}^\heartsuit_w}\bigr)^\vee,\\
 \bfV_w
 &=\bigoplus_{v\in\N^I}
 H^*_{c,G_w}\bigl(\calM(v,w),\varphi_{\mathsf{W}^\heartsuit_w}\bigr)^\vee_{\calL(v,w)}.
\end{aligned}
\end{equation}
We write $\check{\bfV}_w(v)$ and $\bfV_w(v)$ for the respective
summands indexed by $v$, suppressing the dependence on $\mathsf{f}_w$
and $G_w$.
The subscript $\calL(v,w)$ in the second line denotes support on the central
fiber. For $v=0$ both spaces are free of rank one over $R_{G_w}$.
Their canonical generator $v_\emptyset$ is the highest weight vector
(Definition~\ref{def:hw-vector}).

The nilpotent COHA $\calH_{\nil}$ of $(\mathsf{Q},\mathsf{W})$ acts
on both modules by Hecke correspondences. These actions factor through
the critical convolution algebra $\calA(w,\mathsf{f}_w)$ via the homomorphism
$\omega^+$ of \eqref{eq:omegaplus}
(Proposition~\ref{prop:fromHalltoconv}). 
Assume there is an algebra $\calY_{G_w}$, which acts on the standard and costandard modules and their tensor products, such that it contains the Hecke operators, their transposes and the
tautological classes (\S\ref{subsec:calY}). One example is the cohomological critical convolution algebra of Varagnolo and
Vasserot \cite[Proposition~2.11]{VV23a}. At the level of operators
on localized critical cohomology, another example is the RTT Yangian of Cao, Okounkov, Zhou and Zhou
\cite[\S4.1]{COZZ2} for fixed framing $w$.

\paragraph{Algebra and coalgebra structures.}
Let us now vary the framing. Fix a monoid of framings $\Gamma$ and a
compatible family of potentials $\mathsf{f}=(\mathsf{f}_w)_{w\in\Gamma}$ as in
Assumption~\ref{assumption:beta_family}. For $w=w_1+w_2$ the torus action via
scaling the two summands of the framing space gives rise to the action on the moduli space.
On its fixed locus the potential splits as $\mathsf{W}^\heartsuit_{w_1}\boxplus \mathsf{W}^\heartsuit_{w_2}$.
We require the splitting tori to preserve the framed potentials.
Let $\bfV^\hbar(\mathsf{f})=\bigoplus_{w\in\Gamma}\bfV_w$.

In order to formulate the theorem below  (see part~\textup{(3)}) we set $G=G_w$ and assume that the
coproduct \eqref{eq:coA} induced by stable envelopes maps
$\calY_G$ into $\calY_{G_{w_1}}\otimes\calY_{G_{w_2}}$ for every
decomposition $w=w_1+w_2$.

\begin{thmintro}\label{thmintro:A}
For a symmetric $D$-invariant Calabi--Yau datum of quiver type and
a family $\mathsf{f}$ as above, the critical stable envelopes of
\cite{COZZ1} have the following properties:
\begin{enumerate}[(1)]
\item They endow
$\check{\bfV}^\hbar(\mathsf{f})=\bigoplus_{w\in\Gamma}\check{\bfV}_w$
with the structure of an associative $H_D^*(\pt)$-algebra.
The  multiplication preserves highest weight vectors.
\item They give a coassociative coproduct on
$\bfV^\hbar(\mathsf{f})$, with components
\[
 \Delta^{\rm fr}_{w_1,w_2}\colon \bfV_w\longrightarrow
 (\bfV_{w_1}\boxtimes \bfV_{w_2})
 \otimes_{R_{G_{w_1}}\otimes R_{G_{w_2}}}R_{G_w},
 \qquad w=w_1+w_2.
\]
\item The maps in (1) and (2) are $\calY_G$-linear, with $\calY_G$ acting
on the tensor products via the coproduct~\eqref{eq:coY}.
\end{enumerate}
\end{thmintro}

For the details see  Propositions~\ref{prp:DPalgebra} and~\ref{prop:Commuting},
\eqref{coprod:std} and Lemma~\ref{lem:module_homomorphism}.

\paragraph{The category of lines.}
For the construction of the category of lines we use the graded duals of
the standard modules. Denote
\[
 S_{\mathsf{f}}=\bigoplus_{w\in\Gamma}\bfV_w^{\vee_{R_{G_w}}},
 \]
where the notation in the RHS means the dual  taken over the base ring $R_{G_w}$. Then
$ S_{\mathsf{f}}$ is an associative algebra with multiplication determined by 
$
 \langle u_1u_2,x\rangle
 =\langle u_1\boxtimes u_2,\Delta^{\rm fr}_{w_1,w_2}(x)\rangle$, 
for 
$u_i\in \bfV_{w_i}^{\vee_{R_{G_{w_i}}}}$
and $x\in \bfV_{w_1+w_2}$. The triangle identity for stable envelopes
(Theorem~\ref{thm:triangleLemma}) gives associativity, and the empty
framing gives the unit. 

Let $\calY$ be a graded Hopf algebra. Assume that $\calY^{\mathrm{cop}}$ acts
on each $\bfV_w$ through $\calY_{G_w}$ and that these actions are
compatible with the coproduct \eqref{eq:coY}. With the dual actions
of \S\ref{category of line operators}, $S_{\mathsf{f}}$ is an algebra in
the category of  $\calY$-modules. For such an algebra $S_{\mathsf{f}}$ we denote by
$\operatorname{mod}^{\bullet}(\calY\ltimes S_{\mathsf{f}})$ the exact category of graded
left modules over the smash product which are finitely generated over $S_{\mathsf{f}}$.

The summand of $S_{\mathsf{f}}$ of framing $w$ is defined
over the equivariant parameter ring $R_{G_w}$.
For example, for a dominant coweight $\lambda=\sum_i m_i\omega_i^\vee$
and $\GL_\lambda=\prod_i\GL_{m_i}$, we write
\[
 R_\lambda\seq H^*_{\GL_\lambda}(\pt)=\C[\Hilb^\lambda],
 \qquad R_\lambda^\hbar\seq R_\lambda[\hbar].
\]
Here $\Hilb^\lambda$ parametrizes $\lambda$-colored divisors on
$\mathbb A^1$. The additional parameter $\hbar$ records the
$\C^\times_\hbar$-equivariance.

For the construction of the tensor product of lines, it is
convenient to fix the charge $\lambda$ and vary the level $\ell$.
Let $\bfV_{\lambda,\ell}$ be a family of standard modules over
$R_\lambda^\hbar$ indexed by the level $\ell\geq0$, and define
\[
 S_\lambda=\bigoplus_{\ell\geq0}
 \bfV_{\lambda,\ell}^{\vee_{R_\lambda^\hbar}},
\]
using restricted graded duals as in \S\ref{hb:subsec:main}, with
multiplication dual to splitting the level. For the tripled quiver of
Example~\ref{ex:QuiverVar}, we take
$\bfV_{\lambda,\ell}=\bfV^\hbar(\ell,\lambda)$,
of framing $\ell\lambda$.
The distinction between splitting the level at fixed charge
and splitting the charge at fixed level is explained in
Remark~\ref{rmk:equalspin}.

In the noetherian setting we take finite $\calY$-lattices, that is,
finite graded projective $R_\lambda^\hbar$-modules with a compatible
graded action of $\calY$. For every $\lambda$, fix a category $\mathcal C_\lambda$
of $\calY$-lattices satisfying the assumptions of
\S\ref{category of line operators}. Let $\mathcal A_\lambda$ be the full subcategory of
$\operatorname{mod}^{\bullet}(\calY\ltimes S_\lambda)$
consisting of modules $M=\bigoplus_j M_j$ such that each $M_j$
is a subquotient of an object of the dual category
$\mathcal C_\lambda^\vee$. Here the lattices are closed under
duals, so $\mathcal C_\lambda^\vee=\mathcal C_\lambda$.
We define the \emph{derived category of lines of charge $\lambda$}
by
\[
 \mathrm{DLine}_\hbar^{\lambda,\mathrm{lat}}
 \seq D^b(\mathcal A_\lambda/\mathrm{tor})
 \qquad\text{(Definition~\ref{def:DLineP}),}
\]
where $\mathrm{tor}$ denotes the modules vanishing in sufficiently
large levels. For the weightwise version of this definition, where
the two coefficient categories must be distinguished, see
\S\ref{category of line operators}.
We also consider the category
\[
 \mathrm{DLine}(\calC)
 \seq D^b\!\left(\operatorname{mod}^{\bullet}
       (\calY\ltimes S_{\mathsf{f}})\right)
 \qquad\text{(Definition~\ref{def:DLine}),}
\]
which is defined without the choice of the $\mathcal C_\lambda$, and refer to
\S\ref{category of line operators} for the differences between the two definitions.

\paragraph{The tensor product on the category of lines.}
Let us discuss the tensor product of two objects of the category
of lines (sometimes we call such objects simply {\it lines})
of charges $\lambda_1$ and $\lambda_2$. It has charge
$\lambda=\lambda_1+\lambda_2$ and its construction
does not require the two colored divisors to have disjoint supports.

The factorization of standard modules given by critical stable
envelopes after localization in the equivariant parameters
(Lemma~\ref{lem:Sigma-stab}) suggests a localized monoidal
structure on the category of lines.

Motivated by convolution on the affine Grassmannian, we construct
an \emph{integral} tensor product $\circledast$ by derived saturation,
restriction to the diagonal and graded $\hbar$-adic completion
(Definition~\ref{def:monoidalDP}). Under the noetherian and resolution hypotheses and
the assumptions on quantization data in
\S\ref{category of line operators}, we obtain a bifunctor,
triangulated in each variable,
\[
 \circledast\colon
 \mathrm{DLine}_\hbar^{\lambda_1,\mathrm{lat}}\times
 \mathrm{DLine}_\hbar^{\lambda_2,\mathrm{lat}}
 \longrightarrow
 \mathrm{DLine}_\hbar^{\lambda_1+\lambda_2,\mathrm{lat}}.
\]

For example, let $M_i=S_{\lambda_i}\otimes_{\C}U_i$,
where each $U_i$ is a finite-dimensional vector space in
level zero on which $\calY$ acts through the counit.
Under the hypotheses of Example~\ref{ex:DLine-stab},
we recover the equal-level product defined by critical
stable envelopes,
\[
 M_1\circledast M_2\cong M_1\otimes_{\mathrm{Stab}}M_2.
\]

The construction is more involved when $\calY$ acts
nontrivially on $U_i$. We illustrate this difficulty
in the example of $\PGL_2$ in \S\ref{subsec:intro-Gr}.

In \S\ref{hb:subsec:standard} we give examples of RTT
data\footnote{By RTT data we mean a description of a quantum
group in terms of the quantum $R$-matrix.}
and state without proof that they satisfy the hypotheses for constructing
$\circledast$ in types $A$ and $D$ with
$\lambda_1=p\omega_1^\vee$ and $\lambda_2=q\omega_1^\vee$,
where $1$ is an end vertex of $A_n$ or the vector vertex of $D_n$.

Under the hypotheses of
Theorem~\ref{hb:thm:comparison-schubert}, derived specialization
of $\circledast$ at $\hbar=0$ recovers equivariant coherent
convolution.
We explain this comparison in
\S\ref{subsec:intro-Gr}.

\subsection{Relation to the Beilinson--Drinfeld Grassmannian}
\label{subsec:intro-Gr}

Let $Q$ be a Dynkin quiver of type $ADE$, and let $G$ be the adjoint
group with Lie algebra $\fg=\fg_Q$. For the tripled quiver
$\mathsf{Q}=\widehat Q$, we compare our construction with the
description of line operators in pure $4d \,\,\mathcal N=2$ gauge theory
by equivariant coherent sheaves on the affine Grassmannian
\cite{BFM05,CW18,CW23}.

For a maximal torus $T\subset G$, the root datum of $G^\vee$ gives
$X_*=X^*(T)$ and $X^*=X_*(T)$ (Example~\ref{ex:CY-root-lattices}).
\footnote{Thus the magnetic charge is a coweight of $G$.} For a dominant coweight
$\lambda=\sum_i\lambda_i\omega_i^\vee$ and a level $\ell\geq1$,
take $w=\ell\lambda$ and let $\gamma(\ell,\lambda)$ have $\lambda_i$
Jordan blocks of size $\ell$ at vertex $i$. The framing potential is
given by
\[
 \mathsf{f}_w=\tr(\epsilon(i\cdot j))+f_\gamma,
 \qquad f_\gamma=\langle\mu_w,\gamma\rangle
 \qquad\text{(Example~\ref{ex:QuiverVar})}, 
\]
where $\tr(\epsilon(i\cdot j))$ is the usual potential as seen in the Nakajima quiver variety $M(v, w)$, and 
$\mu_{w}: M(v, w)\to \mathfrak{gl}_{w}^*$ is the moment map.  The pairing $\langle\mu_w,\gamma\rangle$ where $\gamma$ is an arbitrary nilpotent is a function on $ M(v, w)$. 

Let  $\bfV^\hbar(\ell,\lambda)$ be the resulting standard module $\bfV_{\ell\lambda}$.
We also use the notations $\Hilb^\lambda=\Spec R_\lambda$ and
$K_\lambda^\hbar=\Frac(R_\lambda^\hbar)$.

Let $\Pi^\lambda\colon X^\lambda=\overline{\Gr}{}^\lambda_{\Hilb^\lambda}
\to\Hilb^\lambda$ be the global Schubert variety with determinant
line bundle $\calL$ (\S\ref{sec:globalaff}). Denote
$\calO(\ell)=\calL^{\otimes\ell}$. At fixed charge $\lambda$ we compare
\[
 S_\lambda=\bigoplus_{\ell\geq0}
 \bfV^\hbar(\ell,\lambda)^{\vee_{R_\lambda^\hbar}},
 \qquad
 A_\lambda=\bigoplus_{\ell\geq0} H^0(X^\lambda,\calO(\ell)).
\]
At $\hbar=0$, we consider the category
\[
 \mathrm{DLine}_0^\lambda
 \seq D^b\bigl(\operatorname{mod}^{\bullet}_{\mathrm{int}}
        (U(\fg[t])\ltimes A_\lambda)/\mathrm{tor}\bigr).
\]
Here the subscript $\mathrm{int}$ denotes the integrability
condition under which the $\fg[t]$-action corresponds to
a $G[t]$-equivariant structure on the associated sheaf
(see \S\ref{hb:subsec:families}).

\begin{thmintro}\label{thmintro:B}
Let $\mathsf{Q}=\widehat Q$ be a tripled Dynkin quiver of type $ADE$.
Assume the hypotheses of Theorem~\ref{prp:filtration}. 
\begin{enumerate}[(1)]
\item For every nonzero dominant coweight $\lambda$ and every
$\ell\geq1$, there is an isomorphism of graded
$U(\fg[t])\otimes R_\lambda^\hbar$-modules
\[
 H^0(X^\lambda,\calO(\ell))[\hbar]
 \cong
 \bigl(\gr_F\bfV^\hbar(\ell,\lambda)\bigr)^{\vee_{R_\lambda^\hbar}}.
\]
Here $F$ is the filtration induced by the cohomological grading, with
$\hbar$ in filtration degree zero 
(Definition~\ref{def:hbar-filtration}).
\item The equivariant Serre equivalences \eqref{hb:eq:Gamma} give
an equivalence of monoidal categories
\[
 \Gamma=\bigoplus_{\lambda\in X_{*}^+(T)}\Gamma_\lambda\colon
\Big(\bigoplus_\lambda D^b\Coh_{G(\calO)\rtimes\Gm}(X^\lambda),\star\Big)
 \xrightarrow{\sim}
 \Big(\bigoplus_\lambda\mathrm{DLine}_0^\lambda,\circledast_0\Big),
\]
where $\star$ denotes convolution and $\circledast_0$ is the classical
product given by \eqref{eq:schubert-twisted-diagonal} modulo level torsion.
\end{enumerate}
\end{thmintro}

We write $\mathrm{DLine}_\hbar^\lambda$ for the category
obtained by dropping the lattice condition in the definition
of $\mathrm{DLine}_\hbar^{\lambda,\mathrm{lat}}$
(see \S\ref{category of line operators}).
We denote by
$\bar M=M\otimes^{\mathbb L}_{\C[\hbar]}\C$
the derived specialization at $\hbar=0$, keeping the nilpotent $\gamma$ fixed.

For $\lambda=\lambda_1+\lambda_2$, let
$M_1\in\mathrm{DLine}_\hbar^{\lambda_1}$ and let $M_2$ be a
bounded complex of graded $\calY$-equivariant
$S_{\lambda_2}$-modules.
Assume that the hypotheses of
Theorem~\ref{hb:thm:comparison-schubert}\textup{(3)}
hold for the global Schubert family at $(\lambda_1,\lambda_2)$
and the pair $(M_1,M_2)$.
Set $\calF_i\seq\Gamma_{\lambda_i}^{-1}(\bar M_i)$ for $i=1,2$.
Then, modulo level torsion, there are natural isomorphisms
\[
 \overline{M_1\circledast M_2}
 \cong (\bar M_1\circledast_0\bar M_2)\{\delta\}
 \cong \Gamma_\lambda(\calF_1\star\calF_2^{\rm ad})\{\delta\},
\]
where $\{\delta\}$ denotes the shift of the internal grading and
$\calF_2^{\rm ad}$ is $\calF_2$ equipped with the adjoint
linearisation introduced in
Theorem~\ref{hb:thm:comparison-schubert}\textup{(3)}.

For every nonzero dominant coweight $\lambda$, take $w=\ell\lambda$
and $\gamma=\gamma(\ell,\lambda)$. Theorem~\ref{thmintro:C} and
dimensional reduction give freeness of the weight spaces and highest
weight generation over the spherical algebra. For the Yangian action
in Theorem~\ref{thmintro:B}, the same generation statement follows
when the image of \eqref{eq:YangiantoY} contains the spherical generators.

\paragraph{Example:  $G=\PGL_2$.}
Let us illustrate Theorem \ref{thmintro:B} in the example  $G=\PGL_2$. 

Let $\omega^\vee$ be the fundamental coweight.  The local Schubert
variety $\overline{\Gr}^{\omega^\vee}$ is $\mathbb P^1$ and its global version is
$\mathbb P^1\times\mathbb A^1$. On the quiver side there is one
gauge vertex with one loop. At level $\ell$ the framing space is
$\C^\ell$ and $\gamma$ is a single Jordan block. Dimensional reduction along the loop gives, up to
cohomological shifts (Lemma~\ref{lem:standard-module-dimred}),
\[
 \bfV^\hbar(\ell,\omega^\vee)\cong
 \bigoplus_{v=0}^{\ell}
 H^*_{c,C_\gamma}\bigl(T^*\Gr(v,\ell),\varphi_{f_\gamma}\bigr)
 ^\vee_{\Gr(v,\ell)}.
\]
Here the support
$\Gr(v,\ell)$ is the zero section of the cotangent bundle of the Grassmannian $\Gr(v,\ell)$.
For $0\leq v\leq\ell$, the unique $\gamma$-stable
$v$-dimensional subspace is $\ker\gamma^v$.
Write $R=R_{\omega^\vee}^\hbar=\C[z,\hbar]$, where $z$ is the framing parameter.
Theorem~\ref{thmintro:B} yields an
isomorphism of $U(\mathfrak{sl}_2)\otimes_\C R$-modules
\[
 \bfV^\hbar(\ell,\omega^\vee)\cong\Sym^\ell(\C^2)\otimes_\C R.
\]
Dualizing and varying the level, we recover at $\hbar=0$
the section algebra
\[
 \bigoplus_{\ell\geq0}H^0(\mathbb P^1,\calO(\ell))\otimes_\C\C[z]
 \cong\C[z][x,y].
\]
The variables $x,y$ have level one and $z$ has level zero.
Relative $\operatorname{Proj}$ gives $\mathbb P^1\times\mathbb A^1$.
Over $z=0$, retaining the origin in the affine cone gives the
Drinfeld--Pl\"ucker compactification $[\C^2/\Gm]$ of $\mathbb P^1$
(Example~\ref{ex:compactX}).

For charge $2\omega^\vee$, consider the global Schubert family
\[
 \Pi^{2\omega^\vee}\colon X^{2\omega^\vee}\longrightarrow
 \Hilb^{2\omega^\vee}\cong\operatorname{Sym}^2(\mathbb A^1).
\]
Its fiber over $a+b$ is $\mathbb P^1\times\mathbb P^1$ for $a\ne b$.
Over $2a$ the fiber is the quadric cone $\overline{\Gr}{}^{2\omega^\vee}$.
The local convolution morphism
$
 m\colon \mathbb F_2\cong
 \overline{\Gr}{}^{\omega^\vee}\tilde\times
 \overline{\Gr}{}^{\omega^\vee}
 \longrightarrow \overline{\Gr}{}^{2\omega^\vee}
$
contracts the unique $(-2)$-section $B_a$ of the Hirzebruch surface
$\mathbb F_2$ to the vertex of the cone
(see the example following \eqref{eq:funtilde}).

This example also illustrates the role of the coefficients in
convolution. Take $\calF_1=\calO$ and
$\calF_2=\calO\otimes\mathfrak{sl}_2$. Over the divisor $2a$, the jet group acts on $\mathfrak{sl}_2$
by evaluation at $a$ followed by the adjoint representation
of $\PGL_2$. Ignoring this action in the
stable-envelope tensor product formula of Example~\ref{ex:DLine-stab}
amounts to ordinary extension of scalars and gives the trivial bundle
$\calO_{B_a}^{\oplus 3}$ on the exceptional curve. In the convolution
$\calF_1\star\calF_2=Rm_*(\calF_1\tilde\boxtimes\calF_2)$,
the twisted external product retains the adjoint action.
Example~\ref{ex:twist-counterexample} gives
\[
 (\calF_1\tilde\boxtimes\calF_2)|_{B_a}
 \cong \End_0\bigl(\calO(1)\oplus\calO(-1)\bigr)
 \cong \calO(2)\oplus\calO\oplus\calO(-2).
\]

\subsection{Highest weight generation and equivariant formality}
\label{subsec:intro-hwg}
Theorem~\ref{thmintro:B} uses highest weight generation for the
chosen action of $\calY_{G_w}$. We prove a general result for the
spherical algebra of the tripled quiver.

Let $Q$ be a finite loopless quiver, $w\in\N^I$, $\gamma\in\mathfrak{gl}_w$ nilpotent and
$K\subseteq C_\gamma$ a connected closed subgroup, where $C_\gamma$ is
the subgroup defined in \eqref{eqn:C_gamma}.
Set $R_K=H^*_K(\pt)$.
Dimensional reduction along the loops identifies the standard module
$\bfV_\gamma^{\hbar,K}$, up to a shift, with
\[
 \bfH_\gamma^K=\bigoplus_v\bfH_\gamma^K(v),\qquad
 \bfH_\gamma^K(v)=
 H^*_{c,K}\bigl(M(v,w),\varphi_{f_\gamma}\bigr)^\vee_{L(v,w)}
\]
(Lemma~\ref{lem:standard-module-dimred}). Here $M(v,w)$ is the
Nakajima quiver variety and $L(v,w)$ its central fiber.
Write $\bfH_\gamma(v)$ for the non-equivariant space.
For $\gamma=0$ we recover the Borel--Moore homology of $L(v,w)$
with Nakajima's Hecke action \cite{Nak99,Var00}.

Let $\calY_K^{\mathrm{sph},\Lambda}$ denote the $R_K$-algebra
of operators on $\bfH_\gamma^K$ generated by the tautological classes
and the Hecke operators of degrees $ke_i$ for $i\in I$ and $k\geq1$.
The superscript $\Lambda$ means that the doubled representation is required to be nilpotent, while the
extra loops are unrestricted (\S\ref{i1:sec:DR}).

\begin{thmintro}\label{thmintro:C}
Let $Q$ be a finite loopless quiver. For every framing vector
$w\in\N^I$, every nilpotent $\gamma\in\mathfrak{gl}_w$ and every
connected closed subgroup $K\subseteq C_\gamma$, the standard module
is generated by its highest weight vector,
\[
 \bfH_\gamma^K=\calY_K^{\mathrm{sph},\Lambda}v_\emptyset^\gamma.
\]
Each weight space $\bfH_\gamma^K(v)$ is equivariantly formal.
In particular, it is finite free over $R_K$, and forgetting equivariance
induces an isomorphism
$\bfH_\gamma^K(v)\otimes_{R_K}\Q\xrightarrow{\sim}\bfH_\gamma(v)$.
\end{thmintro}

By Corollary~\ref{corimU}\textup{(1)}, non-equivariant highest weight
generation is equivalent to the surjectivity of
\[
 \Upsilon_H(v)\colon\bfH_0(v)\longrightarrow\bfH_\gamma(v)
 \qquad\text{for every }v\in\N^I.
\]
This is condition~\eqref{C3} of \S\ref{hwgA:sec:quiver}.
Together with the Kirwan surjectivity theorem of McGerty and
Nevins \cite[Theorem~1.2]{MN18}, \eqref{C3} implies that the
equivariant Kirwan map to the fibre $f_\gamma^{-1}(1)$ is surjective
(Corollary~\ref{cor:hwg-kirwan}).

In two families we prove the stronger condition~\eqref{C2}, which
concerns each connected component of the fixed locus separately.

\begin{thmintro}\label{thmintro:D}
Let $Q$ be of type $A_n$ or $D_n$ ($n\geq4$ in type $D$) and
$w=Ne_1$, $N\in\N$, where $1$ is an end vertex of $A_n$ or the
vector vertex of $D_n$, respectively. Orient the edges towards $1$.
For every nilpotent $\gamma\in\mathfrak{gl}_w$, every $v\in\N^I$
and every connected component $F_\alpha$ of
$F=M(v,w)^{\C^\times_{\rm ctr}}$ for the action \eqref{hwgA:eq:action},
restriction induces a surjection
\[
 H^*(F_\alpha;\Q)\longrightarrow H^*(F_\alpha^\gamma;\Q),
 \qquad F_\alpha^\gamma=F_\alpha\cap\Crit(f_\gamma).
\]
\end{thmintro}

Since \eqref{C2} implies \eqref{C3}
(Proposition~\ref{prp:hwg-implications}), Theorem~\ref{thmintro:D}
gives a second proof of Theorem~\ref{thmintro:C} in these cases.

\subsection{An application to the Baumann--Kamnitzer--Knutson conjecture}
\label{subsec:intro-bkk}

Let $\Lambda$ be the preprojective algebra and $I(\lambda)$ the
injective $\Lambda$-module associated with $\lambda$.
At level one, Baumann, Kamnitzer and Knutson
\cite[Theorem~12.9]{BKK} established an isomorphism of
$\fg[t]$-modules
\[
H^0(\overline{\Gr}{}^\lambda,\calL)
 \cong H^\bullet(F_1(I(\lambda))),
\]
where $F_1(I(\lambda))$ is the variety of $\Lambda$-submodules
of $I(\lambda)$. %
Theorem~\ref{thmintro:B}\textup{(1)} provides a higher-level analogue of
this result in terms of critical cohomology. Indeed, under the
hypotheses of Corollary~\ref{cor:GrandDP}\textup{(1)}, we obtain
an isomorphism of $\fg[t]$-modules
\[
 H^0(X^\lambda,\calL^{\otimes\ell})[\hbar]
 \cong
 \bigl(\gr_F\bfV^\hbar(\ell,\lambda)\bigr)^{\vee_{R_\lambda^\hbar}}
\]
for every $\ell\geq 1$.

Under the same hypotheses, we deduce the numerical extra-compatibility
conjecture of Baumann, Kamnitzer and Knutson for
$Z=t^{-\lambda}\overline{\Gr}{}^\lambda$ and $I(\lambda)$
in all types $ADE$. More precisely, let $\lambda$ be any nonzero
dominant coweight, $\mu=\sum_i v_i\alpha_i$ and
$\gamma=\gamma(\ell,\lambda)$.
Specializing the above isomorphism at $\hbar=0$ and
$0\in\Hilb^\lambda$ and applying the rank formula in
Corollary~\ref{cor:hwg-kirwan}, we obtain
\[
 \dim\Gamma(Z,\calL^{\otimes\ell})_{-\mu}
= \dim\bfH_\gamma(v)
= \chi\bigl(L(v,\ell\lambda)^\gamma\bigr)
= \chi\bigl(\mathrm{Gr}_{\Lambda[t]}(v,I(\lambda)[t]/t^\ell)\bigr).
\]
Here $\mathrm{Gr}_{\Lambda[t]}(v,I(\lambda)[t]/t^\ell)$ denotes the quiver
Grassmannian of $\Lambda[t]$-submodules of $I(\lambda)[t]/t^\ell$
of dimension vector $v$. The last equality follows from
Lemma~\ref{lem:BKK-Grass}.
This gives an independent proof of the desired identity at every
positive level under the above hypotheses
(Proposition~\ref{prp:BKK-extra}(2)).
For an alternative proof in all types $ADE$ using the geometric
$q$-character formula of Hernandez--Leclerc, see
Remark~\ref{rmk:BKK-numerical}.

\subsection{Related work and perspectives}\label{subsec:intro-matter}

\paragraph{Affine quivers.}
Theorems~\ref{thmintro:A} and~\ref{thmintro:C} apply in particular
when $Q$ is a loopless quiver of affine type. Thus the standard
module of the tripled quiver is generated by its highest weight
vector for every framing and every nilpotent $\gamma$
(Theorem~\ref{thm:hwg}).

In type $A_{n-1}^{(1)}$ with $n\geq3$, Hernandez
\cite[Theorem~6.18]{Her07} established the $Q$-system for the
restrictions of Kirillov--Reshetikhin modules of the quantum
toroidal algebra to the corresponding quantum affine algebra.
As in finite type \cite[Lemma~3.6]{Ked08}, the exchange matrix
has the form
\[
 \begin{pmatrix}0&C\\-C&0\end{pmatrix},
\]
where $C$ is the Cartan matrix of $Q$.

For a framed affine component, the space of sections at a fixed
positive level can be infinite-dimensional after specialising the
parameters. In the definition of $\circledast$ in
\S\ref{hb:subsec:data}, we impose the finiteness conditions on
each level weight by weight.

\paragraph{Gauge theories with matter.}
For a gauge group $G$ and a matter representation $N$, Cautis and
Williams \cite{CW23} construct a category of line operators using
equivariant coherent sheaves on the space of triples $\calR_{G,N}$
of Braverman, Finkelberg and Nakajima \cite{BFN18}. The extension
of our approach to gauge theories with matter is the subject of
ongoing joint work with Ilya Dumanski.

\paragraph{BPS quivers and other constructions of line operators.}
For theories of class $S$ of type $A_1$, Gaiotto,
Moore and Neitzke \cite{GMN} describe line operators in terms of
laminations on a surface. In this description, skein relations
express products of intersecting curves in terms of their
resolutions. Allegretti and Shan \cite{AS} relate the skein
algebras of certain surfaces to quantized $K$-theoretic Coulomb
branches. For surfaces of genus zero with at least three boundary
components, Allegretti, Kim and Shan \cite[Corollary~1.2]{AKS}
obtain a monoidal categorification of the skein algebra using
the category of Cautis and Williams.

Motivated by the wall-crossing formulas of \cite{KS08,KS},
Gaiotto, Grygoryev and Li \cite{GGL} propose, for each Coulomb
vacuum, a monoidal functor from the category of line defects to
the category of bimodules over the COHA of the BPS quiver.
They conjecture that this functor is an equivalence.
For BPS quivers in four and five dimensions, see \cite{ACCERV}
and \cite{CDZ}, respectively.

DeHority, Latyntsev and Niu (work in progress) \cite{DLN} propose a refinement of
this construction using a category of bimodules over the BPS
algebra endowed with a spectral braiding. Jindal, Kaubrys and
Latyntsev \cite[\S0.5.4]{JKL} construct a vertex coproduct on
the COHA of a quiver with potential and discuss its interpretation
in terms of line operators in three-dimensional
holomorphic-topological theories arising on boundaries or
interfaces of four-dimensional theories. For the related proposal
of Hilburn and Yoo in three-dimensional $\mathcal N=4$ gauge
theories, see \cite[\S4.3]{WY} and the references therein.

Dimofte and Bramley (work in progress) \cite{DB} study the holomorphic-topological
twist by Tannakian methods. In their proposal, line operators
are modules over a BPS Yangian whose positive half is
conjecturally a COHA.

For pure gauge theory with simply-laced gauge group, the BPS
quiver is described in \cite{Ce}. Its representation stack contains
an open substack, associated with $W$-bosons, isomorphic to the
representation stack of the tripled quiver. The BPS quiver
itself is not symmetric and hence lies outside the scope of the
construction of the present paper.

\subsection*{Acknowledgements}
We thank Tudor Dimofte, Davide Gaiotto, Jiuzu Hong, Joel Kamnitzer,  Ian Le, Wei Li, Ivan Mirkovi\'c, Paul Zinn-Justin and Yehao Zhou for helpful discussions.  

R.~F.\ was supported by JSPS KAKENHI Grant Numbers JP23K12955 and JP26K16962. R.~F.\ thanks the hospitality of University of Melbourne during his visit in October 2024, where this work started.
Y.S.\ is partially supported by the NSF grant 2401518 and by the Simons travel grant MP-TSM-00001658. Y.S.\ thanks IHES for excellent research conditions during the time when part of this work was conducted. G.~Z.~is partially supported by the Australian Research Council via grants DE190101222 and DP210103081. Y.~Y.~is partially supported by DP210103081.

\subsection*{AI assistance disclosure}
OpenAI's Codex and Anthropic's Claude assisted with organizing and
compiling the LaTeX sources and with copyediting. Claude helped
identify a gap in the argument for highest weight generation in the
first version. 
Codex and Claude assisted in finding and
writing the general proof of Theorem~\ref{thmintro:C} in
Appendix~\ref{app:hwg}. The example in Appendix~\ref{app:purity-example}
was found by Claude and verified by the authors. Claude also assisted
in drafting some of the standard arguments in Sections~\ref{sec:hbar-deform}
and~\ref{hb:subsec:columns}, all of which were reviewed and rewritten
by the authors.
The examples in \S\ref{hb:subsec:standard} were developed with AI
assistance and independently checked by Codex and Claude. We state
the corresponding results without proof in the present paper.
The authors take full responsibility for the content
of this paper.

\part{Equivariant critical cohomology}

\section{Constructible sheaves}

\subsection{Pullback and pushforward on cohomology}\label{subsec:6-fun}
Let $X$ be a complex algebraic variety, and let $p_{X}\colon X\to \pt$ be the structure map of $X$. 
Let $D_{c}^b(X)$ be the bounded derived category of sheaves of $\Q$-vector spaces on $X$ with constructible cohomology sheaves. 
Denote by $\mathrm D_X$ the Verdier dual in $D_{c}^b(X)$.

Throughout, by a {\it constructible sheaf} on $X$ we mean an object of $D_{c}^b(X)$. For any constructible sheaf $\calF$ on $X$, we write 
\[\begin{gathered}\mathrm R\Gamma(X,\calF)\seq p_{X*}\calF,\qquad \mathrm R\Gamma_c(X,\calF)\seq p_{X!}\calF,\\ H^i(X,\calF)\seq H^i\mathrm R\Gamma(X,\calF),\qquad H_c^i(X,\calF)\seq H^i\mathrm R\Gamma_c(X,\calF),\\ H_c^*(X,\calF)^\vee\seq H_c^*(X,\calF)^{\vee_{\Q}}=H^*(\mathrm D_{\pt}\,\mathrm R\Gamma_c(X,\calF)),\qquad (U^{\vee_{\Q}})^d=(U^{-d})^*.\end{gathered}\]

Let $g\colon X\to Y$ be a  morphism. 
Let $\calF$ and $\calG$ be constructible sheaves on $X$ and $Y$ respectively.

\begin{defn}
\begin{enumerate}
\item 
Given a morphism $\calG \to g_{!}\calF$, we call the induced map 
\begin{equation}
g_{*}: H^*_{c}(X, \calF)^{\vee}\to 
H^*_{c}(Y, \calG)^{\vee},
\end{equation}
obtained by applying $\mathrm D_{\pt}\circ p_{Y!}$, the {\it pushforward} along $g$. 
\item Given a morphism $g_{!}\calF\to \calG$, the {\it pullback} along $g$ is the map \begin{equation}
g^{*}: H^*_{c}(Y, \calG)^{\vee}
\to H^*_{c}(X, \calF)^{\vee}
\end{equation}
induced by applying $\mathrm D_{\pt}\circ p_{Y!}$.
\end{enumerate}
\end{defn}
\begin{exa}\label{ex:push-pull} Recall that the adjoint pairs $(g_!,g^!)$ and $(g^*,g_*)$ come with units and counits.
The counit $g_!g^!\calG\to \calG $ defines a pullback  \[g^*\colon H^*_{c}(Y, \calG)^{\vee}\to H^*_{c}(X, g^!\calG)^{\vee} 
.\]

When $g$ is proper, the unit $\calG\to g_*g^*\calG=g_!g^*\calG$ defines a proper pushforward \[g_*\colon H^*_{c}(X, g^*\calG)^{\vee}\to 
H^*_{c}(Y, \calG)^{\vee}.\]
\end{exa}
\subsection{Convolution of constructible sheaves}
We collect here some results from \cite[\S~8.6]{CG}.

Following the conventions from  {\it loc. cit.}, for a constructible sheaf $\calF$ on $X$, we denote the Verdier dual $\sHom(\calF,\omega_X)$ by $\mathrm D_X\calF$. 
We have an isomorphism \cite[(8.3.6)(iii)]{CG} \begin{equation}\label{eqn:dual_tensor}
\Delta^!(\mathrm D_X\calF\boxtimes\calG)\cong\sHom(\calF,\calG),
\end{equation} 
where $\Delta:X\to X^2$ is the diagonal map. 
There are canonical morphisms which are dual to each other \cite[(8.3.17)]{CG}
\begin{equation}\label{eqn:dual_pairing}\Q\to \Delta^!(\mathrm D_X\calF\boxtimes\calF)\hbox{ and } \Delta^*(\mathrm D_X\calF\boxtimes\calF)\to\omega_X \end{equation}
corresponding to the identity morphism of $\calF$ and its dual respectively.

\begin{prp}\label{prop:conv=ext}
Let $g_1\colon X_1\to X_0$ and $g_2\colon X_2\to X_0$ be two  maps with $g_2$ being proper, and  
let $\calF_1$ and $\calF_2$ be  constructible sheaves on $X_1$ and $X_2$ respectively. Let \[i\colon Z_{12}\seq X_1\times_{X_0}X_2\to X_1\times X_2\] be the embedding and $g_{12}$ the projection $Z_{12}\to X_0$. Then, there is an isomorphism of vector spaces 
\[H^*(Z_{12},i^!(\mathrm D_{X_1}\calF_1\boxtimes\calF_2))\to \Ext^*_{X_0}(g_{1!}\calF_1,g_{2!}\calF_2).\]
\end{prp}

\begin{proof}
By definition, $\mathrm R\Gamma(Z_{12},i^!(\mathrm D_{X_1}\calF_1\boxtimes\calF_2))$ is  the (derived) global section functor applied to  the following sheaf on $X_0$
\[\begin{aligned}g_{12*}(i)^!\big(  \mathrm D_{X_1}\calF_1\boxtimes \calF_2 \big)&\cong \Delta^!(g_{1}\times g_{2})_*\big(  \mathrm D_{X_1}\calF_1\boxtimes \calF_2 \big)\\&\cong \Delta^!\big( \mathrm D_{X_0}(g_{1!}\calF_1)\boxtimes g_{2!}\calF_2 \big).\end{aligned}\]
Here we used the facts that $g_{1*}\mathrm D_{X_1}=\mathrm D_{X_0}g_{1!}$ and, as $g_2$ is proper, $g_{2*}=g_{2!}$.   Using \eqref{eqn:dual_tensor}, applying global section functor to $\Delta^!\big( \mathrm D_{X_0}(g_{1!}\calF_1)\boxtimes g_{2!}\calF_2 \big)$,  we obtain $\Ext^*_{X_0}(g_{1!}\calF_1,g_{2!}\calF_2)$. 
\end{proof}
\begin{exa}\label{ex:pull-push}
Let $g\colon X\to Y$ be a  morphism, and $\calF$ and $\calG$ be sheaves on $X$ and $Y$ respectively. Let $\Gamma_g\colon X\to X\times Y$ be the graph of $g$. By Proposition \ref{prop:conv=ext} with $g_1=g$ and $g_2=\id$ and $i=\Gamma_g$, 
having a morphism $g_{!}\calF\to \calG$ is equivalent to having a class in $H^0(X,\Gamma_g^!(\mathrm D_X\calF\boxtimes\calG)),$ which is in turn equivalent to having a morphism $\calF\to g^!\calG$ by \eqref{eqn:dual_tensor}. This agrees with the morphism obtained by adjunction. 
In particular, let $\calF=g^!\calG$, and let the map $g_{!}\calF=g_{!}g^!\calG\to \calG$ be the counit. Then the corresponding class is the identity map by \eqref{eqn:dual_tensor}, which is obtained from the identity section of \eqref{eqn:dual_pairing}.  

Assume that $g$ is proper. Let $\Gamma_g^{op}\colon X\to  Y\times X$ be the opposite of the graph. Then
having a morphism $\calG \to g_{!}\calF$  is equivalent to having a class in  $H^0(X,\Gamma_g^{op!}(\mathrm D_Y\calG\boxtimes\calF)),$ which is equivalent to having a morphism $g^*\calG\to \calF$  by \eqref{eqn:dual_tensor}. This agrees with the morphism obtained by adjunction. 
Taking $\calF=g^*\calG$ and $\calG \to g_{!}\calF=g_*g^*\calG$ to be the unit, the corresponding class is the identity map by \eqref{eqn:dual_tensor}, which is obtained from the identity section of \eqref{eqn:dual_pairing}. %
\end{exa}

Let $g_3:X_3\to X_0$ be another proper map, and $\calF_3$ a constructible sheaf on $X_3$. We write \[i_{ij}\colon Z_{ij}\seq X_i\times_{X_0}X_j\to X_i\times X_j\] for the natural morphisms. Also we have the natural projections $p_{ij}:X_1\times X_2\times X_3\to X_i\times X_j$. 
A morphism 
\begin{equation}\label{eqn:adj_conv}
H^*(Z_{12},i_{12}^!(\mathrm D_{X_1}\calF_1\boxtimes\calF_2))\otimes H^*(Z_{23},i^!_{23}(\mathrm D_{X_2}\calF_2\boxtimes\calF_3))\to H^*(Z_{13},i^!_{13}(\mathrm D_{X_1}\calF_1\boxtimes\calF_3)),\end{equation}
called the convolution product, is constructed in \cite[\S~8.6]{CG}.
\begin{prp}\label{prop:conv=ext_alg}
The isomorphism in Proposition~\ref{prop:conv=ext} intertwines the convolution product above and the Yoneda product on Ext-spaces. 
\end{prp}
The proof is technical.  We refer the interested reader to \cite[Proposition~8.6.35]{CG} for the details. 
\subsection{Equivariance}
Assume that the complex algebraic variety $X$ carries an  action of a complex linear algebraic group $G$. As in \cite[\S 2.4]{D}, we assume every $x\in X$ is contained in a $G$-invariant open affine neighborhood. 
It is worth recalling the convention of homological degree of compactly supported equivariant cohomology following  \cite[\S 2.4]{D}.
Given an embedding $G \subset \mathrm{GL}_{\mathbb{C}}(n)$ and $N \geq n$, let $\mathrm{fr}(n,N)$  be the space of $n$-tuples of linearly independent vectors in $\mathbb{C}^N$. Let us define a scheme
\[
(X,G)_N \seq X \times_G \mathrm{fr}(n,N).
\]
A weakly equivariant constructible complex $\calF$ on $X$ via $!$-pullback becomes a sheaf $\calF_N$ on $(X,G)_N$. There are natural closed embeddings $(X,G)_N \hookrightarrow (X,G)_{N+1}$, and these induce compatible maps in cohomology (see Example~\ref{ex:push-pull}). The compactly supported equivariant cohomology valued in $\calF$ is defined as the colimit
\[
H_{c,G}^*(X, \calF)\seq \varinjlim_{N} H_c^*((X,G)_N, \calF_N)[2 \dim(\mathrm{fr}(n,N)) ],
\]
and $H_{c,G}^*(X, \calF)^\vee$ denotes its graded dual.
The cohomological degree shift is chosen in such a way that when $G$ acts freely on $X$, this definition recovers the usual compactly supported cohomology of the quotient stack $X/G$.
\begin{rmk}[Duality and degrees]\label{rmk:duality-degree}
Let $T$ be an algebraic torus, $S\seq H^*_T(\pt)$ and $S^+\subset S$ the augmentation ideal. For a $T$-variety $X$ with structure map $p_X$, we normalise Verdier duality $\mathrm D_X$ on the equivariant derived category $D^b_T(X)$ \cite{BL} so that it commutes with the forgetful functor to $D^b_c(X)$. Thus $\mathrm D_{\pt}\Q_\pt\cong\Q_\pt$ in $D^b_T(\pt)$, and $H^{BM}_T(X)\seq H^*_T(X,\omega_X)$ satisfies $H^{BM}_T(\pt)=S$.
\begin{enumerate}[(1)]
\item $\mathrm D_X$ is an anti-autoequivalence of $D^b_T(X)$ with $\mathrm D_X\mathrm D_X\cong\id$, and $\mathrm D_Y g_*\cong g_!\mathrm D_X$, $\mathrm D_X g^*\cong g^!\mathrm D_Y$ for every $T$-equivariant morphism $g$.
\item \emph{Degreewise duality.} On $D^b_c(\pt)$, $\mathrm D_{\pt}$ is the graded dual, $H^i(\mathrm D_{\pt} M)\cong H^{-i}(M)^*$. Applying this and (1) to the varieties $(X,T)_N$, with $\calF_N$ normalised as in the note above (e.g.\ $\calF_N=\Q_{(X,T)_N}$ for $\calF=\Q_X$), and passing to the limit, one obtains
\[
H^*_{c,T}(X,\calF)^\vee\cong H^*_T(X,\mathrm D_X\calF)[-2\dim T].
\]
For $X=\pt$ and $\calF=\Q$ both sides are $S[-2\dim T]$. More generally, for a connected group $G$ the same computation gives $H^*_{c,G}(\pt)^\vee\cong H^*_G(\pt)[-2\dim G]$. Since the Borel construction is not proper, $H^*_{c,T}(X,\calF)$ differs from $H^*_T(X,\calF)$ even for proper $X$: for instance, $H^*_T(\pt)^\vee$ lies in non-positive degrees and is not finitely generated over $S$.
\item \emph{$S$-linear duality over $\pt/T$.} Let $M\in D^b_T(\pt)$. By (1),
\[
H^*_T(\pt,\mathrm D_{\pt} M)=\Hom^\bullet(\Q_\pt,\mathrm D_{\pt} M)\cong\Hom^\bullet(M,\Q_\pt),
\]
and since $H^*_T(\pt,M)=\Hom^\bullet(\Q_\pt,M)$ and $\End^\bullet(\Q_\pt)=S$, composition of morphisms gives a natural $S$-linear map
\begin{equation}\label{eq:S-dual}
H^*_T(\pt,\mathrm D_{\pt} M)\longrightarrow H^*_T(\pt,M)^{\vee_S}\seq\underline{\Hom}_S\big(H^*_T(\pt,M),S\big).
\end{equation}
Here $\underline{\Hom}_S$ denotes the graded $\Hom$, i.e.\ the direct sum over $d\in\Z$ of the spaces of homogeneous homomorphisms of degree $d$.
It is an isomorphism if $H^*_T(\pt,M)$ is free over $S$. Indeed, let $(e_i)$ be a homogeneous basis, with $e_i$ of degree $d_i$. It defines a morphism $\bigoplus_i\Q_\pt[-d_i]\to M$, which induces an isomorphism on equivariant cohomology. So its cone $C$ has $H^*_T(\pt,C)=0$, and hence $C=0$, since otherwise the lowest non-zero cohomology sheaf $\mathcal{H}^q(C)$ would survive to $E_\infty^{0,q}$ in the spectral sequence
\[
E_2^{p,q}=H^p_T(\pt,\mathcal{H}^q(C))\Longrightarrow H^{p+q}_T(\pt,C).
\]
So $M\cong\bigoplus_i\Q_\pt[-d_i]$, and \eqref{eq:S-dual} is an isomorphism for such $M$. Modulo $S^+$, \eqref{eq:S-dual} becomes the degreewise duality between the underlying complexes of $M$ and $\mathrm D_{\pt} M$; this is the compatibility of $\mathrm D_{\pt}$ with the forgetful functor.
\item Let $X$ be proper, and assume that $H^*_T(X,\calF)$ is free over $S$. As $p_{X*}=p_{X!}$, (1) gives $p_{X*}\mathrm D_X\calF\cong\mathrm D_{\pt} p_{X*}\calF$, and (3) applied to $M=p_{X*}\calF$ gives
\[
H^*_T(X,\mathrm D_X\calF)\cong\underline{\Hom}_S\big(H^*_T(X,\calF),S\big).
\]
In particular $H^*_T(X,\mathrm D_X\calF)$ is free over $S$, and $H^{BM}_T(X)\cong\underline{\Hom}_S(H^*_T(X),S)$ if $H^*_T(X)$ is free.
\end{enumerate}
\end{rmk}

\subsection{Vanishing cycle functor}\label{subsec:van}
Let $f \colon X\to\C$ be a regular function, and $X^{(0)}=Z(f)$ be the zero locus of $f$, with embedding $i_0\seq i_{Z(f)} \colon X^{(0)}\to X$, and 
$$X^{(c)}\seq f^{-1}(c)\quad(c\in\C),\qquad X_{\leq0}\seq f^{-1}(\bbR_{\leq0})$$ with embedding 
$i_{\leq0}\colon X_{\leq0}\to X.$

Following \cite{Mas}, we define  the functor
\[\varphi_f\seq i_{0*}i_0^*i_{\leq0!}i_{\leq0}^!:D_c^b(X)\to D_c^b(X).\]
Here we use an equivalent definition due to \cite[Ex.~VIII.13]{KaSc}. 
The counit $i_{\leq0!}i_{\leq0}^!\to\id$ induces the natural transformation 
\begin{equation}
    \label{eqn:Milnor} can \colon\varphi_f\to i_{0*}i_0^*, \end{equation}
which we call the \textit{canonical map}. We write this as $can$ or $can_X$. 
Recall the \textit{Milnor triangle} (also known as the canonical triangle), which is a distinguished triangle of functors from 
$D_c^b(X)$ to $D_c^b(X)$. 
\[
    \varphi_f\xrightarrow{can}i_{0*}i_0^*\to\psi_f\xrightarrow{[1]},
\]
where $\psi_f\seq i_{0*}i_0^*j_*j^*$ is the nearby cycle functor, $j\colon X\setminus X_{\leq0}\inj X$ being the open complement of $X_{\leq0}$.
For convolution we use Verdier duality in the form
\[
 \mathrm D_X\varphi_f\cong\varphi_{-f}\mathrm D_X
\]
as in the proof of \cite[Theorem~3.1]{MasD}, before the rotation by $\pi$.
Keeping the opposite potentials avoids choosing between the two
half-turns identifying $\varphi_f$ with $\varphi_{-f}$, which differ
by monodromy.

In what follows, we assume that the critical locus of $f$ is contained in its zero locus, $\Crit(f)\hookrightarrow Z(f)$; this holds, for instance, when $X$ is smooth and $f$ is homogeneous of positive weight for a $\C^*$-action, by the Euler identity.
We are primarily interested in the complex $\varphi_f(\Q_X)$, which, when $X$ is smooth, is supported on the critical locus of $f$. 
Denote by $\omega_X\seq \mathrm D_X\Q_X$. 
If $X$ is smooth, then  $\varphi_f\omega_{X}$ is also supported on the critical locus.  
Without causing confusion, we also consider both $\varphi_f\Q_X$ and $\varphi_f\omega_{X}$ as objects in $D_c^b(X)$.

Given complex manifolds $X, Y$ with regular functions $f\colon X\to \C$,  $f'\colon Y\to \C$, one can define
$f\boxplus f':X\times Y\to \C$ as the sum of the two pullback functions. 
Let 
$$i_{Z(f)}\times i_{Z(f')}\seq j\circ k: Z(f)\times Z(f')\stackrel{k}{\hookrightarrow}  Z(f\boxplus f') \stackrel{j}{\hookrightarrow}  X\times Y $$ 
be the natural inclusions. 
There exists a natural isomorphism of functors $D_c^b(X)\times D_c^b(Y)\to D_c^b(Z(f)\times Z(f'))$:
\[k^*\varphi_{f\boxplus f'}(-\boxtimes -)\stackrel{\mathrm{TS}}{\cong} \varphi_f(-)\boxtimes\varphi_{f'}(-),\]
called \textit{Thom-Sebastiani isomorphism} (e.g. \cite{Mas}). This isomorphism is compatible with the canonical map \eqref{eqn:Milnor}, i.e. 
the following is commutative \cite[Lemma~1.2]{MasST}
\begin{align}\label{compatible of TS and Milnor}\xymatrix{
k^*\varphi_{f\boxplus f'} \ar[r]^{\stackrel{\mathrm{TS}}{\cong}\,\,}\ar[d]& \varphi_f\boxtimes\varphi_{f'} \ar[d] \\
k^*j^* \ar[r]^{= \quad \,\, }&i_{Z(f)}^*\boxtimes i_{Z(f')}^*. }
\end{align}
Recall the notation of Proposition~\ref{prop:conv=ext}.
Let $g_a:X_a\to X_0$, $a=1,2$, be maps of complex algebraic varieties
and $i\colon Z_{12}\seq X_1\times_{X_0}X_2\inj X_1\times X_2$ the embedding.
For a function $f$ on $X_0$, set $f_a=f\circ g_a$,
$\calF_a=\varphi_{f_a}\Q_{X_a}$ and $W=f_1\boxplus(-f_2)$.
Let $i_Z:Z(W)\inj X_1\times X_2$ be the embedding.

\begin{lmm}\label{lmm:HtoExt}
Assume that $X_2$ is smooth of pure dimension $d_2$.
The canonical morphism $\varphi_W\to i_{Z*}i_Z^*$ induces a homomorphism
\[
 H_{BM}^{*-2d_2}(Z_{12})
 \to H^*(Z_{12},i^!(\mathrm D_{X_1}\calF_1\boxtimes\calF_2)).
\]
\end{lmm}
\begin{proof}
Since $i$ factors through $i_Z$, we have $i^*i_{Z*}i_Z^*=i^*$.
Applying $i^*$ to the canonical map \eqref{eqn:Milnor} gives
\[
 i^*\varphi_W(\Q_{X_1}\boxtimes\omega_{X_2})
 \to i^*(\Q_{X_1}\boxtimes\omega_{X_2})
 \cong \Q_{Z_{12}}[2d_2],
\]
where the last isomorphism uses $\omega_{X_2}\cong\Q_{X_2}[2d_2]$.
On $Z_{12}$ the two functions $f_1$ and $f_2$ agree.
Away from their common zero fibre, $f_2$ is a submersion by the
standing assumption on $\Crit(f_2)$, so the source vanishes there.
Thus Thom--Sebastiani and Verdier duality give
\[
\begin{aligned}
 i^*\varphi_W(\Q_{X_1}\boxtimes\omega_{X_2})
 &\cong i^*(\varphi_{f_1}\Q_{X_1}\boxtimes\varphi_{-f_2}\omega_{X_2})\\
 &\cong i^*(\calF_1\boxtimes\mathrm D_{X_2}\calF_2).
\end{aligned}
\]
Applying $\mathrm D_{\pt}p_{Z!}$, where $p_Z:Z_{12}\to\pt$ is
the structure map, and taking cohomology gives the asserted map.
\end{proof}

\begin{cor}\label{cor:conv_crit}
\begin{enumerate}
\item Assume that $g_2$ is proper. Then there is a natural isomorphism
\[
 H^*(Z_{12},i^!(\mathrm D_{X_1}\calF_1\boxtimes\calF_2))
 \cong \Ext^*(g_{1!}\calF_1,g_{2!}\calF_2).
\]
If $X_2$ is smooth of pure dimension $d_2$, composition with the
map of Lemma~\ref{lmm:HtoExt} gives
\[
 H_{BM}^{*-2d_2}(Z_{12})\to \Ext^*(g_{1!}\calF_1,g_{2!}\calF_2).
\]
This map is compatible with convolution in the sense of \eqref{eqn:adj_conv}.
\item For a map $g\colon  X\to Y$ between complex manifolds and a function $f\colon Y\to \C$, consider the following diagram
\[
\xymatrix{
X\ar[r]^{g} \ar[rd]_{f\circ g}& Y \ar[d]^{f}\\
& \C}.
\]
The fundamental class of $X$ defines a natural transformation of functors (see \cite[\S 2.7]{D})\[
g_{!}\varphi_{f\circ g} \to \varphi_{f} g_{!}. 
\]
\item Similarly, 
there is a natural transformation (see \cite[(20)]{D}) 
\[
\varphi_{f} \to g_{*} \varphi_{f \circ g} g^*,
\]
as well as $g^* \varphi_{f} \to  \varphi_{f \circ g} g^*$ obtained by adjunction.
\end{enumerate}
\end{cor}
\begin{proof}[Proof of \textup{(1)}]
The isomorphism is Proposition~\ref{prop:conv=ext}.
Set $A_a=g_{a!}\Q_{X_a}$ and let
$\eta_a\colon g_{a!}\calF_a\to\varphi_f A_a$ be the natural map induced
by sections with supports. Since $g_2$ is proper, $\eta_2$ is an
isomorphism. Under Proposition~\ref{prop:conv=ext}, the map of
Lemma~\ref{lmm:HtoExt} sends
\[
 \alpha\in\Ext^*(A_1,A_2)
 \longmapsto \eta_2^{-1}\circ\varphi_f(\alpha)\circ\eta_1.
\]
Indeed, let $h:Z_{12}\to X_0$ be the common projection.
By base change and the projection formula,
$h_!i^*(\Q_{X_1}\boxtimes\omega_{X_2})\cong A_1\otimes\mathrm D_{X_0}A_2$.
The opposite ray supports in Thom--Sebastiani intersect on $Z_{12}$
over $f^{-1}(0)$. Thus after applying $h_!$, pairing the canonical
map with $\alpha$ gives the Verdier evaluation of $\varphi_f A_2$
against $\varphi_{-f}\mathrm D_{X_0}A_2$, precomposed on the first
factor with $\varphi_f(\alpha)\circ\eta_1$.
This proves the formula. The intermediate isomorphisms cancel under
composition, so the assertion follows from
Proposition~\ref{prop:conv=ext_alg} and functoriality of $\varphi_f$.
\end{proof}

Proofs of the following statements can be found in the corresponding  references.
\begin{enumerate}

\item Vanishing cycle functor commutes with proper pushforwards. Namely, if $g\colon X\to Y$ is a proper map then
\[
\varphi_{f}g_{*}\cong g_{*} \varphi_{f\circ g}
\]
(see \cite[Exercise~VIII.15, p.~358]{KaSc}).

\item  Vanishing cycle functor commutes with smooth pullback. Namely, if  $g$ is smooth  then the natural map $g^* \varphi_{f} \to  \varphi_{f \circ g} g^*$ is  an isomorphism \begin{equation}\label{eqn:phi_flat}g^* \varphi_{f} \cong  \varphi_{f \circ g} g^*\end{equation}
(see, e.g.,  \cite[(23)]{D}).
\end{enumerate}

Using Example~\ref{ex:push-pull}, we obtain proper pushforward and smooth pullback in critical cohomology.  More precisely:
\begin{enumerate}

\item 
Assume $g$ is proper.
Applying $\varphi_f$ to the unit $\Q_Y\to g_*g^*\Q_Y=g_*\Q_X$ and using $\varphi_f g_*\cong g_*\varphi_{f\circ g}$, we get a morphism $\calG\to g_{!} \calF$, where $\calG=\varphi_f(\Q_Y)$ and $\calF=\varphi_{f\circ g}(\Q_X)$. This gives the pushforward
\[
g_{*}\colon H^*_{c,G}(X, \varphi_{f\circ g}(\Q_X))^{\vee}\to 
H^*_{c,G}(Y, \varphi_{f}(\Q_Y))^{\vee}. 
\]
\item Let $f$ be a function on $Y$. Assume  one has an isomorphism
\[
g^!\Q_{Y}\cong\Q_X[2\dim(g)],
\] where $\dim(g)\seq\dim(X)-\dim(Y)$. Composing the natural transformation $g_{!}\varphi_{f\circ g}\to\varphi_{f}g_{!}$ of Corollary~\ref{cor:conv_crit}(2) with the counit $g_!g^!\to\id$, and applying the result to $\Q_{Y}$, we obtain \[g_{!}  \varphi_{f\circ g}\Q_X[2\dim(g)]\to \varphi_{f} (\Q_{Y}).\]
This defines a pullback
\[
g^{*}\colon H^*_{c, G}(Y, \varphi_{f}(\Q_Y))^{\vee}
\to H^*_{c,G}(X, \varphi_{f\circ g}(\Q_X))^{\vee}[-2 \dim(g)]=H_{c, G}^{*+2\dim(g)}(X, \varphi_{f\circ g}(\Q_X))^{\vee}.
\]
In particular, $g^{*}$ is well defined if $g$ is smooth, or %
if $X$ and $Y$ are smooth.
\end{enumerate}
By Corollary~\ref{cor:conv_crit}, these maps agree with the convolution with the fundamental class of the graph $\Gamma_g\cong X$.

\section{Critical cohomology with support}

\subsection{Definition}
\begin{defn}
Let $\calF$ be a $G$-equivariant constructible sheaf on $X$ and let $i\colon Z\hookrightarrow X$ be a $G$-invariant locally closed subvariety, with structure map $p_Z\colon Z\to\pt$.
Define the dual compactly supported cohomology of $X$ with coefficients in $\calF$ and support on $Z$ as
\begin{equation}\label{eq:support}
H^*_{c,G}(X,\calF)^\vee_Z\seq H^*_{c,G}(Z,i^*\calF)^\vee.
\end{equation}
For $\calF=\varphi_f\Q_X$ we call it the \emph{critical cohomology} of $X$ with support on $Z$.
\end{defn}

For the localization sequence associated with this definition, consider the following maps, where $U\subset X$ is open with closed complement $Z=X\setminus U$, and $k\colon L\to X$ is a closed embedding
\[
\xymatrix{
U\ar@{^{(}->}[r]^{j}&X & Z \ar@{_{(}->}[l]_{i}\\
U\cap L\ar@{^{(}->}[r]^{j_0} \ar@{^{(}->}[u]^{k_0}&L \ar@{^{(}->}[u]^{k}& Z\cap L \ar@{_{(}->}[l]_{i_1} \ar@{^{(}->}[u]^{k_1}
}
\]
We then have 
\[
j_{!}j^! k_{*}k^* \calF\xrightarrow{\text{counit of $j$}} k_{*}k^* \calF
\xrightarrow{\text{unit of $i$}}
i_{*}i^* k_{*}k^* \calF
\]
We have the isomorphism
\[
i_{*}i^* k_{*}k^* \calF\xrightarrow[\cong]{\text{base change}} 
i_*k_{1, !} i_1^{*}k^* \calF
\xrightarrow[\cong]{\text{commutativity}} 
k_*i_{1, !} i_1^{*}k^* \calF
\cong k_!i_{1, !} i_1^{*}k^* \calF
\]
and 
$$j_{!}j^! k_{*}k^* \calF
\xrightarrow[\cong]{\text{base change}}
j_{!}k_{0*} j_{0}^!k^* \calF \xrightarrow[\cong]{\text{commutativity}} 
k_{!}j_{0!} j_{0}^!k^* \calF\cong k_{!}j_{0!} j_{0}^*k^*\calF. 
$$
Applying $\mathrm D_{\pt} p_{X, !}$ to the resulting distinguished triangle, we get a long exact sequence
\begin{equation}\label{eq:les}
\cdots  \leftarrow H_{c}^*(U, j^*\calF)_{U\cap L}^{\vee}
\leftarrow H_{c}^*(X, \calF)_{L}^{\vee} \leftarrow H_{c}^*(X, \calF)_{Z\cap L}^{\vee} \leftarrow \cdots
\end{equation}
Similarly for equivariant cohomology.

Let $W\subset Z$ be a $G$-invariant closed subset, with inclusion $s\colon W\to Z$. The unit $\id\to s_{*}s^*$ induces a map, called {\it forgetting the support},
\begin{equation}\label{eq:forgsupp}
H^*_{c,G}(X,\calF)^\vee_W\to H^*_{c,G}(X,\calF)^\vee_Z.
\end{equation}
This map can also be considered as pushforward along $s$.

\begin{lmm}\label{lem:push_support}
Consider the following commutative diagram (not necessarily Cartesian). 
\[
\xymatrix{
Z \ar@{^{(}->}[r]^{i} \ar[d]_{g'}& X \ar[d]^{g}\\
W \ar@{^{(}->}[r]^{r} & Y
}
\]
Here the maps $i, r$ are closed embeddings, and assume $g'$ is proper. Let $\calG$ be a constructible sheaf on $Y$.  Then we have a well-defined pushforward with proper supports
\begin{equation}
g_{*}^{}\colon  H^*_{c}(X,  g^*\calG)^{\vee}_{Z}   \to H^*_{c}(Y,  \calG)^{\vee}_{W}. 
\end{equation}
\end{lmm}
\begin{proof}

We have the composition
\[
r^* \calG \xrightarrow{\text{$\id\to g'_{*} g'^*$}} g'_{*} g'^* r^* \calG \xrightarrow{ \text{commutativity}} g'_{*} i^* g^* \calG. 
\]
Applying $\mathrm D_{\pt} p_{W, !}$ to the above, we obtain
\[
 H^*_{c}(X,g^*\calG)^\vee_Z\seq H^*(\mathrm D_{\pt}p_{Z,!}i^*g^*\calG)\to H^*_{c}(Y,\calG)^\vee_W\seq H^*(\mathrm D_{\pt}p_{W,!}r^*\calG). \qedhere\]
\end{proof}

\begin{lmm}\label{lmm:pullback}
Let $X, Y$ be smooth. Consider the Cartesian diagram
\[
\xymatrix{
Z \ar@{^{(}->}[r]^{i} \ar[d]_{g'}& X \ar[d]^{g}\\
W \ar@{^{(}->}[r]^{r} & Y
}
\]
where the maps $i, r$ are closed embeddings. Given $\calF$  and $ \calG$ on $X$ and $Y$ respectively, and a morphism
\[
g_{!}\calF \to \calG,
\]
we have the pullback with supports
\begin{equation}
g^{*}_{}\colon  H^*_{c}(Y,  \calG)^{\vee}_{W} \to H_{c}^{*}(X,\calF)^{\vee}_{Z}. 
\end{equation}
\end{lmm}
\begin{proof}
Using functoriality of $r^*$, the element in $\Hom_Y(g_!\calF,\calG)$ gives one in $\Hom_W(r^*g_!\calF,r^*\calG)$. By base change, we obtain 
\[
g'_{!} i^{*}  \calF \cong r^*g_{!}  \calF\to  r^*\calG . 
\]
Applying $\mathrm D_{\pt} p_{W, !}$, we obtain the pullback $g^{*}_{}$. 
\end{proof}
Consider the embeddings $Z\subset X$, $W\subset Y$, such that $g^{-1}(W)\subset Z$. 
Let $i\colon g^{-1}(W)\subset Z$ be the embedding. Composing the pullback with supports of Lemma~\ref{lmm:pullback}, applied with $g^{-1}(W)$ in place of $Z$, with the forgetting support map \eqref{eq:forgsupp} gives
\begin{equation}
g^{*}_{}\colon  H^*_{c}(Y,  \calG)^{\vee}_{W} \to H_{c}^*(X, \calF)^{\vee}_{Z}
\end{equation}
which by an abuse of terminology is also called the pullback with support.

Let $f: X\to \C$ be a function on $X$, and let $i: Z\inj X$ be a closed embedding. Let $\varphi_{f}$ be the vanishing cycle functor associated to the function $f$. {\bf We will often
abbreviate $\varphi_{f}(\Q_{X})$ to  $\varphi_{f}$}  when considering the cohomology with coefficients in the sheaf of vanishing cycles.
\begin{rmk}\label{rmk:support}
\begin{enumerate}
\item When $i: Z=X\inj X$ is the identity map, we have 
\[H^*_{c,G}(X,\varphi_f)^\vee_X=H^*_{c,G}(X, \varphi_{f})^{\vee}.\] 
\item 
In \cite[\S 2.4]{VV23a}, the  critical cohomology of $X$ with support on $Z$ is defined to be 
\[(p_{Z})_{*} i^! \varphi_{f}(\mathbb{C}_{X}[\dim(X)]).\] 
When $X$ is smooth, we have
\[
\mathrm D_{\pt}(p_{Z})_{!} i^* \varphi_{f}(\mathbb{C}_{X})
\cong (p_{Z})_{*} i^! \varphi_{f}(\mathrm D_X\mathbb{C}_{X})
\cong (p_{Z})_{*} i^! \varphi_{f}(\mathbb{C}_{X}[2\dim(X)]).
\]
Thus the two conventions differ by the shift $[\dim(X)]$.
\end{enumerate}
\end{rmk}

\begin{exa}\label{ex:push_support}
\begin{enumerate}
\item 
Notations as in  Lemma~\ref{lem:push_support}.  Let $f\colon Y\to \C$ be a function on $Y$. 
Take $\calG$ to be the vanishing cycle $ \varphi_{f}(\Q_{Y})$. We have $g^* \varphi_{f}(\Q_{Y})\to \varphi_{f \circ g}(g^*\Q_{Y})=\varphi_{f \circ g}(\Q_{X})$, which induces
\[H^*_{c}(X, \varphi_{f \circ g})^{\vee}_{Z}\to H^*_{c}(X, g^*\varphi_{f})^{\vee}_{Z}.\]
Composing with the map defined in Lemma~\ref{lem:push_support}, we obtain  the pushforward with support map \[g_{*}^{}\colon H^*_{c}(X, \varphi_{f \circ g})^{\vee}_{Z}\to H^*_{c}(Y, \varphi_{f})^{\vee}_{W}.\] 
\item 
Let $X, Y$ be smooth. Denote $\dim(g)\seq\dim(X)-\dim(Y)$. 
Let $f\colon Y\to \C$ be a function on $Y$.  
Consider the embeddings $Z\subset X$, $W\subset Y$, such that $g^{-1}(W)\subset Z$. 
Let $i\colon g^{-1}(W)\subset Z$ be the embedding. In Lemma~\ref{lmm:pullback}, take $\calF=\varphi_{f \circ g}(\Q_X)[2\dim(g)]$ and take $\calG=\varphi_{f}(\Q_Y)$.
Since $X, Y$ are smooth, we have
\[
g^!\Q_{Y}=\Q_X[2\dim(g)]
\]
We have a morphism of functors
\[
g_{!}\varphi_{f\circ g} \to \varphi_{f} g_{!}. 
\]
Applying it to $\Q_{X}$,  
we get
\[
\xymatrix{
g_{!} \varphi_{f\circ g}(\Q_{X}) \ar[r] \ar[ddr]&  \varphi_{f} g_{!}(\Q_{X})\ar[d]^{\cong}\\
&  \varphi_{f} g_{!} g^{!}(\Q_{Y})[-2 \dim(g)]\ar[d]^{\text{counit}}\\
&  \varphi_{f} (\Q_{Y})[-2 \dim(g)]\\
}
\]
We have the pullback with supports
\begin{equation}\label{eqn:crit_pull_supp}
g^{*}_{}\colon  H^*_{c}(Y,  \varphi_{f})^{\vee}_{W} \to H_{c}^{*+2\dim(g)}(X, \varphi_{f \circ g})^{\vee}_{Z}. 
\end{equation}
\end{enumerate}\end{exa}
Recall that by Corollary~\ref{cor:conv_crit}(2), $g_{!}\varphi_{f\circ g} \to \varphi_{f} g_{!}$ is given by convolution with the fundamental class of $\Gamma_g$.

\subsection{A pairing on critical cohomology}\label{subsec:convolu}
Let $X$ be a scheme, $f_{1}, f_{2}$ be two regular functions on $X$, and $i_1\colon L_1\inj X$ and $i_2\colon L_2 \inj X$ be two closed embeddings. We have the following commutative diagram
\[
\xymatrix{
L_1 \ar@{^{(}->}[r]^-{i_1} & X\\
L_1\cap L_2 \ar@{^{(}->}[r]^-{h_2} \ar@{^{(}->}[u]^{h_1} & L_2 \ar@{^{(}->}[u]^{i_2} 
}
\]
\begin{lmm}\label{lmm:tensor}
Assume $X$ is a smooth variety. 
There is a canonical morphism 
 \begin{equation}\label{eq:Can}
 \Delta^*\colon H_{c}^*(X, \varphi_{f_{1}})^{\vee}_{L_1}\otimes  H_{c}^*(X,  \varphi_{f_{2}})^{\vee}_{L_2}\to H_{c}^{*-2\dim(X)}(X,  \varphi_{f_1+f_2})^{\vee}_{L_1\cap L_2}.\end{equation}
\end{lmm}
\begin{proof}Let $\Delta: X\inj X\times X$ be the diagonal embedding. 
We have the following diagram
\[
\xymatrix{
&L_1\cap L_2 \ar@{^{(}->}[r]^-{\Delta} \ar@{^{(}->}[d]& L_1\times L_2 \ar@{^{(}->}[d]^-{i_1\times i_2}&&\\ 
&X \ar@{^{(}->}[r]^-{\Delta}& X\times X\\ %
}
\]

Let $f_1\boxplus f_{2}\colon X\times X\to \C$ be the sum function on $X\times X$. Recall the Thom-Sebastiani isomorphism of vanishing cycles functors.
\begin{equation}
\mathrm{TS}^{-1}\colon \varphi_{f_{1}} \boxtimes \varphi_{f_{2}}\cong \varphi_{f_1\boxplus f_2} 
\end{equation} on $X\times X$. 

Consider the composition, where the second map is induced by the unit morphisms $\id\to  i_{1*} i_1^*$, and $\id\to  i_{2*} i_2^*$: 
\begin{equation}\label{eq:compPhi}
 \varphi_{f_1\boxplus f_2}(\Q_{X\times X})\xrightarrow{\mathrm{TS}} \varphi_{f_{1}}(\Q_{X}) \boxtimes \varphi_{f_{2}}(\Q_{X})  \to  i_{1*} i_1^* \varphi_{f_1}(\Q_X) \boxtimes  i_{2*} i_2^* \varphi_{f_2}(\Q_X). \end{equation}
 
Therefore, \eqref{eq:compPhi} induces
 \[
(i_1\times i_2)_*(i_1\times i_2)^*  \varphi_{f_1\boxplus f_2} (\Q_{X\times X})\cong i_{1*} i_1^* \varphi_{f_1}(\Q_X) \boxtimes  i_{2*} i_2^* \varphi_{f_2}(\Q_X). 
 \]

 Taking cohomology by applying $\mathrm D_{\pt} p_{X\times X, !}$ gives a map
 \begin{align*}
 H_{c}^*(X,  \varphi_{f_{1}})^{\vee}_{L_1} \otimes H_{c}^*(X,  \varphi_{f_{2}})^{\vee}_{L_2}\cong &
H^*\Bigl(\mathrm D_{\pt}p_{X\times X, !}\Big(i_{1*} i_1^* \varphi_{f_1}(\Q_X) \boxtimes  i_{2*} i_2^* \varphi_{f_2}(\Q_X)\Big)\Bigr)  \\
\cong& H_{c}^*(X\times X,  \varphi_{f_1\boxplus f_2})^{\vee}_{p_1^{-1}(L_1) \cap p_2^{-1}(L_2) }. 
 \end{align*}
 We also have the pullback defined in \eqref{eqn:crit_pull_supp}
 \[
 \Delta^*_{}: H_{c}^*(X\times X,  \varphi_{f_1\boxplus f_2})^{\vee}_{p_1^{-1}(L_1) \cap p_2^{-1}(L_2) }
 \to H_{c}^*(X,  \varphi_{f_1+f_2})^{\vee}_{L_1\cap L_2}[-2\dim(\Delta)]. 
 \]
Composing these two maps, we obtain  \eqref{eq:Can}. Here $\dim(\Delta)\seq\dim(X)-\dim(X\times X)=-\dim(X)$, so $[-2\dim(\Delta)]=[2 \dim(X)]$. 
\end{proof}
\begin{rmk}\label{rmk:pairing=diag}
By Corollary~\ref{cor:conv_crit}(2), this map is convolution with the fundamental class of $\Delta_X\subseteq X\times X$ under the map from Proposition~\ref{prop:conv=ext}. 
\end{rmk}
\begin{cor}
Assume $X$ is a smooth variety. 
 Assume $f_1$ vanishes on $L_1$. Then there is a canonical morphism 
 \begin{equation}\label{eq:Can1}
H_{c}^*(X)^{\vee}_{L_1}\otimes H_{c}^*(X,  \varphi_{f_{2}})^{\vee}_{L_2}\to H_{c}^{*-2\dim(X)}(X,  \varphi_{f_1+f_2})^{\vee}_{L_1\cap L_2}. 
\end{equation}
\end{cor}

\begin{proof}
By assumption $f_1$ vanishes on $L_1$. We have  a canonical morphism $$\varphi_{f_1}(\Q_{X})\to i_{1*}\varphi_{f_1\circ i_1}i^{*}_1(\Q_{X})=i_{1*} i^{*}_1(\Q_{X}).$$
Applying $i_1^*$ and then $\mathrm D_{\pt} p_{L_1, !}$, we obtain
\[
 H^*_{c}(X)^\vee_{L_1}=H^*(\mathrm D_{\pt}p_{L_1,!}i_1^*\Q_X)\to H^*(\mathrm D_{\pt}p_{L_1,!}i_1^*\varphi_{f_1}\Q_X)=H^*_{c}(X,\varphi_{f_1})^\vee_{L_1}.
\]
The morphism \eqref{eq:Can1} is obtained by composing the above with the morphism \eqref{eq:Can}.
\end{proof}

\begin{cor} Assume $X$ is a smooth variety.
 Assume $f_2=-f_1$, and $L_2$ is proper. Then there is a canonical pairing
 \begin{equation}\label{eq:Can2}
H_{c}^*(X,\varphi_{f_1})^{\vee}\otimes H_{c}^*(X,  \varphi_{-f_{1}})^{\vee}_{L_2}\to H_{c}^*(X)^{\vee}_{L_2}[2\dim(X)]\to H_{c}^*(\pt)^\vee[2\dim(X)]. 
\end{equation}
\end{cor}

\begin{proof}
The first map is \eqref{eq:Can} with $L_1=X$, since $\varphi_{f_1-f_1}=\varphi_0=\id$. The second map is the proper pushforward $H_{c}^*(X)^{\vee}_{L_2}\to H_{c}^*(\pt)^\vee$ in Borel--Moore homology, shifted by $[2\dim(X)]$; it is defined because $L_2$ is proper.
\end{proof}

Let $a=1, 2, 3$, and let $X_a$ be a smooth $G$-variety with a $G$-invariant function $f_a\colon X_a\to \C$. 
Denote $X_{ab}\seq X_a\times X_b$, and $f_{ab}\seq f_a\boxplus (-f_b)$ for $1\leq a<b \leq 3$ . Let $Z_{ab}\subset X_{ab}$ be a  $G$-invariant closed subset. Denote by $\pi_{ab}\colon X_1\times X_{2}\times X_{3}\to X_{ab}$ the projection. Assume $\pi_{13}|_{ \pi_{12}^{-1}(Z_{12})\cap \pi_{23}^{-1}(Z_{23})}$ is proper, and that \[Z_{12} \circ Z_{23} \seq \pi_{13}\big(\pi_{12}^{-1}(Z_{12})\cap \pi_{23}^{-1}(Z_{23})\big)\subset Z_{13}.\]
Similarly to \cite[formula (2.26)]{VV23}, we have the convolution product
\begin{equation}\label{eq:convolution}
H_{c, G}^*(X_{12}, \varphi_{f_{12}})^{\vee}_{Z_{12}}\otimes 
H_{c, G}^*(X_{23}, \varphi_{f_{23}})^{\vee}_{Z_{23}}\to 
H_{c, G}^*(X_{13}, \varphi_{f_{13}})^{\vee}_{Z_{13}}.
\end{equation}
Let $\pi\colon X\to X_0$ be a proper $G$-morphism, where $X$ is smooth quasi-projective and $X_0$ affine. Assume there exists a $G$-invariant function $f_0 : X_0 \to  \C$ such that $f= f_0 \circ  \pi$.  Let $Z\seq X\times_{X_0} X$. Let $L\subset X$ such that $Z\circ L\subset L$. 
We have the following
\begin{prp}\cite[Prop 2.11, Cor 2.12]{VV23a}\label{prop:VV}
\begin{enumerate}
\item $H^*_{c,G}(X\times X, \varphi_{f\boxplus -f} )^{\vee}_{Z}$ is an algebra over $H^*_{c,G}(\pt)^{\vee}$. 
\item $H^*_{c,G}(X\times X, \varphi_{f\boxplus -f} )^{\vee}_{Z}$ acts on the $H^*_{c,G}(\pt)^{\vee}$-modules $H^*_{c,G}(X, \varphi_f)^{\vee}$ and $H^*_{c,G}(X, \varphi_f)^{\vee}_{L}$. 
\item There is an algebra homomorphism $\Upsilon\colon
H^{*-2\dim(X)}_{c, G}(Z, \C)^{\vee} \to H^*_{c,G}(X\times X, \varphi_{f\boxplus -f} )^{\vee}_{Z}$. 
\end{enumerate}
\end{prp}
\begin{proof}
The statements (1) and (2) follow from the convolution product \eqref{eq:convolution}. 
Statement (3) follows from Corollary~\ref{cor:conv_crit}. 
\end{proof}
 
\section{Equivariant formality}
We recall the notion of equivariant formality and the criterion of \cite{GKM} for it, which are used in the proofs of Theorems~\ref{sec13:cor:actions} and~\ref{prp:filtration}.

Suppose that a compact torus $K=(S^1)^n$ acts on a (possibly singular) space $X$, and write
$\mathfrak t=\Hom(S^1,K)\otimes_{\Z}\Q$ and
$S=\operatorname{Sym}(\mathfrak t^*)=H^*_K(\pt)$. An equivariant complex of constructible sheaves $A\in D^+_{K}(X)$ is said to be \textit{equivariantly formal} if the spectral sequence for its equivariant cohomology
\[
E_{2}^{pq}\seq H_{K}^p(\pt)\otimes H^q(X, A) \Rightarrow H^{p+q}_{K}(X; A)
\]
degenerates at $E_2$.

\begin{thm}\cite[Theorem 1.6.2]{GKM}\label{thm:GKM-formal}
The following are equivalent:
\begin{enumerate}
\item $A$ is equivariantly formal;
\item the edge morphism $H^{\bullet}_{K}(X;A) \to H^{\bullet}(X;A)$, given in degree $q$ by $H^q_K(X;A)\to E_{\infty}^{0,q}\subset E_{2}^{0, q}=H^q(X;A)$, is surjective.
\end{enumerate}
In this case $H^{\bullet}_{K}(X;A)$ is a free $S$-module, and the natural map $H^{\bullet}_{K}(X;A) \otimes_Sk\to H^{\bullet}(X;A)$ is an isomorphism, where $k$ denotes the coefficient field, regarded as an $S$-module via the augmentation.
\end{thm}

\section{Critical cohomology of a stratified space}\label{hwgA:sec:classes}

\subsection{Contracting action}\label{hwgA:subsec:setting2}

A complex of sheaves $\calG$ on a $\C^*$-variety is called \emph{conic} if it is conic for the action of $\R_{>0}\subset\C^*$ in the sense of \cite[\S3.7]{KaSc}, i.e.\ if its cohomology sheaves are locally constant on the orbits of $\R_{>0}$.

\begin{lemma}[Contraction]\label{hwgA:lem:contraction}
Let $\pi\colon X\to X_0$ be a proper $\C^*$-equivariant morphism from a quasi-projective variety to an affine variety, let $x_0\in X_0$ be a fixed point, and set $L\seq \pi^{-1}(x_0)$, with inclusion $i\colon L\inj X$. Let $\calG$ be a bounded below conic complex of sheaves of $\Q$-vector spaces on $X$. Suppose that a closed $\C^*$-stable subvariety $Y_0\subseteq X_0$ contains $\pi(\supp\calG)$ and satisfies $\lim_{t\to0}t\cdot y=x_0$ for every $y\in Y_0$. Then restriction induces an isomorphism
\[
H^*(X,\calG)\xrightarrow{\ \sim\ }H^*(L,i^*\calG).
\]
If a torus $T$ acts compatibly, preserves $L$, and $\calG$ is $T$-equivariant, the same restriction is an isomorphism in $T$-equivariant cohomology.
\end{lemma}
\begin{proof}
By proper base change and \cite[Proposition~2.7.8]{KaSc}, $\pi_*\calG$ is conic; it is supported on $Y_0$. As $Y_0$ is contracted to $x_0$, it embeds $\C^*$-equivariantly into a representation with positive weights, with $x_0\mapsto0$, and a homeomorphism of the representation turns the $\R_{>0}$-action into scalar multiplication. Then \cite[Proposition~3.7.5]{KaSc}, applied to the extension by zero of $(\pi_*\calG)|_{Y_0}$, gives $H^*(X,\calG)=H^*(Y_0,(\pi_*\calG)|_{Y_0})\cong(\pi_*\calG)_{x_0}$, which is $H^*(L,i^*\calG)$ by proper base change. For the equivariant assertion, compare the Leray spectral sequences over $BT$.
\end{proof}
Let $X$ be a non-empty smooth quasi-projective complex variety of pure dimension $n$ with an algebraic action of $\C^*$, written $x\mapsto t\cdot x$, and let $f\colon X\to\C$ be a regular function with
\[
f(t\cdot x)=t\,f(x)\qquad(t\in\C^*,\ x\in X).
\]
We say that we are \emph{in the presence of a contracting action} if, moreover, there are an affine variety $X_{\aff}$ (reduced) with a $\C^*$-action, a proper $\C^*$-equivariant morphism $\pi\colon X\to X_{\aff}$, a point $x_0\in X_{\aff}$ with $\lim_{t\to0}t\cdot y=x_0$ for every $y\in X_{\aff}$, and a regular function $f_{\aff}$ on $X_{\aff}$ with $f=f_{\aff}\circ\pi$. This is a hypothesis on $(X,f)$; for quiver varieties it is verified in \S\ref{hwgA:sec:quiver}.

Let $L\seq \pi^{-1}(x_0)$ and $F\seq X^{\C^*}$. Then $F\subseteq L$, and $F$ is a smooth projective variety. Write $F^f\seq F\cap\Crit(f)$; for the function $f_\gamma$ of \S\ref{hwgA:sec:quiver} this is the variety $F^\gamma$ there.

Let $F_\alpha$, $\alpha\in A$, be the connected components of $F$, and set $F^f_\alpha\seq F^f\cap F_\alpha$; we give $F^f$ and the $F^f_\alpha$ their reduced structures. Let
\[
X_\alpha^+\seq\{x\in X\mid\lim_{t\to0}t\cdot x\in F_\alpha\}
\]
be the attracting set of $F_\alpha$, and $p_\alpha\colon X^+_\alpha\to F_\alpha$, $x\mapsto\lim_{t\to0}t\cdot x$. For $x\in F$, the group $\C^*$ acts on the tangent space $T_xX$; let $T_xX=\bigoplus_{a\in\Z}T_x(a)$ be its decomposition into weight spaces, $t$ acting on $T_x(a)$ by $t^a$, and define $d_\alpha\seq \sum_{a>0}\dim T_x(a)$ for $x\in F_\alpha$. Finally, let $X^{(c)}\seq f^{-1}(c)$ for $c\in\C$. The following is standard, see \cite[Theorems~4.1 and~4.3]{BB73} and \cite[Theorem~3]{BB76}. 

\begin{lemma}[Bia{\l}ynicki-Birula] \label{hwgA:lem:BB}
In the presence of a contracting action, $\lim_{t\to0}t\cdot x$ exists for every $x\in X$, and the following hold.
\begin{enumerate}
\item $F$ is a smooth closed subvariety of $X$, and $f|_F=0$.
\item $A$ is finite, $X=\bigsqcup_{\alpha\in A}X^+_\alpha$, each $X^+_\alpha$ is a locally closed $\C^*$-stable subvariety of $X$, and $p_\alpha$ is a morphism.
\item Every point of $F_\alpha$ has an open neighbourhood $U\subseteq F_\alpha$ with a $\C^*$-equivariant isomorphism $p_\alpha^{-1}(U)\cong U\times N_\alpha$ over $U$. Here $\C^*$ acts trivially on $U$, and $N_\alpha=\bigoplus_{a>0}N_\alpha(a)$ is a $\C^*$-module on which $t$ acts by $t^a$ on $N_\alpha(a)$. For $u\in U$ and $a>0$, the tangent space at $(u,0)$ of $\{u\}\times N_\alpha(a)$ is $T_u(a)$. In particular $d_\alpha$ does not depend on $x\in F_\alpha$, and $p_\alpha$ is a Zariski locally trivial fibration with fibre $\mathbb A^{d_\alpha}$.
\item The components of $F$ can be enumerated as $F_{\alpha_1},\dots,F_{\alpha_N}$ in such a way that $C_m\seq \bigsqcup_{l\leq m}X^+_{\alpha_l}$ is closed in $X$ for $0\leq m\leq N$.
\end{enumerate}
\end{lemma}

We use the vanishing cycle functor of \S\ref{subsec:van}. 
In keeping with the notation $X^{(c)}=f^{-1}(c)$, we write $X^{(0)}$ and $X_{\leq0}\seq f^{-1}(\bbR_{\leq0})$ for the sets called $Z(f)$ and $f^{-1}(\bbR_{\leq0})$ there,
with inclusions $i_0$ and $i_{\leq0}$ into $X$. So
\[
\varphi_f=i_{0*}i_0^*\,i_{\leq0!}i_{\leq0}^!,
\]
and the Milnor triangle is $\varphi_f\to i_{0*}i_0^*\to\psi_f\to$, with $\psi_f=i_{0*}i_0^*j_*j^*$ for the open embedding $j\colon X\smallsetminus X_{\leq0}\inj X$.

\begin{lemma}[Functions of weight one]\label{hwgA:lem:weightone} Notations as in Lemma~\ref{hwgA:lem:BB}(3), in the presence of a contracting action, we have
\begin{enumerate}
\item There is a unique regular map $\xi_U\colon U\to N_\alpha(1)^\vee$ such that 
\[
f(u,n)=\big\langle\xi_U(u),n_1\big\rangle \]
for any $u\in U$ and $n=(n_a)_{a>0}\in N_{\alpha}$.
\item For $u\in U$, the differential $df_u\in T^*_uX$ vanishes if and only if $\xi_U(u)=0$. Hence $F^f_\alpha\cap U=\{\xi_U=0\}$.
\end{enumerate}
\end{lemma}
\begin{proof}
(1) We may assume that $U$ is affine. Then $\calO(U\times N_\alpha)=\calO(U)\otimes\Sym(N_\alpha^\vee)$, and a linear form $\lambda$ on $N_\alpha(a)$ satisfies $\lambda(t\cdot n)=t^a\lambda(n)$. So a monomial in linear forms on $N_\alpha(a_1),\dots,N_\alpha(a_m)$ is multiplied by $t^{a_1+\dots+a_m}$. As all $a_j\geq1$, this exponent is $1$ only for $m=1$ and $a_1=1$. Since $f(u,t\cdot n)=t\,f(u,n)$, the function $f$ is an $\calO(U)$-linear combination of linear forms on $N_\alpha(1)$.

(2) The group $\C^*$ acts on $T_uX$, and $df_u(t\cdot\nu)=t\,df_u(\nu)$ for $\nu\in T_uX$, as $f$ has weight one and $u$ is fixed. So $df_u$ vanishes on $T_u(a)$ for $a\neq1$. By Lemma~\ref{hwgA:lem:BB}(3), $T_u(1)$ is the tangent space at $(u,0)$ of $\{u\}\times N_\alpha(1)$, and by~(1) the restriction of $df_u$ to it is $\xi_U(u)$.
\end{proof}

Let 
\begin{equation}
c\colon H^k\big(L,i_L^*\varphi_f\Q_X\big)\to H^k(X)
\end{equation} be the morphism induced by the canonical map $\varphi_f\to i_{0*}i_0^*$, followed by the inverse of the restriction isomorphism $H^k(X)\cong H^k(L)$ of Lemma~\ref{hwgA:lem:contraction}.
Recall that $X^{(1)}=f^{-1}(1)$.
Denote $\chi(Y)\seq\sum_k(-1)^k\dim H^k(Y;\Q)$ denotes the Euler characteristic.
\begin{proposition}\label{hwgA:prop:rel}
In the presence of contracting action, we have the following
\begin{enumerate}
\item there are canonical isomorphisms
\[
H^k\big(L,i_L^*\varphi_f\Q_X\big)\ \cong\ H^k_{X_{\leq0}}(X;\Q)=H^k\big(X,X\smallsetminus X_{\leq0}\big)\ \cong\ H^k\big(X,X^{(1)}\big)\qquad(k\in\Z).
\]
\item Under the isomorphism in (1) and $H^*(X)\cong H^*(L)$, the long exact sequence obtained from the Milnor triangle by applying $H^*(L,i_L^*(-))$ to $\Q_X$ is the long exact sequence of the pair $(X,X^{(1)})$:
\begin{equation}\label{hwgA:eq:les}
\cdots\to H^{k-1}(X^{(1)})\to H^k\big(L,i_L^*\varphi_f\Q_X\big)\xrightarrow{\ c\ }H^k(X)\xrightarrow{\ r\ }H^k(X^{(1)})\to\cdots,
\end{equation}
where $r$ is the restriction. 
\item $\displaystyle\sum_k(-1)^k\dim H^k\big(L,i_L^*\varphi_f\Q_X\big)=\chi(X)-\chi(X^{(1)})=\sum_\alpha\chi(F^f_\alpha)=\chi(F^f)$. \end{enumerate}
\end{proposition}
\begin{proof}
(1) Let $\calK\seq i_{\leq0!}i^!_{\leq0}\Q_X$, so that $\varphi_f\Q_X=i_{0*}i_0^*\calK$ and, as $L\subseteq X^{(0)}$, $i_L^*\varphi_f\Q_X=\calK|_L$. The complex $\calK$ is conic, by Lemma~\ref{hwgA:lem:contraction}, we have $H^k(L,\calK|_L)\cong H^k(X,\calK)$, which is the cohomology of $X$ with supports in $X_{\leq0}$, i.e.\ the cohomology of the pair $(X,X\smallsetminus X_{\leq0})$. The map
\[
(\C\smallsetminus\R_{\leq0})\times X^{(1)}\longrightarrow X\smallsetminus X_{\leq0}=f^{-1}(\C\smallsetminus\R_{\leq0}),\qquad(c,x)\longmapsto c\cdot x,
\]
is a homeomorphism, with inverse $y\mapsto\big(f(y),f(y)^{-1}\cdot y\big)$. As $\C\smallsetminus\R_{\leq0}$ is contractible, the inclusion $X^{(1)}\inj X\smallsetminus X_{\leq0}$ is a homotopy equivalence, and the restriction $H^k(X,X\smallsetminus X_{\leq0})\to H^k(X,X^{(1)})$ is an isomorphism by the five lemma.

(2) The Milnor triangle for $\Q_X$ is $i_{0*}i_0^*$ applied to the triangle $\calK\to\Q_X\to j_*j^*\Q_X\to$. All three complexes are conic. By Lemma~\ref{hwgA:lem:contraction}, applying $H^*(L,(-)|_L)$ to this triangle gives the same sequence as applying $H^*(X,-)$, which is the long exact sequence of the pair $(X,X\smallsetminus X_{\leq0})$. By the homotopy equivalence in (1) it is the sequence of the pair $(X,X^{(1)})$.

(3) The first equality follows from the long exact sequence~\eqref{hwgA:eq:les} of the pair. The last equality holds as $F^f$ is the disjoint union of the closed subvarieties $F^f_\alpha$.

For the second equality we use the Grothendieck ring $K_0(\mathrm{Var}_\C)$ of complex varieties. Write $\bbL\seq [\mathbb A^1]$. If $E\to B$ is a Zariski locally trivial fibration with fibre $\mathbb A^m$, then $[E]=\bbL^m[B]$. We claim that in $K_0(\mathrm{Var}_\C)$, we have
\begin{align*}
&[X]=\sum_\alpha\bbL^{d_\alpha}[F_\alpha], \,\ 
[X^{(1)}]=\sum_{\alpha\colon d_\alpha\geq1}\bbL^{d_\alpha-1}\big([F_\alpha]-[F^f_\alpha]\big),\\
&[X^{(0)}]=\sum_\alpha\bbL^{d_\alpha}[F^f_\alpha]+\sum_{\alpha\colon d_\alpha\geq1}\bbL^{d_\alpha-1}\big([F_\alpha]-[F^f_\alpha]\big).
\end{align*}
Hence
\begin{equation}\label{hwgA:eq:main}
[X^{(0)}]-[X^{(1)}]=[X]-\bbL\,[X^{(1)}]=\sum_\alpha\bbL^{d_\alpha}[F^f_\alpha].
\end{equation}
We show the claim implies the second equality. For a variety $Y$ let
$
\chi_c(Y)\seq\sum_k(-1)^k\dim H^k_c(Y;\Q)
$
be its Euler characteristic with compact supports. By the long exact sequence $\cdots\to H^k_c(Y\smallsetminus C)\to H^k_c(Y)\to H^k_c(C)\to\cdots$ and the K\"unneth formula, $\chi_c$ induces a ring homomorphism $\chi_c\colon K_0(\mathrm{Var}_\C)\to\Z$, with $\chi_c(\bbL)=\chi_c(\mathbb A^1)=1$.

If $Y$ is smooth of pure dimension $m$, then $\chi(Y)=\chi_c(Y)$ by Poincar\'e duality $H^k(Y;\Q)\cong H^{2m-k}_c(Y;\Q)^\vee$. This applies to $X$, and to $X^{(1)}$, which is smooth of pure dimension $n-1$: by the Euler identity $df_x(\xi_x)=f(x)$, where $\xi$ is the vector field generating the $\C^*$-action, $f$ has no critical point on $X^{(1)}$.
If $Y$ is compact, then $\chi(Y)=\chi_c(Y)$; this applies to the $F^f_\alpha$, which are closed in the projective variety $F$. Hence, applying $\chi_c$ to~\eqref{hwgA:eq:main} gives
\[
\chi(X)-\chi(X^{(1)})=\chi_c\big([X]-\bbL\,[X^{(1)}]\big)=\sum_\alpha\chi_c\big(\bbL^{d_\alpha}[F^f_\alpha]\big)=\sum_\alpha\chi(F^f_\alpha),
\]
which is the second equality. 

We now prove the claim. By Lemma~\ref{hwgA:lem:BB}(2) and~(3), $X=\bigsqcup_{\alpha\in A}X^+_\alpha$, so $[X^{(c)}]=\sum_\alpha[X^{(c)}\cap X^+_\alpha]$, and $[X^+_\alpha]=\bbL^{d_\alpha}[F_\alpha]$. If $d_\alpha=0$, then $X^+_\alpha=F_\alpha$, and $F^f_\alpha=F_\alpha$ by Lemma~\ref{hwgA:lem:weightone}(2), as $N_\alpha(1)=0$; such $\alpha$ contribute $[F_\alpha]=[F^f_\alpha]$ to $[X]$ and to $[X^{(0)}]$, and nothing to $[X^{(1)}]$, as $f$ vanishes on $F$. By Lemma~\ref{hwgA:lem:weightone}, for a chart $U\times N_\alpha$
\[
X^{(c)}\cap p_\alpha^{-1}(U)=\big\{(u,n)\mid\langle\xi_U(u),n_1\rangle=c\big\},\qquad F^f_\alpha\cap U=\{\xi_U=0\}.
\]
So $X^{(1)}\cap X^+_\alpha$ is a Zariski locally trivial fibration over $F_\alpha\smallsetminus F^f_\alpha$ with fibre $\mathbb A^{d_\alpha-1}$, and $X^{(0)}\cap X^+_\alpha$ is the disjoint union of $p_\alpha^{-1}(F^f_\alpha)$ and of such a fibration over $F_\alpha\smallsetminus F^f_\alpha$. This gives the three formulas, and~\eqref{hwgA:eq:main} follows by subtraction. 
\end{proof}

\subsection{Stratification by attracting sets}\label{hwgA:sec:filtration}

\begin{lemma}\label{hwgA:cor:filtration}
In the presence of a contracting action, assume that $\iota_{\alpha*}\colon H_*(F^f_\alpha)\to H_*(F_\alpha)$ is injective for all $\alpha$, i.e.\ that $H^*(F_\alpha)\to H^*(F^f_\alpha)$ is surjective for all $\alpha$. Then the map $c\colon H^k\big(L,i_L^*\varphi_f\Q_X\big)\to H^k(X)$ is injective for every $k$.
\end{lemma}
\begin{proof}
Enumerate the components of $F$ as in Lemma~\ref{hwgA:lem:BB}(4), so that $C_m\seq \bigsqcup_{l\leq m}X^+_{\alpha_l}$ is closed in $X$ for $0\leq m\leq N$. For a closed subset $C\subseteq X$ write $H^k_C(X)\seq H^k(X,X\smallsetminus C;\Q)$, and define
\[
\mathsf A^k_m\seq H^k_{C_m\cap X_{\leq0}}(X),\qquad\mathsf B^k_m\seq H^k_{C_m}(X)\qquad(0\leq m\leq N).
\]
By Proposition~\ref{hwgA:prop:rel}(1), $\mathsf A_N^k\cong H^k(L,i_L^*\varphi_f\Q_X)$, and $c$ is the map $\mathsf A^k_N\to\mathsf B^k_N=H^k(X)$ which enlarges the support.

Let $1\leq m\leq N$ and $\alpha=\alpha_m$. Then $S\seq X^+_\alpha=C_m\smallsetminus C_{m-1}$ is a closed submanifold of $X'\seq X\smallsetminus C_{m-1}$ of codimension $c_\alpha\seq n-\dim F_\alpha-d_\alpha$. The map $p_\alpha\colon S\to F_\alpha$ is an affine bundle, and by Lemma~\ref{hwgA:lem:weightone} its restriction $S\smallsetminus X_{\leq0}\to F_\alpha\smallsetminus F^f_\alpha$ is a fibre bundle with contractible fibres. So $p_\alpha^*$ maps the long exact sequence of the pair $(F_\alpha,F_\alpha\smallsetminus F^f_\alpha)$ isomorphically to that of $(S,S\smallsetminus X_{\leq0})$. With excision, the Thom isomorphism for $S\subseteq X'$ and Poincar\'e duality on $F_\alpha$, the long exact sequences for the supports $C_{m-1}\subseteq C_m$ and $C_{m-1}\cap X_{\leq0}\subseteq C_m\cap X_{\leq0}$ give a commutative diagram with exact rows
\[
\xymatrix@C=1.3em{
\cdots\ar[r]&\mathsf A^k_{m-1}\ar[r]\ar[d]&\mathsf A^k_m\ar[r]\ar[d]&H_{e}(F^f_\alpha)\ar[r]\ar[d]^{\iota_{\alpha*}}&\mathsf A^{k+1}_{m-1}\ar[r]\ar[d]&\cdots\\
\cdots\ar[r]&\mathsf B^k_{m-1}\ar[r]&\mathsf B^k_m\ar[r]&H_{e}(F_\alpha)\ar[r]&\mathsf B^{k+1}_{m-1}\ar[r]&\cdots
}
\]
where $e\seq 2\dim F_\alpha-(k-2c_\alpha)=2(n-d_\alpha)-k$ and the unlabelled vertical maps enlarge the support. The lower rows are short exact: by induction on $m$, all the terms in cohomological degree $k$ carry pure Hodge structures of weight $k$, the third one being $H^k_S(X')\cong H^{k-2c_\alpha}(F_\alpha)(-c_\alpha)$ with $F_\alpha$ smooth and projective, so the connecting maps, which are morphisms of mixed Hodge structures, vanish.

We show by induction on $m$ that $\mathsf A^k_m\to\mathsf B^k_m$ is injective for all $k$. The connecting map $H_e(F^f_\alpha)\to\mathsf A^{k+1}_{m-1}$ of the upper row, followed by the injection $\mathsf A^{k+1}_{m-1}\to\mathsf B^{k+1}_{m-1}$, is $\iota_{\alpha*}$ followed by the connecting map of the lower row, hence zero. So the upper rows are short exact, and $\mathsf A^k_m\to\mathsf B^k_m$ is injective, the outer vertical maps being injective. For $m=N$ this is the injectivity of $c$.
\end{proof}

\subsection{Parity}\label{hwgB:sec:parity}
A \emph{space} is a subset of a complex algebraic variety which is locally closed for the Zariski topology, with the classical topology. %
A space $X$ is called \emph{even} if $H^k_c(X)=0$ for all odd $k\in \Z$.
\begin{lemma}[Parity]\label{hwgB:lem:parity}
Let $X$ be a compact space and $A\subseteq X$ a closed subspace. If $A$ and $X\smallsetminus A$ are even, then $X$ is even and the restriction $H^*(X)\to H^*(A)$ is surjective.
\end{lemma}
\begin{proof}
This follows from the exact sequence $H^k_c(X\smallsetminus A)\to H^k(X)\to H^k(A)\to H^{k+1}_c(X\smallsetminus A)$; see \cite[Corollary~2.5]{BrOs}.
\end{proof}
\begin{lemma}\label{hwgB:lem:bundle}
Let $\pi\colon E\to B$ be a bundle with fibre $F$ and connected structure group. If $B$ and $F$ are even, then $E$ is even.
\end{lemma}
\begin{proof}
A path-connected structure group acts trivially on $H^*_c(F)$, so $R^q\pi_!\Q_E$ is the constant sheaf with stalk $H^q_c(F)$, and the Leray spectral sequence $E_2^{p,q}=H^p_c(B)\otimes H^q_c(F)\Rightarrow H^{p+q}_c(E)$ has $E_2^{p,q}=0$ unless $p$ and $q$ are even.
\end{proof}

A finite partition $X=\bigsqcup_{i=1}^rX_i$ is called \emph{filtrable} if, for a suitable numbering, $X_1\sqcup\dots\sqcup X_i$ is closed in $X$ for every $i$. Then each $X_i$ is locally closed in $X$.

A function $\rho\colon X\to\Z$ with finitely many values is \emph{upper semicontinuous} if $\{\rho\geq c\}$ is closed for every $c$. The examples below are $\rho(x)=\dim\ker\phi_x$ for a morphism $\phi$ of vector bundles on $X$.

\begin{lemma}\label{hwgB:lem:filtrable}
\leavevmode
\begin{enumerate}
\item If $\rho\colon X\to\Z$ is upper semicontinuous with finitely many values, then the partition of $X$ into the sets $\{\rho=c\}$ is filtrable.
\item If $X=\bigsqcup_iX_i$ is filtrable and each $X_i=\bigsqcup_jX_{ij}$ is filtrable, then $X=\bigsqcup_{i,j}X_{ij}$ is filtrable.
\item If $X=\bigsqcup_iX_i$ is filtrable and $X'\subseteq X$ is a subspace, then $X'=\bigsqcup_i(X'\cap X_i)$ is filtrable. If $f\colon X''\to X$ is continuous, then $X''=\bigsqcup_if^{-1}(X_i)$ is filtrable.
\item If $\rho_1,\dots,\rho_N\colon X\to\Z$ are upper semicontinuous with finitely many values, then the partition of $X$ into the sets $\{\rho_1=c_1,\dots,\rho_N=c_N\}$ is filtrable.
\item If $X=\bigsqcup_iX_i$ is filtrable and all $X_i$ are even, then $X$ is even.
\end{enumerate}
\end{lemma}
\begin{proof}
(1) Number the sets by decreasing $c$. (2) Order the pairs $(i,j)$ lexicographically. As $X_{i1}\sqcup\dots\sqcup X_{ij}$ is closed in $X_i$, it equals $C\cap X_i$ for a closed subset $C$ of $X$, and
\[
\textstyle\bigsqcup_{i'<i}X_{i'}\ \sqcup\ \bigsqcup_{j'\leq j}X_{ij'}=\bigsqcup_{i'<i}X_{i'}\ \cup\ \Big(C\cap\bigsqcup_{i'\leq i}X_{i'}\Big)
\]
is closed in $X$. (3) is clear. (4) follows from (1), (2) and (3) by induction on $N$, as the restriction of $\rho_N$ to a subspace is upper semicontinuous. (5) Let $X_{\leq i}\seq X_1\sqcup\dots\sqcup X_i$. Then $X_i$ is open in $X_{\leq i}$ with closed complement $X_{\leq i-1}$, and the exact sequence $H^k_c(X_i)\to H^k_c(X_{\leq i})\to H^k_c(X_{\leq i-1})$ gives the claim by induction on $i$.
\end{proof}

\subsection{Nilpotent endomorphisms}\label{hwgB:sec:nilp}
Let $M$ be a finite-dimensional vector space with a nilpotent endomorphism $\gamma$, i.e.\ a finite-dimensional $\C[t]$-module on which $t$ acts nilpotently. Its \emph{type} $\operatorname{type}(M)$ is the partition of $\dim M$ given by the sizes of the Jordan blocks of $\gamma$. For a partition $\lambda$ we write $\lambda'$ for the conjugate partition and $\ell(\lambda)=\lambda'_1$ for the number of parts; so if $\lambda=\operatorname{type}(M)$, then $\lambda'_i=\dim\ker\gamma^i-\dim\ker\gamma^{i-1}$, and the type of $M$ is determined by $\dim M$ and the numbers $\dim\gamma^iM$, $i\geq1$.

A \emph{submodule} of $M$ is a subspace $K\subseteq M$ which is preserved by $\gamma$. For a submodule $K\subseteq M$ we call $\operatorname{type}(M/K)$ the \emph{cotype} of $K$. Let $\Gr(k,M)^\gamma$ be the variety of submodules of dimension $k$.
For partitions $\mu$, $\nu$ and an integer $\kappa$ let
\begin{align*}
&S_\mu(M)\seq\{K\in\Gr(k,M)^\gamma\mid\operatorname{type}(K)=\mu\},\\
&S^\nu(M)\seq\{K\in\Gr(k,M)^\gamma\mid\operatorname{type}(M/K)=\nu\},\\
&\Sigma_\kappa(k,M)\seq\{K\in\Gr(k,M)^\gamma\mid\dim\ker(\gamma\text{ on }M/K)=\kappa\}=\textstyle\bigsqcup_{\ell(\nu)=\kappa}S^\nu(M),
\end{align*}
where $k=|\mu|$, resp.\ $k=\dim M-|\nu|$. 

\label{hwgB:subsec:families}Let $\mathcal Q$ be an algebraic vector bundle on a space $B$ with a nilpotent endomorphism $\gamma$. For a partition $\lambda$ of $\operatorname{rk}\mathcal Q$ let
\[
B_\lambda\seq \{b\in B\mid\operatorname{type}(\mathcal Q_b,\gamma_b)=\lambda\};
\]
these are the level sets of the upper semicontinuous functions $b\mapsto\dim\ker\gamma_b^i$, so they are locally closed and form a filtrable partition of $B$ (Lemma~\ref{hwgB:lem:filtrable}(4)). We say that $(\mathcal Q,\gamma)$ has \emph{constant type $\lambda$} if $B=B_\lambda$. Let $\Gr(k,\mathcal Q)^\gamma$ be the space of pairs $(b,K)$ of a point $b\in B$ and a submodule $K\subseteq\mathcal Q_b$ of dimension $k$, and let $\mathcal K$ be its tautological bundle. Define the spaces $S_\mu(\mathcal Q)$, $S^\nu(\mathcal Q)$ and $\Sigma_\kappa(k,\mathcal Q)$ over $B$ fibrewise: their fibres over $b$ are $S_\mu(\mathcal Q_b)$, $S^\nu(\mathcal Q_b)$ and $\Sigma_\kappa(k,\mathcal Q_b)$. They are locally closed in $\Gr(k,\mathcal Q)^\gamma$. 
\begin{proposition}\label{hwgB:prop:S}
Let $\mathcal Q$ be an algebraic vector bundle on a space $B$ with a nilpotent endomorphism $\gamma$, and assume that $B_\lambda$ is even for every $\lambda$. Then:
\begin{enumerate}
\item the spaces $S_\mu(\mathcal Q|_{B_\lambda})$ and $S^\nu(\mathcal Q|_{B_\lambda})$ are even, for all $\lambda$, $\mu$, $\nu$;
\item for every $k$, the spaces $\Gr(k,\mathcal Q)^\gamma$ and $\Gr(k,\mathcal Q)\smallsetminus\Gr(k,\mathcal Q)^\gamma$ are even.
\end{enumerate}
\end{proposition}
\begin{proof}
For vector spaces $N_0\subseteq N$ let $\Gr^\circ(e;N,N_0)\subseteq\Gr(e,N)$ be the space of subspaces $\bar U$ with $\bar U\cap N_0=0$. It is a union of Schubert cells for a flag through $N_0$, as $\dim(\bar U\cap N_0)$ is constant on these cells; ordering the cells by dimension gives a filtrable partition into affine spaces, so $\Gr^\circ(e;N,N_0)$ is even by Lemma~\ref{hwgB:lem:filtrable}(3),(5). For a subbundle $\mathcal N_0\subseteq\mathcal N$ the spaces $\Gr^\circ(e;\mathcal N_b,\mathcal N_{0,b})$ form a bundle $\Gr^\circ(e;\mathcal N,\mathcal N_0)$ with connected structure group, a parabolic subgroup.

\emph{Modules.} Let $M$ be a module of type $\lambda$, and $\nu$ a partition. For $K\in S^\nu(M)$, the submodule $K_1\seq K\cap\gamma M$ of $\gamma M$ has cotype $\nu^-$, where $(\nu^-)'_i=\nu'_{i+1}$, since $\gamma M/K_1\cong\gamma(M/K)$. Conversely, the submodules $K$ with $K\cap\gamma M=K_1$ are the subspaces $K_1\subseteq K\subseteq\gamma^{-1}(K_1)$ with $(K/K_1)\cap N_0=0$, where $N_0\seq (\gamma M\cap\gamma^{-1}(K_1))/K_1$. All those of dimension $\dim M-|\nu|$ have cotype $\nu$, since the cotype of $K$ is determined by $\dim K$ and the numbers $\dim(K\cap\gamma^iM)=\dim(K_1\cap\gamma^iM)$, $i\geq1$. So $K\mapsto K_1$ identifies $S^\nu(M)$ with the bundle $\Gr^\circ(e;\mathcal N,\mathcal N_0)$ over $S^{\nu^-}(\gamma M)$, where $\mathcal N=\gamma^{-1}(\mathcal K_1)/\mathcal K_1$ has rank $\lambda'_1$, $\mathcal N_0$ is defined as $N_0$ above, and $e=\lambda'_1-\nu'_1$. By induction on $\dim M$ and Lemma~\ref{hwgB:lem:bundle}, $S^\nu(M)$ is even. As $K\mapsto K^\perp\subseteq M^*\cong M$ identifies $S_\mu(M)$ with $S^\mu(M)$, these spaces are even too.

(1) Fix a module $M_\lambda$ of type $\lambda$. Its automorphism group $Z_\lambda$, the group of units of $\End_{\C[t]}(M_\lambda)$, is connected. The isomorphisms of modules $M_\lambda\to\mathcal Q_b$, $b\in B_\lambda$, form a principal $Z_\lambda$-bundle over $B_\lambda$, locally trivial for the classical topology, as the orbit map $g\mapsto g\gamma_\lambda g^{-1}$ from $\GL(M_\lambda)$ to the conjugacy class of the endomorphism $\gamma_\lambda$ of $M_\lambda$ has local sections, and $\gamma$ is locally a morphism to this class. Hence $S_\mu(\mathcal Q|_{B_\lambda})$ and $S^\nu(\mathcal Q|_{B_\lambda})$ are bundles over $B_\lambda$ with fibres $S_\mu(M_\lambda)$ and $S^\nu(M_\lambda)$ and connected structure group, and they are even by Lemma~\ref{hwgB:lem:bundle}.

(2) The partition of $B$ into the $B_\lambda$ is filtrable, and so is the partition of $\Gr(k,\mathcal Q|_{B_\lambda})^\gamma$ into the $S^\nu(\mathcal Q|_{B_\lambda})$, which are the level sets of the upper semicontinuous functions $(b,K)\mapsto\dim(K\cap\gamma^i\mathcal Q_b)$, $i\geq1$. By Lemma~\ref{hwgB:lem:filtrable}(2)--(4), the spaces $S^\nu(\mathcal Q|_{B_\lambda})$ form a filtrable partition of $\Gr(k,\mathcal Q)^\gamma$, which is therefore even by (1) and Lemma~\ref{hwgB:lem:filtrable}(5). The same holds for $\Sigma_\kappa(k',\mathcal Q)$, the union of the $S^\nu(\mathcal Q|_{B_\lambda})$ with $|\nu|=\operatorname{rk}\mathcal Q-k'$ and $\ell(\nu)=\kappa$.

For the complement, let $U^\flat\seq \bigcap_{i\geq0}\gamma^{-i}(U)$ be the largest submodule contained in a subspace $U\subseteq\mathcal Q_b$. It is the kernel of $U\to\bigoplus_{i=1}^{m}\mathcal Q_b/U$, $u\mapsto(\gamma^iu)_i$, where $m=\operatorname{rk}\mathcal Q$, so $(b,U)\mapsto\dim U^\flat$ is upper semicontinuous on $\Gr(k,\mathcal Q)$, and $\Gr(k,\mathcal Q)^\gamma$ is the locus where it equals $k$. A subspace $\bar U$ of a module contains no non-zero submodule if and only if $\bar U\cap\ker\gamma=0$. Hence, on the locus where $\dim U^\flat=k-e$ and $\dim\ker(\gamma\text{ on }\mathcal Q_b/U^\flat)=\kappa$, the map $U\mapsto(U^\flat,U/U^\flat)$ is an isomorphism onto the bundle $\Gr^\circ(e;\mathcal Q/\mathcal K,\mathcal K_0)$ over $\Sigma_\kappa(k-e,\mathcal Q)$, where $\mathcal K_0\subseteq\mathcal Q/\mathcal K$ is the kernel of $\gamma$, a subbundle of rank $\kappa$. For $e\geq1$ and $\kappa\geq0$ these loci form a filtrable partition of $\Gr(k,\mathcal Q)\smallsetminus\Gr(k,\mathcal Q)^\gamma$, by Lemma~\ref{hwgB:lem:filtrable}(1)--(3), and they are even by Lemma~\ref{hwgB:lem:bundle}. So the complement is even by Lemma~\ref{hwgB:lem:filtrable}(5).
\end{proof}

\subsection{Towers of subspaces}\label{dnV:sec:towers}

Let $W$ be a finite-dimensional vector space with a nilpotent endomorphism $\gamma$. A \emph{tower} consists of integers $r\geq0$ and $k_1,\dots,k_r$ and, for every $m\in\{1,\dots,r\}$, two \emph{bounds} $\ell(m),\varrho(m)\in\{\bot,\top\}\cup\{1,\dots,m-1\}$. Set $X_\bot\seq 0$, $X_\top\seq W$, $k_\bot\seq 0$, $k_\top\seq \dim W$, let $T_0\seq \pt$, and for $1\leq m\leq r$ let
\[
T_m\seq \big\{(X_1,\dots,X_m)\colon\dim X_i=k_i,\ X_{\ell(i)}\subseteq X_i\subseteq X_{\varrho(i)}\ (i\leq m)\big\},
\]
the $X_i$ being subspaces of $W$. We assume that $X_{\ell(m)}\subseteq X_{\varrho(m)}$ holds on $T_{m-1}$, i.e.\ follows from the conditions defining $T_{m-1}$. Then, with
\[
Q_m\seq X_{\varrho(m)}/X_{\ell(m)},\qquad q_m\seq k_{\varrho(m)}-k_{\ell(m)},\qquad\kappa_m\seq k_m-k_{\ell(m)},
\]
$Q_m$ is a vector bundle of rank $q_m$ on $T_{m-1}$ (a subquotient of the trivial bundle $W$ by tautological subbundles), and $X_m\mapsto X_m/X_{\ell(m)}$ identifies the forgetful map $T_m\to T_{m-1}$ with the Grassmannian bundle $\Gr(\kappa_m,Q_m)\to T_{m-1}$. 
If $T_r$ is non-empty then it is smooth, projective and connected.  

Let
\[
T_m^\gamma\seq \{(X_1,\dots,X_m)\in T_m\colon\gamma X_i\subseteq X_i\ (1\leq i\leq m)\}.
\]
On $T_{m-1}^\gamma$ the subspaces $X_{\ell(m)}$ and $X_{\varrho(m)}$ are $\gamma$-stable, so $\gamma$ induces a nilpotent endomorphism $\bar\gamma$ of $Q_m$, and a subspace between them is $\gamma$-stable if and only if its image in $Q_m$ is $\bar\gamma$-stable. Hence
\begin{equation}\label{dnV:eq:Tm}
T_m^\gamma=\Gr\big(\kappa_m,Q_m|_{T^\gamma_{m-1}}\big)^{\bar\gamma}.
\end{equation}
For a partition $\lambda$ let $T^\gamma_{m-1}(\lambda)\subseteq T^\gamma_{m-1}$ be the locus where $(Q_m,\bar\gamma)$ has type $\lambda$.

\begin{lemma}\label{dnV:prop:criterion}
If $T^\gamma_{m-1}(\lambda)$ is even for all $m\in\{1,\dots,r\}$ and all $\lambda$, then $T_r^\gamma$ and $T_r\smallsetminus T_r^\gamma$ are even.
\end{lemma}
\begin{proof}
    Let $Z\seq T_r$ and $Z^\gamma\seq T_r^\gamma$.
Let $p_m\colon Z\to T_m$ be the projection, a composite of Grassmannian bundles, and set $Z_{(m)}\seq p_m^{-1}(T^\gamma_m)$, so that $Z=Z_{(0)}\supseteq Z_{(1)}\supseteq\dots\supseteq Z_{(r)}=Z^\gamma$ are closed. Let $Y_m\seq \Gr(\kappa_m,Q_m|_{T^\gamma_{m-1}})$. Then $Z_{(m-1)}=p_m^{-1}(Y_m)$ and $Z_{(m-1)}\smallsetminus Z_{(m)}=p_m^{-1}(Y_m\smallsetminus T^\gamma_m)$. Proposition~\ref{hwgB:prop:S}, for the base $T^\gamma_{m-1}$, whose strata $T^\gamma_{m-1}(\lambda)$ are even by hypothesis, and for the bundle $Q_m$, shows with~\eqref{dnV:eq:Tm} that $T^\gamma_m$ and $Y_m\smallsetminus T^\gamma_m$ are even. Grassmannian bundles have connected structure groups, so Lemma~\ref{hwgB:lem:bundle}, applied to the steps of $p_m$, shows that $Z_{(m)}$ and $Z_{(m-1)}\smallsetminus Z_{(m)}$ are even. Finally $Z\smallsetminus Z^\gamma=\bigsqcup_m\big(Z_{(m-1)}\smallsetminus Z_{(m)}\big)$ is a filtrable partition, numbered by decreasing $m$, so $Z\smallsetminus Z^\gamma$ is even by Lemma~\ref{hwgB:lem:filtrable}(5).
\end{proof}

\subsection{Contracting actions and Verdier duality}\label{subsec:contracting-duality}
Let $T$ be a torus and $S=H^*_T(\pt)$, as in Remark~\ref{rmk:duality-degree}.

\begin{prp}\label{lem:contracting-duality}
Let $X$ be a smooth quasi-projective variety with commuting actions of $T$ and of $\C^*$. Let $f\colon X\to\C$ be a $T$-invariant function, such that $f(t\cdot x)=t^m f(x)$ for some $m\in\Z$ and all $t\in\C^*$. Let $\pi\colon X\to X_0$ be a proper $T\times\C^*$-equivariant map, with $X_0$ an affine variety, and  $x_0\in X_0$ a $\C^*$-fixed point. Let $Y_0\subseteq X_0$ be a closed $\C^*$-stable subvariety containing $\pi(\Crit(f))$ such that $\lim_{t\to0}t\cdot y=x_0$ for every $y\in Y_0$ under the $\C^*$-action.  Let $L\seq \pi^{-1}(x_0)$, a proper $T\times\C^*$-stable subvariety, with inclusion $i\colon L\inj X$. Then we have the following. 
\begin{enumerate}
\item Restriction to $L$ induces an isomorphism
\[
H^*_T\big(X,\mathrm D_X\varphi_f(\Q_X)\big)\xrightarrow{\ \sim\ }H^*_T\big(L,i^*\mathrm D_X\varphi_f(\Q_X)\big).
\]
\item The pairing~\eqref{eq:Can2} with $f_1=f$ and $L_2=L$ is perfect.
\item The $S$-module $H^*_{c,T}(X,\varphi_f)^\vee$ is free if and only if $H^*_{c,T}(X,\varphi_{-f})^\vee_L$ is free. In that case the $T$-equivariant version of~\eqref{eq:Can2} is a perfect pairing between these two free modules.
\end{enumerate}
\end{prp}
By Remark~\ref{rmk:duality-degree}(1),(2),
\[
H^*_{c,T}(X,\varphi_f)^\vee\cong H^*_T\big(X,\mathrm D_X\varphi_f(\Q_X)\big)[-2\dim T]
\]
and
\[
H^*_{c,T}(X,\varphi_{-f})^\vee_L=H^*_{c,T}(L,i^*\varphi_{-f}(\Q_X))^\vee\cong H^*_T\big(L,i^!\mathrm D_X\varphi_{-f}(\Q_X)\big)[-2\dim T].
\]

We also comment that if the condition  $\lim_{t\to0}t\cdot x=x_0$  holds for all $x\in X_0$, then we take $Y_0=X_0$.
\begin{proof}
(1) Apply Lemma~\ref{hwgA:lem:contraction} to $\calG\seq \mathrm D_X\varphi_f(\Q_X)$. The subgroup $\R_{>0}\subset\C^*$ maps $f^{-1}(\delta)$ to $f^{-1}(r^m\delta)$ without changing the argument of $\delta$. Thus $\varphi_f(\Q_X)$, and hence its Verdier dual $\calG$, is conic. Moreover $\supp\calG\subseteq\Crit(f)$, so the hypothesis on $Y_0$ is precisely the support condition of that lemma. Its equivariant assertion gives (1).

(2) Let $\calG_L\seq i^*\mathrm D_X\varphi_f(\Q_X)$. By Remark~\ref{rmk:duality-degree}(1) and Verdier duality,
\[
i^!\mathrm D_X\varphi_{-f}(\Q_X)\cong i^!\varphi_f(\Q_X)[2\dim X]\cong\mathrm D_L\calG_L[2\dim X].
\]
Together with (1), this identifies the two factors of~\eqref{eq:Can2} with the cohomology of $\calG_L$ and of its Verdier dual, with the shifts already displayed in~\eqref{eq:Can2}. By the functoriality of Verdier duality and the diagonal construction of that pairing, it becomes the evaluation pairing on $L$:
\[
H^*(L,\calG_L)\otimes H^*(L,\mathrm D_L\calG_L)\longrightarrow H^*(\pt).
\]
This pairing is perfect because $L$ is proper, proving (2).

(3) Observe that the identifications in (2) hold equivariantly. If $H^*_T(L,\calG_L)$ is free over $S$, then Remark~\ref{rmk:duality-degree}(4) gives $H^*_T(L,\mathrm D_L\calG_L)\cong\underline{\Hom}_S(H^*_T(L,\calG_L),S)$. This module is free, and the pairing becomes the evaluation pairing, which is perfect. If $H^*_T(L,\mathrm D_L\calG_L)$ is free, apply the same argument to $\mathrm D_L\calG_L$, using $\mathrm D_L\mathrm D_L\calG_L\cong\calG_L$.
\end{proof}
\part{Standard and costandard modules}
\section{Colored Hilbert schemes and framed quivers with potential}

Hereafter, denote by $\N$ the set of non-negative integers. 

\subsection{Colored Hilbert schemes}\label{subsec:coloured-Hilb}
Let $X_*$ and $X^*$ be lattices with bases $B_*$ and $B^*$,
respectively. Set $X_*^+=\N[B_*]$ and $X^*_+=\N[B^*]$. For a
dimension vector $d=(d_i)_{i\in J}$ on a finite set $J$, write
\[
 \mathbb A^{(d)}=\prod_{i\in J}\Sym^{d_i}(\mathbb A^1),
 \qquad \GL_d=\prod_{i\in J}\GL_{d_i}.
\]
A point of $\mathbb A^{(d)}$ is a family of effective divisors on
$\mathbb A^1$, one of degree $d_i$ for each color $i$. Write
$\Hilb^\lambda=\mathbb A^{(\lambda)}$ for $\lambda\in X^*_+$.
The colored Hilbert schemes and their addition maps are
\begin{equation}\label{eq:SigmaHilb}
\begin{gathered}
 \Hilb_*=\bigsqcup_{v\in X_*^+}\mathbb A^{(v)},\qquad
 \Hilb^*=\bigsqcup_{\lambda\in X^*_+}\Hilb^\lambda,\qquad
 \Hilb=\Hilb_*\times\Hilb^*,\\
 \Sigma\colon\Hilb\times\Hilb\longrightarrow\Hilb,\qquad
 \Sigma\colon\Hilb^{\lambda_1}\times\Hilb^{\lambda_2}
 \longrightarrow\Hilb^{\lambda_1+\lambda_2}.
\end{gathered}
\end{equation}
Here $\Sigma$ adds divisors of each color and is equivariant for
the dilation action of $\Gm$ on $\mathbb A^1$.

The Chern roots identify $\Spec H^*_{\GL_d}(\pt)$ with $\mathbb A^{(d)}$.
Thus $R_\lambda\seq H^*_{\GL_\lambda}(\pt)=\C[\Hilb^\lambda]$, $R_\lambda^\hbar\seq R_\lambda[\hbar]$ with $\hbar$ as in \S\ref{subsec:framed-quiver}, and
\[
 \Sigma^*\colon R_{\lambda_1+\lambda_2}
 \longrightarrow R_{\lambda_1}\otimes R_{\lambda_2}
\]
is restriction along the block diagonal inclusion
$\GL_{\lambda_1}\times\GL_{\lambda_2}\hookrightarrow\GL_{\lambda_1+\lambda_2}$.

\subsection{Framed quivers with potential}\label{subsec:framed-quiver}
Let $\mathsf{Q}=(I,H)$ be a quiver. A \emph{framing} of $\mathsf{Q}$ adds a finite set
$I_{\rm fr}$ of vertices and two sets of arrows, $A_1$ from $I$ to $I_{\rm fr}$ and
$A_2$ from $I_{\rm fr}$ to $I$, with no arrows between framing vertices.
Write $\mathsf{Q}^\heartsuit$ for the resulting quiver and $\langle k,b\rangle$,
$\langle b,k\rangle$ for the numbers of arrows from $k$ to $b$ and
from $b$ to $k$, respectively.

Fix $V=(V_k)_{k\in I}$ and $W=(W_b)_{b\in I_{\rm fr}}$ of dimensions
$v\in\N^I$ and $w\in\N^{I_{\rm fr}}$. We write a representation as
\[
 (x,i,j)\in\Rep(\mathsf{Q}^\heartsuit,v,w),\qquad
 x=(x_h)_{h\in H},\quad i=(i_a)_{a\in A_2},\quad j=(j_a)_{a\in A_1}.
\]
For arrows $a\colon b\to k$ and $a'\colon k\to b$ the corresponding
maps are $i_a\colon W_b\to V_k$ and $j_{a'}\colon V_k\to W_b$.
On the quotient stack
\[
 \mathfrak M(v,w)=[\Rep(\mathsf{Q}^\heartsuit,v,w)/\GL_v]
\]
let $\calV_k$ be the tautological bundle associated with $V_k$ and
$\underline W_b$ the trivial bundle with fibre $W_b$ and its natural
$\GL_w$-action. We use the same notation on the stable locus
$\calM(v,w)$ of \S\ref{subsec:conv_corresp}.

A \emph{potential} on $\mathsf{Q}$ is a linear combination of cyclic paths,
viewed as a class $\mathsf{W}\in\C \mathsf{Q}/\allowbreak[\C \mathsf{Q},\C \mathsf{Q}]$. A complex torus
$D$ acting on $\C \mathsf{Q}$ and fixing this class is called a
\emph{Calabi--Yau torus}. We call $R_D\seq H^*_D(\pt)$ the ring of
$D$-equivariant parameters. If $D=\C^\times$, we write $D=\C^\times_\hbar$ and
$R_D=\C[\hbar]$, where $\deg\hbar=2$. For general $D$, a superscript $\hbar$
on a module indicates that it is considered over $R_D$. A framed potential $\mathsf{W}^\heartsuit_w$
restricts to $\mathsf{W}$ when the framing arrows are set to zero.

\section{Convolution algebra, COHA, costandard and standard modules}\label{subsec:CoHA_Conv}
Let $(\mathsf{Q},\mathsf{W})$ be a quiver with potential.
 Let $\mathsf{Q}^{\heartsuit}$ be a framed quiver of $\mathsf{Q}$. 
 \subsection{Convolution algebra}\label{subsec:conv_corresp}
 In this section we consider a given $w\in \bbN^{I_{\rm fr}}$.
 For $v\in \bbN^I$, we write the moduli stack of representations of $\mathsf{Q}$ of dimension vector $v$ as $\fM(v)$, the moduli stack of framed representations of dimension vector $(v,w)$ as
 $\mathfrak{M}(v,w)$, its coarse moduli space $\calM_0(v,w)$, and $\calM(v,w)$ the fine moduli space of $\theta^+$-stable framed representations of dimension vector $(v,w)$.
Here a framed representation is $\theta^+$-stable if no non-zero subrepresentation of its restriction to $\mathsf{Q}$ is contained in the common kernel of the arrows from $\mathsf{Q}$ to the framing vertices. For the framing of Example~\ref{ex:QuiverVar} this means that $\ker j$ contains no non-zero subrepresentation.
Let $$\mathfrak{M}(w)\seq\bigsqcup_{v\in\bbN^I}\mathfrak{M}(v,w) \quad 
\text{ and } \quad 
 \calM(w)\seq\bigsqcup_{v\in\bbN^I}\calM(v,w). $$

Let $D$ be  a Calabi--Yau torus. Then  there is an action of $\GL_w\times D$ on both varieties $\mathfrak{M}(v,w)$ and $\calM(w)$. 

Let $\mathsf{W}^\heartsuit_w$ be a potential on $\mathsf{Q}^{\heartsuit}$ such that the restriction of $\mathsf{W}^\heartsuit_w$ to $\mathsf{Q}$ is equal to $\mathsf{W}$. In other words, 
 \[\mathsf{W}^\heartsuit_w=\mathsf{W}+\mathsf{f}_w,\]
 where $\mathsf{f}_w$ may depend on $w\in \bbN^{I_{\rm fr}}$ and every cycle of $\mathsf{f}_w$ contains at least one arrow in $i$ or $j$.
Let $G_w\seq G(w,\mathsf{f}_w)\subseteq\GL_w\times D$
be a subgroup that preserves the potential $\mathsf{W}^\heartsuit_w$. An example of such is given in \S~\ref{subsec:triple}.
Then we can consider the critical cohomology of the moduli space of stable representations $(\mathsf{Q}^{\heartsuit}, \mathsf{W}^\heartsuit_w)$, equivariant with respect to $G_w$ $(R_{G_w}\seq H^*_{G_w}(\pt))$.

Recall that for any $v\in \bbN^I$, we have the module $0^v$  of dimension vector $v$ such that the action of $\C \mathsf{Q}$ on the module is trivial. Similarly we have a trivial representation  $0^{(v,w)}$ of the framed quiver. We say a {\it representation of $\mathsf{Q}^{\heartsuit}$ is nilpotent} if it is S-equivalent to the trivial representation $0^{(v,w)}$; equivalently, if it admits a filtration all of whose subquotients are trivial. For representations of $\mathsf{Q}$ itself the corresponding notion is recalled in \S\ref{subsec:Hecke}: a representation in $\fM=\bigsqcup_{v\in \N^I}\fM(v,0)$ is nilpotent when its image in the categorical quotient $\Rep(\mathsf{Q}, v)/\!\!/\GL_v$ is zero. We have an injective map $\calM_0(v,w)\to \calM_0(v+v',w)$, sending any module $\tilde V$ to $\tilde V\oplus 0^{v'}$. Let  $\calM_0(w)$ be  the  ind-scheme defined as the inductive  limit of this system of maps. Then each $\calM(v,w)$ has  a proper map to $\calM_0(w)$, which we will denote by $\pi_{v,w}$.

Let $\calL(v,w)$  be the inverse image $\pi^{-1}_{v,w}(0^{(v,w)})$. Similarly to the above, we have their union $\calL(w)\subseteq\calM(w)$. This is a closed sub-scheme consisting of stable nilpotent $\C \mathsf{Q}^{\heartsuit}$-modules. It is proper over the base field. 

We define the costandard and standard modules, respectively, as the graded vector spaces
\begin{align}
&\check{\bfV}_w\seq H^*_{c,G_w}(\calM(w),\varphi_{\mathsf{W}^\heartsuit_w})^\vee=\oplus_{v\in \bbN^I}H^*_{c,G_w}(\calM(v,w),\varphi_{\mathsf{W}^\heartsuit_w})^\vee, 
\\
 &\bfV_w\seq H^*_{c,G_w}(\calM(w),\varphi_{\mathsf{W}^\heartsuit_w})^\vee_{\calL(w)}=\oplus_{v\in \bbN^I}H^*_{c,G_w}(\calM(v,w),\varphi_{\mathsf{W}^\heartsuit_w})^\vee_{\calL(v,w)}.
 \end{align}
We write $\check{\bfV}_w(v)$ and
$\bfV_w(v)$ for the respective summands indexed by $v$, suppressing the choice of
$\mathsf{f}_w$ and $G_w$.

Let $Z(w)\seq\calM(w)\times_{\calM_0(w)}\calM(w)\subseteq \calM(w)\times\calM(w)$.
Then it follows from   Proposition~\ref{prop:VV} that there is an associative algebra structure on the cohomology
\[H^*_{c,G_w}(\calM(w)\times\calM(w),\varphi_{\mathsf{W}^\heartsuit_w\boxplus \mathsf{W}^\heartsuit_w})^\vee_{Z(w)}\]
as well as the module structures over this algebra on the spaces
$\check{\bfV}_w$ and $\bfV_w$.

\subsection{Hecke correspondence}\label{subsec:Hecke}
In this section, we recall the Hecke correspondence from \cite[\S 3.1.7]{VV23a}. 
We denote $\calM(w)^2=\calM(w)\times \calM(w)$. Recall $W=(W_b)_{b\in I_{\rm fr}}$ is an $I_{\rm fr}$-tuple of vector spaces at the framing vertices of $\mathsf{Q}^{\heartsuit}$. 
The Hecke correspondence \(\calP(W)\) is the scheme
\[
\calP(W)
  = \bigl\{\, (x,y,\tau) \in \calM(w)^{2} 
      \times \operatorname{Hom}_{\mathsf{Q}^{\heartsuit}}(x,y)
      \;\big|\; \tau|_{W} = \mathrm{id}_{W} \,\bigr\}.
\]
\begin{lmm}
\begin{enumerate}
\item For each triple \((x,y,\tau)\), the map \(\tau\) is injective.
\item For each pair \((x,y)\), if $\tau$ exists, it is unique.
\item In particular, we have a closed
embedding
\[
\iota \colon \calP(W) \longrightarrow \calM(w)^{2}, 
\qquad
(x,y,\tau) \longmapsto (x,y).
\]
Thus we may identify
$
\calP(W)
  = \bigl\{\, (x,y) \in \calM(w)^{2} \;\big|\; x \subset y \,\bigr\}.
$
\end{enumerate}
\end{lmm}
\begin{proof}
Nontrivial $\ker\tau$ would violate stability of the representation \(x\). Similarly, assume that $\tau$ being non-unique. For two such maps $\tau_1,\tau_2$ the  kernel of $\tau_1-\tau_2$ would violate stability of the representation \(x\). This concludes the proof.
\end{proof}
The opposite Hecke correspondence is defined as
\[
\calP(W)^{\mathrm{op}}
  = \bigl\{\, (x,y) \in \calM(w)^{2} \;\big|\; y \subset x \,\bigr\}.
\]

Let 
$
\pi \colon \calP(W) \longrightarrow \fM
$
be the stack morphism sending a pair \((x,y)\) to the quotient
representation \(y/x\).  
A representation in \(\fM=\sqcup_{v\in \N^I} \fM(v, 0)\) is called \emph{nilpotent} if its image under the map 
$\fM(v, 0)\to \Rep(\mathsf{Q}, v)//\GL_v$ to the
categorical quotient $\Rep(\mathsf{Q}, v)//\GL_v$ is zero. Let 
$
\fM^{\mathrm{nil}} \subset \fM
$
denote the closed substack parametrizing nilpotent representations.

We define the \emph{\bf nilpotent Hecke correspondence} as the fiber
product
\[
\calP(W)^{\mathrm{nil}}
   \;=\;
   \calP(W) \times_{\fM} \fM^{\mathrm{nil}}.
\]

\begin{lmm}\label{lem:Hecke_sm}
\leavevmode
\begin{enumerate}[(a)]
\item 
The schemes 
\(\,{}\calP(W)\,\) and \(\,\calP(W)^{\mathrm{op}}\,\) are smooth and locally of finite type.

\item 
The maps 
$
\pi \colon  {}\calP(W) \to \fM$ and $ 
\pi \colon \calP(W)^{\mathrm{op}} \to \fM
$
are flat.

\item 
The embedding 
\(
\iota
\)
takes 
\({}\calP(W)^{\mathrm{nil}}\) into \({}Z(w)\), 
and 
\(\calP(W)^{\mathrm{op}, \mathrm{nil}}\) into \(Z(w)^{\mathrm{op}}\).
\end{enumerate}
\end{lmm}
\begin{proof}
Let $P\subset \GL_v$ be the parabolic subgroup of automorphisms of $V$  preserving $V^{(1)}$, and let $\Rep^{st}(\mathsf{Q}^{\heartsuit})_{v^{(1)}, v^{(2)}; w} \subset \Rep(\mathsf{Q}^{\heartsuit}, v^{(1)}+v^{(2)}; w)$ consists of stable framed representations that preserves $V^{(1)}$, i.e.\ for which $V^{(1)}\oplus W$ is a subrepresentation. To prove parts (a) and (b), note first that
\[
\calP(v^{(1)},v^{(2)},w) \;=\; \mathcal{M}_{v^{(1)}, v^{(2)}; w}\seq\Rep^{st}(\mathsf{Q}^{\heartsuit})_{v^{(1)}, v^{(2)}; w}/P. 
\]
Choosing a complement of $V^{(1)}$ in $V$, the representations preserving $V^{(1)}$ are those whose arrows are block upper triangular and whose maps out of $W$ land in $V^{(1)}$. They form a linear subspace of $\Rep(\mathsf{Q}^{\heartsuit}, v^{(1)}+v^{(2)}; w)$, in which $\Rep^{st}(\mathsf{Q}^{\heartsuit})_{v^{(1)}, v^{(2)}; w}$ is open, hence smooth. The action of \(P\)  on $\Rep^{st}(\mathsf{Q}^{\heartsuit})_{v^{(1)}, v^{(2)}; w}$ is proper and free because the point \(y\)
is stable.  Hence the quotient is smooth and locally of finite type, and 
the map
$
\pi \colon {}\calP(W) \to \fM
$
is flat.  Indeed, $\pi$ is induced by the projection $\Rep^{st}(\mathsf{Q}^{\heartsuit})_{v^{(1)},v^{(2)};w}\to\Rep(\mathsf{Q},v^{(2)})$ onto the lower right blocks, the representation on $V/V^{(1)}$. This is the restriction of a linear surjection to an open subset, hence smooth, and it is equivariant along the Levi projection $P\to\GL_{v^{(2)}}$, which is surjective with smooth kernel. So the induced morphism of quotient stacks $\calP(v^{(1)},v^{(2)},w)\to\Rep(\mathsf{Q},v^{(2)})/\GL_{v^{(2)}}=\fM(v^{(2)},0)$ is smooth, and in particular flat. The same argument applies to
\(\calP(W)^{\mathrm{op}}\).

Part (c) follows from the Hilbert--Mumford criterion.
Indeed, for any pair \((x,y)\in \Rep^{st}(\mathsf{Q}^{\heartsuit}, v^{(1)}, w)\times \Rep^{st}(\mathsf{Q}^{\heartsuit}, v^{(2)}, w)\)
representing a point in
\(\calP(W)^{\mathrm{nil}}\),
there exists a one-parameter subgroup
\(\lambda \colon \mathbb{G}_{m}\to \GL_{v^{(2)}}\)
such that
\[
\lim_{t\to\infty}\lambda(t)\cdot y = x^{\prime},
\qquad\text{with}\quad x' \sim x\oplus 0.
\]
Therefore
$
\pi(x) = \pi(y)$ in $\calM_{0}(w),
$
which shows that the image lies in \(Z(w)\). The assertion for
\(\calP(W)^{\mathrm{op},\mathrm{nil}}\) follows by interchanging the two factors.
\end{proof}

\subsection{COHA}

Let $(\mathsf{Q},\mathsf{W})$ be a quiver with potential, and  $I$ be the set of vertices of  $\mathsf{Q}$. We denote by $\calH$  the cohomological Hall algebra (COHA for short) associated to $(\mathsf{Q}, \mathsf{W})$ (see \cite[\S 7.6]{KS}). 
 If $v=(v_i)_{i\in I}$ is the dimension vector, then we use the notation $\GL_v$ for $\prod_{i\in I}\GL_{v_i}$.
We denote by $\Rep(\mathsf{Q},v)$ the affine scheme of $v$-dimensional representations of $\mathsf{Q}$.
Let $D$ be a torus acting on $\Rep(\mathsf{Q},v)$ such that the function $\mathsf{W}$ is invariant under the $D$-action. 

Recall that at the level of  graded vector spaces we have
\[
\calH=\oplus_{v\in \N^I} H^*_{\GL_v\times D}(\Rep(\mathsf{Q}, v), \varphi_{\mathsf{W}}).  
\]
Let $v=v^{(1)}+v^{(2)}\in \N^I$. %
Consider a scheme 
$$\begin{aligned}\Rep(\mathsf{Q})_{v^{(1)}, v^{(2)}}&\seq\{(x,V,V^{(1)})\; | \; (x,V)\in \Rep(\mathsf{Q}, v), (x,V^{(1)})\in \Rep(\mathsf{Q},v^{(1)})\\[-2pt]&\hspace{4em} \text{(i.e \,$x\colon V\to V$ preserves $V^{(1)}$)}\}.\end{aligned}$$
We have a projection $p: \Rep(\mathsf{Q})_{v^{(1)}, v^{(2)}}\to \Rep(\mathsf{Q}, v^{(1)})\times \Rep(\mathsf{Q}, v^{(2)})$ sending $x$ to $(x|_{V^{(1)}}, x|_{V/V^{(1)}})$.  In the above notation we will  sometimes omit the map $x$ and denote the represetation of $\mathsf{Q}$ simply by $V$. With this convention  let $P\subseteq\GL_v$ be the parabolic subgroup of automorphisms of $V$  preserving $V^{(1)}$,
and  $L\cong \GL_{v^{(1)}}\times \GL_{v^{(2)}}$ be  the corresponding Levi subgroup.  
Consider the diagram of quotient stacks and their morphisms
\begin{equation}\label{eq:Hallmul}
\xymatrix{
&
\mathfrak{M}_{v^{(1)}, v^{(2)}; 0}
\ar[ld]_{p}\ar[rd]^{q}&\\
\mathfrak{M}(v^{(1)}, 0)\times \mathfrak{M}(v^{(2)}, 0) && \mathfrak{M}(v, 0) 
}
\end{equation}
where $\mathfrak{M}_{v^{(1)}, v^{(2)}; 0}\seq\Rep(\mathsf{Q})_{v^{(1)}, v^{(2)}}/P$. 
Then the multiplication on the graded space $\calH$ is defined as $q_{*}\circ p^*: \calH\otimes \calH\to \calH$.

Recall that $\fM^{\mathrm{nil}} (v^{(1)}, 0)$ consists of nilpotent representations. It coincides with the preimage of zero of the map $\pi\colon \fM(v^{(1)}, 0)\to \calM_{0}(v^{(1)}, 0)$, where $
\calM_{0}(v^{(1)}, 0)$ is the categorical quotient of $\Rep(\mathsf{Q}, v^{(1)})$ by $\GL_{v^{(1)}}$ action. 

We define the {\bf COHA of the category of nilpotent representations} (or simply nilpotent COHA) by
\[
 \calH_{\nil}\seq\bigoplus_{v\in\N^I}\calH_{v,\nil},
 \qquad
 \calH_{v,\nil}\seq H^*_{c,D}(\fM(v),\varphi_{\mathsf{W}})^\vee_{\fM(v)^{\nil}}.
\]
The $\GL_v$-equivariance is implicit in the quotient stack
$\fM(v)=\fM(v,0)=[\Rep(\mathsf{Q},v)/\GL_v]$.
The subscript $D$ records the additional torus action. Thus
\[
 \calH_{v,\nil}
 =H^*_{c,\GL_v\times D}\bigl(\Rep(\mathsf{Q},v),\varphi_{\mathsf{W}}\bigr)^\vee_
 {\Rep(\mathsf{Q},v)^{\nil}}.
\]
The nilpotent COHA is a graded associative algebra.

\subsection{Hall actions on standard and costandard modules}\label{subsec:costd}
We use the costandard and standard modules defined in \S\ref{subsec:conv_corresp}.
\subsubsection{Costandard modules}

As in \S\ref{subsec:Hecke}, the first index of the correspondence
records the dimension vector of the framed subrepresentation and the
second that of the quotient. The maps $p$ and $p^{st}$ below record
the quotient first and the subrepresentation second.
Consider the following diagram (cf.~\eqref{eq:Hallmul})
\[
\xymatrix{
\mathfrak{M}(v^{(1)}, 0)\times \mathcal{M}(v^{(2)}, w)\ar@{^{(}->}[d]^{j}
&
 \mathcal{M}_{v^{(2)}, v^{(1)};w}\ar[l]_-{p^{st}}\ar[r]^-{q^{st}}\ar@{^{(}->}[d]^{j}&  \mathcal{M}(v, w)\ar@{^{(}->}[d]^{j}\\
\mathfrak{M}(v^{(1)}, 0)\times \mathfrak{M}(v^{(2)}, w)
& \mathfrak{M}_{v^{(2)}, v^{(1)};w}\ar[l]_-{p}\ar[r]^-{q}& \mathfrak{M}(v, w)
\\
}
\]
where $ \mathcal{M}_{v^{(2)}, v^{(1)};w}\seq \fM_{v^{(2)}, v^{(1)}; w} \cap q^{-1}( \calM(v, w))$. The left square is not  Cartesian, and the right square is  Cartesian. 
We have the following actions of  $\calH$ on $\check{\bfV}_w$
defined by
\begin{align}
&q^{st}_{*}\circ p^{st, *}\colon  \calH_{v^{(1)}}\otimes \check{\bfV}_w(v^{(2)})\to \check{\bfV}_w(v), \label{eq:Haction}\end{align}
It follows from Corollary~\ref{cor:conv_crit} that the Borel-Moore class in the correspondence induces a map on critical cohomology. Thus this action map is a convolution with  fundamental classes of components of $\calP(W)$.%

\subsubsection{Standard modules}
Use the central fibre $\calL\seq \calL(v,w)\subset\calM\seq \calM(v,w)$ from \S\ref{subsec:conv_corresp}. 
We have the following commutative diagram
\[
\xymatrix{
\mathfrak{M}(v^{(1)}, 0)^{\text{nil}}\times \calL(v^{(2)}, w)\ar@{^{(}->}[d]
&\mathcal{M}_{v^{(2)}, v^{(1)}; w}^{{\text{nil}}}\ar[l]_-{p_{\mathcal{L}}}\ar[r]^-{q_{\mathcal{L}}} \ar@{^{(}->}[d]& \calL(v, w)\ar@{^{(}->}[d]\\
\mathfrak{M}(v^{(1)}, 0)\times \mathcal{M}(v^{(2)}, w)
&
\mathcal{M}_{v^{(2)}, v^{(1)}; w}
\ar[l]_-{p^{st}}\ar[r]^-{q^{st}} & 
\mathcal{M}(v, w)
}
\]

Define $\mathcal{M}_{v^{(2)}, v^{(1)}; w}^{{\text{nil}}}$ to be the pullback, so that the left square containing $p_{\mathcal{L}}$ and $p^{st}$ is  Cartesian. By Lemma~\ref{lem:Hecke_sm}(c) there is a map \[q_\calL\colon \mathcal{M}_{v^{(2)}, v^{(1)}; w}^{{\text{nil}}}\to \calL(v, w).\]

Similarly  to \eqref{eq:Haction}  there is an action of the  algebra $\calH_{\text{nil}}$  on $\bfV_w$
  defined via   $q_{\calL, *}p_{\calL}^*$. 
Recall $Z(w)=\calM(w)\times_{\calM_0(w)}\calM(w) \subset \calM(w)\times \calM(w)$. 
\begin{prp}\label{prop:fromHalltoconv}
This action factors through the convolution algebra. 
More precisely, there is an algebra homomorphism
\[\calH_{\text{nil}}\to H^*_{c,G_w}(\calM(w)\times\calM(w),\varphi_{\mathsf{W}^\heartsuit_w\boxplus \mathsf{W}^\heartsuit_w})^\vee_{Z(w)}\]
which  intertwines the module structure above and the one defined in  \S~\ref{subsec:conv_corresp}.
\end{prp}
Here the algebra homomorphism is the composition of the pullback with support
\[H^*_{c,D}(\fM,\varphi_{\mathsf{W}})^\vee_{\fM^{\mathrm{nil}}}\to H^*_{c,G_w}(\calP(W),\varphi_{\mathsf{W}^\heartsuit_w\boxplus \mathsf{W}^\heartsuit_w})^\vee_{\calP(W)^{{\text{nil}}}}\] with the pushforward morphism
\[H^*_{c,G_w}(\calP(W),\varphi_{\mathsf{W}^\heartsuit_w\boxplus \mathsf{W}^\heartsuit_w})^\vee_{\calP(W)^{{\text{nil}}}}\to H^*_{c,G_w}(\calM(w)\times\calM(w),\varphi_{\mathsf{W}^\heartsuit_w\boxplus \mathsf{W}^\heartsuit_w})^\vee_{Z(w)}.\]

\subsection{Symmetrically framed quiver}\label{subsec:triple}

Let $(\mathsf{Q},\mathsf{W})$ be a quiver with potential, and let $\mathsf{Q}^{\heartsuit}$ be a framed quiver of $\mathsf{Q}$. 

\begin{definition}\label{symmetrically framed quivers}

A framing is \emph{symmetric} if it is equipped with a bijection
$A_1\to A_2$, $a\mapsto a^*$, reversing the endpoints of each arrow
in the notation of \S\ref{subsec:framed-quiver}.
\end{definition}

Using the trace pairing to identify $\mathfrak{gl}_w^*$ with
$\bigoplus_{b\in I_{\rm fr}}\End(W_b)$, define
\[
 \mu_w\colon\calM(v,w)\longrightarrow\mathfrak{gl}_w^*,\qquad
 \mu_w(x,i,j)_b=\sum_{a\colon k\to b}j_a\circ i_{a^*}.
\]
This map is $\GL_w$-equivariant for the coadjoint action.
For $\gamma\in\mathfrak{gl}_w$, define
$f_\gamma(x)=\langle\mu_w(x),\gamma\rangle$. Suppose that $D$ acts
on the framed quiver and $\mu_w(qx)=q^r\mu_w(x)$ for a character
$r$ of $D$. The subgroup
\begin{equation}\label{eqn:C_gamma}
 C_\gamma=\{(q,g)\in D\times\GL_w\mid g\gamma g^{-1}=q^r\gamma\}
\end{equation}
preserves $f_\gamma$, since for $(q,g)\in C_\gamma$ we have
\[
 f_\gamma((q,g)x)
 =q^r\langle g\mu_w(x)g^{-1},\gamma\rangle
 =\langle\mu_w(x),q^r g^{-1}\gamma g\rangle
 =f_\gamma(x).
\]
Thus if $\mathsf{W}^\heartsuit_{w,0}$ is $D\times\GL_w$-invariant, then
the function $\mathsf{W}^\heartsuit_{w,\gamma}\seq\mathsf{W}^\heartsuit_{w,0}+f_\gamma$
is $C_\gamma$-invariant.
\begin{exa}
Let $w=2$ and let $\gamma=\begin{pmatrix} 0& 1\\ 0&0 \end{pmatrix}\in \mathfrak{gl}_2$ be the principal nilpotent element. 
For $D=\C^*$, the equation $g\gamma g^{-1}=q^r\gamma$ holds precisely when
\[
g=\begin{pmatrix} q^r d & b\\ 0 & d\end{pmatrix}, \text{ for $d\neq 0$. }
\]
Let $L_{\gamma}$ be the Levi subgroup of $C_\gamma$. We have
\[
L_{\gamma}=\left\{\left(q, \begin{pmatrix} q^r d & 0\\ 0 & d\end{pmatrix}\right) \; \middle\vert \; q, d\in \C^* \right\} \cong \C^*\times \C^*. 
\]

Note that there is an embedding $\C^*\inj C_{\gamma}$ given by $q\mapsto \left(q,  \begin{pmatrix} q^r  & 0\\ 0 & 1\end{pmatrix}\right)$. 
\end{exa}

\begin{exa}\label{ex:QuiverVar}

Let $Q=(I,H)$ be a finite quiver without edge loops.

Its
\emph{tripled quiver} $\widehat Q=\mathsf{Q}$ is obtained by adjoining the reverse arrow
$h^*$ of every $h\in H$ and a loop $\epsilon_k$ at each vertex $k\in I$.
For the symmetric framing take a copy $I'$ of $I$ and add the arrows
$i_k\colon k'\to k$ and $j_k\colon k\to k'$ for each $k$. In type $A$
the framed quiver has the following form.
\[
\begin{tikzpicture}[scale=0.8]
\node at (2.2, 1.2) {$\epsilon_k$};
\node at (2.2-0.3, -1) {$i_k$};
\node at (2.2+0.3, -1) {$j_k$};
\node at (1.1, 0.6) {$h$};
\node at (1.1, -0.6) {$h^*$};
\node at (-2.2, 0) {$\bullet$};
\node at (0, 0) {$\bullet$};
\node at (2.2, 0) {$\bullet$};
\node at (7, 0) {$\bullet$};
            \node at (4.5, 0) {$\cdots$};

		\draw[-latex,  bend left=30, thick] (-2, 0.1) to  (0-0.2, 0.1);
	\draw[-latex,  bend left=30, thick] (0-0.2, -0.1) to (-2, -0.1);
    		\draw[-latex,  bend left=30, thick] (0+0.2, 0.1) to  (2, 0.1);
	\draw[-latex,  bend left=30, thick] (2, -0.1) to (0+0.2, -0.1);
\draw[-latex,  bend left=30, thick] (4+0.8+0.2, 0.1) to  (6+0.8, 0.1);
	\draw[-latex,  bend left=30, thick] (6+0.8, -0.1) to (4+0.2+0.8, -0.1);

		\draw[-latex,  bend left=30, thick] (2.2+0.2, 0.1) to  (2.2+2-0.2, 0.1);
	\draw[-latex,  bend left=30, thick] (2.2+2-0.2, -0.1) to (2.2+0.2, -0.1);

\node at (-2.2, -2) {$\square$};
 \draw[->, thick] (-2.2-0.1, -1.8) -- (-2.2-0.1, -0.2) ;
 \draw[<-, thick] (-2.2+0.1, -1.8) -- (-2.2+0.1, -0.2) ;
 \node at (0, -2) {$\square$};
 \draw[->, thick] (0-0.1, -1.8) -- (0-0.1, -0.2) ;
 \draw[<-, thick] (0+0.1, -1.8) -- (0+0.1, -0.2) ;
  \node at (2.2, -2) {$\square$};
 \draw[->, thick] (2.2-0.1, -1.8) -- (2.2-0.1, -0.2) ;
 \draw[<-, thick] (2.2+0.1, -1.8) -- (2.2+0.1, -0.2) ;
   \node at (7, -2) {$\square$};
 \draw[->, thick] (7-0.1, -1.8) -- (7-0.1, -0.2) ;
 \draw[<-, thick] (7+0.1, -1.8) -- (7+0.1, -0.2) ;
    \draw[->, thick, shorten <=7pt, shorten >=7pt] ($(-2.2,0)$)
    .. controls +(90+40:1.5) and +(90-40:1.5) .. ($(-2.2,0)$);
        \draw[->, thick, shorten <=7pt, shorten >=7pt] ($(0,0)$)
    .. controls +(90+40:1.5) and +(90-40:1.5) .. ($(0,0)$);
         \draw[->, thick, shorten <=7pt, shorten >=7pt] ($(2.2,0)$)
    .. controls +(90+40:1.5) and +(90-40:1.5) .. ($(2.2,0)$);
             \draw[->, thick, shorten <=7pt, shorten >=7pt] ($(7,0)$)
    .. controls +(90+40:1.5) and +(90-40:1.5) .. ($(7,0)$);
    \end{tikzpicture}
\]
We identify $I_{\rm fr}=I'$ with $I$ via $k'\mapsto k$. The potential on $\widehat Q$ and its framed extension
for $\gamma=0$ are
\[
 \mathsf{W}=\epsilon[h,h^*],\qquad
 \mathsf{W}^\heartsuit_{w,0}=\epsilon\bigl([h,h^*]+i\cdot j\bigr),
\]
where $\epsilon=\sum_{k\in I}\epsilon_k$, $[h,h^*]=\sum_{a\in H}[a,a^*]$ and
$i\cdot j=\sum_{k\in I}i_kj_k$. Let $D=\C^\times_\hbar$ act with weight
$1$ on $h,h^*,i,j$ and weight $-2$ on $\epsilon$. Then $\mathsf{W}^\heartsuit_{w,0}$
is $D\times\GL_w$-invariant and $\mu_w$ has weight $r=2$.

Fix $w=(w_i)_{i\in I}\in X^*_{+}=\N[I]$ and write $W_i$ for the framing space at the vertex $i$, so $\dim W_i=w_i$. Choose, for each $i\in I$, a nilpotent element $\gamma_i\in \mathfrak{gl}_{w_i}=\mathfrak{gl}(W_i)$. Regarded as a module over $\C[\gamma_i]$, the space $W_i$ decomposes as
\begin{equation}\label{eq:decompW}
W_i=\bigoplus_{a=1}^{k_i}W_{0,i,a}\otimes \C[\gamma_i]/(\gamma_i^{\ell_{i,a}}),
\qquad \ell_{i,1}>\ell_{i,2}>\dots>\ell_{i,k_i}>0,
\end{equation}
where $\gamma_i$ acts by multiplication by $\gamma_i$ on the second tensor factor. Writing $w_{0,i,a}\seq\dim W_{0,i,a}$ for the multiplicity of the block length $\ell_{i,a}$, we have $w_i=\sum_{a=1}^{k_i}\ell_{i,a}\,w_{0,i,a}$, and $\gamma_i$ consists of $w_{0,i,a}$ Jordan blocks of size $\ell_{i,a}$:
\begin{equation}\label{eq:gamma}
\gamma_i\cong \bigoplus_{a=1}^{k_i}\big(J_{\ell_{i,a}}\big)^{\oplus w_{0,i,a}},
\qquad
J_{\ell}\seq\begin{pmatrix}
0 & 1  & 0&\cdots & 0\\
0 & 0&1&\cdots& 0\\
\vdots &\vdots &\ddots &\ddots& \\
0 & 0 & \cdots & 0 & 1\\
0 & 0 & \cdots & 0 & 0
\end{pmatrix} \in \mathfrak{gl}_{\ell}.
\end{equation}
For $\gamma=(\gamma_i)_{i\in I}$ let $f_\gamma=\langle\mu_w,\gamma\rangle$
and take $G_w=G(w,\mathsf{f}_w)=C_\gamma$ as in \eqref{eqn:C_gamma}. The framed
potential is
\begin{equation}\label{eq:tripleDynkinpotential}
 \begin{aligned}
 \mathsf{f}_w&=\tr\bigl(\epsilon(i\cdot j)\bigr)+f_\gamma,\\
 \mathsf{W}^\heartsuit_w
 &=\mathsf{W}^\heartsuit_{w,\gamma}
 =\mathsf{W}+\mathsf{f}_w
 =\mathsf{W}^\heartsuit_{w,0}+f_\gamma
 =\sum_{i\in I}\tr(\epsilon_i\mu_i)+f_\gamma,
 \end{aligned}
\end{equation}
where $\mu_i$ denotes the component of the map $\mu(h,h^*,i,j) = [h,h^*]+i\cdot j$ in $\mathfrak{gl}_{v_i}$.

\medskip
\noindent{\textbf{The equal-spin case.}}
Suppose $k_i=1$ for every $i\in I$ and the single block length $\ell\seq \ell_{i,1}$ is independent of $i$. Setting $\lambda_i\seq w_{0,i,1}$ we then have $w_i=\ell\lambda_i$ for all $i$, that is, $w$ lies in the cone
\[
\ell X^*_{+}\seq\{w=(w_i)_{i\in I} \in X^*_{+}\mid w=\ell \lambda,\ \lambda\in X^*_{+}\},
\]
and $\gamma_i$ is the matrix with $\lambda_i$ Jordan blocks, each of size $\ell$. In this case we write
\[
\gamma_i=\gamma_i(\ell, \lambda_i)\cong J_\ell^{\oplus\lambda_i},\qquad \gamma=\gamma(\ell, \lambda),\qquad \mathsf{f}_w=\mathsf{f}(\ell,\lambda),
\]
and call $\ell$ the {\it level}. This is the situation in which the Kirillov--Reshetikhin modules of \S\ref{sub:globDemazureYangian} are indexed.
With $w=\ell\lambda$ and $\mathsf{f}_w=\mathsf{f}(\ell,\lambda)$, we write
\[
\begin{aligned}
 \bfV^\hbar(v,\ell,\lambda)&\seq\bfV_{\ell\lambda}(v),&
 \bfV^\hbar(\ell,\lambda)&\seq\bigoplus_v\bfV^\hbar(v,\ell,\lambda),\\
 \check{\bfV}^\hbar(v,\ell,\lambda)&\seq\check{\bfV}_{\ell\lambda}(v),&
 \check{\bfV}^\hbar(\ell,\lambda)&\seq\bigoplus_v\check{\bfV}^\hbar(v,\ell,\lambda).
\end{aligned}
\]
Here $\hbar$ is the equivariant parameter of $D=\C^\times_\hbar$, so these are
modules over $R_{C_\gamma}\cong R_\lambda[\hbar]=R_\lambda^\hbar$ if $\ell>0$.

\medskip
\noindent{\textbf{ The mixed-spin case.}}
In general the block lengths $\ell_{i,a}$ vary, both with $a$ and with $i$; this is the mixed-spin situation. The multiplicity spaces $W_{0,i,a}$ of \eqref{eq:decompW}, rather than the $W_i$ themselves, are then the natural framing data, and the block lengths reappear as truncation relations. Concretely, at a gauge vertex $i\in I$ the arrows are
\[
\begin{tikzpicture}[scale=1.1]
\node (v) at (0,0) {$\bullet$};
\node at (0.38,0.16) {$V_i$};
\draw[->, thick, shorten <=7pt, shorten >=7pt] (0,0) .. controls +(90+40:1.4) and +(90-40:1.4) .. (0,0);
\node at (0,1.3) {$\epsilon_i$};
\node (b1) at (-2.2,-2) {$\square$};
\node at (-2.2,-2.45) {$W_{0,i,1}$};
\node (bk) at (2.2,-2) {$\square$};
\node at (2.2,-2.45) {$W_{0,i,k_i}$};
\node at (0,-2) {$\cdots$};
\draw[->, thick, shorten <=6pt, shorten >=6pt] (b1) to [](v);
\draw[->, thick, shorten <=6pt, shorten >=6pt] (v) to[bend left=18] (b1);
\draw[->, thick, shorten <=6pt, shorten >=6pt] (bk) to[] (v);
\draw[->, thick, shorten <=6pt, shorten >=6pt] (v) to [bend right=18] (bk);

\node at (-1.55,-0.72) {$i_{i,1}$};
\node at (-0.72,-1.55) {$j_{i,1}$};
\node at (1.55,-0.72) {$i_{i,k_i}$};
\node at (0.72,-1.55) {$j_{i,k_i}$};
\end{tikzpicture}
\]
together with the arrows $h, h^*$ of $\widehat Q$ between the gauge vertices, and $\ell_{i,a}$ records the truncation $\epsilon_i^{\ell_{i,a}}\circ i_{i,a}=0$.
\end{exa}

\section[Stable envelopes and algebra/coalgebra structures]{Stable envelopes and algebra/coalgebra structures}
\subsection{Stable envelopes}\label{sec:stableenv}\label{eq:theta bundle}

In this section, we recall the critical stable envelopes from \cite{COZZ1}. 

Let $X$ be a smooth quasi-projective variety over $\mathbb{C}$ with a torus
$T$-action and $w:X \to \mathbb{C}$ be a $T$-invariant regular
function. Let $A \subset T$ be a subtorus. Let $\text{Fix}_{A}(X)$ be the set of connected components of $X^A$. A cocharacter $\sigma:\mathbb{C}^* \to A$ of $A$ is \emph{generic} if
$X^{\sigma}=X^{A}$. 
There is a wall and chamber structure on $\mathrm{Lie}(A)_{\mathbb{R}}$,
such that $\sigma$ is generic if and only if it lies in a chamber (see \cite[Definition 2.2]{COZZ1}).

For an algebraic variety $X$ with an $A$-action, and a cocharacter $\sigma$,
let $S$ be a subset of $X^{\sigma}$, the \emph{attracting set} of $S$ in $X$ is
\[
\mathrm{Attr}_{\sigma}(S)
\seq
\left\{x \in X \;\middle \vert\; \lim_{t\to 0} \sigma(t) \cdot x \in S \right\}, \text{ and} \,\ 
\mathrm{Attr}_{\mathfrak{C}}(S)\seq\mathrm{Attr}_{\sigma}(S), \text{ for $\sigma\in \mathfrak{C}$}. 
\]
Define the full attracting set to be $
\mathrm{Attr}^{f}_{\mathfrak{C}}(F)
\seq
\bigcup_{F \preceq F'} 
\mathrm{Attr}_{\mathfrak{C}}(F'), 
$
where the  partial order on $\mathrm{Fix}_A(X)$ is given as $F_i \preceq F_j$ if 
$F_j \cap \overline{\mathrm{Attr}_{\mathfrak{C}}(F_i)} \neq \varnothing .
$ Furthermore, let 
$$\mathrm{Attr}^{f}_{\mathfrak{C}}\subset \bigcup_{F\in \text{Fix}_A(X)} \mathrm{Attr}^{f}_{\mathfrak{C}}(F)\times F \subset X\times X^A$$
be the smallest $A$-invariant closed subset of 
$X \times X^{A}$ such that $\mathrm{Attr}^{f}_{\mathfrak{C}}$ contains the diagonal
$
\Delta \subset X^{A} \times X^{A}
$
and
$
(x',y) \in \mathrm{Attr}^{f}_{\mathfrak{C}}$ and
$\lim_{t \to 0} \sigma(t)\cdot x = x'$
implies $(x,y) \in \mathrm{Attr}^{f}_{\mathfrak{C}} .
$

Let $Z\inj X$ be a closed embedding. 
The notation of critical cohomology in \cite{COZZ1}  are
\begin{align*}
H(X,w)&\seq H^*(X,\varphi_w\omega_X)=H^*\bigl(p_{X*}\varphi_w\omega_X\bigr) \cong H^*_{c}(X,\varphi_w\Q_X)^{\vee_{\Q}} = H^*\bigl(\mathrm D_{\pt}\,p_{X!}\varphi_w\Q_X\bigr), \\
H(X,w)_Z&\seq H^*\bigl(p_{Z*}i^!\varphi_w\omega_X\bigr)\cong H^*\bigl(\mathrm D_{\pt}\,p_{Z!}i^*\varphi_w\Q_X\bigr)=H^*_{c}(X,\varphi_w\Q_X)^\vee_Z.
\end{align*}

Let $i_A\colon X^A\to X$ be the embedding. 
\begin{align*}
H_T(X^A,w^A)&\seq H^*_{T}(X^A,\varphi_{w^A}\omega_{X^A})[-2\dim T],\qquad \text{(where $w^A\seq w\circ i_A)$},\\
&\cong H^*_T\bigl(\pt,\mathrm D_{\pt}\,p_{X^A!}\varphi_{w^A}\Q_{X^A}\bigr)[-2\dim T]\cong
H^*_{c,T}(X^A,\varphi_{w^A}\Q_{X^A})^\vee.
\end{align*}

Let $N^+_{F/X}$ (resp.\ $N^-_{F/X}$) denotes the positive (resp.\ negative)
subbundle of the normal bundle $N_{F/X}$ with respect to the chamber
$\mathfrak{C}$. For a class in
$H_T(F',w^A)\cong H_{T/A}(F',w^A)\otimes\Q[\text{Lie}(A)]$,
let $\deg_A$ denote its polynomial degree in $\Q[\text{Lie}(A)]$.
The following generalizes \cite[Prop. 3.5.1]{MO}.
\begin{definition}\cite[Definition 3.19]{COZZ1}
Let $(X,w,T,A)$ be as above, and fix a chamber $\mathfrak{C}$. 
A {stable envelope correspondence} for $(X,w,T,A,\mathfrak{C})$ 
is a critical cohomology class with support on $\mathrm{Attr}_{\mathfrak{C}}^{f}$:
\[
[\Stab_{\mathfrak{C}}] \in 
H_{T}\!\left(X \times X^{A},\, w \boxplus w^{A}\right)_{\mathrm{Attr}_{\mathfrak{C}}^{f}}
\]
which satisfies the following two axioms:

\begin{enumerate}
\item[(i)] For any fixed component $F \in \mathrm{Fix}_{A}(X)$,
$
[\Stab_{\mathfrak{C}}]_{F \times F}
=
e^{T}\!\left(N^{-}_{F/X}\right)\cdot [\Delta_F]
$
for the diagonal $\Delta_F \subseteq F \times F$;

\item[(ii)] For any $F' \neq F$, the inequality
$
\deg_A [\Stab_{\mathfrak{C}}]_{F' \times F}
<
\deg_A e^{T}\!\left(N^{-}_{F'/X}\right)
$
holds.
\end{enumerate}
\end{definition}
Consider the two projections \[
\xymatrix{
X&X\times X^A   \ar[l]_-{p}\ar[r]^-{p^A} &X^A
}
\]

The class $[\Stab_{\mathfrak{C}}]$ induces a map of $H^*_{T}(\pt)$-modules (see \cite[Def 3.4 and Prop. 3.31]{COZZ1}):  
\begin{equation*}
\Stab_{\mathfrak{C}}\colon H_{T}(X^A, w^A) \to H_{T}(X, w), \quad  x\mapsto  p_{*}([\Stab_{\mathfrak{C}}]\otimes p^{A, *} x). 
\end{equation*}

Let $\mathsf{Q}$ be a symmetric quiver and let $v\in \N^I$ be a dimension vector of $\mathsf{Q}$. Let $\mathsf{Q}^{\heartsuit}$ be the framed quiver. 
Let $\bold{d}_{\text{in}}=(\bold{d}_{\text{in}, i})\in \N^I$, where  $\bold{d}_{\text{in}, i}$ is the number of arrows going into $i\in I$, and 
similarly, $\bold{d}_{\text{out}}=(\bold{d}_{\text{out}}, i)\in \N^I$, where  $\bold{d}_{\text{out}, i}$ is the number of arrows going out from $i\in I$. Write ${\mathbf{d}}=(\bold{d}_{\text{in}}, \bold{d}_{\text{out}} )$. 
\begin{definition} 
Let $\mathsf{Q}$ be a symmetric quiver. 
\begin{enumerate}
\item
Assume $\bold{d}_{\text{in}, i}=\bold{d}_{\text{out}, i}$, for any $i\in I$. In other words, $\mathsf{Q}^{\heartsuit}$ is symmetric.  We say that a torus action $A$ on the symmetric quiver variety $\mathcal{M}_{\theta}(v, {\mathbf{d}})$ is self-dual if it is induced from a
self-dual action of $A$ on $R(v, {\mathbf{d}})$.
\item
Asume $\bold{d}_{\text{in}, i}\geq \bold{d}_{\text{out}, i}$, for any $i\in I$. We say that the $A$-action on $R(v,{\mathbf{d}})$ is pseudo-self-dual if it extends to a self-dual $A$-action on the symmetrization $R(v, \mathbf{c})$. We say that the $A$-action on $\mathcal{M}_{\theta}(v, {\mathbf{d}})$ is \emph{pseudo-self-dual} if it is induced from a pseudo-self-dual action on $R(v, {\mathbf{d}})$.
\end{enumerate}
\end{definition}
Here the \emph{symmetrization} of $R(v, {\mathbf{d}})$ is defined to be $R(v, \mathbf{c})$ such that $
\mathbf{c}_i = \max \{\mathbf{d}_{\mathrm{in},i},\allowbreak \mathbf{d}_{\mathrm{out},i}\}$.

\begin{theorem}
In the following cases, the stable envelopes exist and are unique in critical cohomology. 
\begin{enumerate}
\item \cite[Theorem 1.1]{COZZ1}
Let $X$ be a symmetric quiver variety, $A\subset T$ be a torus acting on $X$ such that the $A$-action on $X$ is self-dual.  Assume $w\colon X\to \C$ is a $T$-invariant function.
\item\cite[Theorem 9.20]{COZZ1}
Let $\mathsf{Q}$ be a symmetric quiver and assume that $\mathbf{d}_{\mathrm{in},i} \geqslant \mathbf{d}_{\mathrm{out},i}$ for all $i \in I$. 
let $A\subset T$ be a torus acting on $R_{\theta}(v,\bold{d}_{\text{in}}, \bold{d}_{\text{out}})$ such that the $A$-action is pseudo-self-dual, where $\theta$ is the cyclic stability condition.
\end{enumerate}
\end{theorem}
We recall the following triangle property for stable envelopes. Let $X$ be a symmetric GIT quotient. 
Fix a chamber \(\mathfrak{C}\) and a face \(\mathfrak{C}'\), and let \(A'\subseteq A\) be the subtorus associated with \(\mathfrak{C}'\). Then \(X^{A'}\) is a disjoint union of symmetric GIT quotients, so there exists a cohomological stable envelope correspondence for \((X^{A',0},T,A,\mathfrak{C}/\mathfrak{C}')\). 
\begin{theorem}\cite[Theorem 4.16]{COZZ1} 
\label{thm:triangleLemma}
The following diagram is commutative.
\[
\xymatrix{
H_{T}\bigl(X,w\bigr)
  \ar[rr]^-{\Stab_{\mathfrak{C}}}
  \ar[dr]_-{\Stab_{\mathfrak{C}'}} & & 
  H_{T}\bigl(X^{A},w|_{X^{A}}\bigr)
  \ar[dl]^-{\Stab_{\mathfrak{C}/\mathfrak{C}'}} \\
& H_{T}\bigl(X^{A'},w|_{X^{A'}}\bigr) &
}
\] That is, 
$
\Stab_{\mathfrak{C}/\mathfrak{C}'}\circ\Stab_{\mathfrak{C}}
\;=\;
\Stab_{\mathfrak{C}'}.
$
\end{theorem}

In general, let $X$ be a smooth quasi-projective variety over $\C$ with a general reductive group $F$-action, such that $w: X\to \C$ is $F$-invariant. 
Let $A$ be a torus, such that  $F$ acts on $X^A$. Then, in the definition of stable envelopes, one can replace the equivariance $T$ by $F$.

\subsection{The algebra structure on the costandard modules}\label{subsec:DPalgebra}
In this section we construct an algebra structure on a direct sum of costandard modules $\check{\bfV}_w$, where $w$ runs over a submonoid of $\bbN^{I_{\rm fr}}$ and the potentials $\mathsf{f}_w$ form a compatible family in the sense of Assumption~\ref{assumption:beta_family} below.

We work in the setting of \S\ref{subsec:conv_corresp}. Given $w\in \bbN^{I_{\rm fr}}$ and a decomposition $w=w^{(1)}+w^{(2)}$, let
\[
A=\left\{
\begin{pmatrix}
\id_{w^{(1)}}& 0\\
0 & t\, \id_{w^{(2)}} 
\end{pmatrix}\;\middle\vert\; t\in \C^*
\right\} \subset \GL_{w}
\]
be the associated subtorus, called the \emph{splitting torus} of the decomposition, so that the fixed point locus is
\[
 \mathcal{M}(v, w)^A=\bigsqcup_{v^{(1)}+v^{(2)}=v}  \mathcal{M}(v^{(1)}, w^{(1)} )\times \mathcal{M}(v^{(2)}, w^{(2)}), 
\]
and let $i_A\colon \mathcal{M}(w)^{A}\inj \mathcal{M}(w)$ denote the inclusion.

\begin{assumption}\label{assumption:beta_family}
Let $\Gamma\subseteq \bbN^{I_{\rm fr}}$ be a submonoid. A {\it compatible family of potentials} over $\Gamma$ is a collection $\mathsf{f}=(\mathsf{f}_w)_{w\in\Gamma}$, where each $\mathsf{f}_w$ is a potential increment for $w$ as in \S\ref{subsec:conv_corresp}, so that $\mathsf{W}^{\heartsuit}_{w}=\mathsf{W}+\mathsf{f}_w$, subject to the following two conditions for every decomposition $w=w^{(1)}+w^{(2)}$ with $w^{(1)}, w^{(2)}\in\Gamma$.
\begin{enumerate}[(a)]
\item The restriction of $\mathsf{f}_w$ to the fixed point locus splits:
\[
 \mathsf{f}_w\circ i_A
 =\mathsf{f}_{w^{(1)}}\boxplus\mathsf{f}_{w^{(2)}},\quad
 \text{hence}\quad (\mathsf{W}^\heartsuit_w)^A\seq \mathsf{W}^\heartsuit_w\circ i_A
 =\mathsf{W}^\heartsuit_{w^{(1)}}\boxplus\mathsf{W}^\heartsuit_{w^{(2)}}.
\]
\item There is an embedding of subgroups of $\GL_{w}\times D$
\[
G_w\subseteq G_{w^{(1)}}\times_D G_{w^{(2)}} 
\seq\{(g_1, g_2) \in G_{w^{(1)}} \times G_{w^{(2)}} \mid \pr_2(g_1) = \pr_2(g_2) \}, 
\]
where $\pr_2 \colon \GL_{w^{(i)}} \times D \to D$ is the natural projection for $i=1,2$,
and the right hand side commutes with $A$.
\end{enumerate}
\end{assumption}
Throughout the stable-envelope construction we also require the splitting torus $A$ to preserve the framed potential, as in \S\ref{sec:stableenv}.

\begin{rmk}\label{rmk:equalspin}
For the equal-spin module at fixed $\lambda$ there are two different splittings. At fixed level $\ell$, a decomposition of $\lambda$ splits the multiplicity spaces of Jordan blocks of length $\ell$. The splitting torus then commutes with $\gamma(\ell,\lambda)$, and Lemma~\ref{lem:Sigma-stab} below works equivariantly for its centraliser.

For a level split $\ell=a+b$ with $a,b>0$, the diagonal blocks of each $J_{a+b}$ are $J_a$ and $J_b$. On the fixed locus the moment map is block diagonal, so $f_\gamma$ restricts to the sum of the two potentials. The off-diagonal block of $J_{a+b}$, however, is nonzero. For example, $1+J_2$ centralises $J_2$ and fails to preserve the second summand for $2=1+1$. Thus condition (b) of Assumption~\ref{assumption:beta_family} fails for the full centraliser. The splitting torus also rescales the off-diagonal term in the potential.

Whenever a level coproduct on these standard modules is used, we assume integral, degree-preserving equivariant intertwiners
\[
 \Delta^{\rm lev}_{a,b;\lambda}\colon \bfV^\hbar(a+b,\lambda)\longrightarrow
 \sigma_{\lambda,b}^*\bfV^\hbar(a,\lambda)\otimes_{R_\lambda^\hbar}\bfV^\hbar(b,\lambda),
\]
where $\sigma_{\lambda,b}(D,\hbar)=(D+2b\hbar,\hbar)$ as in \S\ref{subsubsec:Dlambda}. They preserve the vacuum, are counital and coassociative, and are compatible with framing factorization and its prescribed tensor actions. These conditions identify the precise additional data used below. Restriction to the Levi subgroup computes the parameter shifts. Giving the maps a stable-envelope interpretation requires an equivariant correspondence implementing this level split.
\end{rmk}

Fix a compatible family $\mathsf{f}=(\mathsf{f}_w)_{w\in\Gamma}$ and a decomposition $w=w^{(1)}+w^{(2)}$ in $\Gamma$. By Assumption~\ref{assumption:beta_family}(b) both $G_w$ and $G_{w^{(1)}}\times G_{w^{(2)}}$ act on the fixed points $\mathcal{M}(w)^A$, and by (a) the restriction of the potential to $\mathcal{M}(w)^{A}$ is $(\mathsf{W}^\heartsuit_w)^A=\mathsf{W}^\heartsuit_{w^{(1)}}\boxplus \mathsf{W}^\heartsuit_{w^{(2)}}$. The embedding of (b) therefore induces the map given by the composition
\[
H_{G_{w^{(1)}}\times G_{w^{(2)}}}(\mathcal{M}(w)^A,(\mathsf{W}^\heartsuit_w)^A) \to
H_{G_w}(\mathcal{M}(w)^A,(\mathsf{W}^\heartsuit_w)^A)   \label{eq:ev}
\xrightarrow{\Stab_{\mathfrak{C}}} H_{G_w}(\mathcal{M}(w),\mathsf{W}^\heartsuit_w)
\]
It gives rise to the following map
\begin{equation}\label{eq:multip}
m_{w^{(1)},w^{(2)}}\colon
 \bigl(\check{\bfV}_{w^{(1)}}\boxtimes\check{\bfV}_{w^{(2)}}\bigr)
 \otimes_{R_{G_{w^{(1)}}}\otimes R_{G_{w^{(2)}}}} R_{G_w}
 \longrightarrow \check{\bfV}_w.
\end{equation}
\begin{prp}\label{prp:DPalgebra}
Let $\mathsf{f}=(\mathsf{f}_w)_{w\in\Gamma}$ be a compatible family of potentials in the sense of Assumption~\ref{assumption:beta_family}. Then the morphisms \eqref{eq:multip}, for the various decompositions $w=w^{(1)}+w^{(2)}$ in $\Gamma$, give rise to an associative $H_{D}^*(\pt)$-algebra structure on
\[
\check{\bfV}^\hbar(\mathsf{f})\seq\bigoplus_{w\in\Gamma}\check{\bfV}_w. 
\]
Here $R_D=H_D^*(\pt)$ acts on $\check{\bfV}_w$ through the projection
$G_w\subseteq\GL_w\times D\to D$, and the superscript $\hbar$ refers to this
action (\S\ref{subsec:framed-quiver}).
\end{prp}
\begin{proof}
By Assumption~\ref{assumption:beta_family}(b), the two maps $R_D\to R_{G_w}$ induced by the projections $G_w\to G_{w^{(i)}}\to D$, $i=1,2$, coincide. Hence the morphisms \eqref{eq:multip} are $R_D$-bilinear.
The associativity follows from the property $\Stab_{\mathfrak{C}}=\Stab_{\mathfrak{C}'} \circ \Stab_{\mathfrak{C}/\mathfrak{C}'}$ of stable envelopes classes  (see Theorem \ref{thm:triangleLemma}). 
\end{proof}

For a given $w$ and a potential increment $\mathsf{f}_w$ as in \S\ref{subsec:conv_corresp}, we abbreviate the convolution algebra by
\begin{equation}\label{eq:convalg}
\calA(w, \mathsf{f}_w)\seq H^*_{c,G_w}(\calM(w)^2,\varphi_{\mathsf{W}^\heartsuit_w\boxplus \mathsf{W}^\heartsuit_w})^\vee_{Z(w)}.
\end{equation}

Let $w=w^{(1)}+w^{(2)}$. The stable envelope induces the coproduct of the following
\begin{equation}\label{eq:coA}
\xymatrix{
 \calA(w, \mathsf{f}_w) \ar[rr]^-{\Delta^{\mathrm{fr},\calA}_{w^{(1)},w^{(2)}}} & &
\calA(w^{(1)}, \mathsf{f}_{w^{(1)}})
\boxtimes  \calA(w^{(2)}, \mathsf{f}_{w^{(2)}})
}
\end{equation}
The coproduct \eqref{eq:coA} uses the construction of \cite[(3.10)]{Nak13} by taking $c$ to be the stable envelope class $[\Stab_{\mathfrak{C}}]$ and $c^{-1}=[\Stab_{-\mathfrak{C}}]^{\tau}$. For critical stable envelopes this is the coproduct of \cite[(4.9)]{COZZ2}, given by conjugation with $\Stab_{\mathfrak C}$. The matrix element of the associated $R$-matrix $\Stab_{-\mathfrak C}^{-1}\circ\Stab_{\mathfrak C}$ between highest weight vectors (the vacuum matrix element) is computed in \cite[Remark~2.9, Theorem~3.21]{COZZ2}, and the triangle lemma it relies on is Theorem~\ref{thm:triangleLemma}. 
\begin{prp}\label{prop:Commuting}
\begin{enumerate}
\item The map \eqref{eq:multip} preserves the highest weight vector (see Definition \ref{def:hw-vector} below). 

\item The map \eqref{eq:multip} is compatible with the action of the convolution algebra.%
\end{enumerate}
\end{prp}
\begin{proof}
To prove  (1), consider map \eqref{eq:multip} when $v^{(1)}=v^{(2)}=v=0$. 
Notice  that $\mathcal{M}(0, w^{(1)})\times \mathcal{M}(0, w^{(2)})=\mathcal{M}(0, w)$ is a point. The highest weight vector of the module 
$\check{\bfV}_w$ is the canonical generator of $H^*_{G_w}(\pt)$ when $v=0$. 
On this component the map \eqref{eq:multip} is the canonical ring homomorphism 
$H^*_{G_{w^{(1)}}\times G_{w^{(2)}}} (\pt) \to H^*_{G_w} (\pt)$ 
induced by Assumption~\ref{assumption:beta_family}(b). 
Clearly, it maps identity to identity. This shows (1). 

To prove (2), recall that for each $w$, there is an action of the convolution algebra 
$H^*_{c,G_w}(\calM(w)\times\calM(w),\varphi_{\mathsf{W}^\heartsuit_w\boxplus \mathsf{W}^\heartsuit_w})^\vee_{Z(w)}$ 
of \S\ref{subsec:conv_corresp}. 
Define its action on the tensor product via the stable map. Then, the result becomes a tautology. 
\end{proof}

For fixed $\lambda$, take $w=\ell\lambda$ and $\mathsf{f}_w=\mathsf{f}(\ell,\lambda)$ as in Example~\ref{ex:QuiverVar}, and write $\check{\bfV}^\hbar(\lambda)=\bigoplus_{\ell\in\N}\check{\bfV}^\hbar(\ell,\lambda)$. Proposition~\ref{prp:DPalgebra} does not apply to this direct sum, since splitting the level violates Assumption~\ref{assumption:beta_family}(b) (Remark~\ref{rmk:equalspin}). To multiply its summands one needs compatible equivariant level maps as in Remark~\ref{rmk:equalspin}, or the dual maps under a perfect pairing.

\subsection{The coalgebra structure on the standard modules}\label{subsec:standardcoalg}
In this section we keep Assumption~\ref{assumption:beta_family} and construct a coalgebra structure on the standard module
\[
\bfV^\hbar(\mathsf{f})\seq\bigoplus_{w\in\Gamma}\bfV_w.
\]
We keep the notation of \S\ref{subsec:convolu}. Throughout, $\mathcal{M}=\mathcal{M}(w)$ for some $w\in\Gamma$, the torus $A$ and the decomposition $w=w^{(1)}+w^{(2)}$ are as in \S\ref{subsec:DPalgebra}, and we will take $f=\mathsf{W}^\heartsuit_w$, so that $f^A=(\mathsf{W}^\heartsuit_w)^A=\mathsf{W}^\heartsuit_{w^{(1)}}\boxplus \mathsf{W}^\heartsuit_{w^{(2)}}$ by Assumption~\ref{assumption:beta_family}(a).  Let $X=\mathcal{M}\times \mathcal{M}^{A}$. Let $L_1 \subset \mathcal{M}\times \mathcal{M}^{A}$ be the full attracting set. 
 Let $L_2\seq \calL(w)\times   \mathcal{M}^{A}$, where $\calL(w)=\pi^{-1}(0) $. As $\pi$ is equivariant under the action of $D\times \GL_w$, 
we have $\calL(w)^A=\calL(w)\cap \mathcal{M}^A=
(\pi|_{\calM^A})^{-1}(0)$. 
 Let $f$ be a function on $\mathcal{M}$, and $f^A$ be the induced function on  $\mathcal{M}^{A}$. 
 Choose $f_{1}$ to be $(-f)\boxplus f^A$ on $\mathcal{M}\times \mathcal{M}^{A}$, and let $f_{2}\colon \mathcal{M}\times \mathcal{M}^{A}\to \mathcal{M} \xrightarrow{f} \C$ be the pullback of $f$. 
We have the following diagram
 \begin{equation}
 \xymatrix{
 \mathcal{M} & \mathcal{M}\times \mathcal{M}^{A} \ar[l]_-{\pr_1} & \\
  \calL(w) \ar[u]& L_2 \ar[l] \ar[u] & L_1\cap L_2 \ar@{_{(}->}[lu]
 }
 \end{equation}
 The left square is a pullback diagram. It induces the pullback
 \begin{equation}\label{pr1*}
(\pr_1)^*\colon H^*_{c,G_w}(\calM(w),\varphi_{\mathsf{W}^\heartsuit_w}\Q)^\vee_{\calL(w)} \to H^*_{c,G_w}(\calM(w)\times\calM(w)^A,\varphi_{f_2}\Q)^\vee_{L_2}. 
 \end{equation}
 Note that $f_1$ vanishes on the full attracting set $L_1$. 
 
 Recall we have the stable class $[\Stab_{\mathfrak{C}}]$ in  $H^*_{c,G_w}(\calM(w)\times \calM(w)^A,\varphi_{f_1}\Q)^\vee_{L_1}$. 
 The map \eqref{eq:Can} in Lemma \ref{lmm:tensor} gives a map 
 \begin{equation}\label{eq:otimesStab}
 \otimes [\Stab_{\mathfrak{C}}]\colon H^*_{c,G_w}(\calM\times\calM^A,\varphi_{f_2}\Q)^\vee_{L_2}\to H^*_{c,G_w}(\calM\times\calM^A,\varphi_{f_1+f_2}\Q)^\vee_{L_1\cap L_2}.
 \end{equation}
 \begin{lmm}\label{lemm:square}
Under the projection $\pr_2\colon X=\mathcal{M}\times  \mathcal{M}^A\to  \mathcal{M}^A$, we have
\[
\pr_2(L_1\cap L_2) \subset \calL(w)^A.  
\]
In particular, there is a commutative diagram
\[
\xymatrix{
X \ar[r]^-{\pr_{2}}&  \mathcal{M}^A\\
L_1\cap L_2 \ar@{^{(}->}[u] \ar[r]& \calL(w)^A\ar@{^{(}->}[u]
}
\]
 \end{lmm}
 \begin{proof}
 Recall $ \pi\colon \mathcal{M} \to \mathcal{M}_0$ is the projection. We also denote the projection $\mathcal{M}^A \to \mathcal{M}_0^A $ by $\pi$. For any $(x, y)$ in the full attracting set $L_1$ with $x\in \mathcal{M}$ and $y\in \mathcal{M}^A$ and such that $\pi(x)=0$, we want to show that $\pi(y)=0$. 
 
As $L_1$ is the full attracting set, the limiting point $\lim_{t\to 0} (tx)$ and $y$ are connected by a chain of $A$-invariant projective lines $\bbP^1$. Thus, $\lim_{t\to 0} (tx)$ and $y$ lie in a proper $A$-invariant subvariety of $X$ containing $y$.
As $\pi$ is equivariant, we have 
$
\lim_{t\to 0} \pi(tx)=\pi(\lim_{t\to 0} tx )=0$. 
Since  $\pi$ is proper, and in an affine variety any proper subvariety is a point, we conclude that $\pi(y)$ is also $0$. This finishes the proof. 
 \end{proof}
Lemma \ref{lemm:square} guarantees that the following pushforward with supports is well-defined.
\begin{equation}\label{pr2*}
(\pr_2)_*\colon H^*_{c,G_w}(\calM(w)\times\calM(w)^A,\varphi_{f_1+f_2}\Q)^\vee_{L_1\cap L_2}
\to H^*_{c,G_w}(\calM(w)^A,\varphi_{(\mathsf{W}^\heartsuit_w)^A}\Q)^\vee_{\calL(w)^A}. 
\end{equation} %
The composition of \eqref{pr1*}, \eqref{eq:otimesStab} and \eqref{pr2*} gives the map 
 \begin{equation}\label{eq:standardCoprod}
(\pr_2)_*([\Stab_{\mathfrak C}]\otimes(\pr_1)^*)\colon H^*_{c,G_w}(\calM(w),\varphi_{\mathsf{W}^\heartsuit_w}\Q)^\vee_{\calL(w)}\to H^*_{c,G_w}(\calM(w)^A,\varphi_{(\mathsf{W}^\heartsuit_w)^A}\Q)^\vee_{\calL(w)^A}. \end{equation}

The morphisms \eqref{eq:standardCoprod} induce a coproduct on
$\bfV^\hbar(\mathsf{f})$ whose restriction to $\bfV_w$ is
\begin{equation}\label{coprod:std}
\begin{aligned}\Delta^{\rm fr}_w&=\bigoplus_{\substack{w^{(1)}+w^{(2)}=w\\ w^{(1)},w^{(2)}\in\Gamma}}\Delta^{\rm fr}_{w^{(1)},w^{(2)}}\colon \\ & \bfV_w \longrightarrow \bigoplus_{\substack{w^{(1)}+w^{(2)}=w\\ w^{(1)},w^{(2)}\in\Gamma}}\bigl(\bfV_{w^{(1)}}\boxtimes \bfV_{w^{(2)}}\bigr)\otimes_{R_{G_{w^{(1)}}}\otimes R_{G_{w^{(2)}}}} R_{G_w}.\end{aligned}
\end{equation}
For the equal-spin nilpotents, the additional level maps of Remark~\ref{rmk:equalspin}
give the coproduct used in \S\ref{sub:globDemazure},
\[
 \bigoplus_{a+b=\ell}\Delta^{\rm lev}_{a,b;\lambda}\colon
 \bfV^\hbar(\ell,\lambda)\longrightarrow
 \bigoplus_{a+b=\ell}\sigma_{\lambda,b}^*\bfV^\hbar(a,\lambda)
 \otimes_{R_\lambda^\hbar}\bfV^\hbar(b,\lambda).
\]

\begin{lmm}\label{lem:module_homomorphism}
    The map $\Delta^{\rm fr}_w$ is a module homomorphism with respect to the comultiplication of the convolution algebra.
\end{lmm}

\section{Some assumptions}\label{sec:someassumptions}
\subsection{General assumptions}\label{subsec:calY}
Let $w$, $\mathsf{f}_w$ and $G\seq G_w=G(w,\mathsf{f}_w)$ be as in \S\ref{subsec:conv_corresp}, and write $R_{G}\seq H^*_{G(w,\mathsf{f}_w)}(\pt)$.

\begin{defn}\label{def:hw-vector}
The variety $\calM(0,w)=\calL(0,w)$ is a point, on which $\mathsf{W}^\heartsuit_w$ vanishes. As $\varphi_0=\id$ (\S\ref{subsec:van}), the components with $v=0$ of the costandard and standard modules are
\[
\check{\bfV}_w(0)=\bfV_w(0)=H^*_{c,G}(\pt)^\vee,
\]
a free $R_G$-module of rank one. Its canonical generator $v_\emptyset$, the class of the point $\calM(0,w)$, is called the \emph{highest weight vector} of $\check{\bfV}_w$ and of $\bfV_w$, and $R_{G}\,v_\emptyset$ is called their \emph{highest weight component}. \end{defn}

Let $\calV_k$ and $\underline{W}_b$ be the tautological bundles of
\S\ref{subsec:framed-quiver} on the components of $\calM(w)$.
We call $c_m(\calV_k)$ and $c_m(\underline{W}_b)$, for $k\in I$, $b\in I_{\rm fr}$
and $m\ge0$, the \emph{tautological classes}. Via the diagonal
$\calM(w)\inj Z(w)$ they define elements of $\calA(w,\mathsf{f}_w)$.

By Proposition \ref{prop:fromHalltoconv}, there is an $R_{G(w, \mathsf{f}_w)}$-linear algebra homomorphism
\begin{equation}\label{eq:omegaplus}
\omega^+\colon  \calH_{\text{nil}}\otimes R_{G(w, \mathsf{f}_w)}  \to \calA(w, \mathsf{f}_w),
\end{equation}
whose image consists of raising operators.

The subvariety $Z(w)=\calM(w)\times_{\calM_0(w)}\calM(w)\subseteq \calM(w)^2$ is stable under the involution
\[
\varsigma\colon \calM(w)^2\to \calM(w)^2, \qquad (x, y)\mapsto (y, x),
\]
which exchanges the Hecke correspondence $\calP(W)$ with $\calP(W)^{\mathrm{op}}$ of \S\ref{subsec:Hecke}, and the potential $\mathsf{W}^\heartsuit_w\boxplus \mathsf{W}^\heartsuit_w$ is $\varsigma$-invariant. Hence $\varsigma$ induces an anti-automorphism of $\calA(w, \mathsf{f}_w)$, which we denote again by $\varsigma$. Composing it with $\omega^+$ recovers the homomorphism into the opposite algebra
\[
\omega^-\seq\varsigma\circ \omega^+\colon  \calH_{\text{nil}}\otimes R_{G(w, \mathsf{f}_w)}  \to \calA(w, \mathsf{f}_w)^{\mathrm{op}},
\]
whose image consists of lowering operators (see also \cite[Cor 2.12, Thm 3.7]{VV23a}).

Define $\calY^+_{G(w, \mathsf{f}_w)}\subseteq \calA(w, \mathsf{f}_w)$ to be the subalgebra generated by the image of $\omega^+$ together with the tautological classes, set $\calY^-_{G(w, \mathsf{f}_w)}\seq\varsigma\big(\calY^+_{G(w, \mathsf{f}_w)}\big)$, and let
\[
\calY_{G(w, \mathsf{f}_w)}\subseteq \calA(w, \mathsf{f}_w)
\]
be the subalgebra generated by $\calY^+_{G(w, \mathsf{f}_w)}$ and $\calY^-_{G(w, \mathsf{f}_w)}$.

Since $\omega^{\pm}$ are unital and $R_{G(w, \mathsf{f}_w)}$-linear, we have $R_{G(w, \mathsf{f}_w)}\subset \calY^{\pm}_{G(w, \mathsf{f}_w)}\subset \calY_{G(w, \mathsf{f}_w)}$.

\begin{defn}\label{def:hw-generation}
Let $\calY$ be an algebra acting on $\bfV_w$. We require that $\calY$ contains these tautological classes.
\begin{enumerate}[(1)]
\item $\bfV_w$ is \emph{highest weight generated over $\calY$} if $\bfV_w=\calY\cdot v_\emptyset$, i.e.\ if $y\mapsto y\cdot v_\emptyset$ is a surjection $\calY\to\bfV_w$. 
\item Suppose that $\calY$ acts through $G$-equivariant correspondences, and let $\bar y$ be the image of $y\in\calY$ under forgetting the equivariance. Then $\bfV_w$ is \emph{non-equivariantly highest weight generated over $\calY$} if the non-equivariant standard module
\[
\bigoplus_{v\in\N^I}H^*_c\big(\calM(v,w),\varphi_{\mathsf{W}^\heartsuit_w}\big)^\vee_{\calL(v,w)}
\]
is spanned by the elements $\bar y\cdot\bar v_\emptyset$, $y\in\calY$, where $\bar v_\emptyset$ is the class of the point $\calM(0,w)$.
\end{enumerate}
\end{defn}

\begin{rmk}\label{rmk:hw-generation}
\begin{enumerate}[(1)]
\item If $\calY'\subseteq\calY$ is a subalgebra, and $\calY$ acts on $\bfV_w$. Then, $\bfV_w$ is 
 highest weight generation over $\calY'$ implies highest weight generation over $\calY$, and likewise non-equivariantly. 
 \item Suppose that each $\bfV_w(v)$ is free of finite rank over $R_{G}$ and that
\[
\bfV_w(v)\otimes_{R_G} \Q\cong H^*_c\big(\calM(v,w),\varphi_{\mathsf{W}^\heartsuit_w}\big)^\vee_{\calL(v,w)},
\]
compatibly with $y\mapsto\bar y$ as in the proof of Theorem~\ref{cor:hwg-formal} below. Then highest weight generation over $\calY$ implies non-equivariant highest weight generation over $\calY$, and the converse holds if $R_{G}\subseteq\calY$, by the graded Nakayama lemma. \end{enumerate}
\end{rmk}

Let $X=\mathcal{M}(v,  w)$, $L_1=\mathcal{M}(v, w)$ and $L_2=\mathcal{L}(v, w)$. 
Let $f_1=\mathsf{W}^\heartsuit_w$ and let $f_2=-\mathsf{W}^\heartsuit_w$.  
Then \eqref{eq:Can} gives a canonical map
\[
 \Can:  \check{\bfV}_w(v) \otimes  \bfV_w(v)\to H^*_{c,G}(\calM(v,w))^\vee_{\calL(v,w)}. \]
Composing it with the direct image map $H^*_{c,G}(\calM(v,w))^\vee_{\calL(v,w)} \to  H^*_{G}(\pt) $, we obtain a pairing of the costandard  and the standard modules
\begin{equation}\label{eq:pairing}
\check{\bfV}_w(v) \otimes  \bfV_w(v)\to H^*_{G}(\pt)=R_{G}. 
\end{equation}

\begin{assumption}\label{assumption}\label{def:calY}
We assume the submonoid $\Gamma\subseteq \bbN^{I_{\rm fr}}$ of Assumption~\ref{assumption:beta_family} further satisfies following:
\begin{enumerate}[\textbf{(1)}]
\item[] \textbf{Choice of $\calY$.}
We are given subalgebra $\calY_{G}\subseteq \calA(w,\mathsf{f}_w)$ which contains $R_{G}$, tautological classes, 
and closed under comuliplication in the sense that 
for any $w=w^{(1)}+w^{(2)}$, the stable envelope induces the coproduct of the following
\begin{equation}\label{eq:coY}
\xymatrix{
\calY_{G_w} \ar[d] \ar[r]&  \calA(w, \mathsf{f}_w) \ar[d]_{\Delta^{\mathrm{fr},\calA}_{w^{(1)},w^{(2)}}} \\
\calY_{G_{w^{(1)}}} \otimes \calY_{G_{w^{(2)}}} \ar[r]&
{\begin{matrix}
\calA(w^{(1)}, \mathsf{f}_{w^{(1)}})
\otimes  \calA(w^{(2)}, \mathsf{f}_{w^{(2)}})
\end{matrix}
}
}
\end{equation}

\item[] \textbf{Finite generation.}
Each weight space $\check{\bfV}_w(v)$ and $\bfV_w(v)$ is a finitely generated free module over
$R_{G}$. 
\item[] \textbf{Highest weight generation.}
The standard module $\bfV_w$ is highest weight generated (Definition~\ref{def:hw-generation}), i.e.\ generated by $\bfV_w(0)=R_G\,v_\emptyset$ as a module over $\calY_G$. 
\item[] \textbf{Non-degenerate pairing.}
The pairing~\eqref{eq:pairing} is non-degenerate.
\end{enumerate}
\end{assumption}

\subsection{The case of tripled quivers} \label{subsec:assumptions}
In this section, we consider the tripled quivers of Example~\ref{ex:QuiverVar}. We discuss the Assumption \ref{assumption} in this setting.

Let $Q$ be a finite loopless quiver with vertex set $I$ and framing dimension
vector $w$. Write $\bar Q^{\heartsuit}$
for its framed double, $\Pi_Q^{\heartsuit}$ for the corresponding
preprojective relations, and $\widehat Q^{\heartsuit}$ for the quiver
obtained by adjoining an extra loop at every vertex of $I$. Thus
$\widehat Q^{\heartsuit}$ is the quiver denoted by $\mathsf{Q}^{\heartsuit}$ in
Example~\ref{ex:QuiverVar}.

Fix a dimension vector $v$, and write
\[
\GL_v=\prod_{i\in I}\GL(V_i),\qquad
\mathfrak g_v=\bigoplus_{i\in I}\End(V_i),\qquad \GL_w=\prod_{i\in I}\GL(W_i).
\]
Let
$
M(\bar Q^{\heartsuit})
=\Rep(\bar Q^{\heartsuit},v,w)//_\theta \GL_v
$
be the moduli space of stable framed representations of the doubled
quiver. Stability means that $\ker j$ contains no nonzero subrepresentation.
The moment map $\mu$ induces a section of the bundle associated with
$\mathfrak g_v^*$ on $M(\bar Q^{\heartsuit})$, with zero locus
\[
M(v, w)\seq M(\Pi_Q^{\heartsuit})=\mu^{-1}(0)//_\theta \GL_v.
\]
We suppress $w$ and write $M(\Pi_Q^{\heartsuit},v)$ when the dimension
vector needs to be specified, and similarly for the other spaces.

We use $\calM^{\rm open}(v,w)\subseteq\calM^{\rm tri}(v,w)=M(\widehat Q^{\heartsuit})$ for the open subspace of the
tripled-quiver moduli space on which the representation remains stable
after the extra loops are forgotten. There is a vector bundle
\[
p_\epsilon\colon\calM^{\rm open}(v,w)\longrightarrow M(\bar Q^{\heartsuit},v),\qquad \widetilde L(v,w)\seq p_\epsilon^{-1}(L(v,w))
\]
whose fibre coordinate is $\epsilon=(\epsilon_i)_{i\in I}\in
\mathfrak g_v$. We use $\mathfrak g_v$ also for the associated bundle.

Choose an orientation $\Omega$ of the underlying graph of $Q$ without oriented cycles; write the arrows of the doubled quiver as $h\in\Omega$ and $h^*$, and let $\C^\times_{\rm ctr}$ act on $M$ by
\[
t\cdot(x_h,x_{h^*},i,j)=(x_h,\,t\,x_{h^*},\,i,\,t\,j),\qquad h\in\Omega.
\]
Let $\C^\times_{\rm ctr}$ act on $\calM^{\rm tri}(v,w)$ by $t\cdot(x_h,x_{h^*},\epsilon,i,j)=(x_h,t\,x_{h^*},\epsilon,i,t\,j)$ for $h\in\Omega$.
\begin{rmk}
When $\gamma=0$, the Assumption \ref{assumption} follows from \cite[Prop12.3.2]{Nak99} and \cite[Theorem 7.3.5]{Nak99}.
\end{rmk}
In general, choose a nilpotent $\gamma\in\bigoplus_i\mathfrak{gl}(W_i)$, and set
$f_\gamma=\langle\mu_w,\gamma\rangle$, as in
Example~\ref{ex:QuiverVar}. Let $G\subseteq C_\gamma$ be a connected
closed subgroup, and set $R_G=H_G^*(\pt)$. The extra loops carry the
weight opposite to that of $\mu$. In particular, the function
\[
\mathsf{W}^\heartsuit_{w,\gamma}(x,\epsilon)
=f_\gamma(x)+\sum_{i\in I}\tr\bigl(\epsilon_i\mu_i(x)\bigr)
\]
is $G$-invariant. All vector bundles below have the $G$-linearizations
induced by these actions.

Let $L(v,w)=M^{\mathrm{nil}}(\Pi_Q^{\heartsuit},v)$ be the fibre over the origin
of the projective morphism
$
\pi_v\colon M(v,w)\to
M_0(v,w).
$ Let $\pi^{\rm tri}_{v,w}\colon\!\calM^{\rm tri}(v,w)\to\calM^{\rm tri}_0(v,w)$ be the affinization, $\calL^{\rm tri}(v,w)=(\pi^{\rm tri}_{v,w})^{-1}(0)$. 

\begin{enumerate}
\item\textbf{Choice of $\calY$}:

When $Q$ is a finite Dynkin quiver of type $ADE$, let $Y_{\hbar}(\fg)$ be the Yangian associated to $Q$. The generators of $Y_{\hbar}(\fg)$ in its Drinfeld presentation are matched with the generators of $\calY_{G(w, \mathsf{f}_w)}$ of Assumption~\ref{assumption}: the raising part $Y^+_{\hbar}(\fg)$ maps through $\omega^+$, the lowering part through $\varsigma\circ \omega^+$, and the Cartan part to the tautological classes. This gives $R_{G(w, \mathsf{f}_w)}$-linear algebra homomorphisms
 \begin{equation}\label{eq:YangiantoY}
 Y_{\hbar}(\fg)\otimes  R_{G(w, \mathsf{f}_w)} \to  \calY_{G(w, \mathsf{f}_w)},  \,\ Y^+_{\hbar}(\fg)\otimes  R_{G(w, \mathsf{f}_w)} \to  \calY^+_{G(w, \mathsf{f}_w)}.
 \end{equation}

\item

\textbf{Pairing.}
Let $T\subseteq C_\gamma$ be a torus. We apply
Proposition~\ref{lem:contracting-duality} with $m=1$ to
\[
 (\calM^{\rm tri}(v,w),\mathsf{W}^\heartsuit_{w,\gamma},
  \pi^{\rm tri}_{v,w},\calL^{\rm tri}(v,w)).
\]
Extend the contracting action by fixing $\epsilon$. The potential
has weight one. Take $Y_0$ to be the closed locus in the affine
quotient where the traces of all positive powers of each $\epsilon_i$
vanish. At a critical point $\epsilon$ commutes with the doubled
arrows and $j\epsilon=-\gamma j$. Every generalized eigenspace for
a nonzero eigenvalue is therefore contained in $\ker j$ and vanishes
by stability. Thus $\epsilon$ is nilpotent.

To see that $Y_0$ contracts to the origin, set $t=0$ in the action
on a representative. Only $x_\Omega$, $\epsilon$ and $i$ remain.
Choose bases in which each $\epsilon_i$ is strictly upper triangular.
Order the vertices so that all arrows of $\Omega$ point forwards.
Give the basis vectors positive integral weights, decreasing within
each vertex and larger at each successive vertex. The resulting
one-parameter subgroup of $\GL_v$ contracts all three remaining
maps to zero, proving the assertion on the quotient.

Changing $\epsilon$ to $-\epsilon$ identifies the opposite potential
with $\mathsf{W}^\heartsuit_{w,-\gamma}$. Since $C_{-\gamma}=C_\gamma$,
the supported $T$-equivariant module for the opposite potential is
free by Theorem~\ref{thm:hwg}. Thus \eqref{eq:Can2} and its
$T$-equivariant version are perfect by
Proposition~\ref{lem:contracting-duality}(2)--(3).

\item \textbf{Highest weight generation.}
For every finite loopless $Q$, every $w$ and every nilpotent $\gamma$,
Theorem~\ref{thm:hwg} gives freeness of each standard weight space and
highest weight generation over $\calY_G^{\mathrm{sph},\Lambda}$.
The latter holds over any chosen algebra whose action contains
these spherical operators.

\end{enumerate}

\subsection{Framing factorization of standard modules}\label{subsec:framing-factorization}

Fix a tuple $\vec{\lambda}=(\lambda_1, \ldots, \lambda_k)$ of dominant coweights and set $\lambda=\sum_{i=1}^{k}\lambda_i$. For $\vec{\ell}=(\ell_1, \ldots, \ell_k)\in \N^k$, define
\[
 w=\sum_{i=1}^k\ell_i\lambda_i,\qquad
 \gamma=\bigoplus_{\ell_i>0}\gamma(\ell_i,\lambda_i),\qquad
 \mathsf{f}_w=\tr\bigl(\epsilon(i\cdot j)\bigr)+f_\gamma,
\]
as in Example~\ref{ex:QuiverVar}. We take $G=C_\gamma$ in \S\ref{subsec:calY}, and let
$\calY_{C_\gamma}\subseteq\calA(w,\mathsf{f}_w)$ be the subalgebra chosen in Assumption~\ref{assumption}. Write $R_{\vec\lambda}=\bigotimes_i R_{\lambda_i}$ and $R_{\vec\lambda}^{\hbar}=R_{\vec\lambda}[\hbar]$ for the ring of framing parameters. The homomorphism $\prod_i\GL_{\lambda_i}\times D\to C_\gamma$, trivial on the factors with $\ell_i=0$, induces a ring homomorphism $R_{C_\gamma}\to R_{\vec\lambda}^\hbar$. Then $\boxtimes_{i=1}^{k}\bfV^\hbar(\ell_i, \lambda_i)$ is a module over $\calY_{C_\gamma}\otimes_{R_{C_\gamma}}R_{\vec\lambda}^\hbar$ through the coproduct \eqref{eq:coY}.

If $\ell_i=\ell>0$ for all $i$, then $\gamma=\gamma(\ell,\lambda)$ and $R_{C_\gamma}=R_\lambda^\hbar$. In this case we write $\calY_\lambda$ for $\calY_{C_\gamma}$, suppressing $\ell$. For arbitrary $\vec\ell$ we use the notation
\[
 \calY_\lambda\otimes_{R_\lambda^\hbar}R_{\vec\lambda}^\hbar
 \seq\calY_{C_\gamma}\otimes_{R_{C_\gamma}}R_{\vec\lambda}^\hbar .
\]
Denote by $v_{\lambda_i,\ell_i}$ the highest weight vector of $\bfV^\hbar(\ell_i, \lambda_i)$.

\begin{defn}\label{def:DPveclamb}
Let $\bfV^\hbar(\vec{\ell}, \vec{\lambda})$ be the $\calY_{\lambda}\otimes_{R_\lambda^\hbar}R_{\vec\lambda}^\hbar$-submodule of $\boxtimes_{i=1}^{k}\bfV^\hbar(\ell_i, \lambda_i)$ generated by $v_{\lambda_1,\ell_1}\boxtimes \cdots \boxtimes v_{\lambda_k,\ell_k}$, and set
\[
\bfV^\hbar(\vec{\lambda})^{\vee}\seq\bigoplus_{\vec{\ell}\in \N^k}\bfV^\hbar(\vec{\ell}, \vec{\lambda})^{\vee},
\qquad
S_{\lambda_i}=\bfV^\hbar(\lambda_i)^{\vee}\seq\bigoplus_{\ell\in \N}\bfV^\hbar(\ell, \lambda_i)^{\vee}.
\]
\end{defn}

\begin{lemma}\label{lem:Sigma-stab}
Let $\bfV_{w,\gamma}$ be the $C_\gamma$-equivariant standard module for the
potential $\mathsf{W}^\heartsuit_{w,\gamma}$, with $(w,\gamma)$ attached to
$(\vec\ell,\vec\lambda)$ as above. Assume that $\bfV_{w,\gamma}$ is
highest weight generated over the chosen $\calY_{C_\gamma}$. By
Theorem~\ref{thm:hwg} this holds whenever its action contains the
operators of $\calY_{C_\gamma}^{\mathrm{sph},\Lambda}$.
Let $A=(\C^*)^k$ scale the summands $W^{(a)}$ of $W=\bigoplus_aW^{(a)}$,
where $\dim W^{(a)}=\ell_a\lambda_a$.
Then the framing map \eqref{eq:standardCoprod} induces an isomorphism
\[
 \bfV_{w,\gamma}\otimes_{R_{C_\gamma}}R_{\vec\lambda}^\hbar
   \xrightarrow{\;\sim\;}\bfV^\hbar(\vec\ell,\vec\lambda)
   \ \subseteq\ \boxtimes_a\bfV^\hbar(\ell_a,\lambda_a).
\]
The composite becomes an isomorphism onto the full external product after
inverting the equivariant weights of a maximal torus of
$\prod_a\GL_{\lambda_a}\times D$ whose restriction to $A$ is nontrivial.

In particular, if $\ell_a=\ell>0$ for all $a$, then
$\bfV_{w,\gamma}=\bfV^\hbar(\ell,\lambda)$. Writing $\Sigma^*$ for base change
from $R_\lambda^\hbar$ to $R_{\vec\lambda}^\hbar$, the isomorphism reads
\[
 \Sigma^*\bfV^\hbar(\ell,\lambda)
   \xrightarrow[\sim]{\Delta^{\rm fr}_{\lambda_1,\ldots,\lambda_k;\ell}}
   \bfV^\hbar((\ell,\ldots,\ell),\vec\lambda).
\]
For $\ell=0$ this isomorphism is scalar extension for the vacuum parameter rings.
For $k=2$ and $\ell_1=\ell_2=n$, the framing map
$\Delta^{\rm fr}_{\lambda_1,\lambda_2;n}$ gives the isomorphism
$\stab_n$ of Definition~\ref{hb:def:fusion}.
\end{lemma}
\begin{proof}
As $Q$ is finite and loopless, Theorem~\ref{thm:hwg} applied to
the block sum $\gamma$ shows that each weight space
$\bfV_{w,\gamma}(v)$ is finite free over $R_{C_\gamma}$.
Factors with $\ell_a=0$ contribute only their parameter rings, so we may
assume that all $\ell_a>0$. The torus $A$ commutes with $\gamma$, which is
block diagonal. We work equivariantly for the centraliser of $A$ in
$C_\gamma$, which gives the indicated scalar extension. On
$\calM(w)^A=\prod_a\calM(\ell_a\lambda_a)$ the potential is the sum of the
factor potentials. Thom--Sebastiani and K\"unneth therefore identify the
target of \eqref{eq:standardCoprod} with the external product. By
Lemma~\ref{lem:module_homomorphism} the map is
$\calY_{C_\gamma}\otimes_{R_{C_\gamma}}R_{\vec\lambda}^\hbar$-linear for the
coproduct action.
Its value on the vacuum is the tensor of the vacua, since in dimension
vector zero the correspondence is the class of a point. Highest weight
generation identifies its image with the cyclic submodule of
Definition~\ref{def:DPveclamb}.

For injectivity work in one dimension vector, after passage to a maximal
torus $T$ of the centraliser. Write $X=\calM^{\rm tri}(v,w)$, $f=\mathsf{W}^\heartsuit_{w,\gamma}$,
$Z=\calL^{\rm tri}(v,w)$ and $Z_F=Z\cap F$ for a component $F\subset X^A$.
Choose a generic cocharacter in the chamber, with attracting correspondence
$F\xleftarrow{p_F}X^+_F\xrightarrow{\eta_F}X$, and set
$Y_F=p_F^{-1}(Z_F)$. By hyperbolic localization on the smooth ambient
space \cite[Proposition~3.3]{Des},
$p_{F!}\eta_F^*\varphi_f$ is $\varphi_{f|F}$ up to the componentwise
cohomological and Tate shift. In the perverse normalisation of that
proposition the twist is $\bbL^{(d_F^+-d_F^-)/2}$, where $d_F^\pm$ are
the ranks of the attracting and repelling normal bundles.
Base change for $p_{F!}$ along $Z_F\hookrightarrow F$ computes the compactly
supported sections of this restriction on $Z_F$ as those of
$\eta_F^*\varphi_f$ on $Y_F$. Equivariant localization
\cite[Theorem~B2]{EM} on $Y_F$ and on $Z$ restricts these groups to
$Y_F^A=Z_F$ and $Z^A=\coprod_F Z_F$, respectively, in both cases with
the restriction of the ambient $\varphi_f$ as coefficient. Taking the
duals of compactly supported sections as in \eqref{eq:support} shows
that the source and target of the framing map have equal total generic
rank. The componentwise shifts do not affect this rank.

Let $i_F:F\hookrightarrow X$. Its critical proper pushforward
\cite[\S2.2.3]{COZZ1} on these supports is induced by
$\varphi_f\Q_X\to i_{F*}\varphi_{f|F}\Q_F$: apply vanishing cycles to
$\Q_X\to i_{F*}\Q_F$, restrict to $Z$, and dualise compactly supported
sections. Compose $\bigoplus_F i_{F*}$ with the framing map.
By proper base change and the projection formula, the block from $F'$ to
$F$ acts by the restriction of the stable class to $F'\times F$ on the
corresponding supports. Attracting support makes this matrix triangular.
By the diagonal axiom in \S\ref{sec:stableenv}, its $F$-block is
multiplication by $e^T(N^-_{F/X})$. These Euler classes are units in the
localised equivariant theory. Thus the framing map is surjective there.
Equality of generic ranks implies that its kernel has rank zero, and
flatness of its source over the parameter domain forces this kernel to
vanish. The assertion descends from the maximal torus by faithful
flatness of the extension of equivariant parameters.
\end{proof}

\begin{rmk}\label{rmk:Sigma-stab-general}
\begin{enumerate}[(1)]
\item If the levels are positive and pairwise distinct, then
$R_{C_\gamma}\to R_{\vec\lambda}^\hbar$ is an isomorphism. In general this map
corresponds to addition of divisors within each group of equal positive levels.
\item For every finite loopless $Q$, Lemma~\ref{lem:Sigma-stab}
applies at arbitrary levels whenever the chosen action for the
block sum $\gamma$ contains the spherical generators. In the
Yangian case this is a condition on the image of \eqref{eq:YangiantoY}.
The lemma identifies the cyclic module with the scalar extension of
$\bfV_{w,\gamma}$, so its weight spaces are finite free over
$R_{\vec\lambda}^\hbar$. Under the hypotheses of
Theorem~\ref{prp:compa}(2) the same holds for
$\bbD^\hbar(\vec\ell,\vec\lambda)$. In type $ADE$ only finitely many
weight spaces occur, giving the freeness used in
Theorem~\ref{prp:filtration}(2).
\end{enumerate}
\end{rmk}

Under the hypotheses of Lemma~\ref{lem:Sigma-stab}, the inclusion of the cyclic
module into the external tensor product becomes an isomorphism after
localization. For finite projective weight spaces its dual therefore gives
an injection from the external product of the graded duals to the dual
cyclic module, with torsion cokernel in each multidegree.

\part{Construction of line operators from a quiver with potential}

\section{\texorpdfstring{$\hbar$}{hbar}-deformation of convolution products}\label{sec:hbar-deform}
The description of convolution in terms of homogeneous coordinate rings
in \eqref{hb:eq:classical} suggests an algebraic construction of its
$\hbar$-deformation. We define $\circledast$ using a bimodule
functor $\mathsf T$ and construct $\mathsf T$ from fusion data and
a twist. The definition requires only weightwise finiteness of the
levels. In \S\ref{hb:subsec:descent} we give a criterion for descent
under noetherian hypotheses. In \S\ref{hb:subsec:convcomp} we identify
the classical limit with convolution for the families considered there.

\subsection{Graded rings and the tensor product}\label{hb:subsec:data}
Fix two framings $\lambda_1,\lambda_2$. Write
$\vec\lambda=(\lambda_1,\lambda_2)$ and $\lambda=\lambda_1+\lambda_2$.
For $\mu=\lambda_1,\lambda_2,\lambda$ let $R_\mu$ be a positively
graded polynomial ring over $\C$ with degree-zero part $\C$. Fix a graded map
\[
 \Sigma^*\colon R_\lambda\longrightarrow
 R=R_{\vec\lambda}:=R_{\lambda_1}\otimes_\C R_{\lambda_2}.
\]
In \S\ref{hb:subsec:families}, $R_\mu$ is the coordinate ring of
$\Hilb^\mu$ and $\Sigma^*$ is induced by addition of coloured divisors.

\medskip\noindent\emph{Gradings.}
The level monoid is $\N$ for a single framing and
$\Lambda^+=\{(k,j)\in\Z^2\mid k\ge j\ge0\}$ for $\vec\lambda$.
Modules are graded by the corresponding lattice $\Lambda=\Z$ or $\Z^2$.
The grading of the parameter rings and of the Hopf algebra $\calY$
is the \emph{internal} $\Z$-grading. The central parameter $\hbar$
has level zero and positive internal degree. Our shifts are
\[
 (M\langle s\rangle)_{\ell,d}=M_{\ell+s,d},
 \qquad (M\{c\})_{\ell,d}=M_{\ell,d+c},
\]
with the same convention for pairs of levels. 
For a bigraded module $M$, write
$M_{\rm diag}=\bigoplus_{n\ge0}M_{(n,n)}$.

We also allow a $\Z^I$-grading, independent of the level and the
internal degree. In the quiver setting this is the grading by the
dimension vector $v$. The parameter rings are concentrated in degree
$v=0$ and the section rings are supported in $\N^I$. We say that
a support is \emph{bounded below} if it lies in a finite union of
translates of $\N^I$. Two such supports give only finitely many
decompositions of each $v$ as a sum of degrees, one from each support.
We use the trivial grading when no $\Z^I$-grading is specified.

For a graded ring $B$ write $\operatorname{Mod}^{\bullet}(B)$ for
graded left modules and $\operatorname{mod}^{\bullet}(B)$ for those
finite over $B$. Morphisms preserve the gradings. For a
$\calY$-module algebra $B$ we use the same notation with the smash
product $\calY\ltimes B$ for equivariant modules, finiteness still
being over $B$.

\begin{defn}\label{hb:def:data}
The product $\circledast$ requires the following data.
\begin{enumerate}
\item[{\rm (D0)}] A graded Hopf algebra $\calY$, flat over $\C[\hbar]$,
with bijective antipode. Its actions preserve levels and respect the
internal grading, with the corresponding shifts in the $\Z^I$-grading.
The structure maps below preserve total $\Z^I$-degree.
\item[{\rm (D1)}] For $\mu\in\{\lambda_1,\lambda_2,\lambda\}$, an $\N$-graded $\calY$-module algebra
$S_\mu=\bigoplus_{\ell\ge0}S_{\mu,\ell}$ with
$S_{\mu,0}=R_\mu[\hbar]$. For every $\ell,v$ the piece
$S_{\mu,\ell}(v)$ is finite graded projective over $R_\mu[\hbar]$,
hence graded free by graded Nakayama. Write
 $S_i=S_{\lambda_i}$ for $i=1,2$.
\item[{\rm (D2)}] A $\Lambda^+$-graded $\calY$-module algebra $S$ with
$S_{(0,0)}=R[\hbar]$, each $S_{(k,j)}(v)$ finite graded
projective over $R[\hbar]$ for every $(k,j),v$, and
$\calY$-equivariant graded algebra maps
\[
 \iota_1\colon S_1\longrightarrow\bigoplus_{k\ge0}S_{(k,0)},
 \qquad \rho_\lambda\colon S_\lambda\longrightarrow S_{\rm diag}.
\]
The action of $\calY$ on level zero in \textup{(D1)} and \textup{(D2)}
is through the counit. The subring $R_{\lambda_2}[\hbar]$ commutes
with $\iota_1(S_1)$, and $\rho_\lambda$ restricts to $\Sigma^*$ on $R_\lambda$.
\item[{\rm (D3)}] A full additive subcategory
$\mathcal P_{\lambda_2}\subseteq\operatorname{Mod}^{\bullet}(\calY\ltimes S_2)$
of \emph{second inputs} and an additive functor $\mathsf T$ from it
to $\calY$-equivariant bigraded $(S,S_1)$-bimodules. For every
$M\in\mathcal P_{\lambda_2}$ the actions of $\hbar$ on $M$ and on
$\mathsf T(M)$ are injective.
\end{enumerate}
Here a bigraded $(S,S_1)$-bimodule is a $\Lambda^+$-graded left
$S$-module $N$ with a commuting right action satisfying
$N_{(k,j)}\cdot S_{1,m}\subseteq N_{(k+m,j)}$.
The two actions of $\hbar$ agree.
\end{defn}

\medskip\noindent\emph{Torsion and saturation.}
For $C=\N$ or $\Lambda^+$ and $N\ge0$, let
\[
 C_N=
 \begin{cases}
 \{\ell\mid\ell\ge N\} &\text{if }C=\N,\\
 \{(k,j)\mid k-j\ge N,\ j\ge N\} &\text{if }C=\Lambda^+.
 \end{cases}
\]
For a $C$-graded ring $B$, write $B_{C_N}=\bigoplus_{a\in C_N}B_a$,
including all degrees $v$. This is a two-sided ideal. A module is
\emph{$C$-torsion} if every homogeneous element is killed by some
$B_{C_N}$. We speak of \emph{level torsion} for $\N$ and
\emph{cone torsion} for $\Lambda^+$. For a finite module this is
equivalent to vanishing in all levels of some $C_N$.

Let $\widehat{\mathcal T}_B$ be the smallest subcategory containing
the $C$-torsion modules and closed under subquotients, extensions
and arbitrary direct sums. Write
\[
 j_B^*\colon\operatorname{Mod}^{\bullet}(B)\longrightarrow
 \operatorname{Mod}^{\bullet}(B)/\widehat{\mathcal T}_B
\]
for the exact quotient and $j_{B*}$ for its right adjoint \cite{Gab62}.
We omit $B$ when it is clear. For $C=\Lambda^+$, define
\[
 \mathrm{Sat}_{\Lambda^+}=j_*j^*,\qquad
 R\mathrm{Sat}_{\Lambda^+}=Rj_*j^*.
\]
We work in the unbounded derived category, using K-injective
resolutions in the quotient, which is a Grothendieck category.
A complex is \emph{bounded modulo cone torsion} if its image under
$j^*$ is bounded.

For equivariant modules we impose the torsion condition on the
underlying module, using $\widehat{\mathcal T}_B$. Derived saturation commutes with forgetting
equivariance. Indeed, induction is exact by \textup{(D0)} and
preserves modules killed by $B_{C_N}$, since this ideal is
$\calY$-stable and the antipode is bijective. It thus preserves
$\widehat{\mathcal T}_B$ and induces an exact left adjoint to
forgetting equivariance on the quotients. The assertion follows by
adjunction, since both forgetful functors preserve K-injectives.

\medskip\noindent\emph{The product.}
For a complex $Y$ write $\bar Y=Y\otimes^{\mathbb L}_{\C[\hbar]}\C$
and take derived $\hbar$-adic completion in graded modules
\cite[Tag~091N]{Stacks},
\[
 Y^\wedge=R\varprojlim_{r\ge1}
 \bigl(Y\otimes^{\mathbb L}_{\C[\hbar]}\C[\hbar]/(\hbar^r)\bigr).
\]
Write $K^b(\mathcal P_{\lambda_2})$ for the homotopy category of
bounded complexes of second inputs.
\begin{defn}\label{def:monoidalDP}
For $M_1\in D(\operatorname{Mod}^{\bullet}(\calY\ltimes S_1))$ and
$M_2\in K^b(\mathcal P_{\lambda_2})$, set
$Z=\mathsf T(M_2)\otimes^{\mathbb L}_{S_1}M_1$, applying $\mathsf T$
termwise. Define
\[
 M_1\circledast M_2
 =\operatorname{Res}_{\rho_\lambda}
 \left(\bigl((R\mathrm{Sat}_{\Lambda^+}Z)_{\rm diag}\bigr)^\wedge\right)
 \quad\text{in }D(\operatorname{Mod}^{\bullet}(\calY\ltimes S_\lambda)).
\]
Here $\operatorname{Res}_{\rho_\lambda}$ restricts scalars along
$\rho_\lambda$ and preserves the $\calY$-action.
\end{defn}

The diagonal is a boundary ray of $\Lambda^+$,
so a cone-torsion module can be nonzero at every diagonal level.
We therefore saturate for both levels before taking the diagonal.
The product is triangulated in each variable. Indeed, an equivariant
semi-free resolution of $M_1$ is K-flat over $S_1$ by \textup{(D0)},
and the remaining operations are triangulated.

\begin{exa}
If $\mathsf T(M_2)=S$ with right action through $\iota_1$, then
for $s,n\ge0$ we have
\[
 (S_1\langle s\rangle\circledast M_2)_n
 =\bigl((R\mathrm{Sat}_{\Lambda^+}S)_{(n+s,n)}\bigr)^\wedge
\]
with scalars restricted along $\rho_\lambda$. This applies to $M_2=S_2$
by Example~\ref{hb:ex:T-free} below.
\end{exa}

\begin{lemma}[Graded completion]\label{hb:lem:completion}
The map $Y\to Y^\wedge$ induces an isomorphism
$\bar Y\xrightarrow{\sim}\overline{Y^\wedge}$. If $\bar Y=0$, then
$Y^\wedge=0$. If each $H^i(Y)_a(v)$ is bounded below in internal
degree, then $Y\to Y^\wedge$ is an isomorphism.
\end{lemma}
\begin{proof}
Let $e=\deg_{\rm int}\hbar$. The fibre of the completion map is the
derived limit of
\[
 \cdots\xrightarrow{\hbar}Y\{-2e\}\xrightarrow{\hbar}
 Y\{-e\}\xrightarrow{\hbar}Y.
\]
Reduction commutes with this limit, since $\C$ is perfect over
$\C[\hbar]$. The reduced tower has zero transition maps, proving
the first assertion. If $\bar Y=0$, successive extensions give
$Y\otimes^{\mathbb L}_{\C[\hbar]}\C[\hbar]/(\hbar^r)=0$ for every $r$.
Finally, under the lower bound the displayed tower is eventually
zero on each cohomology group in each fixed degree, so its derived
limit vanishes.
\end{proof}

\medskip\noindent\emph{Descent in the first variable.}
We record a sufficient condition for descent in the first variable.
For this paragraph suppose that the finite equivariant $S_i$-modules
are closed under kernels, as in \S\ref{hb:subsec:descent}. Write
$\mathscr D_i=D^b(\operatorname{mod}^{\bullet}(\calY\ltimes S_i))/D^b_{\rm tor}$
for $i=1,2$, and let $D^+(\calY\ltimes S_\lambda)$ denote the
bounded-below derived category of $\calY$-equivariant graded $S_\lambda$-modules.
Here $D^b_{\rm tor}$ and $\mathrm{Tor}$ denote the full subcategories
of complexes with cohomology in $\widehat{\mathcal T}_{S_i}$ and
$\widehat{\mathcal T}_{S_\lambda}$, respectively.

Suppose that for every $M_1\in\operatorname{mod}^{\bullet}(\calY\ltimes S_1)$
and $M_2\in\mathcal P_{\lambda_2}$ we have
\begin{equation}\label{hb:eq:first-descent}
\begin{gathered}
 H^i\bigl(\mathsf T(M_2)\otimes^{\mathbb L}_{S_1}M_1\bigr)
        \in\widehat{\mathcal T}_S\quad\text{for }i\ll0,\\
 \text{and for all }i\text{ if }M_1\in\widehat{\mathcal T}_{S_1}.
\end{gathered}
\end{equation}
Filtering $M_1$ by its cohomology and $M_2$ by its terms shows that
$Z$ in Definition~\ref{def:monoidalDP} is bounded modulo cone torsion,
and $j^*Z=0$ if $M_1$ has cohomology in $\widehat{\mathcal T}_{S_1}$.
Thus $R\mathrm{Sat}_{\Lambda^+}Z$ is bounded below in cohomological
degree. Completion preserves boundedness below, since the derived
reductions modulo $\hbar^r$ have a common lower bound. We obtain a
functor, triangulated in each variable,
\begin{equation}\label{hb:eq:product-functor}
 \circledast\colon\mathscr D_1\times K^b(\mathcal P_{\lambda_2})
 \longrightarrow D^+(\calY\ltimes S_\lambda)/\mathrm{Tor}.
\end{equation}
In \S\ref{hb:subsec:descent} we give criteria at $\hbar=0$ for
\eqref{hb:eq:first-descent} and for descent in the second variable.

\subsection{Fusion data and the bimodule functor}\label{sec:RTT}\label{hb:subsec:main}

Starting from \textup{(D0)--(D1)}, we obtain \textup{(D2)} from
integral fusion data as in Proposition~\ref{hb:prp:RTTdata} and
\textup{(D3)} from a twist as in Definition~\ref{dp:ass:T}.
See \S\ref{hb:subsec:standard} for examples.
For $D=R_\mu[\hbar]$ or $R[\hbar]$ we use restricted graded duals
\[
 V^\vee=\bigoplus_v\underline{\Hom}_D(V(v),D),
 \qquad V_{\mu,n}=S_{\mu,n}^\vee .
\]
Label a functional by the degree $v$ on which it is supported. Duality reverses
weights. Use the coproduct of $\mathcal U=\calY^{\rm cop}$ on standards and lattices
and that of $\calY$ on their duals, with $(x\varphi)(v)=\varphi(S_{\mathcal U}(x)v)$
and the inverse antipode for the reverse duality. As the antipode
reverses coproducts, $V^\vee\otimes W^\vee\simeq(V\otimes W)^\vee$
equivariantly in this order for supports bounded below with finite
graded projective pieces.

\medskip\noindent\emph{Tensor products.}
In this subsection we use the following conventions.
\begin{itemize}
\item For modules $X,Y$ over the same ring $R_\mu[\hbar]$ we write
$X\otimes Y$ for $X\otimes_{R_\mu[\hbar]}Y$. Similarly, for modules over
$R[\hbar]$ we write $X\otimes Y$ for $X\otimes_{R[\hbar]}Y$.
\item For a module $X$ over $R_{\lambda_1}[\hbar]$ and a module $Y$ over
$R_{\lambda_2}[\hbar]$ we write $X\boxtimes Y$ for $X\otimes_{\C[\hbar]}Y$.
This is a module over
$R_{\lambda_1}[\hbar]\otimes_{\C[\hbar]}R_{\lambda_2}[\hbar]=R[\hbar]$.
We use the same notation for $Y\boxtimes X$, and more generally for modules
whose parameters are independent.
\item Tensor products over $\C$ are written $\otimes_\C$. For example,
$R_{\lambda_1}\otimes_\C Y=R_{\lambda_1}[\hbar]\boxtimes Y$ for a module $Y$
over $R_{\lambda_2}[\hbar]$.
\end{itemize}
For both products we use the coproduct on the corresponding side of
the above duality.

\medskip\noindent\emph{Parameter shifts.}
A later factor of level $q$ shifts the parameters of the preceding factor by a graded $\C[\hbar]$-algebra automorphism
\begin{equation}\label{hb:eq:sigma}
 \sigma_{\mu,q}\colon R_\mu[\hbar]\longrightarrow R_\mu[\hbar],\qquad
 \sigma_{\mu,0}=\mathrm{id},\qquad
 \sigma_{\mu,p+q}=\sigma_{\mu,p}\circ\sigma_{\mu,q}.
\end{equation}
We assume the shifts commute with addition, i.e.\ 
$(\sigma_{\lambda_1,q}\boxtimes\sigma_{\lambda_2,q})\Sigma^*=\Sigma^*\sigma_{\lambda,q}$.
In the Yangian example of \S\ref{hb:subsec:standard}, the inclusion
$W_{r+s}(c)\hookrightarrow W_r(c-s\hbar_Y)\otimes_{\C[c,\hbar]}W_s(c)$ gives
\begin{equation}\label{hb:eq:sigma-Yangian}
 \sigma_{\mu,q}(u)=u-q\hbar_Y,\qquad \sigma_{\mu,q}(\hbar)=\hbar,
\end{equation}
where $u$ is any ordered equivariant parameter and $\hbar_Y$ is a fixed nonzero multiple of $\hbar$.

We write $\sigma_{\mu,-q}=\sigma_{\mu,q}^{-1}$. For a module $X$ over $R_\mu[\hbar]$ let
$\sigma_{\mu,q}^*X=R_\mu[\hbar]\otimes_{\sigma_{\mu,q},R_\mu[\hbar]}X$ be the base change.
If $Y$ is an $R_\mu[\hbar]$-module placed in level $q$, we define the
\emph{shifted tensor product}
\begin{equation}\label{hb:eq:shifted-tensor}
 X\otimes^\sigma Y\seq\sigma_{\mu,q}^*X\otimes Y .
\end{equation}
For modules over $R[\hbar]$ with $Y$ placed in level $(q,j)$, we define
$X\otimes^\sigma Y\seq(\sigma_{\lambda_1,q}\boxtimes\sigma_{\lambda_2,j})^*X\otimes Y$.
If $X$ and $Y$ are placed in levels $p$ and $q$, then $X\otimes^\sigma Y$ is placed in level $p+q$.
By \eqref{hb:eq:sigma} the product $\otimes^\sigma$ is associative. A tensor product
$\otimes$ or $\boxtimes$ without $\sigma$ is not shifted.

We assume that the multiplication of $S_\mu$ consists of $R_\mu[\hbar]$-linear maps
$S_{\mu,p}\otimes^\sigma S_{\mu,q}\to S_{\mu,p+q}$. Thus, for
$r\in R_\mu[\hbar]=S_{\mu,0}$ and $s\in S_{\mu,q}$, the product $s\cdot r$ is $rs$
and the product $r\cdot s$ is $\sigma_{\mu,q}(r)s$. Thus the
transposes are coassociative integral $\mathcal U$-intertwiners
\[
 \Delta_{\mathbb V}\colon V_{\mu,p+q}\longrightarrow
     V_{\mu,p}\otimes^\sigma V_{\mu,q}
     =\sigma_{\mu,q}^*V_{\mu,p}\otimes V_{\mu,q}.
\]
Similarly, for a graded left $S_\mu$-module $M$ we let $r\in R_\mu[\hbar]$ act on $M_j$ by
the product $\sigma_{\mu,j}^{-1}(r)\cdot m$. For $M=S_\mu$ this is the given module
structure on $S_{\mu,j}$, and in general the action of $S_\mu$ consists of
$R_\mu[\hbar]$-linear maps
\begin{equation}\label{hb:eq:shifted-action}
 S_{\mu,m}\otimes^\sigma M_j\longrightarrow M_{j+m}.
\end{equation}

\begin{defn}\label{hb:def:fusion}
\emph{Integral fusion data} consist of \textup{(D0)--(D1)} and the above shifts, together with the following.
\begin{enumerate}
\item[{\rm (HW)}] Each $V_{\mu,\ell}$ has a cyclic vector
$v_{\mu,\ell}$ of internal degree zero and $v=0$ for
$\mathcal U\otimes_\C R_\mu$, with
$v_{\mu,0}=1$ and $\Delta_{\mathbb V}(v_{\mu,p+q})=v_{\mu,p}\otimes v_{\mu,q}$,
where $v_{\mu,p}$ also denotes the vector $1\otimes v_{\mu,p}$ of $\sigma_{\mu,q}^*V_{\mu,p}$.
We write $|\mu\rangle$ for this vacuum when the level is clear.
\item[{\rm (R)}] Let $V$ be a tensor product over $R_{\lambda_1}[\hbar]$ of modules
$\sigma_{\lambda_1,q}^*V_{\lambda_1,\ell}$, and $W$ a tensor product over $R_{\lambda_2}[\hbar]$ of
modules $\sigma_{\lambda_2,q}^*V_{\lambda_2,\ell}$, including the empty products $\mathbf 1=R_{\lambda_i}[\hbar]$.
There are $\mathcal U\otimes_\C R$-linear isomorphisms
\[
 \check R_{V,W}\colon(V\boxtimes W)_{\rm loc}\xrightarrow{\sim}(W\boxtimes V)_{\rm loc}
\]
after localization in the equivariant parameters. They are natural for $\Delta_{\mathbb V}$, compatible with the base changes $\sigma_{\lambda_i,q}^*$, satisfy the hexagon identities and interchange the vacua.
\item[$(\mathrm{Fac}_\hbar)$] For the cyclic lattices
\[
 V_{(k,j)}=(\mathcal U\otimes_\C R)\,
       (v_{\lambda_1,k}\boxtimes v_{\lambda_2,j})
  \subseteq V_{\lambda_1,k}\boxtimes V_{\lambda_2,j}
\]
with the coproduct of $\mathcal U$, there are integral $\mathcal U$-linear isomorphisms
\[
 \stab_n\colon\Sigma^*V_{\lambda,n}\xrightarrow{\sim}V_{(n,n)},
 \qquad
 1\otimes v_{\lambda,n}\longmapsto
 v_{\lambda_1,n}\boxtimes v_{\lambda_2,n}.
\]
Here $\Sigma^*$ denotes extension of scalars from $R_\lambda[\hbar]$ to $R[\hbar]$.
\end{enumerate}
\end{defn}

Here the term \emph{integral} refers to the fact that
$\Delta_{\mathbb V}$ and the factorization isomorphisms
$\stab_n$ are defined over the respective parameter rings
before localization. The braidings in \textup{(R)} are
only required after localization.

\begin{prop}\label{hb:prp:RTTdata}\label{dp:lem:braided}
Given integral fusion data, suppose that every $V_{(k,j)}(v)$ is
finite graded projective over $R[\hbar]$ for $(k,j)\in\Lambda^+$.
Then $S=\bigoplus_{(k,j)\in\Lambda^+}V_{(k,j)}^\vee$ satisfies \textup{(D2)} with
\[
 \iota_1(\varphi)=\varphi\boxtimes 1,\qquad
 \rho_\lambda(s)=(\stab_n^\vee)^{-1}(1\otimes s)
 \quad(s\in S_{\lambda,n}).
\]
On the first axis $S_{(k,0)}=\iota_1(S_{1,k})\cdot R_{\lambda_2}[\hbar]$.
On the diagonal $\rho_\lambda$ induces an isomorphism
$\Sigma^*S_\lambda\cong S_{\rm diag}$ of graded $R[\hbar]$-modules.
\end{prop}
\begin{proof}
For $(p,m),(q,j)\in\Lambda^+$, dualise the map
\[
 V_{(p+q,m+j)}\longrightarrow V_{(p,m)}\otimes^\sigma V_{(q,j)}
 =(\sigma_{\lambda_1,q}\boxtimes\sigma_{\lambda_2,j})^*V_{(p,m)}\otimes V_{(q,j)}
\]
obtained by applying $\Delta_{\mathbb V}$ in both factors and braiding $V_{\lambda_1,q}$ past $\sigma_{\lambda_2,j}^*V_{\lambda_2,m}$.
The localised intertwiner is integral since it carries the cyclic vacuum to the tensor of the two vacua. Coassociativity, naturality and the hexagon identities give associativity. On the first axis this is the product on $S_1$ extended by $R_{\lambda_2}$, giving $\iota_1$. On the diagonal it agrees with $\Sigma^*\Delta_{\mathbb V}$ under the maps $\stab_n$, since both intertwiners agree on the cyclic vacuum. The claim follows from $(\mathrm{Fac}_\hbar)$.
\end{proof}

\medskip\noindent\emph{The bimodule functor.}
Retain the hypotheses of Proposition~\ref{hb:prp:RTTdata} and write $H_k=V_{\lambda_1,k}$ and $v_k=v_{\lambda_1,k}$.
A \emph{$\calY$-lattice} is a graded $R_{\lambda_2}[\hbar]$-module
with a compatible graded $\calY$-action, support in $\Z^I$ bounded below
and finite graded projective pieces in each degree $v$. We call
it finite if it is finite over $R_{\lambda_2}[\hbar]$. For lattices
$W,N$ the tensor product $W\otimes N$ is again a lattice, and
$H_k\boxtimes N$ has finite graded projective pieces over $R[\hbar]$.
We assume the braidings in \textup{(R)} are defined over the localization of $R[\hbar]$ at $(\hbar)$, denoted by $(-)_{\rm loc}$.

Let $\mathcal{C}_{\lambda_2}$ be a full subcategory of $\calY$-lattices containing
$\mathbf 1=R_{\lambda_2}[\hbar]$ and all $V_{\lambda_2,j}$, closed
under finite direct sums, internal shifts, parameter shifts
$\sigma_{\lambda_2,q}^*$, $q\in\Z$, and tensor products. Assume that \textup{(R)}
extends to $\mathcal U\otimes_\C R$-linear braidings, natural in $N$,
\[
 \check R_{H_q,N}\colon(H_q\boxtimes N)_{\rm loc}
 \xrightarrow{\sim}(N\boxtimes H_q)_{\rm loc}
 \qquad(N\in\mathcal{C}_{\lambda_2},\ q\ge0)
\]
compatible with $\Delta_{\mathbb V}$ and the base changes $\sigma_{\lambda_i,r}^*$
and satisfying the hexagon identities.

\begin{defn}[Twist]\label{dp:ass:T}
A \emph{twist} on $\mathcal{C}_{\lambda_2}$ consists of $R[\hbar]$-linear
automorphisms $\mathbb A_N$ of $(R_{\lambda_1}\otimes_\C N)_{\rm loc}$
and $R[\hbar]$-linear endomorphisms $B_{q,N}$ of
$(N\boxtimes H_q)_{\rm loc}$, natural in $N\in\mathcal{C}_{\lambda_2}$ and
compatible with parameter shifts in the following sense. For $m\in\Z$ let
$\sigma_{\lambda_2,m}$ act on $R[\hbar]$ trivially on $R_{\lambda_1}$. Then
\begin{equation}\label{hb:eq:twist-shift}
 \mathbb A_{\sigma_{\lambda_2,m}^*N}=\sigma_{\lambda_2,m}^*\mathbb A_N,\qquad
 B_{q,\sigma_{\lambda_2,m}^*N}=\sigma_{\lambda_2,m}^*B_{q,N}
\end{equation}
under the identifications
$R_{\lambda_1}\otimes_\C\sigma_{\lambda_2,m}^*N=\sigma_{\lambda_2,m}^*(R_{\lambda_1}\otimes_\C N)$ and
$\sigma_{\lambda_2,m}^*N\boxtimes H_q=\sigma_{\lambda_2,m}^*(N\boxtimes H_q)$.
The lattice
$\mathbb A_N N:=\mathbb A_N(R_{\lambda_1}\otimes_\C N)$ must be graded,
and $\mathbb A_N$ must fix the vacuum for $N=\mathbf 1,V_{\lambda_2,j}$.
Write $\mathbb A_N^{[q]}=\sigma_{\lambda_1,q}^*\mathbb A_N$ for the
shift in the first parameters and define
\[
 F_k(N)=\Delta_{\mathcal U}(\mathcal U)\bigl(v_k\boxtimes\mathbb A_N N\bigr)
 \subseteq(H_k\boxtimes N)_{\rm loc}.
\]
Here $v_k\boxtimes\mathbb A_N N$ is the image of $\mathbb A_N N$ under the map
$(R_{\lambda_1}\otimes_\C N)_{\rm loc}\to(H_k\boxtimes N)_{\rm loc}$,
$r\otimes n\mapsto rv_k\boxtimes n$.
We impose the following conditions for $W,N\in\mathcal{C}_{\lambda_2}$ and $q\ge0$.
\begin{enumerate}
\item[{\rm (Ex)}] $\check R_{H_q,N}(v_q\boxtimes\mathbb A_N n)
 =B_{q,N}(n\boxtimes v_q)$ for $n\in N$.
\item[{\rm (Tw)}] There is a factorization
\[
 B_{q,W\otimes N}
 =(\mathbb A_W^{[q]}\otimes1)
 \Bigl(\sum_\alpha X_\alpha\otimes Y_\alpha\Bigr)(1\otimes B_{q,N}),
\]
where each term preserves total $\Z^I$-degree and only finitely many
terms act nontrivially on any given vector. Here
$X_\alpha\in\operatorname{End}_{R[\hbar]}(R_{\lambda_1}\otimes_\C W)$
and $Y_\alpha\in R_{\lambda_1}\otimes_\C\mathcal U$ acts on
$N\boxtimes H_q$ by $\Delta_{\mathcal U}$. We identify
$(W\otimes N)\boxtimes H_q$ with $(R_{\lambda_1}\otimes_\C W)\otimes(N\boxtimes H_q)$.
\item[{\rm (Cyc)}] $F_k(V_{\lambda_2,j})=V_{(k,j)}$ for $k\ge j\ge0$.
\end{enumerate}
\end{defn}

\begin{prp}\label{hb:prp:T-bimodule}
Let $\mathcal P_{\lambda_2}$ be a full additive subcategory of
$\operatorname{Mod}^{\bullet}(\calY\ltimes S_2)$ whose objects $M$
have each $M_j$ in the restricted dual category
$\mathcal C_{\lambda_2}^\vee$, with the parameter action of
\eqref{hb:eq:shifted-action}. Thus each $M_j(v)$ is finite graded
projective over $R_{\lambda_2}[\hbar]$ and $M_j^\vee$ belongs to
$\mathcal C_{\lambda_2}$, using the inverse duality.

Fix a twist on $\mathcal{C}_{\lambda_2}$. For $N\in\mathcal{C}_{\lambda_2}$ and
$M\in\mathcal P_{\lambda_2}$, define
\[
 \mathsf C(N)_k=F_k(N)^\vee\quad(k\ge0),\qquad
 \mathsf T(M)_{(k,j)}=\mathsf C(M_j^\vee)_k\quad((k,j)\in\Lambda^+).
\]
Then the following hold.
\begin{enumerate}
\item For $W,N\in\mathcal{C}_{\lambda_2}$ and $p,q\ge0$ there are natural, associative and unital $\calY$-linear products
\[
 \sigma_{\lambda_1,q}^*\mathsf C(W)_p\otimes\mathsf C(N)_q\longrightarrow\mathsf C(W\otimes N)_{p+q},
\]
where $\sigma_{\lambda_1,q}$ acts on $R[\hbar]$ trivially on $R_{\lambda_2}$.
\item These products make $\mathsf T$ an additive functor from $\mathcal P_{\lambda_2}$ to $\calY$-equivariant bigraded $(S,S_1)$-bimodules on which $\hbar$ acts injectively.
\end{enumerate}
\end{prp}
\begin{proof}
(1) Split $H_{p+q}$ by $\Delta_{\mathbb V}$ and braid $H_q$ past $W$. We claim that the resulting localised intertwiner $\Psi_{p,q}$ satisfies
\[
 \Psi_{p,q}F_{p+q}(W\otimes N)\subseteq\sigma_{\lambda_1,q}^*F_p(W)\otimes F_q(N),
\]
where the right side denotes the image in the localised tensor product.
It suffices to check the generators. The following sum is finite
on each vector by \textup{(Tw)}. Omitting the first vacuum $v_p$, we obtain
\[
 (\check R_{H_q,W}\otimes1)\bigl(v_q\boxtimes\mathbb A_{W\otimes N}(w\otimes n)\bigr)
 =\sum_\alpha\mathbb A_W^{[q]}X_\alpha w\otimes Y_\alpha(v_q\boxtimes\mathbb A_Nn).
\]
Indeed, applying $1\otimes\check R_{H_q,N}$ reduces this equality to \textup{(Tw)} by the hexagon identity and \textup{(Ex)} for $W\otimes N$ and $N$.
Restoring $v_p$ proves the inclusion. The kernel of localization is torsion, so products of integral functionals descend to the image. Dualising gives the stated products. Their properties follow from naturality, coassociativity and the hexagon identities.

(2) Set $N_j=M_j^\vee$ and let $\nabla\colon N_{j+m}\to V_{\lambda_2,m}\otimes^\sigma N_j=\sigma_{\lambda_2,j}^*V_{\lambda_2,m}\otimes N_j$ be dual to the $S_2$-action \eqref{hb:eq:shifted-action}.
The target belongs to $\mathcal C_{\lambda_2}$ by closure under
parameter shifts and tensor products. Thus we can apply the twist
to both sides of $\nabla$.
By \textup{(Cyc)}, $S_{(p,m)}=\mathsf C(V_{\lambda_2,m})_p$, and $\sigma_{\lambda_2,j}^*S_{(p,m)}=\mathsf C(\sigma_{\lambda_2,j}^*V_{\lambda_2,m})_p$ by \eqref{hb:eq:twist-shift}. Thus the left action is the composite
\[
 S_{(p,m)}\otimes^\sigma\mathsf T(M)_{(q,j)}
 \longrightarrow\mathsf C(\sigma_{\lambda_2,j}^*V_{\lambda_2,m}\otimes N_j)_{p+q}
 \xrightarrow{\mathsf C(\nabla)}\mathsf T(M)_{(p+q,j+m)}.
\]
For the right action use (1) with second factor $\mathsf C(\mathbf 1)_q=S_{(q,0)}$ and restrict along $\iota_1$. The actions commute by (1) and coassociativity of $\nabla$. Each component of $\mathsf T(M)$ is a dual over $R[\hbar]$, hence $\hbar$-torsion-free.
\end{proof}

\begin{exa}\label{hb:ex:T-free}
Take the full category of second inputs allowed in
Proposition~\ref{hb:prp:T-bimodule}. For $s\in\Z$ and a finite
$\calY$-lattice $W$ with $W^\vee\in\mathcal C_{\lambda_2}$, the module
$M=S_2\langle s\rangle\otimes_{R_{\lambda_2}[\hbar]}W$ belongs to
$\mathcal P_{\lambda_2}$. If $W$ is concentrated in degree $v=0$
and $\calY$ acts through the counit, then with \eqref{hb:eq:shifted-action}
\[
 \mathsf T(M)_{(k,j)}=\sigma_{\lambda_2,-s}^*
 \bigl(S_{(k,j+s)}\otimes_{R_{\lambda_2}[\hbar]}W\bigr)
 \qquad\bigl((k,j)\in\Lambda^+,\ 0\le j+s\le k\bigr).
\]
This follows from \textup{(Cyc)} and \eqref{hb:eq:twist-shift} applied to
$M_j^\vee=\sigma_{\lambda_2,-s}^*(V_{\lambda_2,j+s}\otimes W^\vee)$, since $W^\vee$ is a finite
sum of internal shifts of $\mathbf 1$.
Here $\sigma_{\lambda_2,-s}^*$ appears because the component $S_{2,j+s}$ of $S_2\langle s\rangle$ is placed in level $j$ in \eqref{hb:eq:shifted-action}. For $M=S_2$ the products of
Proposition~\ref{hb:prp:T-bimodule} recover multiplication on $S$,
so $\mathsf T(S_2)=S$ as bimodules.
\end{exa}

Proposition~\ref{hb:prp:T-bimodule} gives \textup{(D3)}.
Finite generation of $\mathsf T(M)$ over $S$ is an additional
condition for the descent argument below. We verify it for
convolution families in Proposition~\ref{hb:prp:T-classical}\textup{(4)}.

\subsection{Compatibility with classical limits}\label{hb:subsec:descent}
Write $A=S/\hbar S$, $A_\mu=S_\mu/\hbar S_\mu$ and $A_i=A_{\lambda_i}$.
Use $\bar\iota_1$ to regard $A$ as a right $A_1$-module.
In this subsection assume that $A$ and the $A_\mu$ are noetherian.
For descent take $M_1\in D^b(\operatorname{mod}^{\bullet}(\calY\ltimes S_1))$
and $M_2\in K^b(\mathcal P_{\lambda_2})$, and require each
$M\in\mathcal P_{\lambda_2}$ to be finite over $S_2$ and
$\mathsf T(M)$ to be finite over $S$.

\begin{lemma}\label{dp:lem:lift}
Let $B=\bigoplus_{(a,d)\in\Z^r\times\Z}B_{a,d}$ be a $\Z^r\times\Z$-graded ring. We call $a$ the level and $d$ the internal degree. Assume that for every $a$ we have $B_{a,d}=0$ for $d\ll0$.
Let $\hbar\in B$ be central and regular of level zero and positive internal degree.
Graded noetherianity of $B/\hbar B$ on either side implies graded noetherianity of $B$ on that side.
\end{lemma}
\begin{proof}
The associated graded ring of the $\hbar$-adic filtration of $B$ is $(B/\hbar B)[\hbar]$. Let $e>0$ be the internal degree of $\hbar$.
For fixed level $a$ and internal degree $d$ we have $(\hbar^nB)_{a,d}=\hbar^nB_{a,d-ne}=0$ for $n\gg0$, so the filtration induced on $B_{a,d}$ has finitely many steps.
Thus lifts of finitely many homogeneous generators of the initial ideal of a graded left ideal generate the ideal itself, since subtracting suitable multiples of the lifts raises the $\hbar$-adic order without changing the level or the internal degree.
For right ideals apply the same argument to $B^{\rm op}$.
\end{proof}

Noetherianity of the reductions forces finiteness of whole levels.
Indeed, for $B=A_\mu$ or $A$ and a level $a\in C$, take finitely many
homogeneous generators of the left ideal $\bigoplus_{b\in a+C}B_b$.
Those of level $a$ generate $B_a$ over $B_0$. Thus only finitely many
degrees $v$ occur in $B_a$. By graded Nakayama applied to each
piece in \textup{(D1)--(D2)}, the same holds before reduction, so
each whole level is finite graded projective over its parameter ring.
Lemma~\ref{dp:lem:lift} now applies to $S$ and the $S_\mu$.
Forgetting the gradings successively gives ordinary noetherianity
\cite{NVO82}.

For a left noetherian ring $B$, the $C$-torsion modules already form
a localising subcategory. Indeed, in an extension of such modules
each cyclic graded submodule and its intersection with the kernel
are finite. Both the intersection and the image vanish on some $C_N$,
so the cyclic submodule does as well. We write $\mathrm{tor}$ for
this subcategory and for its intersection with finite modules.

\medskip\noindent\emph{Reduction to $\hbar=0$.}
Let $V$ be a complex of graded modules over $S$ or one of the $S_\mu$.
Use the notation $\bar V$ of \S\ref{hb:subsec:data} and set
$e=\deg_{\rm int}\hbar$.
Multiplication by $\hbar$ gives the triangle and cohomology sequences
\begin{gather}
 V\{-e\}\xrightarrow{\hbar}V\longrightarrow\bar V\longrightarrow V\{-e\}[1],
 \tag{$\triangle_\hbar$}\label{hb:eq:hbar-triangle}\\
 0\longrightarrow H^i(V)/\hbar H^i(V)\longrightarrow H^i(\bar V)
 \longrightarrow \ker(\hbar\mid H^{i+1}(V))\{-e\}\longrightarrow0 .
 \tag{$E_\hbar^i$}\label{hb:eq:hbar-sequence}
\end{gather}
If $V$ is a complex of graded $S$-modules, $H^i(V)$ is finite over $S$ and $H^i(\bar V)$ is cone torsion, then $H^i(V)/\hbar H^i(V)$ vanishes on some $C_N$.
Graded Nakayama at each such level gives the same vanishing for $H^i(V)$.

For the bounded inputs fixed above set
$Z=\mathsf T(M_2)\otimes^{\mathbb L}_{S_1}M_1$ and write
$\overline{\mathsf T}=\mathsf T/\hbar\mathsf T$ termwise.
Forgetting equivariance, choose a bounded-above resolution
$F\to M_1$ by finite graded free $S_1$-modules.
By the finiteness assumption on $\mathsf T$ and \textup{(D3)}, the
terms of $\mathsf T(M_2)\otimes_{S_1}F$ are finite over $S$ and
$\hbar$-regular.
Hence each $H^i(Z)$ is finite over $S$ and
\begin{equation}\label{hb:eq:Zbar}
 \bar Z\simeq\overline{\mathsf T}(M_2)\otimes_{A_1}(F/\hbar F)
 \simeq\overline{\mathsf T}(M_2)\otimes^{\mathbb L}_{A_1}\bar M_1 .
\end{equation}

\medskip\noindent\emph{Descent.}
Let $\mathcal N_{\lambda_2}$ be the kernel of the natural functor
$J\colon K^b(\mathcal P_{\lambda_2})\to\mathscr D_2$, i.e.\ the complexes with level-torsion cohomology.

\begin{prp}[Descent criterion]\label{hb:lem:second-descent}
Suppose that for every $M\in\mathcal P_{\lambda_2}$ and every finite graded $A_1$-module $G$,
\begin{equation}\label{hb:eq:first-descent-classical}
\begin{gathered}
 H^i\bigl(\overline{\mathsf T}(M)\otimes^{\mathbb L}_{A_1}G\bigr)\ \text{is cone torsion for }i\ll0,\\
 \text{and for all }i\text{ if }G\text{ is level torsion}.
\end{gathered}
\end{equation}
Then \eqref{hb:eq:first-descent} holds. If, in addition,
\begin{equation}\label{hb:eq:second-descent}
 M_2\in\mathcal N_{\lambda_2}
 \quad\Longrightarrow\quad
 j^*\,\overline{\mathsf T}(M_2)=0
 \quad\text{in }D^b(\operatorname{mod}^{\bullet}(A)/\mathrm{tor}),
\end{equation}
the functor \eqref{hb:eq:product-functor} factors through
$\mathscr D_1\times\big(K^b(\mathcal P_{\lambda_2})/\mathcal N_{\lambda_2}\big)$.
\end{prp}
\begin{proof}
By \eqref{hb:eq:hbar-sequence}, $\bar M_1$ has bounded, finite cohomology over $A_1$, level torsion whenever the cohomology of $M_1$ is.
Filtering $\bar M_1$ by its cohomology and $M_2$ by its terms in \eqref{hb:eq:Zbar} gives the required vanishing modulo cone torsion for $\bar Z$, hence for $Z$ by graded Nakayama.

For $M_2\in\mathcal N_{\lambda_2}$ filter $\overline{\mathsf T}(M_2)\otimes_{A_1}(F/\hbar F)$ by the degree in $F$.
The graded pieces are finite sums of shifts of $\overline{\mathsf T}(M_2)$ and thus have cone-torsion cohomology by \eqref{hb:eq:second-descent}.
Since $M_2$ is bounded, the filtration is finite in each total degree.
Hence $j^*\bar Z=0$, so $j^*Z=0$ and $M_1\circledast M_2=0$.
\end{proof}

\medskip\noindent\emph{Remark on affine quivers.}
For a framed affine component the weightwise hypotheses allow us
to form the product of Definition~\ref{def:monoidalDP}, but the
noetherian argument above need not apply. Indeed, if the Nakajima
operators over the fraction field give an integrable action with
highest weight $\ell\mu$, its weights include the infinite Weyl
orbit of $\ell\mu$ for $\ell>0$ \cite{Kac90}. This precludes
finiteness of the whole level. We leave descent in both variables
and finiteness of the resulting graded pieces in the affine case
to future work.

\begin{prp}[Saturation and classical limit]\label{hb:thm:bounded}
Let $Z$ be a complex of graded $S$-modules bounded modulo cone
torsion, with each $H^i(Z)$ finite over $S$. There is a natural
isomorphism
\[
 \overline{R\mathrm{Sat}_{\Lambda^+}Z}
 \ \cong\ R\mathrm{Sat}_{\Lambda^+}\bar Z ,
\]
with saturation over $S$ on the left and over $A$ on the right.
If $A$ is commutative, each $H^i(R\mathrm{Sat}_{\Lambda^+}Z)_{\vec a}$
is bounded below in internal degree. In this case the completion in
Definition~\ref{def:monoidalDP} can be omitted for such $Z$.
\end{prp}
\begin{proof}
By \eqref{hb:eq:hbar-sequence}, truncating $Z$ sufficiently far below changes neither $j^*Z$ nor $j^*\bar Z$.
We may therefore assume $Z$ bounded below.

For $B=S,A$, write $I_N^B=B_{C_N}$.
For $V\in D^+(\operatorname{Mod}^{\bullet}(B))$ we have
\begin{equation}\label{hb:eq:Satext}
 (R\mathrm{Sat}_{\Lambda^+}V)_{\vec a}
 \cong\varinjlim_N R\underline{\Hom}_B(I_N^B\langle-\vec a\rangle,V),
\end{equation}
where $\underline{\Hom}$ preserves levels and retains the internal grading
and the $\Z^I$-grading
(compare \cite[Proposition~7.2]{AZ94}).
We recall the argument for cone torsion.
A cone-torsion module $T$ has cone-torsion graded injective envelope $E$.
Indeed, for homogeneous $x\in E$, the finite module $Bx\cap T$ vanishes on some $C_m$.
Thus $I_N^Bx\cap T=0$ for $N\gg0$, so $I_N^Bx=0$ by essentiality.

Consequently a graded injective splits into its torsion part and a torsion-free injective.
The first contributes zero to the colimit since each map from the shifted ideal has finite torsion image and vanishes on a sufficiently deep shifted ideal.
On the second, restriction from $B$ to $I_N^B$ induces an isomorphism on $\underline{\Hom}$ since $B/I_N^B$ is torsion.
The colimit thus recovers the torsion-free summand, which is the saturation. This proves \eqref{hb:eq:Satext} by exactness of filtered colimits.

As $\hbar$ is regular, $A\otimes^{\mathbb L}_S I_N^S\simeq I_N^A$.
By adjunction in \eqref{hb:eq:Satext}, saturation of an $A$-complex
can be tested over $S$. Thus $W=\overline{R\mathrm{Sat}_{\Lambda^+}Z}$
is saturated by \eqref{hb:eq:hbar-triangle}. The cone of $\bar Z\to W$
has cone-torsion cohomology by \eqref{hb:eq:hbar-sequence} applied to
the cone of the unit for $Z$. Saturating this map over $A$ gives the
assertion, also equivariantly.

For the lower bound, suppose $A$ is commutative. Truncating outside
the cohomological range of $j^*Z$ and filtering by cohomology reduces
us to a finite graded $S$-module $M$. We show that the colimit in
\eqref{hb:eq:Satext} stabilises in each cohomological degree at each
fixed level $\vec a$.

Write $d$ for either $j$ or $k-j$, and set $D=S/S_{d>0}$. A resolution
of $D$ by finite graded free $S$-modules gives
\[
 \overline{R\underline{\Hom}_S(D,M)}
 \simeq R\underline{\Hom}_A(D/\hbar D,\bar M),
\]
since $D$ is $\hbar$-regular. Here we collect all level shifts,
indexing a map by the level it adds. Each cohomology module on the
right is finite over $A$ and, by commutativity, killed by $A_{d>0}$.
Hence only finitely many values of $d$ occur in it. On the left,
before reduction, the same free resolution gives an internal lower
bound at each fixed level. By \eqref{hb:eq:hbar-sequence} and
graded Nakayama, $\underline{\operatorname{Ext}}^i_S(D,M)$ therefore
vanishes for $d\gg0$, with a bound depending only on $i$ and $M$.

The difference $C_N\setminus C_{N+1}$ gives a two-step filtration
of $I_N^S/I_{N+1}^S$. Take first the submodule in
$j=N$, $k-j>N$, leaving the quotient in $k-j=N$. Each piece is a
finite module over the corresponding $D$ with $d=N$. Resolve it
by finite free $D$-modules with generators in $d=N$ throughout.
In the spectral sequence computing Ext over $S$ into $M$ at shift
$\vec a$, each free summand contributes Ext from $D$ at coordinate
$N+d(\vec a)$. For fixed $i\ge0$ only the first $i+1$ terms
contribute in total degree $i$, so the preceding vanishing gives
\[
 \underline{\operatorname{Ext}}^i_S(I_N^S/I_{N+1}^S,M)_{\vec a}=0
 \qquad(N\gg0).
\]
The long exact sequence gives stabilisation. For a fixed $N$ the
internal lower bound follows from a resolution of $I_N^S$ by finite
graded free modules. Lemma~\ref{hb:lem:completion} finishes the proof.
\end{proof}

\section{Classical limit and convolution}\label{hb:subsec:convcomp}\label{hb:subsec:classical}
We compare $\circledast$ with convolution by identifying the reductions
of the graded rings and of the twist. Theorem~\ref{hb:thm:comparison-schubert}
states the comparison, which we prove in \S\ref{hb:subsec:columns}.

\subsection{Convolution families}\label{hb:subsec:families}
Let $G$ be a semisimple adjoint group with maximal torus $T$ and
simply connected cover $G_{\mathrm{sc}}$. For
$\lambda=\sum_i m_i\omega_i^\vee\in X_*^+(T)$, write
\[
 \Hilb^\lambda=\prod_i\operatorname{Sym}^{m_i}(\mathbb A^1)=\Spec R_\lambda.
\]
A point $D$ is a coloured divisor with degree $m_i$ in colour $i$.
Write $\mathbb G_{\calO,\Hilb^\lambda}$ for the group of jets of $G$
along $D$, with fibre $\prod_{a\in\operatorname{supp}D}G(\C[[t-a]])$
at a closed point, and $\mathbb G_{\mathrm{sc},\calO,\Hilb^\lambda}$
for its analogue for $G_{\mathrm{sc}}$.

For $\vec\lambda=(\lambda_1,\ldots,\lambda_k)$ with $\sum_i\lambda_i=\lambda$,
addition of divisors gives a finite flat map
$\Sigma\colon\Hilb^{\vec\lambda}=\prod_i\Hilb^{\lambda_i}\to\Hilb^\lambda$.
Write $U_{\vec\lambda}\subseteq\Hilb^{\vec\lambda}$ for the locus of
pairwise disjoint divisors and $Y_{\Hilb^{\vec\lambda}}$ for base change
along $\Sigma$.

\begin{defn}
A \emph{convolution family} over $X_*^+(T)$ consists of the following data.
\begin{enumerate}
\item[{\rm (X0)}] Dilations of $\mathbb A^1$ lift to all spaces and line bundles
below, compatibly with loop rotation on the jet groups. All maps, sections
and identifications are $\Gm$-equivariant.
\item[{\rm (X1)}] For each $\lambda$ there is a flat projective morphism
$\Pi^\lambda\colon X^\lambda\to\Hilb^\lambda$ with a fibrewise jet-group
action and a section $s^\lambda$. Each geometric fibre is the reduced
orbit closure of the point given by $s^\lambda$.
\item[{\rm (X2)}] A relatively ample line bundle $\calL$ on $X^\lambda$ is
linearised for the jets of $G_{\mathrm{sc}}$, with the centre acting by
a character. For $\ell\ge0$, $\calL^\ell$ has vanishing higher
cohomology on the fibres.
\item[{\rm (X3)}] For $\lambda=\lambda_1+\lambda_2$, write $X_i=X^{\lambda_i}$
and let $H$ be the pull-back of $\mathbb G_{\calO,\Hilb^{\lambda_2}}$
to $X_1\times\Hilb^{\lambda_2}$. There is an $H$-torsor $\widetilde T$
on this base. The jets along $D_1+D_2$ act on $X_1$ by restriction
to $D_1$, and this action lifts to $\widetilde T$ and commutes with $H$.
The convolution diagram is
\[
 X_1\times X_2\xleftarrow{\ p\ }\widehat X
 \xrightarrow{\ q\ }X\xrightarrow{\ m\ }X^\lambda,\qquad
 \widehat X=\widetilde T\times_{\Hilb^{\lambda_2}}X_2,
\]
where $p$ is the projection and $q$ is the quotient by the diagonal
action of $H$, assumed to exist. Write $X=X_1\tilde\times X_2=\widehat X/H$,
$\widetilde\Theta_1=(\Theta_1,\Pi_2)\colon X\to X_1\times\Hilb^{\lambda_2}$
for the natural projection and $\Pi^{\vec\lambda}\colon X\to\Hilb^{\vec\lambda}$
for the structure map.
\item[{\rm (X4)}] The morphism $m$ is equivariant for the jets along $D_1+D_2$
and satisfies $\Pi^\lambda m=\Sigma\Pi^{\vec\lambda}$. Set
$m'=(m,\Pi^{\vec\lambda})$. The map
\[
 f=(\widetilde\Theta_1,m')\colon X\longrightarrow
 (X_1\times\Hilb^{\lambda_2})\times_{\Hilb^{\vec\lambda}}
 X^\lambda_{\Hilb^{\vec\lambda}}
\]
is finite. For $\vec\ell\in\Z^2$ set
\[
 \calL(\vec\ell)=\Theta_1^*\calL^{\ell_1-\ell_2}\otimes m^*\calL^{\ell_2}
\]
with the induced linearisations for the jets of $G_{\mathrm{sc}}$
along the total divisor and for loop rotation. For $\vec\ell\in\Lambda^+$
these bundles have vanishing higher cohomology on the fibres of $\Pi^{\vec\lambda}$.
\item[{\rm (X5)}] Over $U_{\vec\lambda}$ there are $G[t]$-equivariant identifications
\[
 X|_{U_{\vec\lambda}}\cong (X_1\times X_2)|_{U_{\vec\lambda}}
 \cong X^\lambda_{\Hilb^{\vec\lambda}}|_{U_{\vec\lambda}}
\]
under which $m'$ is the identity and $\calL(\vec\ell)$ corresponds to
$\calL^{\ell_1}\boxtimes\calL^{\ell_2}$.
\item[{\rm (X6)}] The two iterated torsor diagrams for three factors are
identified compatibly with descent and flat base change. On the common
space $X_{123}$ the two compositions agree,
\[
 m_{\lambda_1+\lambda_2,\lambda_3}
 (m_{\lambda_1,\lambda_2}\tilde\times\mathrm{id})
 =
 m_{\lambda_1,\lambda_2+\lambda_3}
 (\mathrm{id}\tilde\times m_{\lambda_2,\lambda_3}).
\]
For four factors the identifications satisfy the pentagon axiom.
\end{enumerate}
\end{defn}

After trivialising $\widetilde T$, the map $\widetilde\Theta_1$ is a
base change of $\Pi^{\lambda_2}$. Thus $\widetilde\Theta_1$ and
$\Pi^{\vec\lambda}$ are flat. Since $f$ in \textup{(X4)} is finite,
$X$ is projective over $\Hilb^{\vec\lambda}$, $m$ is proper and
$\calL(\vec\ell)$ is relatively ample for $\ell_1>\ell_2>0$.

For $\calF_i\in D^b\Coh_{G(\calO)\rtimes\Gm}(X_i)$, where $G(\calO)$
denotes the relevant jet group, define $\calF_1\tilde\boxtimes\calF_2$
by descent of $p^*(\calF_1\boxtimes\calF_2)$ along $q$, with diagonal rotation.
Their \emph{convolution} is
\[
 \calF_1\star\calF_2=Rm_*(\calF_1\tilde\boxtimes\calF_2)
 =\operatorname{pr}_*Rm'_*(\calF_1\tilde\boxtimes\calF_2),
\]
where $\operatorname{pr}\colon X^\lambda_{\Hilb^{\vec\lambda}}\to X^\lambda$
is the finite projection. A trivialisation of $\widetilde T$ compatible
with \textup{(X5)} identifies the relative product $Rm'_*(\calF_1\tilde\boxtimes\calF_2)$
over $U_{\vec\lambda}$ with the external product.
By \textup{(X6)} and flat base change, both iterated convolutions of
three factors are the pushforward of the same descended external product
on $X_{123}$. This gives the associator for $\star$.

\begin{example}
For $X^\lambda=\Hilb^\lambda$, $s^\lambda=\Pi^\lambda=\mathrm{id}$,
$\calL=\calO$ and the trivial torsor, we have $m=\Sigma$ and
$\calF_1\star\calF_2=\Sigma_*(\calF_1\boxtimes\calF_2)$.
\end{example}

\begin{exa}\label{hb:ex:Gr}
Take the global Schubert varieties
$X^\lambda=\overline{\Gr}^\lambda_{\Hilb^\lambda}$ with the determinant
line bundle $\calL$. Dilations induce loop rotation, and the distinguished
$T$-fixed points give the section $s^\lambda$
\cite[\S5.3]{CW18}, \cite[Theorem~2.1]{D23}.
Each fibre is a product of affine Schubert varieties, hence an orbit
closure as in \textup{(X1)}. Flatness and reducedness follow on passing
to the ordered cover \cite[\S2]{DFF}, \cite[Proposition~1.2.4]{Z09}.

Here $X_1\tilde\times X_2$ parametrises chains of $G$-torsors
\[
 \calP_0\dashrightarrow\calP_1\dashrightarrow\calP_2
\]
as in Definition~\ref{defn:BSHilb}, and $m$ is given by composition.
For fixed divisors, the pairs $(\calP_1,\xi_1)$ and
$(\calP_2,\xi_2\circ\xi_1)$ determine the chain uniquely.
Thus $f$ is proper and quasi-finite. Factorisation gives
\textup{(X5)} (Proposition~\ref{prp:BSresolution}), and longer chains give \textup{(X6)}.
For dominant levels, higher cohomology vanishes on the fibre over the
origin \cite[Proposition~1.1]{D23}, hence on every fibre by flatness,
upper semicontinuity and contraction by dilations. See
\S\S\ref{sec:globalaff}--\ref{subsubsec:hcr}.
\end{exa}

\medskip\noindent\emph{Section rings and Serre equivalence.}
Define
\[
 A_\mu=\bigoplus_{\ell\ge0}\Gamma(X^\mu,\calL^\ell),\qquad
 A^+_{\vec\lambda}=\bigoplus_{\vec\ell\in\Lambda^+}\Gamma(X,\calL(\vec\ell)).
\]
Write $A_i=A_{\lambda_i}$ and $A=A^+_{\vec\lambda}$ as in
\textup{(CL)} below. Pull-back gives graded algebra maps
\begin{equation}\label{eq:tolambda}
 \Theta_1^*\colon A_1\longrightarrow\bigoplus_{k\ge0}A_{(k,0)},
 \qquad m^*\colon A_\lambda\longrightarrow A_{\rm diag}.
\end{equation}
The jet actions induce $U(\fg[t])$-actions. Over $U_{\vec\lambda}$ a
current acts by restriction to the two divisors. We pull back loop
rotation along $z\mapsto z^2$, so $\fg\otimes t^j$ has internal degree
$2j$, and normalise $\calL$ to have weight zero along $s^\mu$.

The subscript $\mathrm{int}$ denotes \emph{integrable} modules.
At each level the current action must integrate to the jets of
$G_{\mathrm{sc}}$, with the relative central kernel at each support
point acting by the character of the corresponding line bundle.

Let $L_1=\Theta_1^*\calL$ and $L_2=m^*\calL$, so that
$\calL(k,j)=L_1^{k-j}\otimes L_2^j$. This explains the choice of
$C_N$ in \S\ref{hb:subsec:data}. For $k>j>0$ both exponents are
positive. By \textup{(X2)} the corresponding external product on the
target of $f$ in \textup{(X4)} is relatively ample. Since $f$ is
finite, its pull-back $\calL(k,j)$ is relatively ample as well.
Thus the interior gives a chamber of relative ampleness. We do not
need a description of the full ample cone.

Both $A_\mu$ and $A$ are finitely generated over their bases. For $A$, use the total grading $a+b$ to
identify it with the section ring of the semiample bundle $\calO(1)$
on $\mathbf P_X(L_1\oplus L_2)$.

Let $P\to X$ be the frame torsor of $L_1^\vee,L_2^\vee$,
$\bar X=[\Spec A/\Gm^2]$ and $Z=V(A_{C_1})$.
\begin{lemma}[Sheafification and saturation]\label{hb:lem:open}
Evaluation identifies $P$ with $\Spec A\setminus Z$ and induces an open
immersion $j\colon X=[P/\Gm^2]\hookrightarrow\bar X$.
For a complex $M$ of graded $A$-modules bounded modulo cone torsion
and $\vec a\in\Z^2$, there is a natural isomorphism
\[
 \bigl(R\mathrm{Sat}_{\Lambda^+}M\bigr)_{\vec a}
 \cong R\Gamma\bigl(X,j^*M\otimes\calL(\vec a)\bigr).
\]
The analogous statements hold for $X^\mu$ with one grading and for
$X_1\times X_2$ with the two external gradings. Write $j_\mu$ for the
corresponding open immersion for $X^\mu$.
\end{lemma}
\begin{proof}
For a homogeneous section $u$ of interior degree, $X_u$ is affine by
ampleness. Homogeneous localization identifies the inverse image of
$X_u$ in $P$ with $\Spec A[u^{-1}]$. As $u$ varies, these opens cover
$P$ and $\Spec A\setminus Z$, respectively. For $J=A_{C_1}$ we have
$A_{C_{rd}}\subseteq J^r\subseteq A_{C_r}$ if $d\ge1$ bounds $j,k-j$
on homogeneous generators. Indeed, count interior factors of a monomial
first, then pair factors on opposite rays. Thus $J$-power torsion is
cone torsion. Taking the weight-$\vec a$ component of $Rj_*j^*M$ gives the formula.
\end{proof}

The open in Lemma~\ref{hb:lem:open} is defined by the interior
levels. The diagonal $k=j$ is a boundary ray and enters the product
only after saturation. For instance, in $\C[u,w]$ with levels
$(1,0),(1,1)$, the module $\C[u,w]/(u)$ is killed by the interior
ideal but has a nonzero class $w^n$ at every diagonal level $(n,n)$.

For a framed affine quiver, identifying a geometric sheafification
kernel with $\widehat{\mathcal T}_A$ would require a separate
comparison. Results on thick flag varieties for restricted duals of
simple highest weight modules \cite{Kat18,KS09} do not give this
identification for the standard modules of the quiver.

In the equivariant integrable case, we write the Serre equivalences as
\begin{equation}\label{hb:eq:Gamma}
\begin{aligned}
 \Gamma_\mu\colon D^b\Coh_{G(\calO)\rtimes\Gm}(X^\mu)
 &\xrightarrow{\sim}D^b\big(\operatorname{mod}^\bullet_{\mathrm{int}}
 (U(\fg[t])\ltimes A_\mu)/\mathrm{tor}\big),\\
 \Gamma_{\vec\lambda}\colon D^b\Coh_{G(\calO)\rtimes\Gm}(X)
 &\xrightarrow{\sim}D^b\big(\operatorname{mod}^\bullet_{\mathrm{int}}
 (U(\fg[t])\ltimes A)/\mathrm{tor}\big).
\end{aligned}
\end{equation}
The inverses $\Gamma_\mu^{-1}$ and $\Gamma_{\vec\lambda}^{-1}$ are
induced by $j_\mu^*$ and $j^*$, respectively.

\medskip\noindent\emph{Lifted frames.}
To allow nontrivial central characters, we may lift the torsor
in \textup{(X3)} to the jets of a connected reductive group
$G'\twoheadrightarrow G$ with central torus kernel and $[G',G']=G_{\mathrm{sc}}$.
Retain the notation $\widetilde T,H$. In \eqref{hb:eq:Gamma} and in
convolution use $G'$-jets on $X_2$ and $G_{\rm sc}$-jets on $X,X^\lambda$,
retaining the chosen linearisations on modules and morphisms.
The central character condition applies to descent to adjoint jets.
For Schubert families, a lift $\tilde\lambda_1$ realises $X_1$ for $G'$,
whose modified bundle supplies the frames.

Bars denote derived specialisation at $\hbar=0$, which agrees with ordinary
reduction on flat modules. In particular, $\overline{\calY}=\calY/\hbar\calY$.

\begin{defn}[Quantisation data]\label{hb:def:quantisation}
\emph{Quantisation data} for a convolution family at
$\vec\lambda=(\lambda_1,\lambda_2)$ consist of integral
fusion data as in Definition~\ref{hb:def:fusion}
satisfying the projectivity hypothesis of
Proposition~\ref{hb:prp:RTTdata}, a twist $\mathbb A$
on $\mathcal{C}_{\lambda_2}$ as in Definition~\ref{dp:ass:T}
with all its lattices finite, and the following choices.
\begin{enumerate}
\item[\textup{(CL)}] \emph{Section rings.}
Choose graded algebra isomorphisms
\[
 \bar S_\mu\simeq A_\mu\quad(\mu=\lambda_1,\lambda_2,\lambda),
 \qquad \bar S\simeq A^+_{\vec\lambda}
\]
identifying $\bar\iota_1,\bar\rho_\lambda$ with $\Theta_1^*,m^*$
in \eqref{eq:tolambda}. The shifts reduce to the identity. Over $U_{\vec\lambda}$
the reductions of $V_{(k,j)}\hookrightarrow H_k\boxtimes V_{\lambda_2,j}$
are dual to factorisation in \textup{(X5)}, compatibly with multiplication.
For equivariance require $U(\fg[t])$-linearity via a graded bialgebra map
$U(\fg[t])\to\bar{\calY}$ or restriction to a Hopf algebra with special
fibre $U(\fg[t])$.

\item[\textup{(CT)}] \emph{Change of frame.}
For $N\in\mathcal C_{\lambda_2}$ the current action on $\bar N$ extends
naturally to $H$, compatibly with rotation, tensor products and reduced
shifts, inducing by duality the chosen linearisation on the section ring of
$X_2$. For $k\ge0$, $\bar v_k$ is cyclic under the currents over
$R_{\lambda_1}$ and evaluates along $s^{\lambda_1}$. The braiding
$\check R_{H_k,N}$ reduces to the flip.

Over $U_{\vec\lambda}$ choose a rotation-equivariant frame $\tau$ of
$\widetilde T$ inducing \textup{(X5)}. Require
$g\tau(y)=\tau(gy)\operatorname{res}_2(g)$, where $\operatorname{res}_2$
restricts jets to the second divisor, via $G_{\rm sc}\to G'$ for lifted frames.
Choose a regular frame $\varepsilon$ over
$s^{\lambda_1}(\Hilb^{\lambda_1})\times\Hilb^{\lambda_2}$. On the overlap
write $\varepsilon=\tau h$ and require $\overline{\mathbb A_N}(n)=h\cdot n$
for $n\in\bar N$.
The $R$-spans of $\bar v_k\otimes h\bar N$ under $\overline{\mathcal U}$
and $U(\fg[t])$ must coincide.
\end{enumerate}
\end{defn}

In particular, $H$ acts on $A_{\lambda_2,j}=\bar V_{\lambda_2,j}^{\,\vee}$
and hence on $\calL$ over $X_2$.

By \textup{(CL)} the reductions are commutative and noetherian.
Thus the levels of $S$ and the $S_\mu$ are finite as in
\S\ref{hb:subsec:descent}. In this section we take
$\mathcal P_{\lambda_2}$ to consist of all the second inputs of
Proposition~\ref{hb:prp:T-bimodule} finite over $S_2$ and take
$M_1\in D^b(\operatorname{mod}^{\bullet}(\calY\ltimes S_1))$.

A lattice $N\in\mathcal C_{\lambda_2}$ is \emph{admissible} if $F_k(N)$ is projective
over $R[\hbar]$ for $k\gg0$. By Proposition~\ref{hb:prp:T-classical}\textup{(2)}
we may restrict the twist to the full subcategory of admissible lattices.

The following theorem will be proved in the next subsection. 

\begin{thm}[Comparison with convolution]\label{hb:thm:comparison-schubert}\label{dp:thm:comparison}
Fix quantisation data for a convolution family and assume that every
lattice in $\mathcal C_{\lambda_2}$ is admissible.
\begin{enumerate}
\item \emph{Descent.}
The pair $(\mathcal P_{\lambda_2},\mathsf T)$ of
Proposition~\ref{hb:prp:T-bimodule} satisfies \textup{(D3)} with
$\mathsf T(M)$ finite over $S$ for every $M\in\mathcal P_{\lambda_2}$.
The product $\circledast$ descends to a functor, triangulated in each variable,
\[
 \mathscr D_1\times\big(K^b(\mathcal P_{\lambda_2})/\mathcal N_{\lambda_2}\big)
 \longrightarrow D^+(\calY\ltimes S_\lambda)/\mathrm{Tor}.
\]
\item \emph{Specialisation.}
Let $M_1$ be as above and $M_2\in K^b(\mathcal P_{\lambda_2})$. Suppose
that $\bar M_1$ is represented by a bounded complex of finite integrable
modules with the linearisation of \eqref{hb:eq:Gamma}. Set
$\calF_i=\Gamma_{\lambda_i}^{-1}(\bar M_i)$, with the $H$-linearisation
of \textup{(CT)} on $\calF_2$. Modulo level torsion we have
\[
 \overline{M_1\circledast M_2}
 \cong\operatorname{For}\,\Gamma_\lambda(\calF_1\star\calF_2)
\]
in the derived category of graded current-equivariant $A_\lambda$-modules, natural for the chosen
linearisations. Here $\operatorname{For}$ retains currents and grading,
and we use $\Gamma_\lambda(\calF_1\star\calF_2)$ as the equivariant lift.
\item \emph{Adjoint frames.}
In \textup{(2)}, take the global Schubert family of type $ADE$ and
$\calF_1$ with its adjoint linearisation.
Suppose $M_2$ has \emph{total level} $\sigma\in\Z$, i.e.\ the jets
of $\ker(G'\to G)$ act on each term of $\calF_2$ by the character
of $\calL^\sigma$. Assume also that $\sigma\omega_j^\vee$ lies in the
coroot lattice for each colour $j$ of $\lambda_2$.

A unique character twist then gives $\calF_2$ an adjoint linearisation
$\calF_2^{\rm ad}$. With the lift in \textup{(2)}, the comparison
in $D^b\Coh_{G(\calO)\rtimes\Gm}(X^\lambda)$ becomes
\[
 \Gamma_\lambda^{-1}\!\left(\overline{M_1\circledast M_2}\right)
 \cong(\calF_1\star\calF_2^{\rm ad})\{2\sigma(\lambda_1\mid\lambda_2)\},
\]
where the invariant form satisfies $(\alpha^\vee\mid\alpha^\vee)=2$
for every coroot.
\end{enumerate}
\end{thm}

\subsection{Comparison with convolution}\label{hb:subsec:columns}
We first express convolution in terms of the section rings. The main step in the proof of Theorem~\ref{hb:thm:comparison-schubert} is then to identify the sheaf of $\overline{\mathsf T}(M)$ with the twisted pull-back of $\Gamma_{\lambda_2}^{-1}(\bar M)$.

\begin{lmm}\label{lem:twisted-split}
\begin{enumerate}
\item The maps $\widetilde\Theta_1$ and $\Theta_1$ are flat, and $\widetilde\Theta_{1*}\calO_X=\calO$. For every equivariant coherent sheaf $\calF_2$ on $X_2$, the twisted pull-back $\calO_{X_1}\tilde\boxtimes\calF_2$ is flat over $X_1$.
\item For bounded equivariant coherent complexes there is a natural isomorphism
\[
 \calF_1\tilde\boxtimes\calF_2
 \cong L\Theta_1^*\calF_1\otimes^{\mathbb L}(\calO_{X_1}\tilde\boxtimes\calF_2).
\]
\item Twisted pull-back is exact and preserves tensor products. For an $H$-equivariant vector bundle $\calW$ on $\Hilb^{\lambda_2}$,
\[
 \calO_{X_1}\tilde\boxtimes(\Pi^{\lambda_2})^*\calW
 \cong\widetilde\Theta_1^*E_{\calW},
 \qquad E_{\calW}=\widetilde T\times^H\calW.
\]
For trivial jet action this is $\Pi_2^*\calW$.
\end{enumerate}
\end{lmm}
\begin{proof}
Trivialising $\widetilde T$ reduces the flatness and tensor assertions to those for the ordinary external product. Moreover $(\Pi^{\lambda_2})_*\calO=\calO$ by \textup{(X1)--(X2)} and cohomology and base change, since the fibres are reduced, proper and connected. This gives the assertion about $\widetilde\Theta_{1*}$ by flat descent. In (2) both sides pull back along $q$ to $p^*(\calF_1\boxtimes\calF_2)$ with the same descent datum. In (3) the descent datum on $\calW$ defines the associated bundle $E_{\calW}$.
\end{proof}

\begin{prp}\label{prp:conv-twisted}
Let $\calF_i\in D^b\Coh_{G(\calO)\rtimes\Gm}(X_i)$ for $i=1,2$.
\begin{enumerate}
\item For $n\ge0$ there is a natural isomorphism
\[
 R\Pi^\lambda_*\big((\calF_1\star\calF_2)\otimes\calL^n\big)
 \cong \Sigma_*R\Pi^{\vec\lambda}_*\big((\calF_1\tilde\boxtimes\calF_2)\otimes\calL(n,n)\big).
\]
On taking the direct sum over $n$, the action of $A_\lambda$ on the right is through $m^*$.
\item Let $N_1$ be a bounded complex of finite graded integrable $A_1$-modules representing $\calF_1$. Let $T^0$ be a bounded complex of graded current-equivariant $(A,A_1)$-bimodules, finite over $A=A^+_{\vec\lambda}$, with an equivariant identification
$j^*T^0\simeq\calO_{X_1}\tilde\boxtimes\calF_2$ compatible with the right $A_1$-action through $\Theta_1^*$. Then, modulo level torsion,
\begin{equation}\label{hb:eq:classical}
 \operatorname{Res}_{m^*}\!\left(
 \bigl(R\mathrm{Sat}_{\Lambda^+}(T^0\otimes^{\mathbb L}_{A_1}N_1)\bigr)_{\mathrm{diag}}\right)
 \cong \operatorname{For}\,\Gamma_\lambda(\calF_1\star\calF_2)
\end{equation}
naturally in the two inputs with their equivariant structures.
\end{enumerate}
\end{prp}
\begin{proof}
Part (1) follows from the projection formula for $m$ and \textup{(X4)}.
For (2), take the graded bar resolution over $\C$ with diagonal current
action. After tensoring with $T^0$ and sheafifying, each $A_1\langle r\rangle$
gives $j^*T^0\otimes\Theta_1^*\calL^r$ and entries $a$ act by $\Theta_1^*a$.
Lemma~\ref{lem:twisted-split}\textup{(2)} gives
\[
 j^*\bigl(T^0\otimes^{\mathbb L}_{A_1}N_1\bigr)
 \simeq L\Theta_1^*\calF_1\otimes^{\mathbb L}j^*T^0
 \simeq\calF_1\tilde\boxtimes\calF_2.
\]
Apply Lemma~\ref{hb:lem:open} in degree $(n,n)$ and use \textup{(1)} to obtain \eqref{hb:eq:classical}.
\end{proof}

\medskip\noindent\emph{The classical limit of $\mathsf T$.}
On $Y=X_1\times\Hilb^{\lambda_2}$ write $\calL_1$ for the pull-back of $\calL$ from $X_1$. For $N\in\mathcal C_{\lambda_2}$, define
\[
 E(N)=\widetilde T\times^H\bar N^\vee,\qquad
 P_k(N)=\Gamma(Y,\calL_1^k\otimes E(N)).
\]

\begin{prp}\label{hb:prp:T-classical}
Fix quantisation data for a convolution family as in Definition~\ref{hb:def:quantisation}.
\begin{enumerate}
\item For $N\in\mathcal C_{\lambda_2}$ and $k\ge0$ there is a natural equivariant embedding
$\overline{\mathsf C(N)_k}\hookrightarrow P_k(N)$ compatible with products. It is an isomorphism for $k\gg0$ if and only if $N$ is admissible.
\item The admissible lattices contain the $V_{\lambda_2,j}$ and are closed under finite direct sums, shifts and tensor products. In an exact sequence $0\to N'\to N\to N''\to0$ in $\mathcal C_{\lambda_2}$, admissibility of $N$ implies that of $N'$ and $N''$.
\item For the frames of the quantisation data there are multiplicatively compatible isomorphisms $\calO_{X_1}\tilde\boxtimes\calL^s\cong\calL(0,s)$ for $s\in\Z$.
\item Suppose all lattices in $\mathcal C_{\lambda_2}$ are admissible.
For $M\in\mathcal P_{\lambda_2}$, set $\calF:=\Gamma_{\lambda_2}^{-1}(\bar M)$.
Then the bimodule $\mathsf T(M)$ is finite over $S$ and there is a natural equivariant isomorphism
\[
 \phi_M\colon j^*\bigl(\overline{\mathsf T}(M)\bigr)
 \xrightarrow{\ \sim\ }\calO_{X_1}\tilde\boxtimes\calF
\]
with right $A_1$-action through $\Theta_1^*$.
\end{enumerate}
\end{prp}
\begin{proof}
(1) Let $\bar F_k(N)$ be the image of $F_k(N)$ in the reduction of
$(H_k\boxtimes N)_{\rm loc}$. By \textup{(CT)} it is generated over $R$
by currents applied to $\bar v_k\otimes h\bar N$. Over $U_{\vec\lambda}$,
$h$ is invertible and currents act independently by the Chinese remainder
theorem, so cyclicity gives the full tensor product. Nakayama gives
$F_k(N)_{\rm loc}=(H_k\boxtimes N)_{\rm loc}$. Thus
$F_k(N)/\hbar F_k(N)\to\bar F_k(N)$ has $R$-torsion kernel and reduction
of functionals gives
\begin{equation}\label{hb:eq:CN-embed}
 \overline{\mathsf C(N)_k}\hookrightarrow
 \Hom_R(F_k(N)/\hbar F_k(N),R)=\Hom_R(\bar F_k(N),R).
\end{equation}

We identify the last module with $P_k(N)$. Over $U_{\vec\lambda}$ the frame $\tau$ identifies sections with functionals $f$ on $\bar H_k\boxtimes\bar N$. In the frame $\varepsilon=\tau h$, evaluation along $s^{\lambda_1}$ is
\begin{equation}\label{hb:eq:frame-value}
 n\longmapsto f(\bar v_k\otimes hn).
\end{equation}
Hence sections in $P_k(N)$ pair integrally with $\bar F_k(N)$, by stability under currents.

Conversely, for $f\in\Hom_R(\bar F_k(N),R)$ and a prime divisor $\pi=0$,
take $m\ge0$ minimal with $\pi^mf$ regular at its generic point.
If $m>0$ the restriction to the closed fibre is nonzero by the exact
sequence for multiplication by $\pi$ on $\calL_1^k\otimes E(N)$.
Yet \eqref{hb:eq:frame-value} and integrality on the current-stable
$\bar F_k(N)$ imply that all current derivatives, including order zero,
vanish at $s^{\lambda_1}$. Currents surject onto the finite jet Lie
algebras of $G_{\rm sc}$ by the Chinese remainder theorem. Connectedness
in characteristic zero gives vanishing on the orbit, contradicting
\textup{(X1)}. Flatness preserves regular sequences of length two from
the smooth base, so $f$ extends across the remaining locus of codimension
at least two. Products agree since the braidings reduce to the flip and
$\Delta_{\mathbb V}$ to the dual of multiplication.

If $F_k(N)$ is projective, \eqref{hb:eq:CN-embed} is an isomorphism. Conversely, assume equality for $k\gg0$. In these degrees $P_k(N)$ is projective and commutes with base change, so $\mathsf C(N)_k$ is projective by graded lifting. The same orbit argument on each closed fibre shows that no nonzero section annihilates the image of $\bar F_k(N)$. This gives a surjection $\bar F_k(N)\to P_k(N)^\vee$. Thus $F_k(N)\to\mathsf C(N)_k^\vee$ is surjective by graded Nakayama and injective by torsion-freeness. This proves admissibility.

(2) For $V_{\lambda_2,j}$ use \textup{(Cyc)} and projectivity of $V_{(k,j)}$. Sums and shifts follow from the definition. For admissible $W,N$, fix $q$ large enough that (1) gives equality for $N$ and $\calL_1^q\otimes E(N)$ is globally generated. Applying Serre vanishing to the kernel of evaluation after tensoring by $\calL_1^p\otimes E(W)$ gives a surjection
\[
 P_p(W)\otimes_R P_q(N)\longrightarrow P_{p+q}(W\otimes N)
 \qquad(p\gg0).
\]
Compatibility with products in (1) gives the claim.

For the exact sequence in (2), taking sections of the dual associated bundles gives
$0\to P_k(N'')\to P_k(N)\to P_k(N')\to0$ for $k\gg0$. By (1) the last map factors through $\overline{\mathsf C(N')_k}$, proving admissibility of $N'$. Graded Nakayama now gives a surjection $\mathsf C(N)_k\to\mathsf C(N')_k$. Its kernel is $\mathsf C(N'')_k$, since $F_k(N')$ spans the kernel of $F_k(N)\twoheadrightarrow F_k(N'')$ after localization. Reducing this exact sequence modulo $\hbar$ gives equality in (1) for $N''$.

(3) For $k\ge s\ge0$, \textup{(Cyc)}, \textup{(CL)} and (1) identify
\[
 \Gamma(X,\calL(k,s))=P_k(V_{\lambda_2,s})
 =\Gamma\bigl(X,\Theta_1^*\calL^k\otimes(\calO_{X_1}\tilde\boxtimes\calL^s)\bigr)
\]
inside the sections over $U_{\vec\lambda}$ by factorisation in \textup{(CL)}.
For $s\gg0$ and then $k\gg0$ both bundles are globally generated,
using for the second relative ampleness over $Y$ after trivialising
the torsor, then ampleness of $\calL_1$ over the base. By flatness
both embed in the direct image of their common restriction and are
generated there by the same sections. Cancel $\Theta_1^*\calL^k$ and
take differences of large $s$. Compatibility follows by restriction
to $U_{\vec\lambda}$.

(4) Set $N_j=M_j^\vee$, $\calG=\calO_{X_1}\tilde\boxtimes\calF$ and
\[
 \mathbf G=\bigoplus_{(k,j)\in\Lambda^+}\Gamma(X,\calG\otimes\calL(k,j)).
\]
This is a finite $A$-module by the same projective bundle argument as for $A$ in \S\ref{hb:subsec:families}, applied to the pull-back of $\calG$.
Choose $j_1$ such that for $j\ge j_1$, $\bar M_j=\Gamma(X_2,\calF\otimes\calL^j)$. Flat base change and (3) give
\[
 E(N_j)=\widetilde\Theta_{1*}(\calG\otimes\calL(0,j)),
 \qquad P_k(N_j)=\mathbf G_{(k,j)}.
\]
Thus (1) embeds $\overline{\mathsf T}(M)_{j\ge j_1}$ in $\mathbf G$ as an $A$-submodule. Each remaining level $j$ embeds in $\bigoplus_kP_k(N_j)$, finite over $\bigoplus_kA_{(k,0)}$. Noetherianity gives finiteness of $\overline{\mathsf T}(M)$ over $A$, and graded Nakayama gives finiteness of $\mathsf T(M)$ over $S$.

For each fixed $j\ge j_1$ the embedding is an isomorphism for $k\gg0$ by admissibility of $N_j$. Thus every homogeneous element of its cokernel in levels $j\ge j_1$ is killed by $A_{(p,0)}$ for $p\gg0$. These sections have no common zero on $X$, so this cokernel sheafifies to zero. The quotients of both modules by their parts in levels $j\ge j_1$ are cone torsion. This proves the isomorphism, with naturality and right action as in (1).
\end{proof}

\medskip\noindent\emph{Adjoint frames.}
When $\calL^s$ on $X_2$ admits an adjoint jet-group linearisation, we shall also use equivariant identifications of the form
\begin{equation}\label{hb:eq:Ds}
 \calO_{X_1}\tilde\boxtimes\calL^s\ \simeq\ \calL(0,s)\{-\delta_s\},\qquad \delta_s\in\Z .
\end{equation}
Thus the shift raises internal degrees by $\delta_s$.

\begin{prp}\label{hb:prp:TL-schubert}
For global Schubert varieties of an adjoint group of type $ADE$, suppose $s\omega_j^\vee$ lies in the coroot lattice for each colour $j$ of $\lambda_2$. Then $\calL^s$ admits an adjoint jet-group linearisation, and \eqref{hb:eq:Ds} holds with $\delta_s=2s(\lambda_1\mid\lambda_2)$, equivariantly for the jets of $G_{\mathrm{sc}}$ along $D_1+D_2$ and for loop rotation. The isomorphism is unique up to scalar.
\end{prp}
\begin{proof}
At $z^\mu$ the $T_{\mathrm{sc}}$-weight of $\calL$ is $(\mu\mid\cdot)$. By factorization and specialisation, the relative centre acts on $\calL$ over $D_2$ through the product of the restrictions of $(\omega_j^\vee\mid\cdot)$ for its coloured points. The hypothesis makes this action trivial on $\calL^s$.

Let $\Delta=(\calO_{X_1}\tilde\boxtimes\calL^s)\otimes\calL(0,s)^{-1}$. The relative determinant for the adjoint representation is a power $\calL^r$, with $r>0$, and is multiplicative along chains of $G$-torsors. Since adjoint jets have no non-trivial characters, the linearisation is unique. Hence $\calO_{X_1}\tilde\boxtimes\calL^r\simeq\calL(0,r)$ and $\Delta^r\simeq\calO_X$.
The fibre $X_0$ over the origin has an affine paving by twisted products of Iwahori orbits. By contraction of the base and proper base change, $H^1(X,\Z/r)=H^1(X_0,\Z/r)=0$. The Kummer sequence now gives $\Delta\simeq\calO_X$.

By Lemma~\ref{lem:twisted-split}\textup{(1)}, $\Gamma(X,\calO_X)^\times=R^\times=\C^\times$. Thus a trivialisation is unique up to scalar and fixed by the jets of $G_{\mathrm{sc}}$. To compute its rotation character, consider the chain $(z^{\lambda_1},z^{\lambda_1+\lambda_2})$. Both $\calL(0,s)$ there and $\calL^s$ at $z^{\lambda_2}$ have weight zero. Rotation moves the frame $z^{\lambda_1}$ by $2\lambda_1$, giving weight $2s(\lambda_1\mid\lambda_2)$ on the twisted pull-back.
\end{proof}

\begin{proof}[Proof of Theorem~\ref{hb:thm:comparison-schubert}]
(1) Proposition~\ref{hb:prp:T-bimodule} gives \textup{(D3)}, and
Proposition~\ref{hb:prp:T-classical}\textup{(4)} gives finite generation
over $S$. To apply Proposition~\ref{hb:lem:second-descent}, let
$M\in\mathcal P_{\lambda_2}$ and let $G$ be a finite graded $A_1$-module.
Write $\calF:=\Gamma_{\lambda_2}^{-1}(\bar M)$.
As in the proof of Proposition~\ref{prp:conv-twisted}\textup{(2)},
\[
 j^*\bigl(\overline{\mathsf T}(M)\otimes^{\mathbb L}_{A_1}G\bigr)
 \simeq(\calO_{X_1}\tilde\boxtimes\calF)\otimes\Theta_1^*j_{\lambda_1}^*G
\]
by flatness over $X_1$ (Lemma~\ref{lem:twisted-split}). This gives \eqref{hb:eq:first-descent-classical}. If $M_2\in\mathcal N_{\lambda_2}$, then $\Gamma_{\lambda_2}^{-1}(\bar M_2)=0$ by \eqref{hb:eq:hbar-sequence}. Exactness of twisted pull-back gives \eqref{hb:eq:second-descent}.

(2) Compute \eqref{hb:eq:Zbar} equivariantly by the semi-free resolution
of \S\ref{hb:subsec:data}. By (1), $Z$ is bounded modulo cone torsion.
Specialisation commutes with saturation and diagonal restriction
and is unchanged by completion (Proposition~\ref{hb:thm:bounded} and
Lemma~\ref{hb:lem:completion}). Using $\bar\rho_\lambda=m^*$,
$\phi_M$ termwise and \eqref{hb:eq:classical} gives
\[
 \overline{M_1\circledast M_2}
 \cong\operatorname{Res}_{m^*}\!\left(
    \bigl(R\mathrm{Sat}_{\Lambda^+}\bar Z\bigr)_{\rm diag}\right)
 \cong\operatorname{For}\,\Gamma_\lambda(\calF_1\star\calF_2)
\]
modulo level torsion, naturally for the chosen linearisations. Both sides
vanish on $\mathcal N_{\lambda_2}$, giving descent in the second variable.

(3) The lifted linearisation of $\calL^\sigma$ is the adjoint one twisted by a character $\kappa$ of the jets of $G'$, unique since the adjoint jets have no non-trivial characters. Comparing Propositions~\ref{hb:prp:T-classical}\textup{(3)} and~\ref{hb:prp:TL-schubert} shows that the twisted pull-back of $\kappa$ is $\calO_X\{\delta_\sigma\}$. By the total level assumption, $\calF_2^{\rm ad}=\calF_2\otimes\kappa^{-1}$ is adjoint-equivariant. Apply (2) and use the tensor compatibility of twisted pull-back.
\end{proof}

\medskip\noindent\phantomsection\label{hb:trivial-coefficients}%
\emph{Coefficients with trivial action.}
Assume \textup{(D0)--(D2)} and \textup{(CL)}. Set $B=R_{\lambda_2}[\hbar]$.
For $M=S_2\langle s\rangle\otimes_B W$ with $s\in\Z$ and $W$ finite
graded projective over $B$ with counit action, we can omit the twist
and use the original right parameter action on $S$ to set
\[
 \mathsf T(M)_{(k,j)}=S_{(k,j+s)}\otimes_B W,
 \qquad S_{\vec a}=0\quad\text{for }\vec a\notin\Lambda^+.
\]
Let $\calW$ be the vector bundle on $\Hilb^{\lambda_2}$ associated to
$\bar W$ and set $\calF:=j_{\lambda_2}^*\bar M$.
Whenever \eqref{hb:eq:Ds} holds, Lemma~\ref{lem:twisted-split}\textup{(3)} gives
\[
 j^*\bigl(\overline{\mathsf T}(M)\bigr)
 \cong\calL(0,s)\otimes\Pi_2^*\calW
 \cong(\calO_{X_1}\tilde\boxtimes\calF)\{\delta_s\}.
\]
For bounded complexes of such second inputs the preceding proof gives
the descent of Theorem~\ref{hb:thm:comparison-schubert}\textup{(1)}
and, under the integrability hypothesis of \textup{(2)}, the comparison
in \textup{(2)} with the shift $\{\delta_s\}$.

\subsection{An example in types A and D}\label{hb:subsec:standard}
For $\lambda_1=p\omega_1^\vee$ and $\lambda_2=q\omega_1^\vee$, $p,q\ge0$,
let $1$ be an end vertex of $A_n$ or the vector vertex of $D_n$.
Write $\eta=\hbar_Y$ and denote the ordered framing parameters by
$u_1,\ldots,u_p$ and $v_1,\ldots,v_q$. We take the trivial $\Z^I$-grading
and record the following results without proof.

\begin{itemize}
\item \emph{Integral RTT algebras.}
In type $A$ let $\mathcal U$ be the integral form of the RTT Yangian
of $\mathfrak{gl}_{n+1}$ generated by the coefficients of $(T(u)-1)/\eta$.
In type $D$ use the extended RTT Yangian of $\mathfrak{so}_{2n}$
\cite{AMR06} with $z_1=0$, adjoining to these generators the coefficients
of $(z(u)-1)/\eta^2$, where $T^t(u+(n-1)\eta)T(u)=z(u)I$.
Both integral forms are flat Hopf algebras with bijective antipode.
Set $\calY=\mathcal U^{\mathrm{cop}}$.

\item \emph{Vector modules.}
On $V(a)$ take $T(u)=R(u-a)$, where $P$ is the flip and
\[
 R(x)=1-\frac{\eta P}{x}\quad\text{in type }A,\qquad
 R(x)=1-\frac{\eta P}{x}+\frac{\eta P^{t_1}}{x-(n-1)\eta}
 \quad\text{in type }D.
\]
Here $t_1$ is orthogonal transposition in the first factor.
In type $D$ the central character is
\begin{equation}\label{hb:eq:vector-central}
 z(u)|_{V(a)}=1-\frac{\eta^2}{(u-a)^2}.
\end{equation}

\item \emph{Integral fusion data.}
For the highest-weight vector $e_1$, define $W_0(c)=\mathbf1$ and
\[
 W_r(c)=\C[c,\eta]\,\mathcal U e_1^{\otimes r}
 \subseteq V(c-(r-1)\eta)\otimes\cdots\otimes V(c)
 \qquad(r>0).
\]
The vacua of $\boxtimes_a W_k(u_a)$ and $\boxtimes_b W_j(v_b)$
generate $V_{\lambda_1,k}$ and $V_{\lambda_2,j}$ over the respective
symmetric parameter rings with the action of $\mathcal U$.
These lattices give integral fusion data with the normalised vector
braidings and the level maps induced by
\[
 W_{r+s}(c)\hookrightarrow W_r(c-s\eta)\otimes_{\C[c,\hbar]}W_s(c).
\]
The mixed lattices $V_{(k,j)}$ of Definition~\ref{hb:def:fusion}
are finite graded free over $R[\hbar]$ for all $k\ge j\ge0$.

\item \emph{Coefficient lattices.}
For each $\mu=a\omega_1^\vee$ there is a rigid category
$\mathcal C_\mu$ of finite lattices containing the $V_{\mu,r}$.
For $\mu=\lambda_2$ it also contains the vector modules $V(b)$
over finite graded free commutative $R_{\lambda_2}[\hbar]$-algebras
$B'$ with $b\in B'$ homogeneous of degree $\deg\hbar$ and
$\prod_{\beta=1}^q(b-v_\beta)$ nilpotent modulo $\hbar$.

\item \emph{Twist and admissibility.}
The braidings extend to $\mathcal C_{\lambda_2}$ and there is a twist
satisfying \textup{(Ex)}, \textup{(Tw)} and \textup{(Cyc)}.
Every $N\in\mathcal C_{\lambda_2}$ is admissible, i.e.\ $F_k(N)$ is
projective over $R[\hbar]$ for $k\gg0$.

\item \emph{Comparison with convolution.}
For the global Schubert families, \textup{(CL)} and \textup{(CT)}
hold for a choice of lifted frames with $V$ a representation of $G'$
and $\tilde\lambda_1$ fixing $e_1$. In type $A$ one may take
$G'=\GL_{n+1}$, $V$ the dual of the defining representation and
$\tilde\lambda_1=(0,-p,\ldots,-p)$. Theorem~\ref{hb:thm:comparison-schubert}
applies to these quantisation data. For $q>0$ the coroot condition in
part \textup{(3)} is $(n+1)\mid\sigma$ in type $A$ and
$2\mid\sigma$ in type $D$.

\item \emph{The product on lines.}
The categories $\mathcal C_\mu$ satisfy the closure, resolution and
internal saturation hypotheses of \S\ref{category of line operators}.
The product $\circledast$ lifts to a bifunctor on the categories of
lines with these coefficients, triangulated in each variable.
\end{itemize}

\section{Category of line operators}

\subsection{Quivers with potential colored by lattices}

Recall that given two sets $I$ and $\Gamma$, a $\Gamma$-coloring of $I$ is a map $c\colon I\to \Gamma$.

In this paper we consider $\Gamma$-colorings of finite sets where $\Gamma$ is a free abelian group of finite rank (``lattice\rq\rq{}). We will call such a coloring {\it lattice $\Gamma$-coloring} (or simply {\it lattice coloring} if $\Gamma$ is clear from the context). The set $I$ will be called {\it lattice $\Gamma$-colored} or simply {\it lattice-colored}.

There is a standard lattice-coloring of any set $I$ with $\Gamma=\Z[I]=\{\sum_{i\in I}n_i\cdot i, n_i\in \Z\}$ and $c(i)=1\cdot i\seq i$.

In what follows we will be interested in lattice colorings associated with the lattice $X_\ast\times X^\ast$, where
$X_\ast$ and $X^\ast$ are free abelian groups endowed with a perfect pairing $\langle \bullet, \bullet\rangle \colon X_\ast\times X^\ast \to \Z$. The pairing is an extra data  on this lattice.
In general it often happens that  lattices which one uses as cloring lattices carry   integer bilinear forms, so we review  the corresponding terminology here. 

We say that a free abelian group is a {\it Poisson lattice} if it is endowed with a skew-symmetric integer pairing $\langle \bullet, \bullet \rangle\colon \Gamma\times \Gamma\to \Z$. We say that $\Gamma$ is a {\it symplectic lattice} if the pairing is not only  skew-symmetric but also  non-degenerate.

In particular, if $X_\ast$ and $X^\ast$ are free abelian groups endowed with a perfect pairing $\langle \bullet, \bullet\rangle \colon X_\ast\times X^\ast \to \Z$ as above, then $\Gamma=X_\ast\times X^\ast =X_\ast\oplus X^\ast$  can be endowed with two natural integer bilinear forms: 

a) The {\it symplectic pairing} $\langle \bullet,\bullet \rangle_\Gamma$ on $\Gamma$ is uniquely determined by the perfect pairing between the factors and the condition that  they are maximal isotropic with respect to $\langle \bullet,\bullet \rangle_\Gamma$. 
In other words,  $\langle (x_1,y_1),(x_2,y_2)\rangle_\Gamma=\langle x_1,y_2\rangle-\langle x_2,y_1\rangle$, where $x_1,x_2\in X_\ast, y_1,y_2\in X^\ast$. 

b) The {\it symmetric pairing} 
$\langle (x_1,y_1),(x_2,y_2)\rangle_\Gamma^{symm}=\langle x_1,y_2\rangle+\langle x_2,y_1\rangle$. This symmetric form is even, since its value on $(x,y)$ paired with itself is $2\langle x,y\rangle$. 

Here is an example of lattice coloring coming from the theory of Kac-Moody  algebras.

\begin{exa}\label{root  datum}

A Cartan datum (see \cite[\S 1.1.1]{Lus93}) is a pair $(I, \cdot)$ consisting of a finite set $I$ and a symmetric bilinear form $(\mu, \mu')\mapsto \mu \cdot \mu'$ on the free abelian group $\Z[I]$, with values in $\Z$ such  that 
\begin{enumerate}
\item [(a)] $i\cdot i\in \{2, 4, 6, \cdots\}$ for any $i\in I$; 
\item [(b)] $2\frac{i\cdot j}{i\cdot i}\in \{0, -1, -2, \cdots \}$ for any $i\neq j$ in $I$. 
\end{enumerate}

Let $(I, \cdot)$ be a Cartan datum.

A root datum of type $(I, \cdot)$ (see \cite[\S 2.2.1]{Lus93}) consists, by definition, of 
\begin{enumerate}
\item[(a)] Two finitely generated free abelian groups $X_\ast, X^\ast$ and a perfect pairing $\langle \bullet, \bullet\rangle \colon X_\ast\times X^\ast \to \Z$; 
\item[(b)] an embedding $I\subset X^\ast, (i\mapsto i')$ and an embedding $ I\subset X_\ast, (i\mapsto i)$ such that 
\item[(c)] $\langle i, j'\rangle=\frac{2 i\cdot j}{i\cdot i}$ for all $i, j\in I$. 
\end{enumerate}

Then a root datum gives rise to a lattice $\Gamma$-coloring of $I$ with $\Gamma=X_\ast\times X^\ast$ and the coloring map is given by (b). 

Notice  that the matrix $(\langle i, j'\rangle)$ is a symmetrizable generalized Cartan matrix.

\end{exa}

Let $\mathsf{Q}$ be a quiver with the finite set of vertices  $I$ such that for any two vertices $i,j\in I$ the set $H_{ij}$ of arrows from $i$ to $j$ is finite.

\begin{defn}\label{colored small categories}
Let $X_\ast$ and $X^\ast$ be free abelian groups endowed with a perfect integer pairing.
By definition, a lattice $X_\ast\times X^\ast$-coloring of  $\mathsf{Q}$ consists of 
two maps $f: I\to X_*$, $i\mapsto f(i)$, and $g: I\to X^*$, $j\mapsto g(j)$, such that: 
 \[
 \langle f(i), g(j)\rangle=
 \begin{cases}

-\#H_{ij}, & \text{if $i\neq j$}\\
  \#H_{ii}+1, & \text{if $i=j$}\\
 \end{cases}
 \]

In this case we will call $\mathsf{Q}$ an $X_\ast\times X^\ast$-colored quiver. Unless we say otherwise our quivers will be colored by the lattice $X_\ast\times X^\ast$ for some pair of free abelian groups endowed with a perfect pairing. For that reason we will often speak about {\bf lattice-colored quivers} omitting the lattice from the notation.

\end{defn}
Recall that $\mathsf{Q}$ is \emph{symmetric} if $\#H_{ij}=\#H_{ji}$ for all $i,j\in I$. For a lattice-colored quiver this is equivalent to
$\langle f(i),g(j)\rangle=\langle f(j),g(i)\rangle$ for all $i,j\in I$. In particular, this property depends only on $\mathsf{Q}$ and not on the coloring.

\
Recall that for  any quiver $\mathsf{Q}$ endowed with potential $\mathsf{W} \in \C \mathsf{Q}/[\C \mathsf{Q},\C \mathsf{Q}]$ \footnote{ The potential $\mathsf{W}$ is a linear combination of cyclic paths in the path algebra \( {\bfC}\mathsf{Q} \). Thus it can be thought of as an element of the vector space ${\bfC}\mathsf{Q}/[{\bfC}\mathsf{Q}, {\bfC}\mathsf{Q}]$.}
one has the  \emph{Jacobi algebra} $J_{(\mathsf{Q}, \mathsf{W})}$ of $(\mathsf{Q}, \mathsf{W})$  defined as the quotient

$$J_{(\mathsf{Q}, \mathsf{W})} \seq{\bf C}\mathsf{Q}/\langle \partial \mathsf{W} \rangle,$$
where  $\langle \partial \mathsf{W} \rangle$ denote the $2$-sided ideal generated by \emph{cyclic derivatives} of $\mathsf{W}$ with respect to the arrows of $\mathsf{Q}$ (see e.g. \cite[Definition 3.1]{DWZ}).
Then $(\mathsf{Q},\mathsf{W})$ defines: 

a) the abelian category $J_{(\mathsf{Q}, \mathsf{W})}\text{-mod}$ of modules over the Jacobi algebra which are finite-dimensional as vector spaces; 

b) a functor $J_{(\mathsf{Q}, \mathsf{W})}\text{-mod}\to \C \mathsf{Q}\text{-mod}$;

c)  $\C \mathsf{Q}\text{-mod}\to \Vect^I$, where $\Vect^I$ is the category of $I$-graded vector spaces.

Let $\Gamma(\mathsf{Q},\mathsf{W})$ be the Ginzburg dg algebra of $(\mathsf{Q},\mathsf{W})$.
Its degree-zero cohomology is $J_{(\mathsf{Q},\mathsf{W})}$. With completed path algebras
the same statement holds for the completed Jacobi algebra
\cite[Lemma~2.8]{KY11}. The standard $t$-structure on the derived category
of dg modules with finite-dimensional total cohomology has heart the
finite-dimensional $H^0(\Gamma(\mathsf{Q},\mathsf{W}))$-modules.

For a quiver-type CY datum with simples indexed by $I$ (Definition~\ref{CY datum} below), we use the
triangulated subcategory generated by the vertex simples, assuming these
satisfy the Jacobi relations, as they do for potentials with no linear terms.
The induced heart consists of the finite-dimensional Jacobi modules annihilated
by a power of the arrow ideal. Indeed, the filtration by powers of this ideal
has subquotients that are sums of vertex simples, and any finite extension of
vertex simples is annihilated by a power of the ideal. This full triangulated
subcategory inherits the $3$-Calabi--Yau pairing of the finite-dimensional
derived category of the Ginzburg dg algebra.

\begin{defn}\label{CY torus}
Let $D\simeq (\C^\ast)^m$ be a complex torus acting on $\C \mathsf{Q}$.
The pair $(\mathsf{Q},\mathsf{W})$ is $D$-invariant if the action fixes the cyclic
class of $\mathsf{W}$. For the $D$-graded vertex-simple heart we take the
action to preserve the vertex idempotents and the arrow ideal.
\end{defn}
Given a $D$-invariant pair $(\mathsf{Q},\mathsf{W})$ 
one has  a $D$-grading on the Jacobian algebra $J_{(\mathsf{Q}, \mathsf{W})}$, hence  the $D$-graded categories and functors  between $D$-graded categories

$$J_{(\mathsf{Q}, \mathsf{W})}\text{-}D\text{-mod}\to \C \mathsf{Q}\text{-}D\text{-mod}\to D\text{-}\Vect^I. $$

\begin{defn}\label{CY datum}
3-dimensional Calabi-Yau datum $\calC$ (or CY datum for short) consists of the following:

a) A small $\C$-linear 3-dimensional Calabi-Yau category $\mathcal{D}$ together with a $t$-structure with the abelian heart $\mathcal{A}\subset \mathcal{D}$ such  that the set $I$ of simple objects of $\mathcal{A}$ is finite.

b) A pair of free abelian groups $X_\ast$ and $X^\ast$  endowed with a perfect pairing 
$\langle \bullet, \bullet\rangle \colon X_\ast\times X^\ast\to {\bf Z}$.

 c) A $X_\ast\times X^\ast$ lattice-coloring of $I$.

 In the case when $\mathcal{D}$ comes from the quiver $\mathsf{Q}$ endowed with a potential $\mathsf{W}$ we will speak about {\bf  CY datum of quiver type}.  
 
 A symmetric quiver CY datum is a CY datum for $(\mathsf{Q},\mathsf{W})$ where $\mathsf{Q}$ is a symmetric quiver.
 
 A $D$-invariant (resp.\ $D$-invariant symmetric) CY datum consists a $D$-invariant pair $(\mathsf{Q},\mathsf{W})$ with respect to the torus $D$ and a lattice coloring of $\mathsf{Q}$ (resp.\ symmetric $\mathsf{Q}$).

\end{defn}

Thus a quiver with potential satisfying the vertex-simple hypothesis above gives a CY datum of quiver type upon choosing a lattice-coloring of its vertices. A $D$-invariant CY datum of quiver type adds in addition an action of the torus $D$ such that the potential is $D$-invariant. In categorical terms this means an additional $D$-grading of objects of the corresponding category $\mathcal{D}$.

\begin{defn}
\begin{enumerate}
\item
The CY datum   is called semisimple, if $|I|=\rank(X^*)$ and $f, g$ are embeddings. 
\item
The CY datum is called abelian when $\mathcal D$ is the zero triangulated category, as for the quiver with no vertices.
Hence an  abelian CY  datum consists of two free abelian groups $X_{*}, X^*$   of finite rank as well as a perfect pairing between them. 
\item The CY datum $\calC$ is of adjoint type if the map $\Z[I]\to X_*$ induced by $f$ is an isomorphism. 
\item The CY datum $\calC$ is of simply-connected type if the map $\Z[I]\to X^*$ induced by $g$ is an isomorphism. 
\end{enumerate}
\end{defn}

Clearly any Calabi-Yau datum $\calC$ has an underlying abelian Calabi-Yau datum, denoted by $\calC_{\text{ab}}$.

Dualising the coloring interchanges $(X_*,f)$ and $(X^*,g)$ and transposes
the matrix of their pairings. This gives a coloring of the opposite quiver,
and of the same quiver when the matrix is symmetric. 
Given two CY data $\calC=(I, X_{*}, X^*, f, g, \cdots)$ and $\calC'=(I, X_{*}', X\rq{}^*, f', g', \cdots)$ of quiver type with the same underlying quiver with potential $(\mathsf{Q}, \mathsf{W})$, a morphism from $\calC$ to $\calC'$ is by definition, a pair of group homomorphisms
$\alpha\colon X\rq{}_*\to X_*$
$\beta\colon X^*\to X\rq{}^*$, such that 
$\langle \alpha(x'), y\rangle=\langle x', \beta(y)\rangle$ for all $x' \in X\rq{}_*,  y\in  X^*$. Furthermore, $f=\alpha \circ f'$ and $g'=\beta \circ g$. 

For any CY datum $\calC=(I, X_*, X^{*}, \cdots)$ of quiver type with underlying pair $(\mathsf{Q}, \mathsf{W})$, there is a unique morphism from the simply connected CY datum $(I, \Hom(\Z[I], \Z), \Z[I], \cdots)$ with underlying $(\mathsf{Q}, \mathsf{W})$ to $\calC$, and a unique morphism from $\calC$ to the adjoint CY datum $(I, \Z[I], \Hom(\Z[I], \Z), \cdots)$.

All these considerations have straightforward versions in the case of symmetric and $D$-invariant CY data. 

\begin{rmk}\label{categorical meaning}
The notion of CY datum as well as its versions looks a bit artificial, since in fact it  depends not on the Calabi-Yau structure,
but on the lattice coloring of the set of simple objects of its $t$-structure .

From the categorical perspective there is a bijection between the set of gauge equivalence classes of pairs $(\mathsf{Q},\mathsf{W})$ and the set of equivalence casses of $3CY$ categories together with a collection of ``good\rq\rq{} generators corresponding to the vertices of $\mathsf{Q}$ (e.g. spherical generators, see \cite{KS08}, Section 8). Then the corresponding CY datum in this case amounts to a homomorphism of the Grothendieck group of this $3CY$ category to a free abelian group which can be thought of as the Grothendieck group of some category associated with a Kac-Moody algebra (or its quantized version), where the  lattices which appear in the coloring correspond to weight and coweight lattices of the Kac-Moody  algebra. One can hope that the homomorphism of Grothendieck groups respecting the Euler forms comes from a functor from a category of representations of COHA of the 3CY category to the above-mentioned category associated with the Kac-Moody algebra.
\end{rmk}

\begin{exa}\label{ex:CY-root-lattices}
For the Dynkin quiver dictionary let $T\subset G$ be a maximal torus of
the gauge group and $T^\vee\subset G^\vee$ its Langlands dual. We use the
root datum of $G^\vee$ to color the quiver. Thus
\[
 X_*=X_*(T^\vee)=X^*(T),\qquad
 X^*=X^*(T^\vee)=X_*(T).
\]
In terms of $G$, $f(i)=\alpha_i$ is a simple root and
$g(i)=\alpha_i^\vee$ is its coroot. In particular the framing coweight
$\lambda$ indexing a Schubert variety of $G$ lies in $X^*$.
For the two rank-one forms the lattices are
\[
\begin{array}{c|cc}
 G & X_* & X^* \\ \hline
 \SL_2 & \Z\omega_1 & \Z\alpha_1^\vee \\
 \PGL_2 & \Z\alpha_1 & \Z\omega_1^\vee
\end{array}
\qquad
 \alpha_1=2\omega_1,\qquad \alpha_1^\vee=2\omega_1^\vee .
\]
For $G=\PGL_2$ the single $f(i)$ generates $X_*$, so the CY datum is
of adjoint type. Its framing lattice contains the minuscule charge
$\omega_1^\vee$ used in the convolution example following \eqref{eq:funtilde}.
\end{exa}

For the framed quiver choose a basis $B$ of $X_*$ such that
$f(i)\in\N[B]$ for every $i$, and let $B^*$ be the dual basis of $X^*$.
The vertices of $\mathsf{Q}^{\heartsuit}$ are
$I\sqcup I_{\rm fr}$, where $I_{\rm fr}=B^*$.
Keep the arrows of $\mathsf{Q}$ and, for each $i\in I$ and
$b^*\in B^*$, add $\langle f(i),b^*\rangle$ arrows in each
direction between $i$ and $b^*$.

Conversely, let $\mathsf{Q}^{\heartsuit}$ be a symmetric quiver
with framing as above. Denote by $H_{ij}$ the set of arrows from
$i$ to $j$, and by $d_{ib^*}$ the number of arrows from $i$ to
$b^*$. Set
\begin{equation}\label{eq:funQfr}
 c_{ij}=
 \begin{cases}
 -\#H_{ij}, & i\neq j,\\
 1+\#H_{ii}, & i=j,
 \end{cases}
 \qquad d_{ib^*}\in\N.
\end{equation}
Let $X^*=\Z[B^*]$ and $X_*=\Hom(X^*,\Z)$.
The framing arrows uniquely determine $f\colon I\to X_*$ by
$
 \langle f(i),b^*\rangle=d_{ib^*}.
$
It remains to determine $g\colon I\to X^*$ satisfying
\[
 \langle f(i),g(j)\rangle=c_{ij},  i,j\in I.
\]
Writing
$
 g(j)=\sum_{b^*\in B^*}m_{b^*j}b^*,
 m_{b^*j}\in\Z,
$
this condition becomes
$
 \sum_{b^*\in B^*}d_{ib^*}m_{b^*j}=c_{ij}, i,j\in I,
$
or equivalently, in matrix form,
$
 D_{\rm fr}M=C,
$
where $D_{\rm fr}=(d_{ib^*})$, $M=(m_{b^*j})$ and
$C=(c_{ij})$. Thus, a compatible coloring exists if and only if
every column of $C$ is an integral linear combination of the
columns of $D_{\rm fr}$.

In particular, when $B^*=\{b_i^*\}_{i\in I}$ and
$D_{\rm fr}$ is the identity matrix, the coloring is uniquely
determined by the quiver, with
$
 f(i)=b_i, 
 g(j)=\sum_{i\in I}c_{ij}b_i^*,
$
where $B=\{b_i\}_{i\in I}$ is the basis dual to $B^*$.

\begin{exa}
For the tripled quiver $\widehat Q$ of
Example~\ref{ex:QuiverVar} with $Q$ of type $ADE$, write the roots and weights in the
notation of the quiver root datum of $G^\vee$. Take
\[
 B=\{\alpha_i^\vee(G^\vee)\}_{i\in I},
 \qquad
 I_{\rm fr}=B^*=\{\omega_i(G^\vee)\}_{i\in I}.
\]
In this case $D_{\rm fr}$ is the identity matrix and $C$ is
the Cartan matrix. Hence
\[
 f(i)=\alpha_i^\vee(G^\vee),\qquad
 g(j)=\sum_{i\in I}c_{ij}\omega_i(G^\vee)
     =\alpha_j(G^\vee).
\]
In the gauge group notation of
Example~\ref{ex:CY-root-lattices}, these bases are the simple
roots and the fundamental coweights of the adjoint group $G$.
\end{exa}

\subsection{The category of line operators}\label{category of line operators}

\noindent\emph{Quiver with potential.}
Let $(\mathsf{Q},\mathsf{W})$ be a quiver with potential. Choose a framed quiver
$\mathsf{Q}^\heartsuit$ with framing vertices $I_{\rm fr}$, a monoid of framings
$\Gamma\subseteq\N^{I_{\rm fr}}$ and a compatible family of potentials
$\mathsf{f}=(\mathsf{f}_w)_{w\in\Gamma}$ as in Assumption~\ref{assumption:beta_family}.
We write
\[
 \mathsf{W}^\heartsuit_w=\mathsf{W}+\mathsf{f}_w,\qquad
 G_w=G(w,\mathsf{f}_w)
\]
and require that $\mathsf{W}^\heartsuit_w$ is preserved by the splitting torus
$A\subset\GL_w$ of \S\ref{subsec:DPalgebra} for every decomposition
$w=w^{(1)}+w^{(2)}$ with $w^{(1)},w^{(2)}\in\Gamma$.
Here $\bfV_w$ denotes the standard module of \S\ref{subsec:conv_corresp}
for this choice of $\mathsf{f}_w$ and $G_w$.

\smallskip\noindent\emph{Calabi--Yau datum.}
Alternatively, start with a symmetric $D$-invariant Calabi--Yau datum
$\calC$ of quiver type. The lattice coloring and the basis $B$ in
the preceding subsection give $\mathsf{Q}^\heartsuit$ with framing vertices
$I_{\rm fr}=B^*$. Choose $\Gamma\subseteq\N[B^*]\subset X^*$ and a compatible
family $\mathsf{f}$ as above. The effective framing at $i$ is
$b_f(w)(i)=\langle f(i),w\rangle$. We retain the labels $w$ and their
colored divisor spaces even when distinct labels have the same image
under $b_f\colon X^*\to\Hom(\Z[I],\Z)$.

\smallskip\noindent\emph{The algebra of graded duals.}
Define
\[
S_{\mathsf{f}}=\bigoplus_{w\in\Gamma}\bfV_w^{\vee_{R_{G_w}}},\qquad
 \bfV_w^{\vee_{R_{G_w}}}=\bigoplus_{v\in\N^I}
 \underline{\Hom}_{R_{G_w}}\bigl(\bfV_w(v),R_{G_w}\bigr),
 \qquad R_{G_w}=H^*_{G_w}(\pt).
\]
For $w=w^{(1)}+w^{(2)}$, let $\Delta^{\rm fr}_{w^{(1)},w^{(2)}}$ be the corresponding component
of the stable-envelope coproduct~\eqref{coprod:std} of
\S\ref{subsec:standardcoalg}. Its transpose defines multiplication by
\[
 \langle u_1u_2,x\rangle
 =\langle u_1\boxtimes u_2,\Delta^{\rm fr}_{w^{(1)},w^{(2)}}(x)\rangle,
 \qquad u_i\in \bfV_{w^{(i)}}^\vee,\quad x\in \bfV_w,
\]
where the coefficients on the right are pulled back to $R_{G_w}$
along the group inclusion in Assumption~\ref{assumption:beta_family}\textup{(b)}.
Associativity follows from the triangle identity for stable envelopes
(Theorem~\ref{thm:triangleLemma}). The empty framing gives the unit.

Choose a graded Hopf algebra $\calY$ such that $\calY^{\mathrm{cop}}$ acts on
the standard modules through the algebras $\calY_{G_w}$ of
Assumption~\ref{assumption}, compatibly with~\eqref{eq:coY}. This is the
acting algebra in Definition~\ref{def:hw-generation}. We use the dual actions of $\calY$
as in \S\ref{hb:subsec:main}, for which the
transposes of the intertwiners of Lemma~\ref{lem:module_homomorphism}
make $S_{\mathsf{f}}$ a $\calY$-module algebra.

\begin{defn}\label{def:DLine}
For these data the \emph{derived category of lines} is
\[
 \mathrm{DLine}(\mathsf{Q}^\heartsuit,\mathsf{W}^\heartsuit)
 \seq D^b\!\left(\operatorname{mod}^{\bullet}
      \bigl(\calY\ltimes S_{\mathsf{f}}\bigr)\right).
\]
Here $\operatorname{mod}^{\bullet}$ denotes the exact category of
graded left modules over the smash product which are finitely generated
over $S_{\mathsf{f}}$. We retain the framing and internal gradings.
For the associated Calabi--Yau datum $\calC$ we also write
$\mathrm{DLine}(\calC)$.
\end{defn}

\smallskip\noindent\emph{Proposed monoidal structure.}
We propose that the product of lines of charges $\lambda_1,\lambda_2$
have charge $\lambda=\lambda_1+\lambda_2$ and be computed by
$\circledast$ of Definition~\ref{def:monoidalDP}.
For each charge $\mu$, choose a family of standard modules $\bfV_{\mu,\ell}$
indexed by the level $\ell\ge0$ and define
\[
 S_\mu=\bigoplus_{\ell\ge0}\bfV_{\mu,\ell}^{\vee_{R_\mu^\hbar}},\qquad S_i=S_{\lambda_i}.
\]
Here the restricted dual is taken with respect to the $\Z^I$-grading. Multiplication is dual
to splitting the level at fixed $\mu$, with the parameter shifts of
\S\ref{hb:subsec:main}.
For the tripled quiver of Example~\ref{ex:QuiverVar}, $\bfV_{\mu,\ell}=\bfV^\hbar(\ell,\mu)$ has
framing $\ell\mu$ and nilpotent $\gamma(\ell,\mu)$. In this case we require
the additional level maps of Remark~\ref{rmk:equalspin}.

Fix \textup{(D0)--(D3)} for $\vec\lambda=(\lambda_1,\lambda_2)$.
Given fusion data and a twist, we use the bimodule functor of
Proposition~\ref{hb:prp:T-bimodule}. For a representative $M_1$ and
a bounded complex $M_2$ of second inputs, we apply
Definition~\ref{def:monoidalDP}. In the noetherian setting of
\S\ref{hb:subsec:descent}, Proposition~\ref{hb:lem:second-descent}
gives a criterion for this product to descend modulo level torsion.
The proposal includes
realising these level-graded quotients in $\mathrm{DLine}$, extending
the product to all lines, in particular to second inputs that do not come
from $\mathcal P_{\lambda_2}$, and constructing the unit and associativity
isomorphisms satisfying the triangle and pentagon identities.

\smallskip\noindent\emph{Lines with coefficients in a category of $\calY$-lattices.}
Let $\lambda$ run over a monoid of charges. We distinguish the lattices
on which the twist acts from the coefficients of a graded module.
Write $\mathcal C_\lambda$ for the former category and
$\mathcal C_\lambda^\vee$ for the category of their restricted graded duals,
with the dual action used to transpose the intertwiners. We use the
inverse duality to pass back from coefficients to lattices. We work
in either of the following settings.

\smallskip\noindent\emph{Finite levels.}
Take categories $\mathcal C_\lambda$ of finite lattices as in
\S\ref{hb:subsec:main}, with a twist on $\mathcal C_{\lambda_2}$ for
every pair $(\lambda_1,\lambda_2)$. Assume closure under left and
right duals, so $\mathcal C_\lambda^\vee=\mathcal C_\lambda$, and
under the parameter shifts $\sigma_{\lambda,q}^*$ for all $q\in\Z$.
With $N$ include $N'$ and $N/N'$ for every $\calY$-stable graded
submodule $N'\subseteq N$ with projective quotient. If
$N_i\in\mathcal C_{\lambda_i}$, require $N_1\boxtimes N_2$, with
$R_{\lambda_1+\lambda_2}^\hbar$ acting through $\Sigma^*$, to lie in
$\mathcal C_{\lambda_1+\lambda_2}$. Assume $S_\lambda/\hbar S_\lambda$
noetherian as in \S\ref{hb:subsec:descent}. Then $S_\lambda$ is
noetherian by Lemma~\ref{dp:lem:lift}.

\smallskip\noindent\emph{Weightwise finite levels.}
Use the lattices of \S\ref{hb:subsec:main}, with the same closure
conditions read degree by degree, except for closure under duals.
Indeed, if $V$ has infinitely many nonzero free components $V(v)$, the
weight-zero part of $V\otimes V^\vee$ contains
$\bigoplus_v\End_{R_\lambda^\hbar}(V(v))$ by pairing opposite weights.

Assume $V_{\lambda,j}(0)=R_\lambda^\hbar v_{\lambda,j}$. By
\textup{(HW)} the dual vacuum sections satisfy $p_jp_k=p_{j+k}$,
so $S_\lambda(0)=\bigoplus_jR_\lambda^\hbar p_j$ is a noetherian
skew polynomial ring with the parameter shift of
\S\ref{hb:subsec:main}. Write $\mathcal O^{\rm fin}(S_\lambda)$
for graded modules with support in $\Z^I$ bounded below such that
$M(v)=\bigoplus_j M_j(v)$ is finite over $S_\lambda(0)$ for each $v$.
This condition involves all levels together.

\begin{defn}\label{def:DLineP}
In the finite-level setting, set
$\mathcal B_\lambda=\operatorname{mod}^{\bullet}(\calY\ltimes S_\lambda)$
and let $\mathrm{tor}_\lambda$ denote level torsion. In the weightwise
setting let $\mathcal B_\lambda$ consist of equivariant modules in
$\mathcal O^{\rm fin}(S_\lambda)$ and define
\[
 \mathrm{tor}_\lambda=\mathcal B_\lambda\cap
 \widehat{\mathcal T}_{S_\lambda}.
\]
In both cases let $\mathcal A_\lambda$ be the full subcategory of
$\mathcal B_\lambda$ consisting of modules $M=\bigoplus_j M_j$
for which each $M_j$, with the parameter action of
\eqref{hb:eq:shifted-action}, is a subquotient of an object of
$\mathcal C_\lambda^\vee$. Define the \emph{derived category of lines
of charge $\lambda$ with coefficients in $\mathcal C_\lambda$} by
\[
 \mathrm{DLine}_\hbar^{\lambda,\mathrm{lat}}
 \seq D^b\bigl(\mathcal A_\lambda/
       (\mathcal A_\lambda\cap\mathrm{tor}_\lambda)\bigr).
\]
We suppress the coefficient category from the notation and write
$\mathrm{tor}$ for the indicated Serre subcategory when the ambient
category is clear.
\end{defn}

In the weightwise case $\mathcal B_\lambda$ is abelian by
noetherianity of $S_\lambda(0)$, and in the finite-level case by
noetherianity of $S_\lambda$.
In either case $\mathcal A_\lambda$ is closed under submodules,
quotients and finite sums in $\mathcal B_\lambda$, so it is abelian
and its inclusion is exact. This gives a conservative functor
\[
 J\colon\mathrm{DLine}_\hbar^{\lambda,\mathrm{lat}}\longrightarrow
 D^b(\mathcal B_\lambda/\mathrm{tor}_\lambda).
\]
Indeed, $J$ commutes with cohomology and a module in $\mathcal A_\lambda$
is zero in either quotient precisely when it lies in
$\mathrm{tor}_\lambda$. Fullness is a separate question, since
$\mathcal A_\lambda$ need not be closed under extensions.

\smallskip\noindent\emph{Resolutions in the finite-level setting.}
Here the target of $J$ identifies with
\[
 \mathrm{DLine}_\hbar^\lambda
 =D^b\bigl(\operatorname{mod}^{\bullet}(\calY\ltimes S_\lambda)\bigr)
 /D^b_{\rm tor}.
\]
For computations take the finite $S_\lambda$-modules in
Proposition~\ref{hb:prp:T-bimodule} as $\mathcal P_\lambda$. Let
$\mathcal N_\lambda\subseteq K^b(\mathcal P_\lambda)$ be the subcategory of
complexes with level-torsion cohomology. Since $\mathcal C_\lambda$ is closed
under duals, $\mathcal P_\lambda$ is contained in $\mathcal A_\lambda$, and we
get a conservative functor
\[
 K^b(\mathcal P_\lambda)/\mathcal N_\lambda\longrightarrow
 \mathrm{DLine}_\hbar^{\lambda,\mathrm{lat}}.
\]
Its composite with $J$ is induced by the functor $J$ of
\S\ref{hb:subsec:descent}, and it is conservative as well.

We say that the coefficients have the \emph{resolution property}
if every $\calY$-stable graded $R_\lambda^\hbar$-submodule of an object
of $\mathcal C_\lambda^\vee$ is a quotient of an object of
$\mathcal C_\lambda^\vee$. Under this assumption every object of
$\mathcal A_\lambda$ has a finite resolution by objects of
$\mathcal P_\lambda$. Indeed, choose finitely many generating levels.
At each of them the subquotient condition and the resolution property
give a surjection from a dual lattice. Inducing these surjections to
$S_\lambda$ with the shifts of \eqref{hb:eq:shifted-action} gives a
surjection from an object of $\mathcal P_\lambda$. Its kernel is again
in $\mathcal A_\lambda$. The polynomial ring $R_\lambda^\hbar$ has
finite global dimension, so after uniformly many steps the kernels at
all levels are projective over it. One further step places the kernel
in $\mathcal P_\lambda$ by closure under submodules with projective
quotient. Thus the preceding functor is an equivalence,
\[
 \mathrm{DLine}_\hbar^{\lambda,\mathrm{lat}}
 \cong K^b(\mathcal P_\lambda)/\mathcal N_\lambda .
\]

Until the end of Remark~\ref{rmk:no-resolution}, assume quantization data with
all lattices admissible for each pair of charges. Work internally with equivariant modules whose
normalised levels are filtered unions of subquotients of coefficient lattices,
also over the two-block base. Assume that the relative bar construction
and diagonal restriction preserve these conditions and that internal
derived saturation agrees naturally with ambient derived saturation.
Under the resolution property Theorem~\ref{hb:thm:comparison-schubert}
then lifts to a bifunctor, triangulated in each variable,
\[
 \circledast\colon
 \mathrm{DLine}_\hbar^{\lambda_1,\mathrm{lat}}\times
 \mathrm{DLine}_\hbar^{\lambda_2,\mathrm{lat}}\longrightarrow
 \mathrm{DLine}_\hbar^{\lambda_1+\lambda_2,\mathrm{lat}}.
\]
Represent both inputs in $K^b(\mathcal P_{\lambda_i})$ and form
$Z=\mathsf T(M_2)\otimes^{\mathbb L}_{S_1}M_1$ by the bar resolution
relative to $R_{\lambda_1}^\hbar$. For the internal quotient $q$ by cone torsion,
$qZ$ is bounded and vanishes on either null subcategory by
Proposition~\ref{hb:lem:second-descent}, since inclusion on abelian
quotients is exact and conservative. Apply $Rq_*$ before diagonal
restriction. By compatibility and Proposition~\ref{hb:thm:bounded}
the result $W$ represents $M_1\circledast M_2$ after inclusion.

By Lemma~\ref{hb:lem:open}, $\bar W$ is computed by the derived
sections of the sheafified $\bar Z$ twisted by $m^*\calL^n$, $n\ge0$.
Properness of $m$ and relative ampleness of $\calL$ give bounded
cohomology finite over $A_\lambda$. As
$H^i(W)/\hbar H^i(W)\hookrightarrow H^i(\bar W)$, graded Nakayama
levelwise with the lower bound of Proposition~\ref{hb:thm:bounded}
gives bounded cohomology finite over $S_\lambda$. Each level thus lies
in a single subquotient. The internal category for one charge is
$\operatorname{Ind}(\mathcal A_\lambda)$, generated by induction from
finite coefficients. Its bounded derived objects with noetherian
cohomology form $D^b(\mathcal A_\lambda)$. Passing to the level-torsion
quotient gives the lift.

At $\hbar=0$, for the currents and all $\calY$-lattices on which they integrate
to the jets of $G_{\mathrm{sc}}$, the resolution property holds by the proof of
Lemma~\ref{lem:flat-resolution}\textup{(1)}. For the modules $M$ in
$\mathcal A_\lambda$ such that the kernel of the map to the jets of $G$ acts on
$M_j$ as on $\calL^j$, the same construction gives the category
$\mathrm{DLine}_0^\lambda$ of \S\ref{subsec:intro-Gr}.
As stated without proof in \S\ref{hb:subsec:standard}, the categories
considered there satisfy the resolution and internal saturation
hypotheses in both types.

\begin{rmk}\label{rmk:no-resolution}
Without the resolution property the category
$\mathrm{DLine}_\hbar^{\lambda,\mathrm{lat}}$ is still defined, but the functor
from $K^b(\mathcal P_\lambda)/\mathcal N_\lambda$ need not be an equivalence.
We still have a triangulated functor
\[
 (-)\circledast M_2\colon\mathrm{DLine}_\hbar^{\lambda_1}\longrightarrow
 D^+(\calY\ltimes S_{\lambda_1+\lambda_2})/\mathrm{Tor}
\]
for every $M_2$ in $K^b(\mathcal P_{\lambda_2})/\mathcal N_{\lambda_2}$, by
Theorem~\ref{hb:thm:comparison-schubert}\textup{(1)}. These functors need not
define an action, because $M_2\circledast M_3$ need not come from a complex in
$\mathcal P_{\lambda_2+\lambda_3}$, and then
$M_1\circledast(M_2\circledast M_3)$ is not defined. With the resolution
property it is defined. If associativity holds as well, the categories
$\mathrm{DLine}_\hbar^{\lambda,\mathrm{lat}}$ act from the right on the
categories of complexes of graded $\calY\ltimes S_\lambda$-modules with bounded
cohomology, finite over $S_\lambda$, modulo level torsion.
\end{rmk}

\smallskip\noindent\emph{Weightwise coefficients.}
For second inputs take the objects of $\mathcal A_\lambda$ with
$M_j\in\mathcal C_\lambda^\vee$ at every level. The twist must be
defined on the $M_j^\vee$ and their shifted tensor products as in
Proposition~\ref{hb:prp:T-bimodule}. The resolution property is again
a condition on $\mathcal C_\lambda^\vee$. Extending the product to
arbitrary lines would require resolutions with finitely many
generating levels in each degree $v$ and a uniform bound on
length, in addition to descent and finiteness of the output.
We leave these questions open for framed affine quivers and return
to the finite-level setting.

\begin{exa}\label{ex:DLine-stab}
Take the algebra $S$ of Proposition~\ref{hb:prp:RTTdata}, with the framing maps of
Lemma~\ref{lem:Sigma-stab}.
Let
\[
 M_i=S_i\otimes_{{R_{\lambda_i}^\hbar}}U_i,\qquad i=1,2,
\]
where $U_i$ is finite graded projective over ${R_{\lambda_i}^\hbar}$, placed in level
zero, with $\calY$ acting through the counit. We may therefore take
$\mathsf T(M_2)=S\otimes_{R_{\lambda_2}^\hbar}U_2$
\hyperref[hb:trivial-coefficients]{without choosing a twist}
(see the end of \S\ref{hb:subsec:columns}). For $\ell \ge0$ write
\[
 \stab_\ell\colon\Sigma^*V_{\lambda,\ell}\xrightarrow{\sim}V_{\ell, \ell}
 \subseteq V_{\lambda_1,\ell}\boxtimes V_{\lambda_2,\ell}
\]
for the framing map onto the cyclic module generated by the tensor of
the vacua. Thus $\stab_\ell$ of Definition~\ref{hb:def:fusion} is
$\Delta^{\rm fr}_{\lambda_1,\lambda_2;\ell}$ of Lemma~\ref{lem:Sigma-stab}.
Define the equal-level tensor product on these modules by
\[
 M_1\otimes_{\mathrm{Stab}}M_2
 \seq\bigoplus_{\ell \ge0} V_{\ell, \ell}^\vee\otimes_{R_{\vec\lambda}^\hbar}(U_1\boxtimes U_2).
\]
By \textup{(D2)} the right actions of $R_{\lambda_2}^\hbar$ and $S_1$
on $S$ commute. We tensor first with $U_2$ over $R_{\lambda_2}^\hbar$,
then with $M_1$ over $S_1$.
Here $S_{\rm diag}=\bigoplus_{\ell \ge0}V_{\ell, \ell}^\vee$ carries the fusion
multiplication, and $s\in S_{\lambda,\ell}$ acts by left multiplication by
\[
 \rho_\lambda(s)=(\stab_\ell^{-1})^\vee(1\otimes s)
\]
as in Proposition~\ref{hb:prp:RTTdata}.

Suppose the unit
$S_{(\ell,\ell)}\to(R\mathrm{Sat}_{\Lambda^+}S)_{(\ell,\ell)}$
is a quasi-isomorphism for every $\ell\ge0$. Since $M_1$ is projective
over $S_1$, we have
$\mathsf T(M_2)\otimes^{\mathbb L}_{S_1}M_1\cong
 S\otimes_{R_{\vec\lambda}^\hbar}(U_1\boxtimes U_2)$.
Derived saturation commutes with tensoring by these finite projective
coefficients. Each diagonal level is then bounded below in internal
degree, so Lemma~\ref{hb:lem:completion} gives a natural isomorphism
in cohomological degree zero
\[
 M_1\circledast M_2\cong M_1\otimes_{\mathrm{Stab}}M_2.
\]
In particular, $S_1\circledast S_2\cong\operatorname{Res}_{\rho_\lambda}S_{\rm diag}$.
For the Schubert section ring of \S\ref{sec:monoidalcompa}, the
reduction of the unit in level $(\ell,\ell)$ is a quasi-isomorphism
by Proposition~\ref{hb:thm:bounded}, the section-ring condition
\textup{(CL)} of Definition~\ref{hb:def:quantisation},
Lemma~\ref{hb:lem:open} and the vanishing in \textup{(X4)}.
Its cone is internally bounded below in each cohomological degree by
Proposition~\ref{hb:thm:bounded}. Hence the unit is a quasi-isomorphism
by graded Nakayama.
Write $(-)_{\mathrm{loc},A}$ for the localization of Lemma~\ref{lem:Sigma-stab}.
After this localization, the inclusion of $V_{\ell,\ell}$ into the
external product becomes an isomorphism. Thus
\[
\phi_{\ell}:  \bigl((S_1\circledast S_2)_{\ell}\bigr)_{\mathrm{loc},A}
 \cong \bigl((S_1)_{\ell}\boxtimes(S_2)_{\ell}\bigr)_{\mathrm{loc},A}
\]
with the action transported by the inverse stable envelope. 

If $\phi_{\ell}$ is right $R_{\vec\lambda}^\hbar$-linear, then
tensoring with $U_1\boxtimes U_2$ gives a natural isomorphism
\[
 \bigl((M_1\circledast M_2)_{\ell}\bigr)_{\mathrm{loc},A}
 \cong
 \bigl((M_1)_{\ell}\boxtimes(M_2)_{\ell}\bigr)_{\mathrm{loc},A}.
\]
For $M_i=S_i\otimes_{\C}U_i$, where $U_i$ are
finite-dimensional vector spaces with the counit action of
$\calY$, this isomorphism holds without the additional
right-linearity assumption.
\end{exa}

\part{Highest weight generation of standard modules}\label{part:hwg}
\section{Highest weight generation and fixed loci}

We study highest weight generation for the standard modules $\bfV_w$
over the spherical subalgebra $\calY_G^{\mathrm{sph},\Lambda}$ of
\S\ref{i1:sec:DR}, generated by $R_G$, the tautological classes and the
images of $\mathcal H_\Lambda(ke_i)$ for $i\in I$ and $k\geq1$.

For nilpotent $\gamma\in\mathfrak{gl}_w$, let $\bfV_\gamma^{\hbar,G}$ denote
the standard module of \S\ref{subsec:conv_corresp} for the framed tripled
quiver $\widehat Q^{\heartsuit}$ with potential
\[
\mathsf{W}^\heartsuit_{w,\gamma}(x,\epsilon)=\tr\bigl(\epsilon([x,x^*]+ij)\bigr)+\langle\mu_w,\gamma\rangle
\]
and $G\subseteq C_\gamma$, as in Example~\ref{ex:QuiverVar}.
We use $v_\emptyset$ and highest weight generation as in
Definitions~\ref{def:hw-vector} and~\ref{def:hw-generation}.

\begin{thm}\label{thm:hwg}
Let $Q$ be a finite loopless quiver. For every $w\in\N^I$,
every nilpotent $\gamma\in\mathfrak{gl}_w$ and every connected
closed subgroup $G\subseteq C_\gamma$, we have
\[
 \bfV_\gamma^{\hbar,G}=\calY_G^{\mathrm{sph},\Lambda}v_\emptyset.
\]
Each weight space is finite free over $R_G$.
\end{thm}
\begin{proof}
Lemma~\ref{lem:standard-module-dimred} identifies the weight spaces
with those of $\bfH_\gamma^G$ up to a shift and takes the vacuum to
$v_\emptyset^\gamma$. By Proposition~\ref{i1:thm:G2}, the spherical
operators correspond under this identification. The result follows
from Theorem~\ref{thmintro:C}, proved in Appendix~\ref{app:hwg}.
\end{proof}

The key step in the proof of Theorem~\ref{thmintro:C} is to prove
the surjectivity of
$\Upsilon_H\colon\bfH_0\to\bfH_\gamma$, or equivalently
\eqref{C3} for every $v$. In \S\ref{subsec:comparison_standard} we
relate its image to the submodule generated by the vacuum
(Corollary~\ref{corimU}) and deduce the equivariant statements
from non-equivariant surjectivity (Theorem~\ref{sec13:cor:actions}).
The map is related to the specialization map of \cite{COZZ2},
whose injectivity is studied there. See also \cite{Cao}.
One difficulty is that purity of the global cohomology need not
imply purity of the vanishing cycle sheaf, even in type $A_1$
(Appendix~\ref{app:purity-example}).

In \S\ref{hwgA:sec:quiver} we give a stronger criterion in terms of
the fixed locus of the contracting action. The following result is
Theorem~\ref{thmintro:D}.

\begin{thm}\label{thm:hwgof3d}
Let $Q$ be of type $A_n$ or $D_n$ ($n\geq4$ in type $D$) and
let $w=Ne_1$, $N\in\N$, where $1$ is an
end vertex of $A_n$ or the vector vertex of $D_n$, respectively.
Orient the edges towards $1$. Then \eqref{C2} holds for every
$v\in\N^I$ and every nilpotent $\gamma\in\mathfrak{gl}_w$.
\end{thm}
\begin{proof}
In type $A_n$, the description in \S\ref{An:sec:end} identifies
$F$ with a partial flag variety and $F^\gamma$ with its subvariety
of $\gamma$-stable flags. Proposition~\ref{prop:stable-Spaltenstein-surj}
gives \eqref{C2}. In type $D_n$, Propositions~\ref{dnV:thm:main}
and~\ref{prop:F=T} give \eqref{C1} on each open and closed piece
$F_{\mathbf v}$, hence on each connected component. Now apply
Proposition~\ref{prp:hwg-implications}.
\end{proof}

\section{Comparison of the two standard modules}\label{subsec:comparison_standard}

In the setting of Example~\ref{ex:QuiverVar}, dimensional reduction identifies
the 3d standard module of the tripled quiver with the 2d standard module
$\mathbf H_\gamma^G$ of the doubled quiver. We study its highest weight
generation and equivariant formality by comparison with $\mathbf H_0^G$
and the non-equivariant module $\mathbf H_\gamma$.
We suppress cohomological shifts and Tate twists throughout this section.

\subsection{Dimensional reduction of standard modules}
\label{sec13:subsec:dimred}
Notations and setup as  in \S\ref{subsec:assumptions}. 

Let
\[
\widetilde L(v,w)=p_\epsilon^{-1}\bigl(L(v,w)\bigr)
\subset \calM^{\rm open}(v,w).
\]
The support $\widetilde L(v,w)$ imposes nilpotence on the doubled representation and
allows arbitrary extra loops. With $G$ and $\gamma$ fixed, write
\[
\begin{split}
\bfV_\gamma^{\hbar,G}(v)&=
H_{c,G}^*\bigl(\calM^{\rm open}(v,w),\varphi_{\mathsf{W}^\heartsuit_{w,\gamma}}\bigr)^\vee_{\widetilde L(v,w)},\\
\mathbf H_\gamma^G(v)&=
H_{c,G}^*\bigl(M(v,w),\varphi_{f_\gamma}\bigr)
^\vee_{L(v,w)}.
\end{split}
\]

In the equal-spin case of Example~\ref{ex:QuiverVar}, with
$w=\ell\lambda$ and $\mathsf{f}_w=\mathsf{f}(\ell,\lambda)$, we write
\[
\bfV^\hbar(v,\ell,\lambda)\seq\bfV_{\ell\lambda}(v),\qquad
\bfV^\hbar(\ell,\lambda)\seq\bigoplus_{v\in\N^I}\bfV^\hbar(v,\ell,\lambda),
\]
and similarly for the costandard module $\check{\bfV}^\hbar(\ell,\lambda)$. In both cases we write $v_\lambda\seq v_{\lambda,\ell}=v_\emptyset$, suppressing $\ell$.

Note that the tripled nilpotent support of \S\ref{subsec:costd} gives the same module, as the proof below shows.

\begin{lemma}\label{lem:standard-module-dimred}
Up to shift, there is a canonical isomorphism
\begin{equation}\label{sec13:eq:DR}
\begin{split}
\mathrm{DR}_v\colon
\bfV_\gamma^{\hbar,G}(v)
\xrightarrow{\ \sim\ }
\mathbf H_\gamma^G(v).
\end{split}
\end{equation}
\end{lemma}
\begin{proof}
This follows from the deformed dimensional reduction, see \cite[Theorem 1.3]{DP}. We now briefly recall. 
Let
\[
j_0\colon M(v,w)\inj M(\bar Q^{\heartsuit}),
\qquad
j\colon p_\epsilon^{-1}\bigl(M(v,w)\bigr)
\inj \calM^{\rm open}(v,w)
\]
be the natural closed embeddings. They form a Cartesian square with
the two bundle projections.

On the image of $j$, the function $\mathsf{W}^\heartsuit_{w,\gamma}$ is the pullback of
$f_\gamma|_{M(v,w)}$. The unit $\id\to j_*j^*$, base change
for vanishing cycles, and smooth pullback give
\begin{equation}\label{eq:standard-module-sheaf-dimred}
(p_\epsilon)_!\varphi_{\mathsf{W}^\heartsuit_{w,\gamma}}\Q_{\calM^{\rm open}(v,w)}
\xrightarrow{\sim}
j_{0,*}\varphi_{f_\gamma}\Q_{M(v,w)}.
\end{equation}
Indeed, $\mu$ is transverse on the stable locus. In normal coordinates
$u=\mu$, translating the extra loops puts the potential in the form
$f_\gamma(y,0)+\langle u,\epsilon'\rangle$. Thom--Sebastiani gives the
isomorphism with the fixed quadratic normalization.

Let $k_0\colon L(v,w)
\inj M(\bar Q^{\heartsuit})$ and
$k\colon\widetilde L(v,w)\inj \calM^{\rm open}(v,w)$ be the inclusions.
Since $\widetilde L(v,w)$ is the inverse image of $L(v,w)$,
base change for $(p_\epsilon)_!$ gives
\[
(p_\epsilon)_!k_*k^*\varphi_{\mathsf{W}^\heartsuit_{w,\gamma}}\Q
\cong k_{0,*}k_0^*j_{0,*}\varphi_{f_\gamma}\Q.
\]
Taking compactly supported cohomology and dualizing gives the inverse
of $\mathrm{DR}_v$ in \eqref{sec13:eq:DR}. The construction is $G$-equivariant.

At a critical point of
$\mathsf{W}^\heartsuit_{w,\gamma}$ the extra loops commute with the doubled arrows and
satisfy
$\epsilon i=-i\gamma$ and $j\epsilon=-\gamma j$. If $\gamma^N=0$,
the image of $\epsilon^N$ is a subrepresentation contained in
$\ker j$, so stability gives $\epsilon^N=0$. Moreover, the
$\epsilon$-span of a doubled subrepresentation in $\ker j$ is a tripled
subrepresentation in $\ker j$. Thus every tripled-stable critical point
is doubled-stable. Since the nilpotent loops commute with the doubled
arrows there, the tripled nilpotent support $\calL^{\rm tri}(v,w)$ and $\widetilde L(v,w)$ agree
on $\Crit(\mathsf{W}^\heartsuit_{w,\gamma})$. They therefore give the same critical cohomology.
\end{proof}

\begin{lemma}\label{lem:dimred-pairing}
The dimensional-reduction isomorphisms for $\pm \mathsf{W}^\heartsuit_{w,\gamma}$, with and
without supports, identify the pairing~\eqref{eq:Can2} for
$\calM^{\rm open}(v,w)$ with that for
$M(v,w)$, up to a nonzero rational constant depending
only on $r=\dim\mathfrak g_v$.
\end{lemma}
\begin{proof}
In the preceding normal coordinates, $\mathsf{W}^\heartsuit_{w,\gamma}=g(y)+q$ with
$q=\sum_a u_a\epsilon'_a$.
The Thom--Sebastiani pairing for $\pm \mathsf{W}^\heartsuit_{w,\gamma}$ is the product of the
pairing for $\pm g$ with that for $\pm q$.
The latter pairs two rank-one vanishing-cycle spaces of a
nondegenerate quadratic form. It is nonzero, by
Proposition~\ref{lem:contracting-duality}, and depends only on $r$ after
the normalization in the preceding proof has been fixed.
The Thom--Sebastiani isomorphism is compatible with the diagonal
pullback defining~\eqref{eq:Can2}. The critical part of $\widetilde L(v,w)$ is
identified with $\Crit(f_\gamma)\cap
L(v,w)$, which is proper. Thus the
pushforward defining the pairing is taken on a proper support and
gives the assertion. The same local construction applies to the
factor without supports.
\end{proof}

\subsection{The maps $\Upsilon$ and $\Upsilon_H$}\label{ub:sec:B}

Fix $\bar v\in\N^I$ and consider $v\le\bar v$.
Let $M_0=M_0(\Pi_Q^{\heartsuit},\bar v)$, so that all the
projective morphisms $\pi_v$ have a common target. The
function $f_\gamma=\bar f_\gamma\circ\pi_v$ descends to a function $\bar f_\gamma$ on $M_0$.
Let $\Q_0$ be the skyscraper sheaf at the origin, and let
\[
\mathcal G_v=
\pi_{v,*}\Q_{M(\Pi_Q^{\heartsuit},v)},
\qquad \varphi=\varphi_{\bar f_\gamma}.
\]
In particular, $\mathcal G_0=\Q_0$.
We work in $D_c^b(M_0)$ and its equivariant version $D_G^b(M_0)$
\cite{BL}. The bound $\bar v$ makes the sums finite. The assertions are
independent of this bound.

Define
\[
\begin{aligned}
&\mathcal A_0=\bigoplus_{v,v'}
\Ext^\bullet(\mathcal G_v,\mathcal G_{v'}), \,\ 
\mathcal A_\gamma=\bigoplus_{v,v'}
\Ext^\bullet(\varphi\mathcal G_v,\varphi\mathcal G_{v'}),\\
&\mathbf H_0=\bigoplus_v
\Ext^\bullet(\mathcal G_v,\Q_0),\,\ 
\mathbf H_\gamma=\bigoplus_v
\Ext^\bullet(\varphi\mathcal G_v,\Q_0).
\end{aligned}
\]
Use a superscript $G$ for equivariant groups and $(v,v')$ for the corresponding
summand. The actions of $\mathcal A_0$ on $\mathbf H_0$ and of
$\mathcal A_\gamma$ on $\mathbf H_\gamma$ are by precomposition and are
denoted by $\rho_0$ and $\rho_\gamma$, respectively. For composable morphisms,
$e\star e'=e'\circ e$ and $e\star y=y\circ e$. All other products are zero.
Applying the functor $\varphi$ defines a unital algebra homomorphism
\[
\Upsilon\colon\mathcal A_0\longrightarrow\mathcal A_\gamma,
\qquad e\longmapsto\varphi(e).
\]
The same notation is used for its equivariant version.

By proper base change and the convolution--$\Ext$ identification of
Proposition~\ref{prop:conv=ext},
\[
\begin{aligned}
\mathbf H_0^G(v)&\cong H_G^{\BM}\bigl(L(v,w)\bigr),\\
\mathbf H_\gamma^G(v)&\cong\Ext_G^\bullet(\varphi\mathcal G_v,\Q_0).
\end{aligned}
\]
These identifications agree with \S\ref{sec13:subsec:dimred}.
We also write $\rho_\gamma^G$ for the equivariant action.

Let $\Sigma_0=\bar f_\gamma^{-1}(0)$ with inclusion $i_{\Sigma_0}$.
Recall the canonical map
$
\operatorname{can}\colon\varphi\to i_{\Sigma_0,*}i_{\Sigma_0}^*
$
from~\eqref{eqn:Milnor}. On a complex supported on $\Sigma_0$ it is
an isomorphism. In particular,
$\operatorname{can}_{\Q_0}\colon\varphi\Q_0\xrightarrow{\sim}\Q_0$.
For $y\colon\mathcal G_v\to\Q_0[n]$ in $\mathbf H_0(v)$, define
\begin{equation}\label{ub:eq:UpsH}
\Upsilon_H(y)=\operatorname{can}_{\Q_0}[n]\circ\varphi(y)\colon \varphi\mathcal G_v\to\Q_0[n].
\end{equation}
This gives a map $\Upsilon_H\colon\mathbf H_0\to\mathbf H_\gamma$,
and similarly $\Upsilon_H^G\colon\mathbf H_0^G\to\mathbf H_\gamma^G$.

Equivalently, $\Upsilon_H(v)$ is dual to
\[
H^*\bigl(L(v,w),
i_L^*\varphi_{f_\gamma}\Q\bigr)
\longrightarrow
H^*\bigl(L(v,w),\Q\bigr).
\]

Let $
v_\emptyset=\id_{\Q_0}\in\mathbf H_0(0),
v_\emptyset^\gamma=\operatorname{can}_{\Q_0}\in\mathbf H_\gamma(0).
$
\begin{proposition}\label{ub:prop:B}
The following diagram commutes and $\Upsilon_H(v_\emptyset)=v_\emptyset^\gamma$.  \[
\xymatrix{
\mathcal A_0\otimes \mathbf H_0\ar[r]^{\rho_0}  \ar[d]_{\Upsilon\otimes \Upsilon_{H} }& \mathbf H_0 \ar[d]_{\Upsilon_H}\\
\mathcal A_{\gamma} \otimes \mathbf H_\gamma \ar[r]^{\rho_{\gamma}}   & \mathbf H_\gamma \\
}
\]
The same statements hold equivariantly. In particular,
$\Upsilon_H$ is an $\mathcal A_0$-module map when $\mathbf H_\gamma$
is regarded as an $\mathcal A_0$-module through $\Upsilon$.
\end{proposition}
\begin{proof}
For composable $e\in\mathcal A_0$ and $y\in\mathbf H_0$, functoriality gives
\[
\Upsilon_H(e\star y)
=\operatorname{can}_{\Q_0}\circ\varphi(y\circ e)
=\bigl(\operatorname{can}_{\Q_0}\circ\varphi(y)\bigr)\circ\varphi(e)
=\Upsilon(e)\star\Upsilon_H(y).
\]
For noncomposable summands both sides are zero. Taking
$y=\id_{\Q_0}$ proves the assertion about the highest-weight vector.
All morphisms used in the construction are equivariant, so the same
proof applies in $D_G^b(M_0)$.
\end{proof}

\subsection{Compatibility of the two algebra actions}\label{i1:sec:DR}
Fix $i\in I$, $k\geq1$, and $v=v'+ke_i$ with $v'\in\N^I$.
All sums over arrows count parallel arrows separately. Since $Q$
is loopless, every doubled arrow acts by zero on a quotient of
dimension $ke_i$.

\textbf{The COHA action on 3d standard modules.}
Let $\mathfrak M^\Lambda$ be the substack of unframed tripled representations whose doubled
representation is nilpotent, with no nilpotence condition on the extra
loops. Denote the corresponding COHA by $\mathcal H_\Lambda$. 
Write $\omega^+_\Lambda$ for the action of $\mathcal H_\Lambda$ on $\bfV_\gamma^{\hbar,G}$
by the pullback and pushforward of \S\ref{subsec:costd}. Its composition
with extension of supports from nilpotent to arbitrary extra loops is $\omega^+$.

Since $Q$ is loopless, the unframed potential in dimension $ke_i$ is zero. Thus
\[
\mathcal H_\Lambda(ke_i)
=H_{\GL_k\times G}^{\BM}(\mathfrak{gl}_k)
\cong \Lambda_k\otimes R_G, 
\]
where $\Lambda_k=\Q[e_1,\ldots,e_k]$ is the ring of symmetric polynomials
in $k$ variables and $R_G=H_G^*(\pt)$. The action is
\[
\omega^+_\Lambda\colon\mathcal H_\Lambda(ke_i)\otimes\bfV_\gamma^{\hbar,G}(v')
\longrightarrow\bfV_\gamma^{\hbar,G}(v),\qquad (\eta,m)\longmapsto\eta\cdot m.
\]
Together with $R_G$ and the tautological classes, these operators generate
$\mathcal Y_G^{\mathrm{sph},\Lambda}$.

Let $\mathcal P^D$ parametrize pairs $x' \subset x$ of stable doubled
framed representations of dimensions $(v',w)$ and $(v,w)$, with the identity
on the framing. Let $\mathcal S=\mathcal V_i/\mathcal V'_i$ be the quotient
bundle on $\mathcal P^D$, let $\mathfrak p$ be the bundle of extra-loop
endomorphisms preserving $V'$, and set
$\mathcal P^T=\Tot\mathfrak p$. There are correspondences
\[
\xymatrix{
\calM^{\rm open}(v',w)\ar[d]& \mathcal P^T \ar[l]_{\widetilde p} \ar[r]^{\widetilde q} \ar[d]& \calM^{\rm open}(v,w) \ar[d]\\
M(\bar Q^{\heartsuit},v') & \mathcal P^D \ar[l]_{p} \ar[r]^{q} & M(\bar Q^{\heartsuit},v)
}
\]
Here $p(x'\subset x)=x'$, $q(x'\subset x)=x$,
$\widetilde p(x'\subset x,\epsilon)=(x',\epsilon|_{V'})$, and
$\widetilde q(x'\subset x,\epsilon)=(x,\epsilon)$.
The Hall action is given by
\begin{equation}\label{i1:eq:omega}
\eta \cdot m
=\widetilde q_*\bigl(\eta(\mathcal S)\cap\widetilde p^*m\bigr).
\end{equation}

\textbf{Dimensional reduction.}

Let $B$ be smooth, let $E\to B$ have rank $r$,
and let $s\in\Gamma(B,E^\vee)$ be an equivariant cosection. Write
$Z=Z(s)$, $\iota\colon Z\inj B$, and
$h(e)=\langle e,s\rangle$ on $\Tot E$. Dimensional reduction gives
an isomorphism
\[
D_s\colon (\pi_E)_!\varphi_h\Q_{\Tot E}
\xrightarrow{\sim}\iota_*\Q_Z[-2r].
\]
Restriction to the zero section of $E$ induces
$\beta_s\colon(\pi_E)_!\varphi_h\Q_{\Tot E}\to\Q_B$.
Define
\begin{equation}\label{sec13:eq:cs}
c(s)=\beta_sD_s^{-1}\in
\Hom\bigl(\iota_*\Q_Z[-2r],\Q_B\bigr)=H^{2r}_{G,Z}(B).
\end{equation}
Dimensional reduction gives the following properties of $c(s)$.
\begin{lemma}\label{sec13:lem:linear-calculation}
\begin{enumerate}
\item
For a smooth equivariant morphism $u\colon B'\to B$,
$c(u^*s)=u^*c(s)$ in $H^{2r}_{G,u^{-1}(Z)}(B')$.

\item 
Let $F\subset E$ be an equivariant subbundle on which $s$ vanishes.
Set $N=E/F$, and let $s_N$ be the induced cosection of $N$, so that
$Z(s_N)=Z$. Under the Thom isomorphism for $F$ and dimensional reduction
for $E$, the critical pushforward along $\Tot F\inj\Tot E$ is
\[
H_k^{\BM,G}(B)\longrightarrow H_{k-2\operatorname{rk}N}^{\BM,G}(Z),\qquad
\alpha\longmapsto c(s_N)\cap\alpha.
\]
\item If $Z$ has pure codimension $r$, then $c(s)\cap[B]$ is a linear
combination of its component classes. Each generically transverse component
has coefficient $\epsilon_r$.
If all components are generically transverse, $c(s)\cap[B]=\epsilon_r[Z_{\mathrm{red}}]$,
with $\epsilon_r\in\Q^\times$ fixed by the quadratic normalization.
\end{enumerate}
\end{lemma}
\textbf{The Hecke action on the 2d standard module.}
Consider the correspondence
\[
\xymatrix{
M(\bar Q^{\heartsuit},v') & \mathcal P^D \ar[l]_{p} \ar[r]^{q} & M(\bar Q^{\heartsuit},v)\\
& Z'\ar@{^{(}->}[u] \ar[ld]_{p} &\\
M(\Pi_Q^{\heartsuit},v') \ar@{^{(}->}[uu] & \mathfrak P_{i,k}(v) \ar[l] \ar[r] \ar@{^{(}->}[u]&M(\Pi_Q^{\heartsuit},v)\ar@{^{(}->}[uu]
}
\]
Here $Z'=p^{-1}\bigl(M(\Pi_Q^{\heartsuit},v')\bigr)$ is cut out by $\mu(x')=0$.
On $Z'$, the zero scheme of $\bar s\colon\mathcal S\to\mathcal V'_i$
is Nakajima's Hecke correspondence
\[
Z(\bar s)=\mathfrak P_{i,k}(v)
=\{(x,x')\mid x'\subset x,\ \mu(x)=\mu(x')=0\}
\subseteq Z(v,v'),
\]
where $Z(v,v')=M(\Pi_Q^{\heartsuit},v)\times_{M_0}M(\Pi_Q^{\heartsuit},v')$.
Choose a splitting $V_i=V'_i\oplus S$, where $S=V_i/V'_i$.
The quotient has no doubled arrows, so on $\mathcal P^D$
\[
\mu_i(x)=
\begin{pmatrix}
\mu_i(x') & b\\
0&0
\end{pmatrix},
\qquad \mu_j(x)=\mu_j(x')\quad(j\neq i),
\]
where $b\colon S\to V'_i$. On $Z'$, this block is independent of the splitting
and equals $\bar s$.

The transverse equations $\mu(x')=0$ give the fundamental class $[Z']$.
The remaining equation $\bar s=0$ gives the localized cycle $c(\bar s)\cap[Z']$.

For $\eta\in\Lambda_k\otimes R_G$, let $\eta(\mathcal S)$ be obtained
by substituting the $a$th Chern class $c_a(\mathcal S)$ for $e_a$.
Its cap product with the localized cycle, pushed forward to $Z(v,v')$,
defines the Nakajima Hecke operator
\begin{equation}\label{sec13:eq:hecke-class}
e(\eta)=(q,p)_*\bigl(\eta(\mathcal S)\cap(c(\bar s)\cap[Z'])\bigr)
\in H_G^{\BM}\bigl(Z(v,v')\bigr)\subseteq\mathcal A_0^G.
\end{equation}

\begin{prop}\label{i1:thm:G2}
For $v=v'+ke_i$, the following diagram commutes up to a nonzero rational scalar.
\[
\xymatrix{
\mathcal H_\Lambda(ke_i)\otimes\bfV_\gamma^{\hbar,G}(v')\ar[r]^{\omega^+_\Lambda}
 \ar[d]_{(\Upsilon\circ e)\otimes\mathrm{DR}_{v'}}&
\bfV_\gamma^{\hbar,G}(v)\ar[d]^{\mathrm{DR}_v}\\
\mathcal A_\gamma^G(v,v')\otimes\mathbf H_\gamma^G(v')\ar[r]^{\rho_\gamma^G}&
\mathbf H_\gamma^G(v)
}
\]
Explicitly, for $\eta\in\Lambda_k\otimes R_G$ and $m\in\bfV_\gamma^{\hbar,G}(v')$,
\begin{equation}\label{sec13:eq:main-comparison}
\begin{split}
\mathrm{DR}_v
\bigl(\eta \cdot m\bigr)
={}&a_{i,k,v}\,\rho_\gamma^G\!\left(\Upsilon\bigl(e(\eta)\bigr)\right)
\mathrm{DR}_{v'}(m),
\end{split}
\end{equation}
where $a_{i,k,v}\in\Q^\times$ is independent of $\eta$ and $m$.
\end{prop}

\begin{proof}
Let $K_\eta$ be the critical pushforward of
$\eta(\mathcal S)\cap[\mathcal P^T]$ along
$(\widetilde q,\widetilde p)$ for the difference potential
$\mathsf{W}^\heartsuit_{w,\gamma}\boxplus(-\mathsf{W}^\heartsuit_{w,\gamma})$. By \eqref{i1:eq:omega},
\[
\eta\cdot m
=\widetilde q_*\bigl(\eta(\mathcal S)\cap\widetilde p^*m\bigr)
=K_\eta\star m.
\]
Write $\mathrm{DR}_{v,v'}$ for reduction on
$\calM^{\rm open}(v,w)\times \calM^{\rm open}(v',w)$,
and $\doteq$ for equality up to a nonzero scalar depending only on $i,k,v$.

Over $\mathcal P^D$, the product loop bundle is
\[
E=q^*\mathfrak g_v\oplus p^*\mathfrak g_{v'},
\qquad
\mathfrak p\inj E,\quad
\epsilon\longmapsto(\epsilon,\epsilon|_{V'}).
\]
Let $j\colon\mathcal P^T=\Tot\mathfrak p\inj\Tot E$ be the inclusion.
For $x'\subset x$, the framing gives $f_\gamma(x)=f_\gamma(x')$.
Since $\mu(x)$ restricts to $\mu(x')$ on $V'$ and induces zero on $V/V'$,
$\tr(\epsilon\mu(x))=\tr(\epsilon|_{V'}\mu(x'))$ for $\epsilon\in\mathfrak p$.
Thus the difference potential vanishes on $\mathcal P^T$, and $(\mu,-\mu')$
induces a cosection $s_N$ of $N=E/\mathfrak p$.
By Lemma~\ref{sec13:lem:linear-calculation},
\[
\mathrm{DR}\!\left(
  j_*\bigl(\eta(\mathcal S)\cap[\mathcal P^T]\bigr)
\right)
=
c(s_N)\cap\bigl(\eta(\mathcal S)\cap[\mathcal P^D]\bigr)
\quad\text{in } H_G^{\BM}\bigl(\mathfrak P_{i,k}(v)\bigr).
\]
Here $Z(s_N)=\mathfrak P_{i,k}(v)$. Splitting off the transverse equations
$\mu(x')=0$ as a quadratic factor, as in Lemma~\ref{lem:standard-module-dimred}, gives
\[
c(s_N)\cap[\mathcal P^D]\doteq c(\bar s)\cap[Z'].
\]
After capping with $\eta(\mathcal S)$, the pushforward of the
right-hand side to $Z(v,v')$ is precisely $e(\eta)$
by \eqref{sec13:eq:hecke-class}. Under the convolution--$\Ext$
identification, $e(\eta)$ is a morphism from $\mathcal G_v$
to $\mathcal G_{v'}$. Proper base change for vanishing cycles identifies its critical
kernel with the morphism obtained by applying $\varphi_{\bar f_\gamma}$,
as in Corollary~\ref{cor:conv_crit}. Hence
$
\mathrm{DR}_{v,v'}(K_\eta)
\doteq \varphi_{\bar f_\gamma}\bigl(e(\eta)\bigr)
=\Upsilon\bigl(e(\eta)\bigr).
$
Reduction commutes with smooth pullback and proper pushforward, and
Lemma~\ref{lem:dimred-pairing} compares the contraction of the $v'$-factor. Thus
\[
\begin{aligned}
\mathrm{DR}_v(\eta\cdot m)
 &=\mathrm{DR}_v(K_\eta\star m)\\
 &\doteq \mathrm{DR}_{v,v'}(K_\eta)\star\mathrm{DR}_{v'}(m)\\
 &\doteq \rho_\gamma^G\!\left(\Upsilon\bigl(e(\eta)\bigr)\right)
          \mathrm{DR}_{v'}(m).
\end{aligned}
\]
The product of the quadratic normalization constants gives $a_{i,k,v}$ in
\eqref{sec13:eq:main-comparison}.
\end{proof}
\subsection{Highest weight generation}
As a consequence of Proposition \ref{i1:thm:G2}, we have 
\begin{cor}\label{corimU}
\begin{enumerate}
\item The equality $\operatorname{im}\Upsilon_H
=\rho_\gamma\!\left(\Upsilon(\mathcal A_0^{\mathrm{sph}})\right)v_\emptyset^\gamma=\mathcal Y^{\mathrm{sph},\Lambda}
v_\emptyset^\gamma$ holds. 
In other words, 
$$
 \text{
$\Upsilon_H$ is surjective if and only if $\mathbf H_\gamma=\bigl(\mathcal Y^{\mathrm{sph},\Lambda}\bigr)
v_\emptyset^\gamma$}. $$
\item The  identity in (1) holds with $G$ equivariance.
In other words, 
$$
 \text{
$\Upsilon_H^G$ is surjective if and only if $\mathbf H^{G}_\gamma=\bigl(\mathcal Y_G^{\mathrm{sph},\Lambda}\bigr)
v_\emptyset^\gamma$}. $$
\end{enumerate}
\end{cor}

\begin{proof}
The cohomological form of the Hecke induction in the proof of
\cite[Proposition~12.3.2]{Nak99} gives
$\mathbf H_0=\rho_0(\mathcal A_0^{\mathrm{sph}})v_\emptyset$, where
$\mathcal A_0^{\mathrm{sph}}$ is generated by the ordinary Hecke operators
$e(\eta)$ and the tautological classes. By Proposition \ref{ub:prop:B}, we have 
\[
\Upsilon_H\bigl(\rho_0(e)m\bigr)
=\rho_\gamma\bigl(\Upsilon(e)\bigr)\Upsilon_H(m),
\qquad
\Upsilon_H(v_\emptyset)=v_\emptyset^\gamma.
\] for any $e\in \calA_0$, and any $m\in \mathbf H_{0}$. 
Therefore, $\operatorname{im}\Upsilon_H=\rho_\gamma\!\left(\Upsilon(\mathcal A_0^{\mathrm{sph}})\right) v_\emptyset^\gamma$. 

Proposition \ref{i1:thm:G2}  identifies the operators
\(\rho_\gamma(\Upsilon(e(\eta)))\) with the operators coming from
\(\mathcal H_\Lambda(ke_i)\). Therefore, we have the identity
${
\operatorname{im}\Upsilon_H
=
\mathcal Y^{\mathrm{sph},\Lambda}v_\emptyset^\gamma.
}
$

The proof of (2) is similar. 
\end{proof}

\begin{thm}\label{sec13:cor:actions}\label{cor:hwg-formal}
Suppose that $\Upsilon_H$ is surjective.
\begin{enumerate}
\item For every $v$, $\mathbf H_\gamma^G(v)$ is equivariantly formal.
In particular, it is free over $R_G$, and forgetting equivariance induces
$\mathbf H_\gamma^G(v)\otimes_{R_G}\Q\xrightarrow{\sim}\mathbf H_\gamma(v)$.
\item $\mathbf H_\gamma^G=\mathcal Y_G^{\mathrm{sph},\Lambda}v_\emptyset^\gamma$.
\end{enumerate}
\end{thm}
\begin{proof}
For each dimension vector $v$, consider the commutative square
\[
\xymatrix@C=4em{
\mathbf H_0^G(v)
  \ar[r]^{\Upsilon_H^G}\ar[d]_{q_0}
&\mathbf H_\gamma^G(v)\ar[d]^{q_\gamma}\\
\mathbf H_0(v)\ar[r]^{\Upsilon_H}
&\mathbf H_\gamma(v)
}
\]
where $q_0$ and $q_\gamma$ forget equivariance. The ordinary module is
even by \cite[\S7]{Nak99}, so $q_0$ is surjective. Since $\Upsilon_H$ is
surjective, the square gives surjectivity of $q_\gamma$.

For~(1), apply the edge-map criterion of Theorem~\ref{thm:GKM-formal}
to the equivariant complex computing
the standard module on the proper variety
$L(v,w)$.
Surjectivity of $q_\gamma$ implies degeneration of its Borel
spectral sequence, freeness over $R_G$, and the specialization
isomorphism in~(1). For a general connected $G$, apply the torus
criterion to a maximal torus $T$ of a Levi subgroup. The forgetful
map for $T$ is surjective because $q_\gamma$ factors through it.
The change-of-groups isomorphism and faithful flatness of
$R_T$ over $R_G$ give the same conclusions for $G$.

For~(2), write $R_G^+=H_G^{>0}(\pt)$ and
$C(v)=\operatorname{coker}\Upsilon_H^G(v)$.
By~(1) and equivariant formality of the ordinary module, specialization
of $\Upsilon_H^G$ is precisely $\Upsilon_H$. Right exactness of
tensor product therefore gives
\[
C(v)/R_G^+C(v)
\cong\operatorname{coker}\Upsilon_H(v)=0.
\]
The module $C(v)$ is a finitely generated graded quotient of
the free module $\mathbf H_\gamma^G(v)$.
The graded Nakayama lemma gives $C(v)=0$.
Thus $\Upsilon_H^G$ is surjective in each dimension vector, and
Corollary~\ref{corimU} gives~(2).
\end{proof}

\section{Conditions for highest weight generation}\label{hwgA:sec:quiver}
On the doubled quiver, write $M=M(v,w)=M(\Pi_Q^{\heartsuit},v)$ and
$L=L(v,w)=M^{\mathrm{nil}}(\Pi_Q^{\heartsuit},v)=\pi_v^{-1}(0)$.
Assume $M\neq\emptyset$. For $h$ in the acyclic orientation $\Omega$,
write $h^*$ for its reverse. Let $\C^\times_{\rm ctr}$ act on $M$ by
\begin{equation}\label{hwgA:eq:action}
t\cdot(x_h,x_{h^*},i,j)=(x_h,\,t\,x_{h^*},\,i,\,t\,j)\qquad(h\in\Omega). 
\end{equation}
This action commutes with $\GL_w$
and contracts $M_0(v,w)$ to $0$. The function $f_\gamma=\langle\mu_w,\gamma\rangle$
has weight one and factors through the proper equivariant map $\pi_v$.
The results of \S\ref{hwgA:sec:classes} therefore apply. Set
\begin{equation}\label{eq:Fgamma}
d\seq \tfrac12\dim M,\quad F\seq M^{\C^\times_{\rm ctr}},\quad F^\gamma\seq F\cap\Crit(f_\gamma),\quad
L^\gamma\seq L\cap\Crit(f_\gamma),\quad M^{(c)}\seq f_\gamma^{-1}(c).
\end{equation}

\begin{lemma}\label{hwgr:lem:critNak}
$\Crit(f_\gamma)=M^{\exp(\C\gamma)}$. In particular,
$F^\gamma=F^{\exp(\C\gamma)}$ and $L^\gamma=L^{\exp(\C\gamma)}$.
\end{lemma}
\begin{proof}
Since $f_\gamma$ is the Hamiltonian for $\gamma$, its differential vanishes
precisely where the vector field of $\gamma$ vanishes, namely on
$M^{\exp(\C\gamma)}$.
\end{proof}
The fixed-point description of \cite[\S4.1]{Nak99} gives
$F=\bigsqcup_{\mathbf v}F_{\mathbf v}$, where the open and closed pieces
are indexed by the dimensions $\mathbf v=(v_k[e])$ of the graded spaces
$V_k=\bigoplus_{e\geq1}V_k[e]$. On $F_{\mathbf v}$ the maps $x_h$ preserve
degree, the $x_{h^*}$ lower it by one, $i=0$, and $j$ vanishes outside
degree one. Write $\GL_{\mathbf v}=\prod_{k,e}\GL(V_k[e])$ for the graded
change-of-basis group.
The non-equivariant standard module $\mathbf H_\gamma(v)=H_c^*(M,\varphi_{f_\gamma})^\vee_L$
is \emph{even} if $H^k(L,i_L^*\varphi_{f_\gamma}\Q_M)=0$ for odd $k$. Write
\[
\chi(\mathbf H_\gamma(v))=\sum_k(-1)^k\dim H^k(L,i_L^*\varphi_{f_\gamma}\Q_M).
\]
Since $L$ is proper, the map $\Upsilon_H(v)\colon\mathbf H_0(v)\to\mathbf H_\gamma(v)$
of \eqref{ub:eq:UpsH} is dual to
\[
c\colon H^k(L,i_L^*\varphi_{f_\gamma}\Q_M)\longrightarrow H^k(L)\cong H^k(M)
\]
from Proposition~\ref{hwgA:prop:rel}(2). For each connected component
$F_\alpha$ of $F$, write $F_\alpha^\gamma=F_\alpha\cap F^\gamma$. Consider
\begin{align}
& F_\alpha^\gamma \text{ and } F_\alpha\setminus F_\alpha^\gamma
  \text{ are even for every }\alpha. \label{C1}\tag{C1}\\
& H^*(F_\alpha;\Q)\longrightarrow H^*(F_\alpha^\gamma;\Q)
  \text{ is surjective for every }\alpha. \label{C2}\tag{C2}\\
& \Upsilon_H(v)\colon\mathbf H_0(v)\longrightarrow\mathbf H_\gamma(v)
  \text{ is surjective}. \label{C3}\tag{C3}
\end{align}
\begin{prp}\label{prp:hwg-implications}
$\eqref{C1}\Rightarrow\eqref{C2}\Rightarrow\eqref{C3}$.
\end{prp}
\begin{proof}
Apply Lemma~\ref{hwgB:lem:parity} to the closed subset $F_\alpha^\gamma$
of the projective variety $F_\alpha$ to obtain $\eqref{C1}\Rightarrow\eqref{C2}$.
Under \eqref{C2}, Lemma~\ref{hwgA:cor:filtration} gives injectivity of
$c$ in every degree. Dualizing gives \eqref{C3}.
\end{proof} 
By the Kirwan surjectivity theorem of McGerty and Nevins
\cite[Theorem~1.2]{MN18}, the cohomology of $M(v,w)$ is
generated by the Chern classes of the tautological bundles.
In particular, $H^*(M(v,w))$ is concentrated in even degrees.
Since $H^*(L)\cong H^*(M)$, it follows that $\mathbf H_0(v)$
is even. Hence \eqref{C3} implies that $\mathbf H_\gamma(v)$
is even.

\begin{cor}\label{cor:hwg-kirwan}
Under the hypotheses of Theorem~\ref{thmintro:C}, for every $v\in\N^I$
both the Kirwan map and the restriction map
\[
 H^*_{\GL_v\times K}(\pt)\xrightarrow{\ \kappa_K\ }H_K^*(M)
 \xrightarrow{\ r_K\ }H_K^*(M^{(1)})
\]
are surjective. The weight space $\bfH_\gamma^K(v)$ is equivariantly
formal and finite free over $R_K$, with
\[
 \bfH_\gamma^K(v)\otimes_{R_K}\Q\xrightarrow{\sim}\bfH_\gamma(v),
 \qquad
 \rank_{R_K}\bfH_\gamma^K(v)=\dim\bfH_\gamma(v)=\chi(L^\gamma).
\]
\end{cor}
\begin{proof}
The assertions are immediate if $M=\emptyset$.
Theorem~\ref{thmintro:C} for $K=\{1\}$ and Corollary~\ref{corimU}(1)
give \eqref{C3}. Thus $c$ is injective in every degree, so $r$ is
surjective by \eqref{hwgA:eq:les}. The tautological Chern classes
therefore generate both $H^*(M)$ and $H^*(M^{(1)})$. By Leray--Hirsch
their equivariant lifts generate over $R_K$, proving both surjections.
The remaining assertions follow from Theorem~\ref{thmintro:C},
the evenness of $\bfH_\gamma(v)$ proved above and \eqref{eq:BKK-chi}.
\end{proof}

\section{The end vertex of $A_n$}\label{An:sec:end}

In this section, we prove Theorem \ref{thm:hwgof3d} in type $A_n$. 
For $Q=A_n$ with all edges oriented towards the framing vertex $1$,
$F$ is the variety of flags $U_n\subseteq\cdots\subseteq U_1\subseteq W$
with $\dim U_l=v_l$. Under this identification, $F^\gamma$ consists of
the $\gamma$-stable flags.

The following proposition gives \eqref{C2}.

\begin{proposition}\label{prop:stable-Spaltenstein-surj}
Let $\gamma\in\mathfrak{gl}(W)$ be nilpotent and let $\mu=(\mu_1,\ldots,\mu_r)$ be a composition of $w=\dim W$. Let $X_\mu$ be the variety of partial flags $0=V_0\subseteq V_1\subseteq\cdots\subseteq V_r=W$ with $\dim V_i/V_{i-1}=\mu_i$, and let
\[
X^\gamma_\mu\seq \{V_\bullet\in X_\mu\mid \gamma V_i\subseteq V_i\ \text{for}\ 1\leq i\leq r\}
\]
be the variety of $\gamma$-stable flags of type $\mu$. Then the restriction map $j^*\colon H^*(X_\mu;\Q)\to H^*(X^\gamma_\mu;\Q)$ is surjective.
\end{proposition}
\begin{proof}
Choose $V_1,\ldots,V_r$ in this order, with bounds $V_{m-1}$ and $W$ at step $m$.
This is a tower as in \S\ref{dnV:sec:towers}, with $k_m=\mu_1+\cdots+\mu_m$,
$Q_m=W/V_{m-1}$ and $\kappa_m=\mu_m$. Since $V_r=W$, we have
$T_r=X_\mu$ and $T_r^\gamma=X_\mu^\gamma$.

Stratify $T_m^\gamma$ by the partitions $\nu_i=\operatorname{type}(W/V_i)$
for $1\leq i\leq m$, and set $\nu_0=\operatorname{type}(W)$.
For each $i$, the dimensions of the kernels of the powers of the induced
endomorphism of $W/V_i$ are upper semicontinuous and determine $\nu_i$.
Thus the partition is filtrable by Lemma~\ref{hwgB:lem:filtrable}(4).
We show by induction on $m$ that every stratum is even. The base is
$T_0^\gamma=\pt$. On a stratum $\Theta\subseteq T_{m-1}^\gamma$, the bundle
$Q_m$ has constant type $\nu_{m-1}$. Since
$Q_m/(V_m/V_{m-1})=W/V_m$, the stratum over $\Theta$ with prescribed
$\nu_m$ is $S^{\nu_m}(Q_m|_\Theta)$. It is even by
Proposition~\ref{hwgB:prop:S}(1).

For every $\lambda$, the locus $T_{m-1}^\gamma(\lambda)$ is the union
of the strata with $\nu_{m-1}=\lambda$, hence is even by
Lemma~\ref{hwgB:lem:filtrable}(3),(5). Lemma~\ref{dnV:prop:criterion}
now gives the evenness of $X_\mu^\gamma$ and $X_\mu\smallsetminus X_\mu^\gamma$.
As $X_\mu$ is projective, Lemma~\ref{hwgB:lem:parity} gives the surjectivity of $j^*$.
\end{proof}

\begin{rmk}[Proof via the Springer action]
Write $\mathfrak g=\mathfrak{gl}(W)$, let $X=X_{(1,\ldots,1)}$ be the complete flag variety, $p\colon X\to X_\mu$ the projection, $S_w$ the Weyl group of $\GL(W)$ and $S_\mu=S_{\mu_1}\times\cdots\times S_{\mu_r}\subseteq S_w$. As $\gamma$ is nilpotent, $X^\gamma\seq X^\gamma_{(1,\ldots,1)}$ is the Springer fibre of $\gamma$; write $i\colon X^\gamma\inj X$ for the inclusion. Consider the Grothendieck--Springer map and its parabolic analogue
\[
\pi\colon\tilde{\mathfrak g}=\{(x,U_\bullet)\in\mathfrak g\times X\mid xU_i\subseteq U_i\}\to\mathfrak g,\qquad
\pi_\mu\colon\tilde{\mathfrak g}_\mu=\{(x,V_\bullet)\in\mathfrak g\times X_\mu\mid xV_i\subseteq V_i\}\to\mathfrak g,
\]
and the map $\tilde p$ between their sources induced by $p$. The Weyl group
$S_w$ acts on $\pi_*\Q_{\tilde{\mathfrak g}}$. Pullback along $\tilde p$
identifies
\[
\pi_{\mu*}\Q_{\tilde{\mathfrak g}_\mu}\cong
\big(\pi_*\Q_{\tilde{\mathfrak g}}\big)^{S_\mu}
\]
by Borho--MacPherson \cite[Proposition~2.7(a)]{BoMa}, as in \cite[Theorem~4.2]{BrOs}.
On the stalk at $0$ this gives $p^*\colon H^*(X_\mu)\cong H^*(X)^{S_\mu}$.

Both resolutions are vector bundles over their respective flag varieties,
so restriction from global cohomology to the stalk at $0$ is an isomorphism.
Restriction to the stalk at $\gamma$ gives $i^*$ and $j^*$.
The map $i^*$ is $S_w$-equivariant for the Springer action
\cite[Theorem~1.1]{HoSp}. The identification above therefore identifies
$j^*$ with
\[
H^*(X)^{S_\mu}\longrightarrow H^*(X^\gamma)^{S_\mu}.
\]
In type $A$, $i^*$ is surjective by \cite[Corollary~2.5]{BrOs} for
$\mu=(1,\ldots,1)$. Averaging over $S_\mu$ gives surjectivity on
$S_\mu$-invariants and hence surjectivity of $j^*$.
\end{rmk}

\section{The vector vertex of $D_n$}

In this section, we give a proof of Theorem \ref{thm:hwgof3d} in type $D_n$. 

\label{dnV:setup}

\subsection{Identification with a flag variety}
Consider the following Dynkin quiver $Q$ of type $D_n$ ($n \ge 4$) with vertices $1,2, \ldots, n$:
\begin{equation*}
\begin{tikzcd}[row sep=5mm, column sep=8mm]
1 
& 2 \arrow[l, "h_2"'] 
& 3 \arrow[l, "h_3"'] 
& \cdots \arrow[l, "h_4"'] 
& n-2 \arrow[l, "h_{n-2}"'] & n-1 \arrow[l, "h_{n-1}"'] \\
&&&&& n \arrow[ul, shift left, "h_n"]
\end{tikzcd}
\end{equation*}
We are going to discuss the quiver variety $M=M(v,w)$, $F=M^{\C^\times_{\rm ctr}}$ as in \S\ref{hwgA:sec:quiver}, where the framing is at the vertex~$1$: $w=w_1e_1$, $W=W_1$. 

Let $(x,j)$ be a point of $L(v,w)$.
Note that we have $i = 0$ and that $j$ is injective due to the costablity condition.
Define $p(k)=k-1$ for $2\le k<n$ and $p(n)=n-2$.
The point $(x,j)$ consists of linear maps $x_{h_k}\colon V_k \to V_{p(k)}$, $x_{h_k^*}\colon V_{p(k)} \to V_k$ ($2 \le k \le n$) and $j \colon V_1 \to W$ satisfying the moment map equation.
Letting $u_k \seq x_{h_k}$, $u_k^* \seq \epsilon(h_k)x_{h_{k}^*}$, the moment map equation is equivalent to the preprojective relations 
\begin{equation}\label{dnV:eq:rel}
\begin{gathered}
u_2u_2^*=0,\qquad
u_k^*u_k=u_{k+1}u_{k+1}^* \qquad(2\leq k\leq n-3),\\
u_{n-2}^*u_{n-2}=u_{n-1}u_{n-1}^*+u_nu_n^*, \qquad
u_{n-1}^*u_{n-1}=0,\qquad u_n^*u_n=0.
\end{gathered}
\end{equation}
Let $\Lambda$ be the preprojective algebra, that is, the path algebra of the doubled quiver $\bar{Q}$ modulo the preprojective relations~\eqref{dnV:eq:rel}. 
This is a finite-dimensional $\C$-algebra.
For each vertex $k$, we have the idempotent $e_k \in \Lambda$ corresponding to the lazy path at $k$. 

Let $I_1 \seq \Hom_\C(e_1\Lambda, \C)$ be the indecomposable injective $\Lambda$-module at vertex $1$.
Consider $I_1 \otimes_\C W \cong I_1^{\oplus w_1}$ and its submodule Grassmannian $\mathrm{Gr}_\Lambda(v, I_1 \otimes_\C W)$, that is, the projective variety parametrizing $\Lambda$-submodules of $I_1 \otimes_\C W$ of dimension vector $v$.

By \cite[Corollary~3.2]{Shi10} or \cite[Theorem A.5]{ST11}, there is an isomorphism of $\mathrm{GL}(W)$-varieties
\begin{equation} \label{eq:SavTin}
L(v,w) \cong \mathrm{Gr}_\Lambda(v, I_1 \otimes_\C W).
\end{equation}  
Let us describe this isomorphism more concretely.
To this end, we first construct an explicit basis of the injective module $I_1$. 
For any $1 \le k,l \le n$, let $p_{k,l}$ denote the shortest path from $l$ to $k$ in the doubled quiver $\bar{Q}$.
Then, we consider the following elements of $e_1\Lambda$:
\[
s_k \seq p_{1,k} \quad(1 \le k \le n),\qquad
t_l \seq p_{1,n-1} p_{n-1,l} \quad (1\leq l\leq n-2).
\]

\begin{lemma}
The set $\{ s_k \}_{1 \le k \le n} \cup \{ t_l\}_{1 \le l \le n-2}$ forms a linear basis of $e_1 \Lambda$.
\end{lemma}
\begin{proof}
By definition, the space $e_1 \Lambda$ is spanned by paths in $\bar{Q}$ ending at vertex $1$, which are of the form
$x = p_{1,k_1} p_{k_1, k_2} \cdots p_{k_{r-1},k_r}$
for some $r \ge 1$ and $1 \le k_1, k_2, \ldots, k_r \le n$ satisfying $1 \le k_1 > k_2 < k_3 > \cdots.$ 
If $r \ge 2$ and $k_1 \le n-2$, $x$ is zero because it factors through $p_{1,k_1} u^*_{k_1} = u_2u_2^* p_{1,k_1-1} = 0$. 
Therefore, if $x \neq 0$ and $r \ge 2$, we have $k_1 \in \{n-1,n \}$. In this case, if $k_1 = n$, the path $x$ factors though $p_{1,n}u^*_n$, which is equal to $-p_{1,n-1}u^*_{n-1}$ in $\Lambda$. So we may assume $k_1 = n-1$. 
Then, we must have $r=2$ since $p_{n-1,k_2}p_{k_2,k_3} = 0$ for any $1 \le k_2 \le n-2$ and $k_3 > k_2$.
Thus, the set $\{ s_k \}_{1 \le k \le n} \cup \{ t_l\}_{1 \le l \le n-2}$ spans $e_1 \Lambda$.

It remains to show the linear independence.
Consider a vector space $P$ with a basis $\{ \sigma_k\}_{1 \le k \le n} \cup \{ \tau_l \}_{1 \le l \le n-2}$.
We define a right action of the path algebra $\C \bar{Q}$ on $P$ by 
\begin{gather*} 
\sigma_k \cdot e_j = \delta_{k,j} \sigma_k, \qquad \tau_l \cdot e_j = \delta_{l,j}\tau_l, \qquad
\sigma_k \cdot u_i = \delta_{k,p(i)}\sigma_i, \qquad \tau_l \cdot u_i = 0, \\
\sigma_k \cdot u_i^* = \delta_{k,i}(\delta_{k,n-1}-\delta_{k,n})\tau_{n-2}, \qquad \tau_l \cdot u_i^* = \delta_{l,i} \tau_{l-1}, 
\end{gather*}
for $2 \le i \le n$, $1\le j,k \le n$, $1 \le l \le n-2$, where $\tau_0=0$.
It is straightforward to see that this action descends to the action of $\Lambda$. 
Since $e_1 \Lambda$ is the indecomposable projective at vertex $1$, there is a homomorphism $\varphi \colon e_1 \Lambda \to P$ of right $\Lambda$-modules sending $s_1 = e_1$ to $\sigma_1$.  
Then, we have $\varphi(s_k) = \sigma_k$ ($1 \le k \le n$) and $\varphi(t_l) = \tau_l$ ($1 \le l \le n-2$).
Thus, the set $\{ s_k \}_{1 \le k \le n} \cup \{ t_l\}_{1 \le l \le n-2}$ is linearly independent.  
\end{proof}

Now we can describe the isomorphism \eqref{eq:SavTin}.
Let $\{ s_k^\vee \}_{1 \le k \le n} \cup \{ t_l^\vee\}_{1 \le l \le n-2}$ be the basis of $I_1$ dual to the basis $\{ s_k \}_{1 \le k \le n} \cup \{ t_l\}_{1 \le l \le n-2}$ of $e_1 \Lambda$. 
Then, the isomorphism \eqref{eq:SavTin} sends a point $(x,j) \in L(v,w)$ to the following $\Lambda$-submodule of $I_1 \otimes_\C W$:
\[ \bigoplus_{k=1}^n s_k^\vee \otimes js_k(V_k) \oplus \bigoplus_{l=1}^{n-2} t_l^\vee \otimes jt_l(V_l).\]

Consider the restriction of the isomorphism \eqref{eq:SavTin} to a component $F_{\mathbf v}$ of the fixed locus $F = M(v,w)^{\C^\times_{\rm ctr}} = L(v,w)^{\C^\times_{\rm ctr}}$, labeled by a dimension vector ${\mathbf v}=(v_i[e])$ satisfying $v_i = \sum_{e \in \Z}v_i[e]$.
We have the corresponding decomposition $V_i = \bigoplus_{e \in \Z}V_i[e]$. 
A point $(j,x) \in F_{\mathbf v}$ gives rise to a graded representation of $\Lambda$  of dimension vector ${\mathbf v}$.
Here we endow the algebra $\Lambda$ with a $\Z$-grading by 
\[ \deg(u_k) = 0, \qquad \deg(u_k^*) = -1 \qquad (2 \le k \le n ).\]
The injective module $I_1 \otimes_\C W$ is also graded in a natural way so that its socle $W$ is homogeneous of degree $1$. 
Let $\mathrm{Gr}_\Lambda^\bullet(\mathbf{v}, I_1 \otimes_\C W)$ denote the projective variety parameterizing graded $\Lambda$-submodules of $I_1 \otimes_\C W$ of dimension vector $\mathbf{v}$.  
Then \eqref{eq:SavTin} restricts to 
\begin{equation} \label{eq:SavTin2}
F_{\mathbf v} \cong \mathrm{Gr}_\Lambda^\bullet(\mathbf{v}, I_1 \otimes_\C W).
\end{equation}

Using this isomorphism, we shall identify $F_{\mathbf{v}}$ with a kind of flag variety.
Let $P$ be the poset with elements $c_1,\dots,c_{n}, c'_1,\dots,c'_{n-2}$ and order
\[
c_1<c_2<\dots<c_{n-2}<c_{n-1},\,c_{n}<c'_{n-2}<\dots<c'_1,
\]
where $c_{n-1}$ and $c_n$ are incomparable.
For a function $\delta\colon P\to\Z_{\geq0}$, let $F(W;\delta)$ be the variety of families $U=(U_z)_{z\in P}$ of subspaces of $W$ with $\dim U_z=\delta(z)$ and $U_z\subseteq U_{z'}$ whenever $z'\leq z$. 
We call $\delta$ \emph{order-reversing} if $\delta(z)\geq\delta(z')$ whenever $z\leq z'$. 
Note that $F(W;\delta)$ is non-empty if and only if $\delta$ is order-reversing and takes values at most $\dim W$.

Define a map $\theta \colon P \to \{1,\ldots,n \} \times \Z$ by
\[ \theta(c_k) = (k,1), \qquad \theta(c'_l)  = (l, n-l),  \]
for $1 \le k \le n$ and $1 \le l \le n-2$. 
In what follows, we regard the dimension vector $\mathbf{v}$ as the function $\{1,\ldots,n \} \times \Z\to \Z_{\ge 0}$ which maps each $(i,e)$ to $v_i[e]$.

\begin{lemma}
The quiver Grassmannian $\mathrm{Gr}_\Lambda^\bullet(\mathbf{v}, I_1 \otimes_\C W)$ is non-empty if and only if $\mathbf{v}$ is supported on $\theta(P)$ with values $\leq\dim W$ and $\mathbf{v} \circ \theta$ is order-reversing. 
In this case, we have the isomorphism of $\mathrm{GL}(W)$-varieties  
\begin{equation} \label{eq:Gr-to-F} 
\mathrm{Gr}_\Lambda^\bullet(\mathbf{v}, I_1 \otimes_\C W) \cong F(W; \mathbf{v} \circ \theta),
\end{equation}
sending a submodule $V \subset I_1 \otimes_\C W$ to the flag $(U_z)_{z \in P}$ given by 
\[
U_{c_k} = s_k(V_{k}[1]), \qquad U_{c'_l} = t_l(V_l[n-l]),
\]
for $1 \le k \le n$ and $1 \le l \le n-2$. 
\end{lemma}
\begin{proof}
This is clear from the explicit description of the graded module structure of $I_1$ given by the dual basis $\{ s_k^\vee \}_{1 \le k \le n} \cup \{ t_l^\vee\}_{1 \le l \le n-2}$.
\end{proof}

For any $\gamma \in \mathfrak{gl}(W)$, let $F(W;\delta)^\gamma \subset F(W;\delta)$ be the subvariety of families of $\gamma$-stable subspaces.
Composing the isomorphisms \eqref{eq:SavTin2} and \eqref{eq:Gr-to-F}, we obtain the following. 

\begin{prop} \label{dnV:thm:main}
The variety $F_{\mathbf{v}}$ is non-empty if and only if $\mathbf{v}$ is supported on $\theta(P)$ with values $\leq\dim W$ and $\mathbf{v} \circ \theta$ is order-reversing. 
In this case, we have an isomorphism of $\mathrm{GL}(W)$-varieties  
\[ F_{\mathbf{v}} \cong F(W;\mathbf{v} \circ \theta),\]
which restricts to an isomorphism 
$F_{\mathbf{v}}^\gamma \cong F(W;\mathbf{v} \circ \theta)^\gamma$
for any $\gamma \in \mathfrak{gl}(W)$.
\end{prop}

\subsection{A tower}\label{dnV:subsec:tower}

Retain the notation from the previous subsection.
The following proposition together with Proposition~\ref{dnV:thm:main} confirms the condition \eqref{C1} for our $F_\mathbf{v}$ and hence proves Theorem \ref{thm:hwgof3d} in type $D_n$. 

\begin{proposition} \label{prop:F=T}
For any order-reversing $\delta \colon P \to \Z_{\ge 0}$ with values $\le \dim W$ and any nilpotent $\gamma \in \mathfrak{gl}(W)$, the condition \eqref{C1} holds, that is, $F(W;\delta)^\gamma$ and $F(W;\delta)\setminus F(W;\delta)^\gamma$ are even. 
\end{proposition}

For a proof, we first identify $F(W;\delta)$ with a tower in the sense of \S\ref{dnV:sec:towers}.
Given $\delta\colon P\to\Z_{\geq0}$ as in the statement of  Proposition \ref{prop:F=T}, we define a bijection 
\begin{gather*}
\iota \colon \{1,2,\ldots, r \seq 2n-2  \} \to P,\\
\iota(i) \seq \begin{cases}
c'_i & \text{if $1 \le i \le n-2$}, \\
c_{i-n+2} & \text{if $n-1 \le i \le 2n-2$}.
\end{cases}
\end{gather*}
Let $T_r$ be the tower of subspaces of $W$ (in the notation of \S\ref{dnV:sec:towers}) of dimensions $k_i \seq \delta(\iota(i))$ ($1 \le i \le r$) with the following bounds 
\[ (\ell(i),\varrho(i)) \seq \begin{cases}
(\bot, \top) & \text{if $i=1$}, \\
(i-1, \top) & \text{if $2 \le i \le n-1$}, \\
(n-2, i-1) & \text{if $n \le i \le 2n-4$}, \\
(n-2, 2n-4) & \text{if $i \in \{2n-3, 2n-2\}$}.
\end{cases}\] 
It is easy to see that the tower $T_r$ is identical to $F(W;\delta)$, where $(U_z)_{z \in P} \in F(W;\delta)$ corresponds to $(U_{\iota(i)})_{1 \le i \le r} \in T_r$.
It induces an identification $F(W;\delta)^\gamma = T_r^\gamma$ for any nilpotent endomorphism $\gamma \in \mathfrak{gl}(W)$.

We introduce a stratification of $T_r^\gamma$. %
On $T_m^\gamma$ ($0 \le m \le r$), we consider, for the members chosen at the steps $\leq m$, the types of the endomorphisms induced by $\gamma$ as follows:
\begin{gather*}
\nu_i \seq\operatorname{type}(W/U_{\iota(i)})\quad (1 \le i \le n-2),\qquad\nu_i \seq \operatorname{type}(U_{\iota(i)}/U_{\iota(n-2)})\quad(n-1 \le i \le 2n-5),\\
\nu_{2n-4} = \nu_{2n-3} \seq \operatorname{type}(U_{\iota(2n-4)}/U_{\iota(n-2)})\quad(\text{once $U_{\iota(2n-4)}$ is chosen}).
\end{gather*}
For a family $\underline{\nu}$ of partitions, one for each invariant defined at step $m$, let $T^\gamma_m(\underline{\nu}) \subseteq T^\gamma_m$ be the locus where the invariants take the values $\underline{\nu}$. These sets are locally closed, being level sets of the upper semicontinuous functions $\dim\ker\bar\gamma^k$ on the subquotients in question.
Moreover, the partition  $T^\gamma_m=\bigsqcup_{\underline{\nu}}T^\gamma_m(\underline{\nu})$ is filtrable by Lemma \ref{hwgB:lem:filtrable}.

Now, Proposition \ref{prop:F=T} can be deduced from the next lemma with an argument similar to the proof of Lemma \ref{dnV:prop:criterion}.

\begin{lemma}\label{dnV:prop:strata}
For $0\leq m\leq r = 2n-2$,
\begin{enumerate}
\item every stratum $T^\gamma_m(\underline{\nu})$ is even;
\item if $m<r$, the type of $(Q_{m+1},\bar\gamma)$ is constant $\nu_{m}$ on every $T^\gamma_m(\underline{\nu})$.
\end{enumerate}
\end{lemma}
\begin{proof}
(2) Recall that $Q_{m+1}$ is defined to be 
\[ Q_{m+1} = \begin{cases}
W & \text{if $m=0$}, \\
W/U_{\iota(m)} & \text{if $1 \le m \le n-2$}, \\
U_{\iota(m)}/U_{\iota(n-2)} & \text{if $n-1 \le m \le 2n-5$}, \\
U_{\iota(2n-4)}/U_{\iota(n-2)} & \text{if $m \in \{2n-4, 2n-3\}$}.
\end{cases}
\]
It is of type $\nu_m$ on $T_m^\gamma(\underline{\nu})$ by definition.

(1) We prove the assertion by induction on $m$, starting with the trivial initial case $T^\gamma_0=\pt$. Let $0\leq m<r$, and let $\Theta=T^\gamma_{m}(\underline{\nu})$ be a stratum of $T^\gamma_{m}$. By induction, $\Theta$ is even, and by (2) the bundle $(Q_{m+1}|_\Theta,\bar\gamma)$ has constant type $\nu_m$. 
The stratum $T_{m+1}^\gamma(\underline{\nu})$ of $T^\gamma_{m+1}$ over $\Theta$ is given by
\[
T_{m+1}^\gamma(\underline{\nu}) = \begin{cases}
S^{\nu_{m+1}}(Q_{m+1}|_\Theta) & \text{if $0 \le m \le n-3$}, \\
S_{\nu_{m+1}}(Q_{m+1}|_\Theta) & \text{if $n-2 \le m \le 2n-5$}, \\
\Gr(\kappa_{m+1},Q_{m+1}|_\Theta)^{\bar\gamma} & \text{if $m \in \{2n-4, 2n-3\}$},
\end{cases}
\]
which is even by Proposition~\ref{hwgB:prop:S}.
Thus the induction proceeds. 
\end{proof}

\part{Comparison with the affine Grassmannians}

\section{Global Demazure module of the Yangian}\label{sec:Compa}

\subsection{Definition}\label{sub:globDemazureYangian}
We keep the notation of \S\ref{subsec:calY}: the rings $R_{G}$, $R_{\lambda}$ and $R_{\vec{\lambda}}$, the convolution algebra $\calA(w, \mathsf{f}_w)$ of \eqref{eq:convalg}, the homomorphism $\omega^+$ of \eqref{eq:omegaplus} and the involution $\varsigma$, the algebras $\calY_{G_w}$ and $\calY^{+}_{G_w}$ defined in the example preceding \eqref{eq:YangiantoY}, with their coproduct \eqref{eq:coY}, and, in type $ADE$, the homomorphisms \eqref{eq:YangiantoY} from the Yangian.

 In this subsection, we define the global Demazure modules over the algebra $\calY_{G_w}$.

\subsubsection{The case when $\ell=1$ and $\lambda=\omega_i^{\vee}$}
Let $\ell=1$ and assume that $\lambda=\omega_i^{\vee}$ is the $i$-th fundamental coweight. 
Let $\bfV^\hbar(1, \omega_i^{\vee})$ be the standard module of $\mathcal{Y}_{\omega_i^{\vee}}\seq\mathcal{Y}_{\GL_{\omega_i^{\vee}}}$.
Let $\mathbb{A}^1\seq \Spec(R_{{\omega_i^{\vee}}})$. 
Then $\bfV^\hbar(1, \omega_i^{\vee})$ is a sheaf on $\mathbb{A}^1$.

Let $\mathbb{D}^{\hbar}(1, \omega_i^{\vee}) \subset \bfV^\hbar(1, \omega_i^{\vee})$ be the submodule generated by the action of $\mathcal{Y}^+_{\omega_i^{\vee}}$ on the highest weight vector $v_{\omega_i^\vee,1} $ (Definition~\ref{def:hw-vector}) of $\bfV^\hbar(1, \omega_i^{\vee})$.

At level one, the cohomological analogue of
\cite[Proposition~12.3.2]{Nak99} gives generation by the Hecke
operators. More generally, Theorem~\ref{thm:hwg} gives generation
whenever the positive action contains the spherical generators.
Thus in the level-one case we have an isomorphism of
$\mathcal{Y}_{\omega_i^{\vee}}$-modules
\begin{equation}\label{eq:isovarphi}
{\varphi}_{1, \omega_{i}^{\vee}}: 
\mathbb{D}^{ \hbar}(1, \omega_{i}^{\vee}) \xrightarrow{\sim} \bfV^\hbar(1, \omega_{i}^{\vee}). 
\end{equation}

\subsubsection{The case when $\ell$ is general and $\lambda=\omega_i^{\vee}$}
Recall that $R_{G_w}\subset \calY_{G_w},\ R_i\seq R_{G_{w^{(i)}}}$.  
For modules $M_1, M_2$ over $\calY_{G_{w^{(1)}}}$ and $\calY_{G_{w^{(2)}}}$, denote by 
$M_1 \otimes_{R_{G_w}} M_{2}$ the tensor product of $M_1$ and $M_2$, which has an action of $\calY_{G_w}$ by the coproduct of $\calY$ as in \eqref{eq:coY}. Here $R_{G_w}$ acts through the restriction map $R_1\otimes R_2\to R_{G_w}$ induced by the embedding $G_w\subseteq G_{w^{(1)}}\times G_{w^{(2)}}$ of Assumption~\ref{assumption:beta_family}(b), that is, $M_1 \otimes_{R_{G_w}} M_{2}\seq(M_1\boxtimes M_2)\otimes_{R_1\otimes R_2}R_{G_w}$, as in \eqref{eq:multip}.
For a level split of an equal-spin nilpotent, the analogous scalar base change comes from the two maps of the Levi subgroup described in \S\ref{subsubsec:Dlambda}. In this case we use the shifted tensor action and the level maps of Remark~\ref{rmk:equalspin} whenever comparison with a standard module is asserted.

If  $M_1, M_2$ are cyclic $\calY$-modules with cyclic vectors $v_1, v_2$, denote by $M_1 \odot _{R_{G_w}} M_{2}\subset M_1 \otimes_{R_{G_w}} M_{2}$ the $\calY$-submodule generated by $v_1\otimes v_2$.

Now let $\ell$ be general and $\lambda=\omega_i^{\vee}$. 

Consider the tensor product $\mathbb{D}^{ \hbar}(1, \omega_{i}^{\vee})
\otimes_{R_{\omega_i^\vee}^\hbar} 
\ldots  \otimes_{R_{\omega_i^\vee}^\hbar} \mathbb{D}^{ \hbar}(1, \omega_{i}^{\vee})$ ($\ell$ factors) as a module over $R_{\omega_i^\vee}^\hbar$.  There is an action of $\calY_{\omega_i^{\vee}}$ on it via \eqref{eq:coY}. Denote by $\bigl(v_{\omega_i^\vee,1}\bigr)^{\otimes \ell}$ the tensor product of $\ell$ copies of the highest weight vector $v_{\omega_i^\vee,1}$.

Let 
$\mathbb{D}^{ \hbar}(\ell, \omega_{i}^{\vee})\seq\mathbb{D}^{ \hbar}(1, \omega_{i}^{\vee})
\odot_{R_{\omega_i^\vee}^\hbar} 
\ldots  \odot_{R_{\omega_i^\vee}^\hbar} \mathbb{D}^{ \hbar}(1, \omega_{i}^{\vee})$ be the submodule of $\mathbb{D}^{ \hbar}(1, \omega_{i}^{\vee})^{\otimes_{R_{\omega_i^\vee}^\hbar} \ell}$
generated by the action of $\calY^+_{\omega_i^{\vee}}$ on $\bigl(v_{\omega_i^\vee,1}\bigr)^{\otimes \ell}$.

\medskip
\noindent\emph{Relative position of the tensor factors.}
Here $R_{\omega_i^\vee}^\hbar$ acts on the tensor product through the restriction map of equivariant parameters, as in the definition of $M_1\otimes_{R_{G_w}}M_2$ above. In the equal-spin case this map involves shifts of the equivariant parameters. Write $W=\C[\gamma]/(\gamma^{\ell})=\bigoplus_{k=1}^{\ell}\C e_k$ for the framing space at the vertex $i$, with $\gamma e_k=e_{k-1}$ and $e_0\seq 0$. By Example~\ref{ex:QuiverVar}, the maximal torus $D\times\GL_1$ of $C_{\gamma(\ell,\omega_i^{\vee})}$ acts by $(q,c)\colon e_k\mapsto q^{(\ell-k)r}c\,e_k$, with $r=2$. Split $W$ into the lines $\C e_k$; on each successive quotient of the Jordan filtration $\gamma(\ell,\omega_i^{\vee})$ induces $\gamma(1,\omega_i^{\vee})=0$, and $(q,c)$ acts on $\C e_k$ as the element $(q,q^{(\ell-k)r}c)$ of the maximal torus $D\times\GL_1$ of $C_{\gamma(1,\omega_i^{\vee})}$. Let $u$ be the coordinate of $\mathbb{A}^1=\Hilb^{\omega_i^{\vee}}$, i.e.\ the equivariant parameter of $\GL_1$, and $u_k$ that of the $k$-th tensor factor. With $\hbar$ the equivariant parameter of $D$, the restriction map of equivariant parameters is
\[
\C[u_1,\ldots,u_{\ell}][\hbar]\longrightarrow\C[u][\hbar],\qquad u_k\longmapsto u+2(\ell-k)\hbar .
\]
So the $\ell$ tensor factors, all families over the same $\mathbb{A}^1$, are placed at $u+2(\ell-1)\hbar,\ldots,u+2\hbar,u$. Up to a common translation these are the roots of the Drinfeld polynomial $P_i$ of $\mathrm{KR}^{(\ell)}_{i}$ below, and this relative position is what makes $\bbD^{\hbar}(\ell,\omega_i^{\vee})$ a family of Kirillov--Reshetikhin modules; see the discussion after Lemma~\ref{lmm:KR_Weyl}. For $\hbar=0$ the shifts vanish. The same shifts occur for any $\lambda$ and any decomposition $\ell=\ell_1+\ell_2$, see $j_{\lambda,\ell_2}$ in \S\ref{subsubsec:Dlambda} below.

In the special case when $Q$ is of type ADE, following the conventions of \cite{VV23a} (the cohomological analogues), we denote the Kirillov-Reshetikhin module over $Y_{\hbar}(\fg)\otimes_{\C[\hbar]} R_{\omega_i^\vee}^\hbar$  by $\mathrm{KR}^{(\ell)}_{i, k}$, where $i\in I$ is a vertex, $\ell\in \bbN$, and $k\in \bbZ$. The Drinfeld polynomial of $\mathrm{KR}^{(\ell)}_{i, k}$ is given by $(P_{j}(z))_{j\in I}$ where
\[
 P_j(z)= 
\begin{cases}
   (z-(k-\ell+1)\hbar)(z-(k-\ell+3)\hbar)\cdots(z-(k+\ell-1)\hbar),      
        & \text{for $j= i$} \\
        1, & \text{otherwise }
\end{cases}
\]
 If we set $a\seq (k-\ell+1)\hbar$, then $P_i(z)=(z-a)(z-a-2\hbar)\cdots(z-a-2(\ell-1)\hbar)$. Thus $\deg(P_i(z))=\ell$, and the highest weight of $\mathrm{KR}^{(\ell)}_{i, k}$ is $\ell\omega_i$.  Here $\mathrm{KR}^{(\ell)}_{i, k}$ is regarded as a free module over $R_{\omega_i^\vee}^\hbar$, that is, as a family over $\Hilb^{\omega_i^{\vee}}\cong\bbA^1$; the coordinate $u$ of $\bbA^1$ translates the roots of the Drinfeld polynomial, so that the fibre at $u=c$ has Drinfeld polynomial $P_i(z-c)$. By translation invariance the family does not depend on $k$, so in what follows we omit $k$, and we have in this case
\[\bbD^{ \hbar}(\ell, \omega_{i}^{\vee})\cong \mathrm{KR}^{(\ell)}_{i}.\]
For related realizations in critical $K$-theory see \cite{Liu21,VV23a}.

\begin{lmm}\label{lmm:KR_Weyl}
There is a canonical isomorphism between $\mathrm{KR}^{(\ell)}_{i}$ and the highest weight generated submodule of $(\mathrm{KR}^{(1)}_{i})^{\otimes_{R_{\omega_i^\vee}^\hbar} \ell}$.
\end{lmm}
We do not give a proof. The tensor product in Lemma~\ref{lmm:KR_Weyl} is formed as above, so that its $\ell$ factors are fundamental modules at the spectral parameters $u+2(\ell-1)\hbar,\ldots,u+2\hbar,u$; the lemma concerns this relative position of the factors. It also depends on their order: in one order the submodule generated by $\bigl(v_{\omega_i^\vee,1}\bigr)^{\otimes\ell}$ is proper, and it is this submodule that is isomorphic to $\mathrm{KR}^{(\ell)}_i$; in the reversed order the tensor product is cyclic on $\bigl(v_{\omega_i^\vee,1}\bigr)^{\otimes\ell}$. Without the shifts, the submodule generated by $\bigl(v_{\omega_i^\vee,1}\bigr)^{\otimes\ell}$ would generically be the whole tensor product: for $\fg=\mathfrak{sl}_2$ it would have rank $2^{\ell}$, whereas $\operatorname{rk}\mathrm{KR}^{(\ell)}_i=\ell+1$, the rank used in Corollary~\ref{lem:KR-gr}. The order in which the factors occur in the coproduct \eqref{eq:coY} is fixed by the chamber $\mathfrak{C}$ of the stable envelope.

\begin{cor}\label{cor:inj_fundamental}
Assume that $\bfV^\hbar(\ell, \omega_{i}^{\vee})\allowbreak\otimes_{R_{\omega_i^\vee}^\hbar}K_{\omega_i^\vee}^\hbar$ is an irreducible module over $\calY_{\omega_i^{\vee}}\allowbreak\otimes_{R_{\omega_i^\vee}^\hbar}K_{\omega_i^\vee}^\hbar$.
Assume also the integral level intertwiners of Remark~\ref{rmk:equalspin}
and highest weight generation over the chosen algebra as in
Assumption~\ref{assumption}. The latter follows from
Theorem~\ref{thm:hwg} when the action contains the spherical generators.
Then the following hold.
\begin{enumerate}
    \item The map
\begin{align*}
\Delta^{\mathrm{lev}}_{1,\ldots,1;\omega_i^\vee}\colon \bfV^\hbar(\ell, \omega_{i}^{\vee})\to \bfV^\hbar(1, \omega_{i}^{\vee})^{\otimes_{R_{\omega_i^\vee}^\hbar} \ell} 
\end{align*}
is injective.
\item For each $\ell$ and $i$, there is an isomorphism $\varphi_{\ell,\omega_{i}^{\vee}}\colon\mathbb{D}^{ \hbar}(\ell, \omega_{i}^{\vee})\xrightarrow{\sim}  \bfV^\hbar(\ell, \omega_{i}^{\vee})$ preserving the highest weight vectors,
making the diagram commutative
\[\xymatrix@R=3em{
 \bfV^\hbar(\ell, \omega_{i}^{\vee})\ar[r]^(0.4){\Delta^{\mathrm{lev}}_{1,\ldots,1;\omega_i^\vee}}& \bfV^\hbar(1, \omega_{i}^{\vee})^{\otimes_{R_{\omega_i^\vee}^\hbar} \ell} \\
\mathbb{D}^{ \hbar}(\ell, \omega_{i}^{\vee})\ar[r]\ar[u]_{\varphi_{\ell,\omega_{i}^{\vee}}}& \mathbb{D}^{ \hbar}(1, \omega_{i}^{\vee})^{\otimes_{R_{\omega_i^\vee}^\hbar}  \ell}\ar[u]_{\varphi_{1,\omega_{i}^{\vee}}^{\otimes\ell}}
}\]
\end{enumerate}
\end{cor}
\begin{proof}
(1): By the level-intertwiner hypothesis, the map is a homomorphism of $\calY_{\omega_i^{\vee}}$-modules, where $\calY_{\omega_i^{\vee}}$ acts on the target through the coproduct, so its kernel $K$ is a submodule. The map sends $v_{\omega_i^\vee,\ell}$ to $\bigl(v_{\omega_i^\vee,1}\bigr)^{\otimes\ell}$, which is not a torsion element of the flat target. So $K\allowbreak\otimes_{R_{\omega_i^\vee}^\hbar}K_{\omega_i^\vee}^\hbar$ is a proper submodule, hence zero by the irreducibility assumption. Thus $K$ is torsion, and $K=0$ since $\bfV^\hbar(\ell, \omega_{i}^{\vee})$ is torsion free by Theorem~\ref{thm:hwg}.

(2): For each $i$,  we fix an isomorphism $\varphi_{1,\omega_{i}^{\vee}}$ as in \eqref{eq:isovarphi}.   Notice that the vacuum normalisation, (1) and the item \emph{Highest weight} of Assumption~\ref{assumption} identify $\bfV^\hbar(\ell, \omega_{i}^{\vee})$ with the highest weight generated submodule of $\bfV^\hbar(1, \omega_{i}^{\vee})^{\otimes_{R_{\omega_i^\vee}^\hbar} \ell}$, hence, via $\varphi_{1,\omega_{i}^{\vee}}^{\otimes\ell}$, with $\mathbb{D}^{ \hbar}(\ell, \omega_{i}^{\vee})$ by definition. Therefore, there is a unique map $\varphi_{\ell,\omega_{i}^{\vee}}$ preserving the highest weight vectors and making the diagram in (2) commutative.
\end{proof}
Irreducibility is required only after extension of scalars to the fraction field: since $R_{\omega_i^\vee}^\hbar\subseteq\calY_{\omega_i^{\vee}}$ is central and $\bfV^\hbar(\ell,\omega_i^{\vee})$ is torsion free of positive rank, $\mathfrak m\cdot\bfV^\hbar(\ell,\omega_i^{\vee})$ is a proper non-zero submodule for every maximal ideal $\mathfrak m$ of $R_{\omega_i^\vee}^\hbar$. For the same reason, when $\hbar$ is a variable rather than a number, $R_{\omega_i^\vee}^\hbar$ is to be read as $R_{\omega_i^\vee}[\hbar]$ here, in Theorem~\ref{prp:compa} and in Corollary~\ref{conj:local_line_bundle}, and the fraction fields in the rest of this section are those of the rings $R[\hbar]$.

\subsubsection{The case when $\ell$ is general and $\lambda$ is an arbitrary dominant coweight}\label{subsubsec:Dlambda}
Let $\ell$ be general and let $\lambda$ be a dominant coweight. 
Decompose $\lambda$ as a sum of the fundamental coweights $\lambda=\sum_{i=1}^{n} m_i\omega_i^{\vee}$. 
We also write $(\omega^{\vee}_{i_a})_{a}=(\omega_1^{\vee}, \ldots, \omega_1^{\vee}, \ldots,  \omega_n^{\vee}, \ldots, \omega_n^{\vee})$, in which $\omega_{j}^{\vee}$ appears $m_j$ times. 
Let $N=\sum_{i=1}^{n} m_i$. 

Each $\bbD^{\hbar}(\ell, \omega_i^{\vee})$ is a module over $\calY_{{\omega_i^{\vee}}}$. Consider the following module over $\calY_{ (\omega^{\vee}_{i_a})_{a}}$: 
$$ 
\boxtimes_{a=1}^N \bbD^{\hbar}(\ell, \omega_{i_a}^{\vee}) \seq\bbD^{\hbar}(\ell, \omega_1^{\vee}) \boxtimes \ldots  \boxtimes \bbD^{\hbar}(\ell, \omega_1^{\vee}) \boxtimes \ldots   \boxtimes \bbD^{\hbar}(\ell, \omega_n^{\vee}) \boxtimes \ldots  \boxtimes \bbD^{\hbar}(\ell, \omega_n^{\vee}), 
$$
where the order of the tensor factors is that of $(\omega^{\vee}_{i_a})_{a}$. The action of $\calY_{ (\omega^{\vee}_{i_a})_{a}}$ is given by the coproduct in \eqref{eq:coY}. 

Let $\Sigma: \mathbb{A}^{N}\to \Hilb^{\lambda}=\mathbb{A}^{N}/(S_{m_1}\times \cdots \times S_{m_n})$ be the quotient map. 
It is induced by the inclusion of rings $R_{\lambda} \inj R_{T_{\lambda}}$, where $T_{\lambda}\subseteq\GL_{\lambda}$ is a maximal torus. 

The pushforward $\Sigma_{*}( \boxtimes_{a=1}^N \bbD^{\hbar}(\ell, \omega_{i_a}^{\vee}))$ is a module over $\calY_{\lambda}$. 
\begin{definition}\label{eq:defD}
Define 
$$\bbD^{ \hbar}(\ell, \lambda)\subset  \Sigma_{*}( \boxtimes_{a=1}^N \bbD^{\hbar}(\ell, \omega_{i_a}^{\vee}))$$ as the $\calY_{\lambda}^+$-submodule generated by the vector $\boxtimes_{a=1}^N v^{\bbD}_{\omega_{i_a}^\vee,\ell} $. 
\end{definition}
\begin{lemma}
The module $\bbD^{ \hbar}(\ell, \lambda)$ is independent of the ordering $(\omega^{\vee}_{i_a})_{a}$; it depends only on the sum $\lambda=\sum_{a} \omega_{i_a}^{\vee}$. 
\end{lemma}
\begin{proof}
Let $(\omega^{\vee}_{i_b})_{b}$ be another ordering. Since the tensor product $\Sigma_{*}(\boxtimes_{a=1}^N \bbD^{\hbar}(\ell, \omega_{i_a}^{\vee}))\allowbreak\otimes_{R_{\lambda}^\hbar}K_{\lambda}^\hbar$ is irreducible, there exists a $\calY_{\lambda}\allowbreak\otimes_{R_{\lambda}^\hbar} K_{\lambda}^\hbar$-linear isomorphism $\Phi$ in the following diagram such that $\Phi(\boxtimes_{a=1}^N v^{\bbD}_{\omega_{i_a}^\vee,\ell})=\boxtimes_{b=1}^N v^{\bbD}_{\omega_{i_b}^\vee,\ell}$.
\[
\xymatrix{
\Sigma_{*}( \boxtimes_{a=1}^N \bbD^{\hbar}(\ell, \omega_{i_a}^{\vee})) \ar@{^{(}->}[r]& \Sigma_{*}( \boxtimes_{a=1}^N \bbD^{\hbar}(\ell, \omega_{i_a}^{\vee}))\otimes_{R_{\lambda}^\hbar }K_{\lambda}^\hbar \ar[d]^{\Phi}\\
\Sigma_{*}( \boxtimes_{b=1}^N \bbD^{\hbar}(\ell, \omega_{i_b}^{\vee})) \ar@{^{(}->}[r] & \Sigma_{*}( \boxtimes_{b=1}^N \bbD^{\hbar}(\ell, \omega_{i_b}^{\vee}))\otimes_{R_{\lambda}^\hbar }K_{\lambda}^\hbar
}
\]
Therefore, the $\calY^+_{\lambda}$-submodules generated by $\boxtimes_{a=1}^N v^{\bbD}_{\omega_{i_a}^\vee,\ell}$ and $\boxtimes_{b=1}^N v^{\bbD}_{\omega_{i_b}^\vee,\ell}$ are isomorphic. 
\end{proof}

The algebra structure on $\bigoplus_{\ell \geq 0} \mathbb{D}^{\hbar}(\ell, \lambda)^{\vee}$ needs elaboration, which we spell out here. Let $\ell=\ell_1+\ell_2$. As in \S\ref{sub:globDemazureYangian}, write $W_i=W_{0,i}\otimes\C[\gamma]/(\gamma^{\ell})$, and split $W=W^{(1)}\oplus W^{(2)}$ with $W^{(1)}=\ker\gamma^{\ell_1}$ and $W^{(2)}$ spanned by the last $\ell_2$ vectors of each Jordan chain, so that $\gamma(\ell,\lambda)$ restricts to $\gamma(\ell_1,\lambda)$ on $W^{(1)}$ and induces $\gamma(\ell_2,\lambda)$ on $W^{(2)}\cong W/W^{(1)}$ (Remark~\ref{rmk:equalspin}). The maximal reductive subgroup $\GL_{\lambda}\times D$ of $C_{\gamma(\ell,\lambda)}$ preserves $W^{(1)}$ and $W^{(2)}$. As $q\in D$ acts on the $k$-th vector of each Jordan chain by $q^{(\ell-k)r}$, $r=2$ (Example~\ref{ex:QuiverVar}), it maps to the maximal reductive subgroups of $C_{\gamma(\ell_1,\lambda)}$ and $C_{\gamma(\ell_2,\lambda)}$ by
\[
(g,q)\longmapsto\big((q^{r\ell_2}g,\,q),\,(g,\,q)\big).
\]
On spectra of equivariant cohomology, with $\Hilb^{\lambda}\times\mathbb{A}^1_{\hbar}=\Spec R_{\lambda}^\hbar$, this is the \emph{shifted diagonal}
\[
j_{\lambda,\ell_2}\colon\Hilb^\lambda\times\mathbb{A}^1_{\hbar}\inj\Hilb^\lambda\times \Hilb^\lambda\times\mathbb{A}^1_{\hbar},\qquad (D,\hbar)\longmapsto(D+2\ell_2\hbar,\,D,\,\hbar),
\]
where $D+c$ is the translate by $c$ of the colored divisor $D$. For coherent sheaves $\calF$ and $\calG$ on $\Hilb^\lambda\times\mathbb{A}^1_{\hbar}$, we define $\sigma_{\lambda,\ell_2}^*\calF\otimes_{R_\lambda^\hbar} \calG$ to be $j^*_{\lambda,\ell_2} (\calF\boxtimes_{\mathbb{A}^1_{\hbar}}\calG)$. For $\hbar=0$, $j_{\lambda,\ell_2}$ is the diagonal. For $\hbar\neq0$ the shift cannot be dropped, for the reason explained after Lemma~\ref{lmm:KR_Weyl}; for $\lambda=\omega_i^{\vee}$ and $\ell_1=1$ it is the shift of \S\ref{sub:globDemazureYangian}.
The algebra structure is a collection of compatible maps \[
\sigma_{\lambda,\ell_2}^*\bigl(\mathbb{D}^{\hbar}(\ell_1, \lambda)^{\vee}\bigr) \otimes_{R_\lambda^\hbar} \mathbb{D}^{\hbar}(\ell_2, \lambda)^{\vee}
\to \mathbb{D}^{\hbar}(\ell_1+\ell_2, \lambda)^{\vee},
\]
which are dual to the embeddings $\bbD^{\hbar}(\ell,\lambda)\inj\sigma_{\lambda,\ell_2}^*\bbD^{\hbar}(\ell_1,\lambda)\otimes_{R_\lambda^\hbar}\bbD^{\hbar}(\ell_2,\lambda)$.

\subsubsection{The case $\vec{\ell}=(\ell_1, \cdots, \ell_k)$ and $\vec{\lambda}=(\lambda_1, \cdots, \lambda_k)$}
Let $k$ be a positive integer, and let $\vec{\ell}\seq(\ell_1, \cdots, \ell_k)\in \N^k$ be a sequence of $k$ natural numbers. 
Let $\vec{\lambda}=(\lambda_1, \cdots, \lambda_k)$ be a sequence of $k$ arbitrary dominant coweights in $X_\ast^+(T)$.

Recall that there is an action of $\calY^{+}_{{\lambda}}\otimes_{R_{\lambda}^\hbar} R_{\vec{\lambda}}^\hbar$ on the product $\mathbb{D}^{ \hbar}(\ell_1, \lambda_1)\boxtimes\cdots\boxtimes \mathbb{D}^{ \hbar}({\ell_k, \lambda_k})$ by the coproduct from \eqref{eq:coY}. 
We have the inclusion of rings $R_{\lambda} \inj R_{\vec{\lambda}}$, which on the level of spaces is the addition of configurations
\[
\Sigma: \Hilb^{\vec{\lambda}}=\Hilb^{\lambda_1}\times \cdots \times \Hilb^{\lambda_k} \to \Hilb^{\lambda}
\]
of \S \ref{subsec:convBS}. 

\begin{definition}\label{de:Dveclamb}
We define ${\mathbb{D}}^{\hbar}(\vec{\ell}, \vec{\lambda})$
 as the $\mathcal{Y}_{\lambda}\otimes_{R_{\lambda}^\hbar} R_{\vec{\lambda}}^\hbar$-submodule
of
$$\mathbb{D}^{ \hbar}(\ell_1, \lambda_1)\boxtimes\cdots\boxtimes \mathbb{D}^{ \hbar}({\ell_k, \lambda_k})$$
generated by the vector $v^{\bbD}_{\lambda_1,\ell_1} \boxtimes \cdots \boxtimes  v^{\bbD}_{\lambda_k,\ell_k} $.
\end{definition}

Under the hypotheses of Theorem~\ref{prp:compa}(2),
$\bbD^\hbar(\vec\ell,\vec\lambda)$ is free over $R_{\vec\lambda}^\hbar$
for equal levels by Lemma~\ref{lem:Sigma-stab}. The same argument
applies to arbitrary levels when the action for the block sum
contains the spherical generators
(Remark~\ref{rmk:Sigma-stab-general}(2)).

\begin{lmm}
Let $\vec{\lambda}_1$ and $\vec{\lambda}_2$ be sequences of $k_1$ and $k_2$ dominant coweights respectively, and $\vec{\lambda}_1\sqcup\vec{\lambda}_2$ their concatenation, with $k_1+k_2=k$; similarly for $\vec{\ell}_{1}\sqcup \vec{\ell}_2 $. Let $\lambda$ be the sum of all entries of $\vec{\lambda}_1\sqcup\vec{\lambda}_2$. There is a $\calY_{\lambda}\otimes_{R_{\lambda}^\hbar} R_{\vec{\lambda}_1\sqcup \vec{\lambda}_2}^\hbar$-module homomorphism
$$\Delta^{\mathrm{fr}}:\mathbb{D}^{ \hbar}(\vec{\ell}_{1}\sqcup \vec{\ell}_2, \vec{\lambda}_1\sqcup\vec{\lambda}_2)\to \mathbb{D}^{ \hbar}(\vec{\ell}_1, \vec{\lambda}_1)\boxtimes \mathbb{D}^{ \hbar}(\vec{\ell}_2, \vec{\lambda}_2)$$ making the following diagram commutative
\[\xymatrix{
{\boxtimes}_{\ell_i\in \vec{\ell}_1\sqcup \vec{\ell}_2,  \lambda_i\in\vec{\lambda}_1\sqcup\vec{\lambda}_2}\mathbb{D}^{ \hbar}(\ell_i,\lambda_i)\ar[r]^(0.38){\cong}&
({\boxtimes}_{ \ell_i\in \vec{\ell}_1 \lambda_i \in\vec{\lambda}_1}\mathbb{D}^{ \hbar}(\ell_i ,\lambda_i)) \boxtimes
({\boxtimes}_{ \ell_j\in \vec{\ell}_2 \lambda_j \in\vec{\lambda}_2}\mathbb{D}^{ \hbar}(\ell_j ,\lambda_j)) \\
{\mathbb{D}}^{ \hbar}(\vec{\ell}_{1}\sqcup \vec{\ell}_2, \vec{\lambda}_1\sqcup\vec{\lambda}_2) \ar[r]^{\Delta^{\mathrm{fr}}}\ar[u]& {\mathbb{D}}^{ \hbar}(\vec{\ell}_1, \vec{\lambda}_1)\boxtimes \mathbb{D}^{ \hbar}(\vec{\ell}_2, \vec{\lambda}_2) \ar[u]
}\]
\end{lmm}
\begin{proof}
The vertical maps are defined to be the embeddings of the submodules generated by the vector $v^{\bbD}_{\vec\lambda_1,\vec\ell_1} \boxtimes v^{\bbD}_{\vec\lambda_2,\vec\ell_2} $. Hence, the lemma follows from the observation that the right vertical map is injective and that its image contains the vector $v^{\bbD}_{\vec\lambda_1,\vec\ell_1} \boxtimes v^{\bbD}_{\vec\lambda_2,\vec\ell_2} $. 
\end{proof}
For a sequence of dominant coweights
$\vec{\lambda}=(\lambda_1, \cdots, \lambda_k)$,  by Definition \ref{de:Dveclamb} we have that  $\mathbb{D}^{ \hbar}(\vec{\ell}, \vec{\lambda})$ is
 the highest weight generated $\calY_{{\lambda}}\otimes_{R_{\lambda}^\hbar} R_{\vec{\lambda}}^\hbar$-submodule of
$\mathbb{D}^{ \hbar}(\ell_1, \lambda_1)\boxtimes\cdots\boxtimes \mathbb{D}^{ \hbar}({\ell_k, \lambda_k})$.

Let $\vec{\ell}=\vec{\ell}'+\vec{\ell}''$, $\sigma_{\vec\lambda,\vec\ell''}\seq\prod_i\sigma_{\lambda_i,\ell_i''}$. We have an embedding of $\calY_{{\lambda}}\otimes_{R_{\lambda}^\hbar} R_{\vec{\lambda}}^\hbar$-modules
\[\mathbb{D}^{ \hbar}(\vec{\ell}, \vec{\lambda})\inj
\sigma_{\vec\lambda,\vec\ell''}^*\mathbb{D}^{ \hbar}(\vec{\ell}', \vec{\lambda})\otimes_{R_{\vec{\lambda}}^\hbar} \mathbb{D}^{ \hbar}(\vec{\ell}'', \vec{\lambda})\]
making the following diagram of $\calY_{{\lambda}}\otimes_{R_{\lambda}^\hbar} R_{\vec{\lambda}}^\hbar$-modules commutative
\begin{equation}\label{eqn:D^hCoprod}
\xymatrix{
\mathbb{D}^{ \hbar}(\vec{\ell}, \vec{\lambda}) \ar[r]\ar[d]
&\sigma_{\vec\lambda,\vec\ell''}^*\mathbb{D}^{ \hbar}(\vec{\ell}', \vec{\lambda})\otimes_{R_{\vec{\lambda}}^\hbar} \mathbb{D}^{ \hbar}(\vec{\ell}'', \vec{\lambda}) \ar[d]\\
\mathbb{D}^{ \hbar}(\ell_1, \lambda_1)\boxtimes\cdots\boxtimes\mathbb{D}^{ \hbar}(\ell_k, \lambda_k)\ar[r]&
{ \left(
\begin{matrix}
\sigma_{\vec\lambda,\vec\ell''}^*(\mathbb{D}^{ \hbar}(\ell_1', \lambda_1)\boxtimes\cdots\boxtimes\mathbb{D}^{ \hbar}(\ell_k', \lambda_k))\\
\otimes_{R_{\vec{\lambda}}^\hbar}\left(\mathbb{D}^{ \hbar}(\ell_1'', \lambda_1)\boxtimes\cdots\boxtimes\mathbb{D}^{ \hbar}(\ell_k'', \lambda_k)\right)
\end{matrix}\right)
}  %
}\end{equation}

\subsection{Demazure modules and standard modules}
In this subsection, we compare the standard modules $\bfV^\hbar(\vec\ell, \vec\lambda)$ with the global Demazure modules ${\mathbb{D}}^{ \hbar}(\vec\ell, \vec\lambda)
$ of the algebra $\calY_{\lambda}\otimes_{R_{\lambda}^\hbar} R_{\vec{\lambda}}^\hbar$. 

Let $\ell=\ell_1+\ell_2$. For the equal-spin nilpotents take the integral level maps of Remark~\ref{rmk:equalspin}, with the shifted scalar and tensor actions of \S\ref{subsubsec:Dlambda}. Denote the resulting intertwiner by
\begin{align*}
&\Delta^{\mathrm{lev}}_{\ell_1,\ell_2;\lambda}: \bfV^\hbar(\ell, \lambda)\to \sigma_{\lambda,\ell_2}^*\bfV^\hbar(\ell_1, \lambda)\otimes_{R_{\lambda}^\hbar}  \bfV^\hbar(\ell_2, \lambda) 
\end{align*}

\begin{thm}\label{prp:compa}
Assume Assumption~\ref{assumption} and the compatible level maps of Remark~\ref{rmk:equalspin}, and assume further that $\bfV^\hbar(\ell, \omega_{i}^{\vee})\allowbreak\otimes_{R_{\omega_i^\vee}^\hbar}K_{\omega_i^\vee}^\hbar$ is irreducible over $\calY_{\omega_i^{\vee}}\allowbreak\otimes_{R_{\omega_i^\vee}^\hbar}K_{\omega_i^\vee}^\hbar$ for all $i\in I$.
 \begin{enumerate}
 \item
 Then there exists a unique isomorphism of $\calY_{\lambda}$-modules sending the highest weight vector to $v^{\bfV}_{\lambda,\ell}$
 \[
\varphi_{\ell, \lambda}:  \mathbb{D}^{ \hbar}(\ell, \lambda)\xrightarrow{\sim} \bfV^\hbar(\ell, \lambda)
\] such that, for every decomposition $\ell=\ell_1+\ell_2$, the following diagram commutes 
\begin{equation}\label{eq:dia:DP}
\xymatrix{
\mathbb{D}^{ \hbar}(\ell, \lambda)
\ar@{^{(}->}[r]  \ar[d]^{\varphi_{\ell, \lambda}}_{\cong}&
 \sigma_{\lambda,\ell_2}^*\mathbb{D}^{ \hbar}(\ell_1, \lambda) \otimes_{R_{\lambda}^\hbar} 
 \mathbb{D}^{ \hbar}(\ell_2, \lambda)\ar[d]^{\sigma_{\lambda,\ell_2}^*\varphi_{\ell_1, \lambda} \otimes_{R_{\lambda}^\hbar} \varphi_{\ell_2, \lambda}}_{\cong}
\\
 \bfV^\hbar(\ell, \lambda) 
 \ar[r]^(0.4){\Delta^{\mathrm{lev}}_{\ell_1,\ell_2;\lambda}} & 
 \sigma_{\lambda,\ell_2}^*\bfV^\hbar(\ell_1, \lambda)  \otimes_{R_{\lambda}^\hbar} \bfV^\hbar(\ell_2, \lambda) 
 &}
\end{equation}
\item
We have a $\calY_{\lambda}\otimes_{R_{\lambda}^\hbar} R_{\vec{\lambda}}^\hbar$-module isomorphism 
\[
\varphi_{\vec\ell, \vec\lambda}:  {\mathbb{D}}^{ \hbar}(\vec\ell, \vec\lambda)\xrightarrow{\sim} \bfV^\hbar(\vec\ell, \vec\lambda)
\] 
which is compatible, under $\boxtimes_i\varphi_{\ell_i,\lambda_i}$, with their embeddings into
$\mathbb{D}^{ \hbar}(\ell_1, \lambda_1)\boxtimes\cdots\boxtimes \mathbb{D}^{ \hbar}({\ell_k, \lambda_k})$ and $\bfV^\hbar(\ell_1, \lambda_1)\boxtimes\cdots\boxtimes \bfV^\hbar({\ell_k, \lambda_k})$ respectively. 
\end{enumerate}
\end{thm}
Part (2) follows from (1): by Definitions~\ref{de:Dveclamb} and~\ref{def:DPveclamb}, both $\bbD^{\hbar}(\vec\ell, \vec\lambda)$ and $\bfV^\hbar(\vec\ell, \vec\lambda)$ are the $\calY_{\lambda}\otimes_{R_{\lambda}^\hbar}R_{\vec{\lambda}}^\hbar$-submodules generated by the tensor products of the highest weight vectors, and $\boxtimes_i\varphi_{\ell_i,\lambda_i}$ matches these.%

The rest of this subsection is devoted to the proof of Theorem \ref{prp:compa}(1). 

\begin{lmm}\label{lem:torsion_free_localization}
If $\bfV^\hbar(\ell,\lambda)$ is torsion-free over $R_\lambda$ and
highest weight generated over $\calY_\lambda$, then it is the
$\calY_\lambda$-submodule of its localization generated by the
highest weight vector.
\end{lmm}
More precisely, let $\eta:\Hilb^{\lambda}_{\eta}\inj\Hilb^\lambda$ be the generic point of $\Hilb^\lambda$, a connected component of $\Hilb^*$ (see \eqref{eq:SigmaHilb}), and let $\bfV^\hbar(\ell, \lambda)_{\eta}$ be the quasicoherent sheaf $\eta_*\eta^*\bfV^\hbar(\ell, \lambda)$. Then, the natural map  
\[\bfV^\hbar(\ell, \lambda)\to \bfV^\hbar(\ell, \lambda)_{\eta}\] is injective, and its image is the $\calY_{\lambda}$-submodule generated by the highest weight vector $v_{\lambda,\ell} $ in 
$
\bfV^\hbar(0, \ell, \lambda)=H^*_{c, C_{\gamma(\ell,\lambda)}}(\pt)^{\vee}
$ (Definition~\ref{def:hw-vector}).

For any finite loopless quiver and any nilpotent framing
endomorphism, Theorem~\ref{thm:hwg} gives finite freeness of each
weight space and generation by the vacuum over the spherical algebra.
In type $ADE$ there are only finitely many nonzero weight spaces,
so $\bfV^\hbar(\ell,\lambda)$ is finite free over $R_\lambda^\hbar$.
In particular, the hypotheses of Lemma~\ref{lem:torsion_free_localization}
hold for every dominant coweight $\lambda$ whenever the chosen action
contains the spherical generators. In the Yangian case it suffices
that the image of \eqref{eq:YangiantoY} contain these generators.

\begin{proof}[Proof of Lemma \ref{lem:torsion_free_localization}]
    Injectivity follows from torsion-freeness assumption. Notice that the map is a $\calY_{\lambda}$-module homomorphism. The statement about image then follows from the assumption that $\bfV^\hbar(\ell, \lambda)$  is generated by $\bfV^\hbar(0, \ell, \lambda)$.
\end{proof}
Let $\lambda=\sum_{j=1}^k \lambda_j$. Denote $\vec{\lambda}=(\lambda_1, \ldots, \lambda_k)$. Let $\Sigma:\Hilb^{\vec{\lambda}}\to \Hilb^{{\lambda}}$ be the addition map of \S\ref{subsec:convBS}. 
Compatibility of the level intertwiners of Remark~\ref{rmk:equalspin} with the framing maps of Lemma~\ref{lem:Sigma-stab} gives the following commutative diagram of $\calY_\lambda$-modules.
\begin{equation}\label{eq:Wbreak}
\xymatrix{
\bfV^\hbar(\ell, \lambda)\ar[r]^{\Delta^{\mathrm{lev}}_{\ell_1,\ell_2;\lambda}}\ar[d]&  \sigma_{\lambda,\ell_2}^*\bfV^\hbar(\ell_1, \lambda)\otimes_{R_{\lambda}^\hbar} \bfV^\hbar(\ell_2, \lambda) \ar[d]\\
\Sigma_{*}\Big(\bfV^\hbar(\ell, \lambda_1)\boxtimes\cdots\boxtimes\bfV^\hbar(\ell, \lambda_k)\Big)\ar[r]&
\Sigma_{*}\left( 
{\begin{matrix}
\Big(\sigma_{\lambda_1,\ell_2}^*\bfV^\hbar(\ell_1, \lambda_1)\otimes_{R_{\lambda_1}^\hbar}\bfV^\hbar(\ell_2, \lambda_1)\Big) \\
\boxtimes\cdots\boxtimes \\
\Big(\sigma_{\lambda_k,\ell_2}^*\bfV^\hbar(\ell_1, \lambda_k)\otimes_{R_{\lambda_k}^\hbar} \bfV^\hbar(\ell_2, \lambda_k)\Big)
\end{matrix}}
\right)
}\end{equation}

\begin{cor}\label{conj:local_line_bundle}
Assume Assumption~\ref{assumption} and the compatible level maps of Remark~\ref{rmk:equalspin}, and assume further that $\bfV^\hbar(\ell, \omega_{i}^{\vee})\allowbreak\otimes_{R_{\omega_i^\vee}^\hbar}K_{\omega_i^\vee}^\hbar$ is irreducible over $\calY_{\omega_i^{\vee}}\allowbreak\otimes_{R_{\omega_i^\vee}^\hbar}K_{\omega_i^\vee}^\hbar$ for all $i\in I$.
Then all the maps in diagram \eqref{eq:Wbreak} are injective. 
\end{cor}
\begin{proof}
Since $\Hilb^{\lambda}$ is integral, locally free coherent sheaves on it are torsion-free. By Lemma~\ref{lem:torsion_free_localization}, the domain and target of the top horizontal level map  embed into, respectively,
$\bfV^\hbar(\ell, \lambda)_\eta$ and $\bigl(\sigma_{\lambda,\ell_2}^*\bfV^\hbar(\ell_1, \lambda)\bigr)_\eta \otimes  \bfV^\hbar(\ell_2, \lambda)_\eta $. 

For the left vertical map: The moduli spaces $\calM^{\rm tri}(\ell\lambda) $ and $\prod_{i} \calM^{\rm tri}(\ell\lambda_i)$ have the same $T_{\lambda}\times \C^*_{\hbar}$-fixed points. By equivariant localization, the adjoint map $$\Sigma^*\bfV^\hbar(\ell, \lambda)_{\eta} \to \big(\bfV^\hbar(\ell, \lambda_1)\boxtimes\cdots\boxtimes\bfV^\hbar(\ell, \lambda_k)\big)_\eta$$ is an isomorphism, when $\eta\in \Hilb^{\vec{\lambda}}$ is generic. By flatness of $\Sigma$ and freeness of $\bfV^\hbar(\ell, \lambda) $, 
the adjunction 
\[\bfV^\hbar(\ell, \lambda)\to\Sigma_*\Sigma^*\big(\bfV^\hbar(\ell, \lambda)\big)\]
is also injective. By Lemma~\ref{lem:torsion_free_localization}, the left vertical map is injective.

The injectivity of the right vertical map is similar. 

By the irreducibility assumption, the bottom map is injective when all $\lambda_i$ are fundamental coweights. As a consequence, the top horizontal map is injective. 

For general $\lambda_i$, one can decompose $\lambda_i$ further into a sum of fundamental coweights, and a diagram similar to \eqref{eq:Wbreak} shows that the bottom map is injective. 
\end{proof}

\begin{proof}[Proof of Theorem \ref{prp:compa}]

Let $\lambda=\sum_{j=1}^k \lambda_j$ with each $\lambda_j$ a fundamental coweight. 
By Corollary~\ref{conj:local_line_bundle}, we have an injective map 
$$\bfV^\hbar(\ell, \lambda) \inj \Sigma_{*}\Big(\bfV^\hbar(\ell, \lambda_1)\boxtimes\cdots\boxtimes\bfV^\hbar(\ell, \lambda_k)\Big)$$
of modules over $\calY_{\lambda}$. 

Recall that, by Definition \ref{eq:defD}, $\mathbb{D}^{ \hbar}(\ell, \lambda)$ is a submodule of $\Sigma_{*}\Big(\bbD^{ \hbar}(\ell, \lambda_1)\boxtimes\cdots\boxtimes\bbD^{ \hbar}(\ell, \lambda_k)\Big)$ generated by the highest weight vector $\boxtimes_i v^{\bbD}_{\lambda_i,\ell}$. With the highest weight vectors placed in degree zero, we have canonical isomorphisms
\begin{align*}
\bfV^\hbar(0, \ell, \lambda)=H^*_{c, C_{\gamma(\ell,\lambda)}}(\pt)^{\vee} 
\cong R_\lambda^\hbar \cong \mathbb{D}^{ \hbar}(\ell, \lambda)_{v=0}. 
\end{align*} 

Corollary \ref{cor:inj_fundamental} gives the isomorphism  of $\calY_{\lambda}$-modules
\[\boxtimes_{ i} \varphi_{\ell, \lambda_i}:
\Sigma_{*} (\boxtimes_{i} \mathbb{D}^{ \hbar}(\ell,\lambda_i) )\cong 
\Sigma_{*}(\boxtimes_{i} \bfV^\hbar(\ell,\lambda_i)).\]
Taking  on both sides  the $\calY_{\lambda}$-submodules generated by $\boxtimes_{i} v_{\lambda_i,\ell}$, we obtain the isomorphism of $\calY_{\lambda}$-modules
\[
 \varphi_{\ell, \lambda}: \mathbb{D}^{ \hbar}(\ell, \lambda)\xrightarrow{\sim} \bfV^\hbar(\ell, \lambda)\] 
 making the following diagram commute 
\begin{equation*}
\xymatrix{
\mathbb{D}^{ \hbar}(\ell, \lambda)
\ar@{^{(}->}[r]  \ar[d]^{\varphi_{\ell, \lambda}}_{\cong} &
\Sigma_{*} (\boxtimes_{i} \mathbb{D}^{ \hbar}(\ell,\lambda_i) )
\ar[d]^{\boxtimes_{i}\varphi_{\ell, \lambda_i}}\\
 \bfV^\hbar(\ell, \lambda)
\ar[r] & 
\Sigma_{*} (\boxtimes_{i} \bfV^\hbar(\ell,\lambda_i) )
 &}
\end{equation*}

The commutativity of \eqref{eq:dia:DP} follows from the commutativity of diagram \eqref{eq:Wbreak} and the definition of $\bbD^{\hbar}(\ell, \lambda)$. 
\end{proof}

\section{Global Demazure module of the current algebra}\label{sub:globDemazure}
\subsection{Definition}\label{subsec:globDem-def}
In this subsection, we briefly review the global Demazure modules defined in \cite{DFF}. 

Let \(\mathfrak{g}\) be a simple Lie algebra of type $ADE$ and let \(\mathfrak{g}[t]\) denote its current algebra.
Suppose \(M_{1}\) and \(M_{2}\) are cyclic \(\mathfrak{g}[t]\)-modules with fixed cyclic vectors
\(w_{1} \in M_{1}\) and \(w_{2} \in M_{2}\).
The \emph{cyclic product} of \(M_{1}\) and \(M_{2}\) is defined as
\[
M_{1} \odot M_{2}
\;\seq\;
U(\mathfrak{g}[t]) \cdot (w_{1} \otimes w_{2})
\;\subset\;
M_{1} \otimes M_{2}.
\]
Let
\(M_{1},\dots,M_{k}\) be cyclic graded \(\mathfrak{g}[t]\)-modules with chosen cyclic vectors.
We define the global module as
\[
R(M_1, \cdots, M_k)\seq M_1[z_1] \odot M_2[z_2] \odot \cdots \odot M_k[z_k], 
\]
where $M_i[z_i]$ is defined as a module isomorphic to $M_i\otimes \C[z_i]$ with the action of $\mathfrak{g}[t]$ given by
\begin{equation}\label{evalue}
xt^l\cdot (v\otimes z_i^k)=\sum_{j=0}^{l} (-1)^{l-j} {l  \choose j} (xt^j\cdot v)\otimes z_i^{l+k-j}, 
\end{equation} for $l, k\in \Z_{\geq 0}$, $x\in \mathfrak{g}$ and $v\in M_i$. The variables $z_1,\ldots,z_k$ of the different factors $M_i[z_i]$ are independent; they are written $z_i$ below.

For $\ell\in \Z_{\geq 0}$,  we denote by $D_{\ell, \lambda_i}$ the local level $\ell$ affine Demazure module with
highest weight $\ell\iota(\lambda_i)$, $i=1, \cdots, N$ \cite[\S2.3]{DFF}, where $\iota$ is the map from coweights to weights given by the minimal invariant form, an isomorphism as $\fg$ is simply laced. The  global Demazure module $\mathbb{D}(\ell, {\lambda})$ is defined as
\[
\mathbb{D}(\ell, {\lambda})\seq R(D_{\ell, \lambda_1}, \ldots,  D_{\ell, \lambda_N}), 
\] 
where $\lambda=\sum_{i=1}^{N} \lambda_i$ with each $\lambda_i$ a fundamental coweight. Let $m_i=\# \{j: \lambda_j=\omega_i^{\vee}\}$. We have an action of  \[
\C[z_{1}, \ldots, z_{N}]^{S_{m_1}\times \cdots\times S_{m_n}}=R_{\lambda} \inj \C[z_1, \cdots, z_{N}]. 
\] Thus, we view $\mathbb{D}(\ell, {\lambda})$ as a module over $\Hilb^{\lambda}$.  Note that on $\Hilb^{\lambda}$, the definition is independent of the ordering of the fundamental coweights  in $\lambda=\sum_i \lambda_i$. 

Let $\vec{\lambda}=(\lambda_1, \cdots, \lambda_k)$ be a sequence of $k$ arbitrary dominant coweights in $X_\ast^+(T)$. 
Let $\vec{\ell}=(\ell_1, \cdots, \ell_k)\in \N^k$. 
We define generalized global Demazure
modules as in \cite[Remark 2.2]{D23}. 

\begin{definition}\label{def:vecD}
Let ${\bbD}(\vec{\ell}, \vec{\lambda})$ be the $U(\fg[t])\otimes R_{\vec{\lambda}}$-submodule of 
\[
(\bbD(\ell_1, \lambda_1)\boxtimes \bbD(\ell_2, \lambda_2)\boxtimes\cdots 
\boxtimes \bbD(\ell_k, \lambda_k))\]
generated by the tensor product of cyclic vectors. 
\end{definition}

\subsection{The Heisenberg filtration} \label{subsec:assocgr} \label{subsubsec:hbar-filtration}
Throughout this subsection the Calabi--Yau torus is $D=\C^\times_{\hbar}$ of Example~\ref{ex:QuiverVar}, so that $R_D=H^*_D(\pt)=\C[\hbar]$ with $\deg\hbar=2$, and $D\subseteq G_w=C_{\gamma}$. All algebras and modules below are graded $\C[\hbar]$-modules. For a ring $R$ of equivariant parameters we write $R[\hbar]\seq R\otimes_{\C}\C[\hbar]$. For $w=\ell\lambda$ and $\mathsf{f}_w=\mathsf{f}(\ell,\lambda)$ the subgroup $\GL_{\lambda}\times D$ of $C_{\gamma(\ell,\lambda)}$ is a maximal reductive subgroup, so $R_{G_w}=R_{\lambda}^\hbar$, and $\bfV^\hbar(\ell,\lambda)$ is a module over $R_{\lambda}^\hbar$.

Recall from \S\ref{subsec:calY} the $R_{G_w}$-linear algebra homomorphism $\omega^{+}\colon\calH_{\nil}\otimes R_{G_w}\to\calA(w,\mathsf{f}_w)$ of \eqref{eq:omegaplus}, the anti-automorphism $\varsigma$ of $\calA(w,\mathsf{f}_w)$, with $\omega^{-}=\varsigma\circ\omega^{+}$, and the subalgebras $\calY^{+}_{G_w}$, generated by the image of $\omega^{+}$ and the tautological classes, $\calY^{-}_{G_w}=\varsigma(\calY^{+}_{G_w})$, and $\calY_{G_w}$, generated by $\calY^{\pm}_{G_w}$ (Assumption~\ref{assumption}).
Here $\calH_{\nil}$ is the nilpotent COHA defined after \eqref{eq:Hallmul}.

\medskip
\noindent\emph{Gradings.}
Each of $\calH_{\nil}$, $R_{G_w}$, $\calA(w,\mathsf{f}_w)$, $\calY_{G_w}$ and $\bfV_w$ is graded by the cohomological degree. We normalise the degrees of the components, by shifts depending on the dimension vectors, so that the product of $\calH_{\nil}$, the convolution product of $\calA(w,\mathsf{f}_w)$ and its action on $\bfV_w$, the maps $\omega^{+}$ and $\varsigma$, the coproduct \eqref{eq:coY} and the maps \eqref{eq:standardCoprod} are homogeneous of degree $0$, and the highest weight vector $v_\emptyset$ has degree $0$; cf.\ \cite[2.7]{CG} for convolution. The parameter $\hbar$ is central of degree $2$.

\begin{definition}\label{def:hbar-filtration}
Let $M=\bigoplus_{n\in\Z}M^{n}$ be a graded $\C[\hbar]$-module, $\deg\hbar=2$, and $M^{\leq n}\seq\bigoplus_{m\leq n}M^{m}$. The \emph{$\hbar$-filtration} of $M$ is the increasing filtration
\[
F_dM\seq \C[\hbar]\cdot M^{\leq 2d}=\sum_{k\geq 0}\hbar^{k}M^{\leq 2d},\qquad d\in\Z,
\]
that is, the filtration generated by the cohomological grading when $\hbar$ is placed in degree $0$ and degrees are halved. We write $\gr M=\bigoplus_{d}\gr_dM$ with $\gr_dM=F_dM/F_{d-1}M$, and $\bar M\seq M/\hbar M$, a graded $\C$-vector space.
\end{definition}
If $D$ is replaced by the trivial torus, so that there is no $\hbar$, then $F_dM=M^{\leq 2d}$ is the filtration associated with the grading and $\gr M=M$ for $M$ concentrated in even degrees.

\begin{lemma}\label{lem:hbar-filtration}
Let $B$ be a graded $\C[\hbar]$-algebra and $M$ a graded $B$-module, with $\hbar$ central of degree $2$.
\begin{enumerate}[(1)]
\item $F_aB\cdot F_bB\subseteq F_{a+b}B$ and $F_aB\cdot F_bM\subseteq F_{a+b}M$, so that $B$ is a filtered algebra and $M$ a filtered $B$-module; $\gr B$ is a graded algebra and $\gr M$ a graded $\gr B$-module. A homogeneous $\C[\hbar]$-linear map of degree $0$ is filtered. The $\hbar$-filtration of $M_1\otimes_{\C[\hbar]}M_2$ is the tensor product of the $\hbar$-filtrations of $M_1$ and $M_2$.
\item If $M=B\cdot v$ for a homogeneous $v$ of degree $0$, then $F_dM=F_dB\cdot v$.
\item Suppose that $B$ and $M$ are \emph{even}, i.e.\ concentrated in even degrees, and have no $\hbar$-torsion. Multiplication by powers of $\hbar$ induces canonical isomorphisms $\gr_dB\cong\bar B^{2d}\otimes_{\C}\C[\hbar]$ and $\gr_dM\cong\bar M^{2d}\otimes_{\C}\C[\hbar]$. Hence $\gr B\cong\bar B[\hbar]$ as graded algebras and $\gr M\cong\bar M[\hbar]$ as graded $\gr B$-modules, where $\bar B=B/\hbar B$ acts on $\bar M=M/\hbar M$; in particular $\gr M\otimes_{\C[\hbar]}\C_{\hbar=c}\cong\bar M$ for every $c\in\C$. For a homogeneous $\C[\hbar]$-linear map $f\colon M\to M'$ of degree $0$ between such modules, $\gr f$ corresponds to $\bar f\otimes\C[\hbar]$. If $M_1$, $M_2$ are such modules, so is $M_1\otimes_{\C[\hbar]}M_2$, and $\gr(M_1\otimes_{\C[\hbar]}M_2)\cong\gr M_1\otimes_{\C[\hbar]}\gr M_2$.
\end{enumerate}
\end{lemma}
\begin{proof}
(1) $B^{\leq 2a}B^{\leq 2b}\subseteq B^{\leq 2(a+b)}$, $B^{\leq 2a}M^{\leq 2b}\subseteq M^{\leq 2(a+b)}$, and $\hbar$ is central; the remaining assertions are clear.

(2) As the action is graded and $M=Bv$, we have $M^{n}=B^{n}v$; so $F_dM=\C[\hbar]B^{\leq 2d}v=F_dB\cdot v$.

(3) Since $F_dM=\sum_{j\geq0}\hbar^{j}M^{\leq 2d}$ is generated by homogeneous elements, it is a graded submodule of $M$; write $(F_dM)^{n}\seq F_dM\cap M^{n}$ for its component of degree $n$. As $\deg\hbar=2$, the elements of $\hbar^{j}M^{m}$ have degree $m+2j$, so $(F_dM)^{n}$ is the sum of the $\hbar^{j}M^{n-2j}$ with $j\geq0$ and $n-2j\leq 2d$. Let $n$ be even and $k\seq \max(0,(n-2d)/2)$; the condition on $j$ is $j\geq k$. As $\hbar M^{n-2j-2}\subseteq M^{n-2j}$, we have $\hbar^{j+1}M^{n-2j-2}\subseteq\hbar^{j}M^{n-2j}$, so the terms decrease with $j$, and the sum is its first term:
\[
(F_dM)^{n}=\sum_{j\geq k}\hbar^{j}M^{n-2j}=\hbar^{k}M^{n-2k}.
\]
Thus $(\gr_dM)^{n}=0$ for $n<2d$, while for $n=2d+2k$ multiplication by $\hbar^{k}$ induces $\bar M^{2d}=M^{2d}/\hbar M^{2d-2}\cong\hbar^{k}M^{2d}/\hbar^{k+1}M^{2d-2}=(\gr_dM)^{n}$, as $M$ has no $\hbar$-torsion. For $b\in B^{2a}$ and $m\in M^{2d}$ the class of $bm$ in $(\gr_{a+d}M)^{2a+2d}=\bar M^{2a+2d}$ is $\bar b\bar m$, which gives the compatibility with the actions, and likewise with $f$. For the tensor product: $M_1\otimes_{\C[\hbar]}M_2$ has no $\hbar$-torsion because $M_1$ is flat over $\C[\hbar]$ and $M_2$ embeds in $M_2\otimes_{\C[\hbar]}\C(\hbar)$, and $\overline{M_1\otimes_{\C[\hbar]}M_2}=\bar M_1\otimes_{\C}\bar M_2$.
\end{proof}

\begin{lemma}\label{lem:gr-cyclic}
Let $B$ be an algebra with an exhaustive increasing filtration, $1\in F_0B$, let $N$ be a filtered $B$-module, $v\in F_0N$, and $M\seq B\cdot v\subseteq N$ with the filtration $F_dM\seq F_dB\cdot v$.
\begin{enumerate}[(1)]
\item $F_dM\subseteq M\cap F_dN$, and the induced map $\gr M\to\gr N$ is a homomorphism of $\gr B$-modules with image $\gr B\cdot\bar v$, where $\bar v\in\gr_0N$ is the class of $v$.
\item $\gr M\to\gr N$ is injective if and only if $F_dM=M\cap F_dN$ for all $d$.
\item Let $S\subseteq\gr B$ be a central subalgebra which is a domain. If $\gr M$ is a torsion-free $S$-module, and $\gr M\otimes_S\Frac(S)$ and $(\gr B\cdot\bar v)\otimes_S\Frac(S)$ have the same finite dimension, then $\gr M\to\gr B\cdot\bar v$ is an isomorphism. This holds in particular if $\gr M$ and $\gr B\cdot\bar v$ are free $S$-modules of the same finite rank.
\end{enumerate}
\end{lemma}
\begin{proof}
(1) The class of $bv$, $b\in F_dB$, is sent to $\bar b\bar v$. (2) Injectivity in degree $d$ says $F_dB\,v\cap F_{d-1}N=F_{d-1}B\,v$, which holds if $F_eM=M\cap F_eN$ for all $e$. Conversely, let $x\in M\cap F_dN$ and let $e$ be minimal with $x\in F_eB\,v$. If $e>d$, then $x\in F_eB\,v\cap F_{e-1}N=F_{e-1}B\,v$, contradicting the minimality of $e$; so $x\in F_dM$. (3) By (1) the map is surjective. Its kernel is a submodule of $\gr M$, hence torsion free. It vanishes after $\otimes_S\Frac(S)$, since a surjection between vector spaces of the same finite dimension is injective; so it is torsion, hence zero.
\end{proof}

By Lemma~\ref{lem:hbar-filtration}(1), the $\hbar$-filtration makes $\calH_{\nil}$, $R_{G_w}$, $\calA(w,\mathsf{f}_w)$ and $\calY_{G_w}$ filtered algebras, $\bfV_w$ a filtered module, and $\omega^{\pm}$, the coproduct \eqref{eq:coY} and the maps \eqref{eq:standardCoprod} filtered maps. On $\calH_{\nil}$ it is the filtration by the cohomological degree with respect to $\GL_v$, with the $D$-equivariant parameter $\hbar$ placed in degree $0$; we call it the Heisenberg filtration, cf.\ \cite{KS}; it is the geometric counterpart of the loop filtration of the Yangian in \S\ref{subsubsec:ADE} below. On $R_{G_w}$ it is the filtration by half the cohomological degree, again with $\hbar$ in degree $0$.

By Lemma~\ref{lem:hbar-filtration}(2) and the item \emph{Highest weight} of Assumption~\ref{assumption}, the $\hbar$-filtration of the standard module is the cyclic filtration
\[
F_d\bfV^\hbar(\ell,\lambda)=F_d\calY_{\lambda}\cdot v_{\lambda,\ell},
\]
and likewise $F_d\bfV^\hbar(\vec\ell,\vec\lambda)=F_d\big(\calY_{\lambda}\otimes_{R_{\lambda}^\hbar}R_{\vec\lambda}^\hbar\big)\cdot v_{\vec\lambda,\vec\ell}$ for the module of Definition~\ref{def:DPveclamb}, where $\boxtimes_{i}\bfV^\hbar(\ell_i,\lambda_i)$ carries the tensor product of the $\hbar$-filtrations. The maps in diagram \eqref{eq:Wbreak} are homogeneous of degree $0$, hence filtered, and so is $\varphi_{\ell,\lambda}$ of Theorem~\ref{prp:compa}, which is induced by them. Finally, the coproduct $\Delta^{\mathrm{fr}}_{\lambda_1,\lambda_2;\ell}$ of \eqref{coprod:std} is $\calY$-linear for the coproduct \eqref{eq:coY} (Lemma~\ref{lem:module_homomorphism}) and sends $1\otimes v_{\lambda,\ell}$ to $v_{\lambda_1,\ell}\boxtimes v_{\lambda_2,\ell}$, since for $v=0$ all the spaces involved are points and the stable class is $1$ (cf.\ the proof of Lemma~\ref{lem:Sigma-stab}).

\subsection{The case $ADE$}\label{subsubsec:ADE}
Let $Q$ be the Dynkin quiver of a simple Lie algebra $\fg$ of type $ADE$, and let $Y_{\hbar}(\fg)$ be the Yangian in Drinfeld's new realisation, generated over $\C[\hbar]$ by $x^{\pm}_{i,r}$, $h_{i,r}$, $i\in I$, $r\geq 0$. Its defining relations are homogeneous for
\[
\deg\hbar=2,\qquad \deg x^{\pm}_{i,r}=\deg h_{i,r}=2r,
\]
so $Y_{\hbar}(\fg)$ is a graded $\C[\hbar]$-algebra, concentrated in even degrees. It is free over $\C[\hbar]$, and $Y_{\hbar}(\fg)/\hbar Y_{\hbar}(\fg)\cong U(\fg[t])$ with $x^{\pm}_{i,r}\mapsto x^{\pm}_it^{r}$, $h_{i,r}\mapsto h_it^{r}$ (cf.\ \cite[Prop.~12.1.6]{CP}). The $\hbar$-filtration of $Y_{\hbar}(\fg)$ is the loop filtration
\begin{equation}\label{eq:loopfilt}
F_dY_{\hbar}(\fg)=\operatorname{span}_{\C[\hbar]}\Big\{x^{\epsilon_1}_{i_1,r_1}\cdots x^{\epsilon_m}_{i_m,r_m}\;\Big|\;\sum_{j=1}^{m}r_j\leq d\Big\},\qquad \epsilon_j\in\{+,-,0\},\ x^{0}_{i,r}\seq h_{i,r},
\end{equation}
and by Lemma~\ref{lem:hbar-filtration}(3)
\[
\gr Y_{\hbar}(\fg)\cong U(\fg[t])\otimes_{\C}\C[\hbar].
\]
The coproduct $\Delta$ of $Y_{\hbar}(\fg)$ (see \cite[Def.~4.6]{GNW}) is homogeneous of degree $0$, hence filtered, and $\gr\Delta$ is the coproduct of $U(\fg[t])[\hbar]$, for which the elements of $\fg[t]$ are primitive: by Lemma~\ref{lem:hbar-filtration}(3), $\gr\Delta$ is $\bar\Delta\otimes\C[\hbar]$, where $\bar\Delta$ is the coproduct of $Y_{\hbar}(\fg)/\hbar=U(\fg[t])$.

For the comparison we assume that the integral homomorphism
\eqref{eq:YangiantoY} is homogeneous of degree zero for the
cohomological grading of $R_{G_w}$, hence filtered, and that
the coproduct \eqref{eq:coY} corresponds to $\Delta$ under it.
We use highest weight generation over
$Y_\hbar(\fg)\otimes_{\C[\hbar]}R_\lambda^\hbar$ as in
Assumption~\ref{assumption}. By Theorem~\ref{thm:hwg} it suffices
that the image of \eqref{eq:YangiantoY} contain the spherical
generators.
 So by Lemma~\ref{lem:hbar-filtration}(2) its $\hbar$-filtration is
\begin{equation}\label{eq:cyclic-Yangian}
F_d\bfV^\hbar(\ell,\lambda)=F_d\big(Y_{\hbar}(\fg)\otimes_{\C[\hbar]} R_{\lambda}^\hbar\big)\cdot v_{\lambda,\ell},
\end{equation}
with $R_{\lambda}$ in half its cohomological degree. More generally, for a cyclic module $M=Y_{\hbar}(\fg)\cdot v$ we use the cyclic filtration $F_dM\seq F_dY_{\hbar}(\fg)\cdot v$; then $\gr M$ is a graded $U(\fg[t])[\hbar]$-module generated by $\bar v$.

\medskip
\noindent\emph{Evenness.} Lemma~\ref{lem:hbar-filtration}(3) is applied below to even modules, i.e.\ to graded modules concentrated in even degrees. The algebras $Y_{\hbar}(\fg)$ and $R_{\lambda}^\hbar$ are even. If $B$ is an even algebra and $v$ is homogeneous of degree $0$, the cyclic module $B\cdot v$ is even, as $(B\cdot v)^{n}=B^{n}\cdot v$ (proof of Lemma~\ref{lem:hbar-filtration}(2)). So, for the normalisation of the degrees in \S\ref{subsubsec:hbar-filtration}, under the item \emph{Highest weight} of Assumption~\ref{assumption} the module $\bfV^\hbar(\ell,\lambda)=\big(Y_{\hbar}(\fg)\otimes_{\C[\hbar]} R_{\lambda}^\hbar\big)\cdot v_{\lambda,\ell}$ is even, and so are $\bbD^{\hbar}(\vec\ell,\vec\lambda)$ and $\bfV^\hbar(\vec\ell,\vec\lambda)$, which are cyclic by definition. Tensor products over $R[\hbar]$ of even modules are even, and so are the graded $R[\hbar]$-duals of even free modules, for $R=R_{\lambda}$ or $R_{\vec\lambda}$.

\medskip
\noindent\emph{Shifts.}
For $a\in\C$ the shift automorphism $\tau_a$ of $Y_{\hbar}(\fg)$ is given, for $x=x^{\pm}_i,h_i$, by
\[
\tau_a(x_{r})=\sum_{s=0}^{r}\binom{r}{s}a^{r-s}x_{s},
\]
i.e.\ $x(z)\mapsto x(z-a)$ on the generating series $x(z)=\sum_{r\geq 0}x_rz^{-r-1}$. Its universal version $\tau_u\colon Y_{\hbar}(\fg)\to Y_{\hbar}(\fg)[u]$, with $\deg u=2$, is homogeneous of degree $0$ and extends to a $\C[u]$-linear automorphism of $Y_{\hbar}(\fg)[u]$ with inverse $\tau_{-u}$. For a $Y_{\hbar}(\fg)$-module $V$, define
\begin{equation}\label{eq:Vshift}
V(u)\seq\tau_u^{*}\big(V\otimes_{\C}\C[u]\big),
\end{equation}
a $Y_{\hbar}(\fg)[u]$-module whose fibre at $u=a$ is $\tau_a^{*}V$. Give $Y_{\hbar}(\fg)[u]$ the tensor product of the loop filtration and the filtration of $\C[u]$ by degree in $u$.

\begin{lemma}\label{lem:shift}
Let $V=Y_{\hbar}(\fg)\cdot v$ be cyclic, with its cyclic filtration. Then $V(u)=Y_{\hbar}(\fg)[u]\cdot(v\otimes 1)$, its cyclic filtration is $F_dV(u)=\sum_{a+b\leq d}F_aV\otimes u^{b}$, and
\[
\gr V(u)\cong(\gr V)\otimes_{\C}\C[u],\qquad xt^{r}\cdot(\bar w\otimes u^{k})=\sum_{s=0}^{r}\binom{r}{s}\,(xt^{s}\bar w)\otimes u^{k+r-s}.
\]
After the change of coordinate $u=-z$ this is the module $(\gr V)[z]$ of \eqref{evalue}. In particular, if $V=U(\fg)[\hbar]\cdot v$, then $\gr V=V$ with $t\fg[t]$ acting by $0$, and $\gr V(u)\cong V[z]$ is the global module \eqref{evalue} of the evaluation module $V|_{\fg}$.
\end{lemma}
\begin{proof}
Since $\tau_u(x_r)$ has total degree $r$ in the loop degree and the degree in $u$, the automorphisms $\tau_{\pm u}$ of $Y_{\hbar}(\fg)[u]$ preserve the filtration. The action of $y\in Y_{\hbar}(\fg)[u]$ on $V(u)$ is that of $\tau_u(y)$ on $V\otimes\C[u]$. Hence $F_dY_{\hbar}(\fg)[u]\cdot(v\otimes1)=\tau_u\big(F_dY_{\hbar}(\fg)[u]\big)\cdot(v\otimes 1)=F_dY_{\hbar}(\fg)[u]\cdot(v\otimes1)$, computed with the untwisted action, and the latter is $\sum_{a+b\leq d}F_aV\otimes u^{b}$. This gives the first two assertions, and $\gr_dV(u)=\bigoplus_{a+b=d}\gr_aV\otimes u^{b}$. The generator $x_r$ acts on $V(u)$ by $\sum_{s}\binom{r}{s}u^{r-s}x_s$, and each term maps $F_aV\otimes u^{k}$ to $F_{a+s}V\otimes u^{k+r-s}$, of total degree $a+k+r$; this gives the formula for the action on $\gr V(u)$. Substituting $u=-z$ and $\bar w\otimes u^{k}=(-1)^{k}\,\bar w\otimes z^{k}$ gives the signs $(-1)^{r-s}$ of \eqref{evalue}. If $V=U(\fg)[\hbar]v$ then $F_0V=V$, so $\gr V=\gr_0V=V$ and $x t^{s}$, $s>0$, which maps $\gr_0V$ to $\gr_sV=0$, acts by $0$.
\end{proof}

\begin{prop}\label{propbyRyo}
Let $\mathfrak{g}$ be a simple Lie algebra of type $ADE$.
Let $V$ denote the fiber at $u=0$ of the module $\mathrm{KR}^{(\ell)}_i$.
Then we have $\operatorname{gr} V \isom D_{\ell, \omega_i^\vee}[\hbar]$.
\end{prop}
\begin{proof}
By Fourier--Littelman \cite{FL07}, we know that the $D_{\ell, \omega_i^\vee}[\hbar]$ is isomorphic to the KR-module in the sense of Chari--Moura \cite{CM}.
In other words, it has the presentation with a cyclic vector $v$ subject to the relations 
\begin{equation}\label{eq:relKR}
x^+_{j} t^k \cdot v = 0, \quad h t^k \cdot v = \delta_{k,0} \ell \omega_i(h) v \qquad \text{($h \in \mathfrak{h}$, $j \in I$, $k \in \mathbb{Z}_{\ge 0}$)},
\end{equation}
and
\begin{equation}\label{eq:relKR2}
(x^-_i)^{\ell+1}\cdot v = x_i^-t \cdot v = x^-_{j} \cdot v = 0 \qquad \text{($j \in I \setminus \{i\}$)}.
\end{equation}
We note that the KR-modules over the Yangian $Y_\hbar(\mathfrak{g})$ and the quantum affine algebra $U_q(\mathfrak{g})$ shares the same $q$-character (cf.\ Gautam--Toledano-Laredo \cite{GTL} for example). 
In particular, we see that the cyclic vector of $\operatorname{gr}V$ satisfies these relations \eqref{eq:relKR} and \eqref{eq:relKR2}: the relation $x_i^-t \cdot v =0$ follows from the fact that the weight space $V_{\ell \omega_i- \alpha_i}$ is of rank $1$ (see Nakajima \cite{Nak03}) while the other relations are obvious. 
Therefore, we have a canonical surjection of graded $U(\mathfrak{g})[\hbar]$-modules from $D_{\ell, \omega_i^\vee}[\hbar]$ to $\operatorname{gr} V$. 
By Chari--Moura, we know that the rank of $D_{\ell, \omega_i^\vee}[\hbar]$ equals the rank of $V$ ($=$ the rank of $\operatorname{gr} V$). 
Thus the above surjection is an isomorphism $D_{\ell, \omega_i^\vee}[\hbar] \cong \operatorname{gr} V$. 
\end{proof}

As a consequence of Proposition \ref{propbyRyo}, we have the following
\begin{cor}\label{lem:KR-gr}
Let $i\in I$ and $\ell\geq 1$, and let $V$ be the fibre at $u=0$ of $\bbD^{\hbar}(\ell,\omega_i^{\vee})\cong \mathrm{KR}^{(\ell)}_{i}$, a cyclic $Y_{\hbar}(\fg)$-module generated by the highest weight vector $v$, with its cyclic filtration. 
Then there is an isomorphism of graded $U(\fg[t])\otimes R_{\omega_i^{\vee}}^\hbar$-modules
\[
\gr\bbD^{\hbar}(\ell,\omega_i^{\vee})\cong\bbD(\ell,\omega_i^{\vee})\otimes_{\C}\C[\hbar]=D_{\ell,\omega_i^{\vee}}[z]\otimes_{\C}\C[\hbar]
\]
sending the class of $v^{\bbD}_{\omega_i^\vee,\ell}$ to the cyclic vector. In particular $\bbD^{\hbar}(\ell,\omega_i^{\vee})$ has rank $\dim D_{\ell,\omega_i^{\vee}}$ over $R_{\omega_i^{\vee}}^\hbar$.
\end{cor}
\begin{proof}
By the translation invariance of \S\ref{sub:globDemazureYangian} we have $\bbD^{\hbar}(\ell,\omega_i^{\vee})\cong V(u)$, and the $\hbar$-filtration of $\bbD^{\hbar}(\ell,\omega_i^{\vee})$ is the cyclic filtration, by Lemma~\ref{lem:hbar-filtration}(2). By Lemma~\ref{lem:shift}, $\gr\bbD^{\hbar}(\ell,\omega_i^{\vee})\cong(\gr V)[z]$, and $\bbD(\ell,\omega_i^{\vee})=D_{\ell,\omega_i^{\vee}}[z]$ by definition (\S\ref{sub:globDemazure}). So Proposition \ref{propbyRyo} gives the isomorphism.
\end{proof}

\begin{thm}\label{prp:filtration}
Let $Q$ be of type $ADE$. Let $\Gamma\subseteq \bbN^{I_{\rm fr}}$ be a submodoid satisfying Assumption~\ref{assumption}, with $\calY=Y_{\hbar}(\fg)\otimes R$ acting through \eqref{eq:YangiantoY}, and that $\bfV^\hbar(\ell,\omega_i^{\vee})\otimes_{R_{\omega_i^{\vee}}^\hbar}K_{\omega_i^\vee}^\hbar$ is irreducible for all $i$ and $\ell$. Assume that the integral Yangian action respects the tensor actions, and that the compatible level intertwiners of Remark~\ref{rmk:equalspin} are given, so that Theorem~\ref{prp:compa} applies.
\begin{enumerate}[(1)]
\item For $\ell\in\N$ and $\lambda\in X_*^{+}(T)$ there is an isomorphism of graded $U(\fg[t])\otimes R_{\lambda}^\hbar$-modules
\[
\gr\bfV^\hbar(\ell,\lambda)\cong\bbD(\ell,\lambda)\otimes_{\C}\C[\hbar],
\]
sending the class of $v_{\lambda,\ell}$ to the cyclic vector.
\item Let $\vec\ell\in\N^{k}$ and $\vec\lambda\in X_*^{+}(T)^{k}$.
Suppose $\bbD^{\hbar}(\vec\ell,\vec\lambda)$ is free over
$R_{\vec\lambda}^\hbar$. This holds for equal levels and, more
generally, whenever the Yangian image for the block sum contains
the spherical generators (Lemma~\ref{lem:Sigma-stab} and
Remark~\ref{rmk:Sigma-stab-general}(2)). Then there is an isomorphism
of graded $U(\fg[t])\otimes R_{\vec\lambda}^\hbar$-modules
\[
\gr\bfV^\hbar(\vec\ell,\vec\lambda)\cong\bbD(\vec\ell,\vec\lambda)\otimes_{\C}\C[\hbar],
\]
sending the class of $v_{\vec\lambda,\vec\ell}$ to the cyclic vector.
\end{enumerate}
\end{thm}

\begin{proof}
(1) \emph{Step 1: from $\bfV^\hbar$ to $\bbD^{\hbar}$.} Write $\lambda=\sum_{a=1}^{N}\omega_{i_a}^{\vee}$ as in \S\ref{sub:globDemazureYangian}, let $\Sigma\colon\bbA^{N}\to\Hilb^{\lambda}$ be the quotient map, and set
\[
B\seq Y_{\hbar}(\fg)\otimes_{\C[\hbar]} R_{\lambda}^\hbar,\quad P\seq \Sigma_{*}\Big(\boxtimes_{a=1}^{N}\bbD^{\hbar}(\ell,\omega_{i_a}^{\vee})\Big),\quad v\seq \boxtimes_{a}v^{\bbD}_{\omega_{i_a}^\vee,\ell}\in P,
\]
the exterior product being taken over $\C[\hbar]$, so that $\bbD^{\hbar}(\ell,\lambda)\subseteq P$ (Definition~\ref{eq:defD}). By Theorem~\ref{prp:compa}, $\varphi_{\ell,\lambda}\colon\bbD^{\hbar}(\ell,\lambda)\xrightarrow{\sim}\bfV^\hbar(\ell,\lambda)$ is an isomorphism of $B$-modules sending $v$ to $v^{\bfV}_{\lambda,\ell}$; as $\bfV^\hbar(\ell,\lambda)=B\cdot v^{\bfV}_{\lambda,\ell}$, we get $\bbD^{\hbar}(\ell,\lambda)=B\cdot v$. The map $\varphi_{\ell,\lambda}$ is homogeneous of degree $0$, so it identifies the cyclic filtrations, which are the $\hbar$-filtrations by Lemma~\ref{lem:hbar-filtration}(2), and $\gr\bfV^\hbar(\ell,\lambda)\cong\gr\bbD^{\hbar}(\ell,\lambda)$. We filter $P$ by its $\hbar$-filtration and $\bbD^{\hbar}(\ell,\lambda)$ by $F_d\bbD^{\hbar}(\ell,\lambda)=F_dB\cdot v$, so that Lemma~\ref{lem:gr-cyclic} applies with $M=\bbD^{\hbar}(\ell,\lambda)$, $N=P$ and $S\seq R_{\lambda}^\hbar\subseteq\gr B=U(\fg[t])\otimes R_{\lambda}^\hbar$.

\emph{Step 2: the image of $\gr\bbD^{\hbar}(\ell,\lambda)$ in $\gr P$.} By Lemma~\ref{lem:hbar-filtration}(3) and Corollary~\ref{lem:KR-gr},
\begin{align*}
\gr P&\cong\Sigma_{*}\Big(\boxtimes_{a}\gr\bbD^{\hbar}(\ell,\omega_{i_a}^{\vee})\Big)\cong\Sigma_{*}\Big(\boxtimes_{a}\bbD(\ell,\omega_{i_a}^{\vee})\Big)\otimes_{\C}\C[\hbar]\\
&=\Big(\bigotimes_{a}D_{\ell,\omega_{i_a}^{\vee}}\otimes_{\C}\C[z_1,\ldots,z_N]\Big)[\hbar],
\end{align*}
with $\bar v$ corresponding to the product of the cyclic vectors. By Lemma~\ref{lem:gr-cyclic}(1) the image of $\gr\bbD^{\hbar}(\ell,\lambda)\to\gr P$ is $\gr B\cdot\bar v=\big(U(\fg[t])\otimes R_{\lambda}\cdot\bar v\big)[\hbar]=\bbD(\ell,\lambda)[\hbar]$, by the definition of the global Demazure module in \S\ref{sub:globDemazure}, which is an $R_{\lambda}$-submodule by \cite{DFF}.

\emph{Step 3: ranks.} By Assumption~\ref{assumption}, (\emph{Finite generation}), $\bfV^\hbar(\ell,\lambda)$ is a finitely generated graded free module over the polynomial ring $R_{\lambda}^\hbar$. In particular multiplication by $\hbar$ is injective on it, so by the Gysin sequence for the $D$-equivariant parameter, $\bfV^\hbar(\ell,\lambda)/\hbar$ is the $\GL_{\lambda}$-equivariant standard module; it is free over $R_{\lambda}$. This is the equivariant formality of the standard module for $\GL_{\lambda}\times D$. It also follows from the non-equivariant highest weight generation of $\bfV^\hbar(\ell,\lambda)$, by criterion (2) of Theorem~\ref{thm:GKM-formal} for a maximal torus of $\GL_{\lambda}\times D$, which is a maximal torus of $C_{\gamma(\ell,\lambda)}$: the edge morphism commutes with the action of $\calY_{\lambda}$, which is by $C_{\gamma(\ell,\lambda)}$-equivariant correspondences.
By Lemma~\ref{lem:hbar-filtration}(3), applied to the even module $\bbD^{\hbar}(\ell,\lambda)\cong\bfV^\hbar(\ell,\lambda)$ (\S\ref{subsubsec:ADE}), $\gr\bbD^{\hbar}(\ell,\lambda)\cong\big(\bfV^\hbar(\ell,\lambda)/\hbar\big)[\hbar]$ is free over $S$ of rank $r\seq \operatorname{rk}_{S}\bfV^\hbar(\ell,\lambda)$. By the proof of Corollary~\ref{conj:local_line_bundle}, the left vertical map of \eqref{eq:Wbreak} is an isomorphism at the generic point, so $r=\prod_{a}\operatorname{rk}\bbD^{\hbar}(\ell,\omega_{i_a}^{\vee})=\prod_a\dim D_{\ell,\omega_{i_a}^{\vee}}$ by Corollary~\ref{lem:KR-gr}. On the other side, the fibre of $\bbD(\ell,\lambda)$ at a point of $\Hilb^{\lambda}$ with pairwise distinct coordinates is all of $\bigotimes_aD_{\ell,\omega_{i_a}^{\vee}}$, since the cyclic vector generates the tensor product of modules supported at distinct points, by the Chinese remainder theorem. So $\bbD(\ell,\lambda)$ has generic rank $\prod_a\dim D_{\ell,\omega_{i_a}^{\vee}}$ over $R_{\lambda}$, and Lemma~\ref{lem:gr-cyclic}(3) gives $\gr\bbD^{\hbar}(\ell,\lambda)\cong\bbD(\ell,\lambda)[\hbar]$. In particular $\bbD(\ell,\lambda)$ is free over $R_{\lambda}$, as is also shown in \cite[Prop.~4.9(b)]{DFF}.

(2) The same argument applies with $B\seq Y_{\hbar}(\fg)\otimes_{\C[\hbar]} R_{\vec\lambda}^\hbar$, $P\seq \boxtimes_{j=1}^{k}\bbD^{\hbar}(\ell_j,\lambda_j)$, $v\seq \boxtimes_j v^{\bbD}_{\lambda_j,\ell_j}$, and with $\bbD^{\hbar}(\vec\ell,\vec\lambda)=B\cdot v$ (Definition~\ref{de:Dveclamb}) in place of $\bbD^{\hbar}(\ell,\lambda)$; it is isomorphic to $\bfV^\hbar(\vec\ell,\vec\lambda)$ by Theorem~\ref{prp:compa}(2). By (1) and Lemma~\ref{lem:hbar-filtration}(3), $\gr P\cong\big(\boxtimes_j\bbD(\ell_j,\lambda_j)\big)[\hbar]$, and the image of $\gr\bbD^{\hbar}(\vec\ell,\vec\lambda)$ in it is $\bbD(\vec\ell,\vec\lambda)[\hbar]$ by Definition~\ref{def:vecD}. As $\bbD^{\hbar}(\vec\ell,\vec\lambda)$ is even and free over $R_{\vec\lambda}^\hbar$ by hypothesis, $\gr\bbD^{\hbar}(\vec\ell,\vec\lambda)\cong\big(\bbD^{\hbar}(\vec\ell,\vec\lambda)/\hbar\big)[\hbar]$ is free over $R_{\vec\lambda}^\hbar$. It and $\bbD(\vec\ell,\vec\lambda)[\hbar]$ have the same generic rank
\[
\prod_{j=1}^{k}\operatorname{rk}\bbD^{\hbar}(\ell_j,\lambda_j)=\prod_{j=1}^{k}\operatorname{rk}\bbD(\ell_j,\lambda_j),
\]
their fibres at a generic point of $\Hilb^{\vec\lambda}$ being the full tensor products; Lemma~\ref{lem:gr-cyclic}(3) concludes. In particular $\bbD(\vec\ell,\vec\lambda)$ is free over $R_{\vec\lambda}$.
\end{proof}

\begin{remark}\label{rmk:gr-vs-hbar}
By Lemma~\ref{lem:hbar-filtration}(3), Theorem~\ref{prp:filtration}(1) is equivalent to an isomorphism of graded $U(\fg[t])\otimes R_{\lambda}$-modules
\[
\bfV^\hbar(\ell,\lambda)/\hbar\,\bfV^\hbar(\ell,\lambda)\cong\bbD(\ell,\lambda),
\]
where $U(\fg[t])=Y_{\hbar}(\fg)/\hbar$ acts on the left-hand side, which is the $\GL_{\lambda}$-equivariant standard module of Part~\ref{part:hwg}: on highest weight generated modules, the degeneration along the loop filtration and the specialisation $\hbar\to 0$ agree. In particular $\gr\big(\bfV^\hbar(\ell,\lambda)\otimes_{\C[\hbar]}\C_{\hbar=c}\big)\cong\bbD(\ell,\lambda)$ for every $c\in\C$, with the cyclic filtration induced by \eqref{eq:loopfilt} at $\hbar=c$.
\end{remark}

\section{Affine Grassmannian}
\subsection{Definitions}
Let $G$ be a connected reductive algebraic group with Lie algebra $\fg$. 
Let $\Gr(G)=G(\calK)/G(\calO)$ be the affine Grassmannian, where $\calK=\C((t))$ is the field of Laurent series and $\calO=\C[[t]]$ is the ring of formal power series. We also write $G_{\calK}\seq G(\calK)$, $G_{\calO}\seq G(\calO)$ and $\Gr=\Gr_G\seq \Gr(G)$. Let $T\subset G$ be a maximal torus, and denote by $X_*(T)=\Hom(\C^*, T)$ the coweight lattice. 
We have the following isomorphism of reduced ind-schemes:
\[
\Gr(T) \cong X_{*}(T) \cong \Gr(G)^{T}. 
\]

It is known that $G_{\calO}$-orbits on $\Gr(G)$ are parametrized by  $W$-orbits in $X_{*}(T)$. Each orbit contains a unique point $t^\lambda$ with $\lambda\in X_{*}^+(T)$, the monoid of dominant coweights; here $t^{\lambda}\in T(\calK)$ is the image of $t\in\calK^{\times}$ under $\lambda$. For  $\lambda \in X_{*}^+(T)$ we denote by $\Gr^{\lambda}$ the $G(\calO)$-orbit of $t^{\lambda}$ and by $\overline{\Gr}^{\lambda}$ its closure. Then we have $\overline{\Gr}^{\lambda}=\cup_{\mu\leq \lambda} {\Gr}^{\mu}$, where
for two dominant coweights $\lambda, \mu$ the partial order is defined as follows, with $\alpha_1^{\vee},\ldots,\alpha_n^{\vee}$ the simple coroots:
\[
\lambda \geq \mu \iff \lambda-\mu=\sum_{i=1}^{n} m_i \alpha_{i}^{\vee}, \text{ for some $m_i\in\Z_{\geq 0}$}. 
\]

Consider the convolution diagram %
\begin{equation}\label{Gr:conv}
\xymatrix{
\Gr(G) \times \Gr(G) & (G_{\calK}\rtimes \G_m) \times  \Gr(G) \ar[r]^{q}  \ar[l]_{p_1}& 
\Gr(G) \tilde{\times} \Gr(G)
\ar[r]^(0.7){m} &  \Gr(G)
}
\end{equation}
where $\Gr(G) \tilde{\times} \Gr(G)$ is the contracted product $(G_{\calK}\rtimes \G_m)\times_{G_{\calO}\rtimes \G_m} \Gr(G)$. 
The maps $p_1, q$ are the quotient maps, and $m$ is the multiplication induced by the multiplication in $G_{\calK}\rtimes \G_m$.

For given $\calF, \calG \in D_{\Coh}^{G_{\calO}\rtimes \G_m} (\Gr(G))$ we denote by
 $\calF \tilde{\boxtimes}\calG$ their twisted external product in $D_{\Coh}^{G_{\calO}\rtimes \G_m} ( \Gr(G) \tilde{\times} \Gr(G))$. More precisely, the pullback $q^*(\calF \tilde{\boxtimes}\calG)$ to $(G_{\calK}\rtimes \G_m)\times \Gr(G)$ is isomorphic to $p_1^*(\calF {\boxtimes} \calG)$, where $\calF {\boxtimes} \calG \in D_{\Coh}^{G_{\calO}\rtimes \G_m}(\Gr(G)\times  \Gr(G))$. Then the  convolution is defined by
\[
\calF\star \calG\seq {m}_{*} (\calF \tilde{\boxtimes}\calG). 
\]
Let $p$ be the projection $G_{\calK}\rtimes \G_m\to G_{\calK}\rtimes \G_m/(G_{\calO}\rtimes \G_m)=\Gr_{G}$. We have the stratification 
\[
(G_{\calK}\rtimes \G_m)\times_{G_{\calO}\rtimes \G_m} \Gr(G)=\sqcup_{ (\lambda_{1}, \lambda_{2})\in X_*^+(T)^2 }  p^{-1}(\Gr^{\lambda_1})\times_{G_{\calO}\rtimes \G_m} \Gr^{\lambda_2}. 
\]

Let $\overline{\Gr}^{\lambda_1}\tilde{\times} \overline{\Gr}^{\lambda_2}\seq p^{-1}(\overline{\Gr}^{\lambda_1})\times_{G_{\calO}\rtimes \G_m} \overline{\Gr}^{\lambda_2}$. If $\calF$ and $\calG$ are pushforwards of sheaves on $\overline{\Gr}^{\lambda_1}$ and $\overline{\Gr}^{\lambda_2}$ 
respectively, then $\calF \tilde{\boxtimes}\calG$ is the pushforward of a sheaf on the finite-dimensional
convolution variety 
$$\overline{\Gr}^{\lambda_1}\tilde{\times} \overline{\Gr}^{\lambda_2}\subset  (G_{\calK}\rtimes \G_m)\times_{G_{\calO}\rtimes \G_m} \Gr(G).
$$
We have $m: \overline{\Gr}^{\lambda_1}\tilde{\times} \overline{\Gr}^{\lambda_2}\to 
\overline{\Gr}^{\lambda_1+\lambda_2}$. 
\subsection{Global affine Grassmannian}\label{sec:globalaff}
We briefly review the Beilinson-Drinfeld Grassmannian following \cite{DFF, Z09, Z}, and refer the reader to {\it loc.\ cit.} for
 more details.

Let $G$ be a reductive group. For any $k\in \Z_{+}$, 
let $\Gr_{G, \mathbb{A}^k}\to \mathbb{A}^k$ be the Beilinson-Drinfeld Grassmannian of $G$ over $\mathbb{A}^k$. For a point $\textbf{c}=(c_1, c_2, \ldots, c_{k})\in  \mathbb{A}^k$ the corresponding fiber $\Gr_{G, \textbf{c}}$ is the moduli space consisting of a $G$-torsor $\calP$ over $\mathbb{A}^1$ and a trivialization of $\calP$ outside the points $c_i$. For a point $\textbf{c}\in \mathbb{A}^k$ whose coordinates $c_i$ are pairwise distinct, by the factorization property of $\Gr_{G, \mathbb{A}^k}$, we have $\Gr_{G, \textbf{c}}\cong \prod_{i=1}^k \Gr_{c_i}$, where $\Gr_{c_i}$ is the usual affine Grassmannian at $c_i$. 
Denote by $\Gr_{G, \mathbb{A}^{(k)}}\to \mathbb{A}^{(k)}$ the symmetrized version of the Beilinson-Drinfeld Grassmannian over $\mathbb{A}^{(k)}\seq\mathbb{A}^k/S_k$. We have $\Gr_{G, \mathbb{A}^k}= \Gr_{G, \mathbb{A}^{(k)}}\times_{\mathbb{A}^{(k)}} \mathbb{A}^k$. 

The group $G(\C[t])$ naturally acts on $\Gr_{G, \mathbb{A}^k}$ fiberwise. The action factors through the group scheme $\mathbb{G}_{\calO, \mathbb{A}^k}\to \mathbb{A}^k$ over $\mathbb{A}^k$ whose fiber over a point $\textbf{c}=(c_1, \cdots, c_k)$ is the inverse limit 
\[
\mathbb{G}_{\calO, \textbf{c}}=\lim_{\substack{\longleftarrow\\n\to \infty}} G(\C[t]/P(t)^n), \text{where $P(t)=\prod_{i=1}^k (t-c_i)$}. 
\]

Let $T\subset G$ be a maximal torus. We denote by $\Gr_{T, \mathbb{A}^k}\to \mathbb{A}^k$ the Beilinson-Drinfeld Grassmannian of $T$ over $\mathbb{A}^k$, which has a natural embedding $\Gr_{T, \mathbb{A}^k}\subseteq \Gr_{G, \mathbb{A}^k}$. Note that the irreducible components of the reduced ind-scheme $(\Gr_{T, \mathbb{A}^k})_{\mathrm{red}}$ are labelled by $\vec{\lambda}=(\lambda_1, \ldots, \lambda_k) \in X_{*}(T)^k$: the component labelled by $\vec{\lambda}$ is the image of the section $s^{\vec{\lambda}}$ of $\Gr_{T, \mathbb{A}^k}\to \mathbb{A}^k$ whose value at $\textbf{c}$ is $\prod_{i}\lambda_i(t-c_i)\in T(\C[t, P(t)^{-1}])$, so it is isomorphic to $\mathbb{A}^k$. The components labelled by $\vec{\lambda}$ and $\vec{\lambda}^{\prime}$ meet, over the diagonals of $\mathbb{A}^k$, if and only if $\sum_i\lambda_i=\sum_i\lambda^{\prime}_i$, so the connected components of $(\Gr_{T, \mathbb{A}^k})_{\mathrm{red}}$ are labelled by $X_{*}(T)$, via $\vec{\lambda}\mapsto\sum_i\lambda_i$. Over the open subset of $\mathbb{A}^k$ where the coordinates are pairwise distinct, the $\mathbb{G}_{\calO, \mathbb{A}^k}$-orbits in $\Gr_{G, \mathbb{A}^k}$ are parametrized by $X_{*}^+(T)^k$. Let $\vec{\lambda}=({\lambda}_1, \cdots, \lambda_k)$ be a sequence of $k$ dominant coweights, and regard $s^{\vec{\lambda}}$ as a section of $\Gr_{G, \mathbb{A}^k}\to \mathbb{A}^k$. Set 
\[
\overline{\Gr}^{\vec{\lambda}}_{ \mathbb{A}^{k}}\seq\overline{\mathbb{G}_{\calO, \mathbb{A}^k}\cdot s^{\vec{\lambda}}} \subset \Gr_{G, \mathbb{A}^{k}}, 
\]
the closure of the $\mathbb{G}_{\calO, \mathbb{A}^k}$-orbit of the section $s^{\vec{\lambda}}$. 

Assume that $G$ is adjoint, as in \S\ref{subsec:convBS}, so that the fundamental coweights $\omega_i^{\vee}$, $i\in I$, lie in $X_{*}(T)$. Let $\lambda=\sum_{i=1}^{n}m_i \omega_i^{\vee}$ be dominant and let  $\Hilb^{\lambda}$ be the Hilbert scheme of $\lambda$-colored points on $\mathbb A^1$. That is, $\Hilb^{\lambda}$ parametrises points of $\mathbb A^1$ colored by elements $i\in I$ such that the total number of points with color $i$ is $m_i$. Thus $\Hilb^{\lambda}=\prod_{i\in I}\mathbb{A}^{(m_i)}=\Spec R_{\lambda}$, where $\lambda$ is identified with the framing vector $w=(m_i)_{i\in I}\in\N^I\simeq X^*_+$, so that $\GL_{\lambda}=\GL_w=\prod_{i}\GL_{m_i}$ and $\Hilb^{\lambda}$ is the component $\mathbb{A}^{(\lambda)}$ of $\Hilb^{*}$ in \eqref{eq:SigmaHilb}. Let $N=\sum_i m_i$. 
Consider the special case when all $\lambda_i$ in $\vec{\lambda}$ are fundamental coweights and $\sum_{j}\lambda_j=\lambda$, so that $k=N$. In this case, the orbit closure $\overline{\Gr}^{\vec{\lambda}}_{\mathbb{A}^{N}}$ depends only on $\lambda$, up to the corresponding permutation of the coordinates, and descends to the quotient $\mathbb{A}^{N} \surj \Hilb^{\lambda}$. We denote the descended variety, the \emph{global Schubert variety}, by $X^\lambda=\overline{\Gr}^{\lambda}_{\Hilb^{\lambda}}$. 
The morphism $\Pi^\lambda\colon X^\lambda \to \Hilb^{\lambda}$ is flat.

Let $\Delta(\Hilb^{\lambda})\cong \mathbb{A}^{1} \subset \Hilb^{\lambda}$ be the main diagonal in $ \Hilb^{\lambda}$. Restricting to $\Delta(\Hilb^{\lambda})\cong\mathbb{A}^1$, we have $X^\lambda |_{\mathbb{A}^1}\cong \overline{\Gr}^{\lambda}_{ \mathbb{A}^1}$, where $ \overline{\Gr}^{\lambda}_{ \mathbb{A}^1}$ is the $\mathbb{G}_{\calO, \mathbb{A}^1}$-orbit closure of $s^{\lambda}$.

\subsection{Drinfeld-Pl\"ucker compactification}\label{subsec:DPcompact}

Let $X$ be a quasi-projective variety. Let $\Lambda^+\subset \Lambda$ be the positive cone of the lattice $\Lambda$ generated by a basis $\{a_1, \cdots, a_n \}$. Assume we have an embedding $\Lambda\subset \Pic(X)$. Denote the corresponding line bundles by $L_{a_1}, \ldots, L_{a_n}$, write $L_{\chi}\seq L_{a_1}^{\otimes\chi_1}\otimes\cdots\otimes L_{a_n}^{\otimes\chi_n}$ for $\chi=\sum_i\chi_ia_i\in\Lambda$, and let $L_{\Lambda^+}\seq L_{a_1}^{-1}\oplus \cdots \oplus L_{a_n}^{-1}$, a vector bundle on $X$ on which $T=(\Gm)^{\rank(\Lambda)}$ acts by scaling the summands. Then $\Gamma(\Tot(L_{\Lambda^+}),\calO)=\bigoplus_{\chi\in\Lambda^+}\Gamma(X,L_{\chi})$. 

\begin{defn}\label{def:DPcompact}
For the pair $(X, \Lambda^+)$, define the Drinfeld-Pl\"ucker compactification of $X$ to be the stack quotient
\[
\bar{X}\seq\big[\Spec \Gamma\big(\Tot(L_{\Lambda^+}),\calO\big)/T\big].
\]
\end{defn}

\begin{exa}\label{ex:compactX}
Let $X=\bbP^1$ and $\Lambda^+=\N\subset \Lambda=\Z$. Let  $L_a=\calO(1)$ be the standard line bundle on $\bbP^1$. 
Then $\Tot(L_{\Lambda^+})=\Tot(\calO(-1))$ is the blow-up of $\C^2$ at the origin; the complement of its zero section is $\C^2\setminus \{(0, 0)\}$, 
and $\Gamma(\Tot(L_{\Lambda^+}),\calO)\cong \C[x, y]=\bigoplus_{n\geq 0}H^0(\bbP^1,\calO(n))$. 
In this case, the Drinfeld-Pl\"ucker compactification of $\bbP^1$ is given by
\[
\bar{X}=[\C^2/\Gm]. 
\]
The embedding $X\subset \bar{X}$ is given by $\bbP^1=[\C^2 \setminus \{(0, 0)\}/\Gm]\subset [\C^2/\Gm]$. 
\end{exa}

Let $\lambda$ be a dominant coweight, and $\vec{\lambda}=(\lambda_1, \ldots, \lambda_k)$ a sequence of dominant coweights. In our main application we take $X=\overline{\Gr}^\lambda$, or its global version $X^\lambda$, with $\Lambda^+=\N$ and the line bundle $\calL$; or $X$ the convolution variety $\overline{\Gr}^{\lambda_1}\tilde{\times}\cdots\tilde{\times}\overline{\Gr}^{\lambda_k}$, or its global version $X_{\vec\lambda}$ of \S\ref{subsec:convBS}, with the line bundles $\calL(\vec{\ell})$ of \S \ref{sec:linebundles}, for $\vec\ell$ in the dominant cone $\Lambda^+=\{\ell_1\geq\cdots\geq\ell_k\geq0\}\subseteq\Z^k$, with the basis $a_i=(1,\ldots,1,0,\ldots,0)$ ($i$ entries equal to $1$) and $L_{a_i}=\widetilde\Theta_i^*\calL$, so that $L_{\vec\ell}=\calL(\vec\ell)$. (With the standard basis of $\N^k$, the line bundles $\calL(e_i)$, $i\geq2$, are not nef.) For $k=2$ this is the compactification $\bar X$ of \S\ref{hb:subsec:classical}, which contains $X$ as an open substack (Lemma~\ref{hb:lem:open}). 

\subsection{The convolution product}\label{subsec:convBS}
Assume that $\widehat Q$ is the tripled quiver of a Dynkin quiver $Q$ of type $ADE$, and let $G$ be the adjoint group associated to the Lie algebra $\fg_{Q}$.

Let $\vec{\lambda}=(\lambda_1, \cdots, \lambda_k)$ be a sequence of $k$ arbitrary dominant coweights, and set $\lambda=\sum_j\lambda_j$. We write
\[
\Hilb^{\vec{\lambda}}\seq\Hilb^{\lambda_1}\times \ldots \times  \Hilb^{\lambda_k}.
\]
Recall from \S \ref{sec:globalaff} that, for a dominant coweight $\lambda=\sum_{j\in I}m_j\omega_j^{\vee}$ and a $\C$-algebra $R$, an $R$-point of $\Hilb^{\lambda}$ is an $I$-colored relative effective Cartier divisor $D=\sum_{j\in I}D^{(j)}$ on $\mathbb{A}^1_{R}$ with $\deg D^{(j)}=m_j$.
We have the addition map
\[
\Sigma: \Hilb^{\vec{\lambda}}=\Hilb^{\lambda_1}\times \ldots \times  \Hilb^{\lambda_k} \to  \Hilb^{\lambda}, \,\ (D_1, \ldots, D_k)\mapsto D_1+\ldots +D_k,
\]
which is finite and flat.
For a sum $\lambda=\lambda_1+\ldots+\lambda_k$ we write
\begin{equation}\label{eq:GrpullbackHilb}
X^{\lambda}_{\Hilb^{\vec\lambda}}\seq X^\lambda\times_{\Hilb^{\lambda}} \Hilb^{\vec{\lambda}}
\end{equation}
for the pullback of the global Schubert variety $X^\lambda$ of \S \ref{sec:globalaff} along $\Sigma$. More generally, for $1\leq i\leq k$ and $\mu=\lambda_1+\ldots+\lambda_i$ we write $X^{\mu}_{\Hilb^{\vec\lambda}}$ for the pullback of $X^\mu$ along the partial addition map $\Hilb^{\vec{\lambda}}\to \Hilb^{\mu}$, $(D_1,\ldots,D_k)\mapsto D_1+\ldots+D_i$. 

The Bott-Samelson variety $X_{\vec\lambda}=X_1\widetilde\times\cdots\widetilde\times X_k\ (X_i=X^{\lambda_i})$ over $\Hilb^{\vec{\lambda}}$ is defined by the modular description below, which is the counterpart over the colored Hilbert schemes of the construction of \cite[\S 1.2]{Z09}.

\begin{defn}\label{defn:BSHilb}
For a $\C$-algebra $R$, the set of $R$-points of $X_{\vec\lambda}$ is the set of tuples
\[
\Big( (D_1, \ldots, D_k), \,\ (\calP_0, \calP_1, \ldots, \calP_k), \,\ (\xi_1, \ldots, \xi_k)\Big)
\]
where
\begin{enumerate}
\item $(D_1, \ldots, D_k)\in \Hilb^{\vec{\lambda}}(R)$, that is, $D_i$ is an $I$-colored relative effective Cartier divisor on $\mathbb{A}^1_{R}$ whose multidegree is the one prescribed by $\lambda_i$;
\item $\calP_0, \calP_1, \ldots, \calP_k$ are $G$-torsors on $\mathbb{A}^1_{R}$, with $\calP_0$ the trivial $G$-torsor;
\item For $i=1,\ldots,k$,
\[
 \xi_i\colon \calP_{i-1}|_{\mathbb{A}^1_{R}\setminus D_i}
 \xrightarrow{\sim} \calP_i|_{\mathbb{A}^1_{R}\setminus D_i}
\]
is an isomorphism of $G$-torsors. The $i$-th step of the chain
$(D_i,\calP_{i-1},\calP_i,\xi_i)$ is required to be bounded by
$\lambda_i$ in the sense specified below.
\end{enumerate}
The boundedness condition in (3) is the following. \'Etale locally on $\Spec R$, choose a trivialization of $\calP_{i-1}$ on the formal neighbourhood of $D_i$; the datum $(D_i, \calP_i, \xi_i)$ then becomes an $R$-point of the Beilinson-Drinfeld Grassmannian lying over $D_i \in \Hilb^{\lambda_i}(R)$, and we require this point to lie in $X_i$. The condition does not depend on the choice of trivialization.
\end{defn}
We have the structure morphism 
$$
\Pi^{\vec{\lambda}}: X_{\vec\lambda}\to \Hilb^{\vec{\lambda}}, \,\  \big((D_i), (\calP_i), (\xi_i)\big)\mapsto (D_1, \ldots, D_k).
$$
For $i=1, \ldots, k$, the $i$-th partial composition gives a morphism over $\Hilb^{\vec{\lambda}}$
\begin{equation}\label{eq:BSpartial}
\widetilde\Theta_i: X_{\vec\lambda} \to X^{\lambda_1+\ldots+\lambda_i}_{\Hilb^{\vec\lambda}}, \,\
\big((D_j), (\calP_j), (\xi_j)\big)\mapsto \big((D_j), \calP_i, \xi_i\circ \cdots \circ \xi_1\big).
\end{equation}
These maps are used in \S \ref{sec:linebundles} to define the line bundles $\calL(\vec{\ell})$.

When $i=k$, composing $\widetilde\Theta_k$ with $X^{\lambda}_{\Hilb^{\vec\lambda}}\to X^\lambda$, we write $m$ for the composition
\begin{equation}\label{eq:BSmult}
m: X_{\vec\lambda} \xrightarrow{\widetilde\Theta_k} 
X^{\lambda}_{\Hilb^{\vec\lambda}} \to
X^\lambda 
\end{equation}
which lies over $\Hilb^{\lambda}$.
\begin{prp}\label{prp:BSresolution}
The morphism $\widetilde\Theta_k$ is proper and birational over $\Hilb^{\vec\lambda}$.
The composite $m$ in \eqref{eq:BSmult} is proper and surjective, of generic
degree $\deg\Sigma$. Over the open locus $U\subset\Hilb^{\vec\lambda}$
of pairwise disjoint divisors there are canonical isomorphisms
\[
X_{\vec\lambda}\big|_{U}
\cong \big(\prod_{i=1}^{k}X_i\big)\big|_{U}
\cong X^{\lambda}_{\Hilb^{\vec\lambda}}\big|_{U},
\]
under which $\widetilde\Theta_k|_U$ is the identity. On the fibre at divisors
supported at a single point, $\widetilde\Theta_k$ is the local convolution morphism
\[
\overline{\Gr}^{\lambda_1}\tilde{\times}\cdots \tilde{\times}\overline{\Gr}^{\lambda_k}\to \overline{\Gr}^{\lambda}
\]
of \cite[\S 1.2]{Z09}. If all $\lambda_i$ are minuscule, this
local twisted product is smooth and the fibre map is a resolution.
\end{prp}
\begin{proof}
After trivialising the intermediate torsors, extending the chain by one step
amounts to a base change of the corresponding flat proper Schubert family. Flatness and
properness descend, so the source is flat and proper over the labelled base.
The target is separated and flat over this base. Over $U$, the divisors $D_i$
are pairwise disjoint, so the chain can be recovered uniquely from its
image under $\widetilde\Theta_k$.
These opens are dense by flatness. Hence $\widetilde\Theta_k$ is proper, birational
and surjective. The finite projection to the unlabelled base is the base
change of $\Sigma$, giving the assertions about $m$. The common-support
fibre is the local twisted product by Definition~\ref{defn:BSHilb}.
\end{proof}

Locally, that is, after trivializing the torsors on the formal neighbourhood of the divisors, we recover the usual convolution diagram. We have
\[
{\Gr_{G}}\tilde\times\cdots \tilde\times {\Gr_G}
=(G_{\calK}\rtimes \G_m)\times_{G_{\calO}\rtimes \G_m} \cdots \times_{G_{\calO}\rtimes \G_m} (G_{\calK}\rtimes \G_m)\times_{G_{\calO}\rtimes \G_m} \Gr_{G}
\]
and the correspondence
\[
\xymatrix{
\prod_k {\Gr_{G}}&  \prod_k {G_{\calK}} \ar[l]_{p} \ar[r]^{q}&  \tilde \times_k {\Gr_{G}} \ar[r]^{m}& \Gr_{G}
}
\]
where $\tilde\times$ is as in \eqref{Gr:conv}. Globally, over the base $\Hilb^{\vec{\lambda}}$, we also have
\[
\xymatrix{
\prod_i X_i &  p^{-1} (\prod_i X_i ) \ar[l]_{p} \ar[r]^{q} &
X_{\vec\lambda}   \ar[r]^{\widetilde\Theta_k} &  X^{\lambda}_{\Hilb^{\vec\lambda}}
}
\]
where all four terms lie over $\Hilb^{\vec\lambda}$. Using the chosen frames,
$p$ associates to each step of the chain a point of the corresponding $X_i$,
and $q$ forgets the frames. Composing $\widetilde\Theta_k$
with the finite projection gives $m$ in \eqref{eq:BSmult}.

For $\calF_i\in\!D^b\Coh_{G(\calO)\rtimes\Gm}
\!(X_i)$, the jet linearisations
on the successive factors give $p^*\!(\boxtimes_i\calF_i)$ its descent datum
along $q$. Its descent $\tilde\boxtimes_i\calF_i$ carries the action of
jets along the total divisor and the diagonal rotation. The convolution on
$X^\lambda$ is
\[
 \mathop{\star}_i\calF_i
   =Rm_*(\tilde\boxtimes_i\calF_i)
   =\operatorname{pr}_*R(\widetilde\Theta_k)_*(\tilde\boxtimes_i\calF_i),
\]
where $\operatorname{pr}$ is the projection over $\Sigma$.

\subsection{Special case when $k=2$}
Denote by $\widetilde{\Gr}^{\lambda}$ the preimage of $\overline{\Gr}^{\lambda}$ under the quotient map $G_{\calK}\to \Gr=G_{\calK}/G_{\calO}$. 
We write  $\overline{\Gr}^{(\lambda_1,\lambda_2)}=\widetilde{\Gr}^{\lambda_1}\times_{G_{\calO}}\overline{\Gr}^{\lambda_2} \subset G_{\calK}\times_{G_{\calO}} \Gr=\Gr \tilde \times \Gr$, and we have the following diagram,  
\[
\xymatrix{
\Gr\times \Gr& G_{\calK}\times \Gr \ar[r]^{q}\ar[l]_{p} & \Gr \tilde \times \Gr  \ar[r]^{m}& \Gr
\\
\overline{\Gr}^{\lambda_1}\times \overline{\Gr}^{\lambda_2} \ar@{^{(}->}[u]& \widetilde{\Gr}^{\lambda_1}\times \overline{\Gr}^{\lambda_2} \ar[l] \ar[r] \ar@{^{(}->}[u]& \overline{\Gr}^{(\lambda_1,\lambda_2)}\ar@{^{(}->}[u]
\ar[r]^{m}
& \overline{\Gr}^{\lambda_1+\lambda_2} \ar@{^{(}->}[u]
}
\]
where $p, q$ are quotient maps, and $m$ is the multiplication map. 

Write $H=G_{\calO}$. The right $H$-action defining the contracted product is
\[
  (x,y)\cdot h=(xh,h^{-1}y).
\]
It commutes with the left $H$-action on $x$. Since $p(x,y)=(xH,y)$,
the second $H$-linearisation of a complex on
$\overline{\Gr}^{\lambda_1}\times\overline{\Gr}^{\lambda_2}$
gives its pullback the descent datum for $q$. The first linearisation
passes to the quotient. This defines the functor
\begin{equation}\label{eq:funtilde}
 \tilde p^*\colon
 D^b\Coh_{H\times H}(\overline{\Gr}^{\lambda_1}\times\overline{\Gr}^{\lambda_2})
 \longrightarrow D^b\Coh_H(\overline{\Gr}^{(\lambda_1,\lambda_2)}),
 \qquad q^*\tilde p^*\calF\simeq p^*\calF .
\end{equation}
The isomorphism respects the descent datum. For two equivariant inputs,
$\calF_1\tilde\boxtimes\calF_2=\tilde p^*(\calF_1\boxtimes\calF_2)$ and
$\calF_1\star\calF_2=Rm_*(\calF_1\tilde\boxtimes\calF_2)$.
If rotation is retained, it acts diagonally in~\eqref{eq:funtilde}.

\begin{example}
In type $A_1$ when $G=\PGL_2$, there is only one fundamental coweight $\omega^\vee$. Then, 
$\Gr^{(\omega^\vee, \omega^\vee)} \subset \Gr \tilde{\times} \Gr$ is a Hirzebruch surface
$F_2 \cong \bbP(\calO(2)\oplus \calO)$, and each $\Gr^{\omega^\vee}$ is a $\bbP^1$.  
Explicitly, 
\[
\Gr^{(\omega^\vee, \omega^\vee)}=\{L_2\subset L_1\subset L_0=\calO^{\oplus 2}\mid \dim(L_0/L_1)=1, \dim(L_1/L_2)=1, t L_{i-1}\subset L_i\}
\]
The locus consisting of  $L_1\in \bbP(L_0/tL_0)$ gives $\Gr^{\omega^\vee}=\bbP^1$. 
Let $\calE$ be the rank $2$ bundle on $\bbP^1$ whose fibre at $L_1$ is 
$L_1/tL_1$. It is an extension of $L_1/tL_0\cong\calO(-1)$ by $tL_0/tL_1\cong L_0/L_1\cong\calO(1)$, hence $\calE\cong\calO(1)\oplus\calO(-1)$ and $\bbP(\calE)\cong\bbP(\calO\oplus\calO(2))$. Fix $L_1$. Then choosing \(L_2\) is equivalent to choosing a line in $L_1/tL_1$. The set of pairs \((L_1,L_2)\) is therefore
$
\Gr^{(\omega^\vee, \omega^\vee)} \cong \bbP(\calE)\cong \bbP(\calO\oplus \calO(2)) 
$. 
The map $m\colon F_2 \to \overline{\Gr}^{2 \omega^\vee}$ is the contraction of the $(-2)$-section $\bbP^1 \subset F_2$. 

In terms of GIT quotients, $\Tot(\calO \oplus \calO(n)) =(\C^2\setminus 0)\times_{(\C^*)^{(1)}} \C^2$, where the $(\C^*)^{(1)}$-action is given by
$
t_1 (u, v; x, y )\seq(t_1u, t_1v; x, t_1^n y  ). 
$
Therefore, $\bbP( \calO \oplus \calO(n))= (\C^2\setminus 0 )\times_{(\C^*)^{(1)} \times (\C^*)^{(2)}} (\C^2\setminus 0 )$, where
\[
(t_1, t_2)(u, v; x, y )\seq(t_1u, t_1v;  t_2x, t_1^n t_2 y  ). 
\]

Define $\Gm\to \Gm^2, t\mapsto (1, t^n)$ by weights $\sigma=(0, n)$. Then, \[F_n=\bbP(\calO\oplus \calO(n))\cong
(\C^2\setminus\{0\})\times_{\Gm}\Gm^2\times_{\Gm^2} (\C^2\setminus\{0\}/\Gm). \] 
We then have a $\Gm^2$-torsor $F= (\C^2\setminus\{0\} )\times_{\Gm}\Gm^2 $ on $\bbP^1$ such that $F\times_{\Gm^2}\bbP^1=F_n$. 

Let $\Theta_1\colon F_2\to\bbP^1$ record $L_1$. Following \cite{D23},
the mixed line on $F_2$ at arbitrary integer levels is
\[
 \calL(\ell_1,\ell_2)=\Theta_1^*\calO(\ell_1-\ell_2)\otimes m^*\calL^{\ell_2}.
\]
The basic line $\calO(1)$ on the second $\bbP^1$ has central character
$-1$ for the lift to $\mathrm{SL}_2$. Thus $\calO(\ell_2)$ admits the
adjoint jet linearisation used for descent exactly when $\ell_2$ is even.
In that case the descended line is
$\Theta_1^*\calO(\ell_1)\otimes{(\calO_{\bbP^1}\tilde\boxtimes\calO(\ell_2))}$.
For both inputs in the adjoint-equivariant category take $\ell_1$ even as
well. A choice of \eqref{hb:eq:Ds} then identifies the twisted external
product with $\calL(\ell_1,\ell_2)\{-\delta_{\ell_2}\}$, including its
rotation grading. The section calculation below applies to the mixed line
at all dominant pairs.

Notice that  $
F_n=
\frac{(\mathbb C^2\setminus\{0\})\times(\mathbb C^2\setminus\{0\})}
     {(\mathbb G_m)^2},
$
where
$
(t,s)\cdot(u,v;x,y)
=
(tu,tv;\,s x,\;s t^n y).
$
A global section of \(\calL(\vec{\ell})\) is an equivariant function
\[
f:(\mathbb C^2\setminus\{0\})\times(\mathbb C^2\setminus\{0\})
\to \mathbb C
\]
satisfying
\[
f(tu,tv;s x,st^ny)
=
t^a s^b f(u,v;x,y), 
\]
where $a=\ell_1+\ell_2$, $b=\ell_2$. The nefness condition $\ell_1\geq \ell_2 \geq 0$ becomes $a\geq 2b \geq 0$; ampleness corresponds to strict inequalities. 

For a monomial
$
u^j  v^{j'} x^{i'} y^{i},
$
its \((\mathbb G_m)^2\)-weight is
$
t^{j+j'+ni} s^{i'+i}.
$
Therefore it defines a section of \(\calL(\vec{\ell})\) if and only if
$
j+j'+ni=a, 
i+i'=b$. A basis of
\(H^0(F_n,\calL(\vec{\ell}))\) is given by
\[
\{u^j  v^{a-ni-j }x^{b-i} y^{i}\mid 
0\le i\le b,
0\le j\le a-ni\}.
\]
For $n=2$ and $a\geq 2b$ (equivalently $\ell_1\geq \ell_2$), we have the decomposition of $\SL_2$-representations
\begin{align*}
&H^0(F_n,\calL(\vec{\ell}))=\Sym^a(\C^2)\oplus \Sym^{a-2}(\C^2)\oplus \Sym^{a-4}(\C^2) \oplus\cdots \oplus \Sym^{a-2b}(\C^2)\\
\cong &\Sym^{a-b}(\C^2)\otimes \Sym^{b}(\C^2)=\Sym^{\ell_1}(\C^2)\otimes \Sym^{\ell_2}(\C^2). 
\end{align*}
The summands correspond to $i=0,1, \ldots, b$. 
 \end{example}
 
 \subsection{Line bundles}\label{sec:linebundles}
 
 For $(\ell_1,\dots,\ell_k) \in \mathbb{Z}^k$, we say that $(\ell_i)$ is dominant if $\ell_1\geq \ell_2\geq \cdots \geq \ell_k\geq 0$. Set $\ell_{k+1}=0$. 
 The partial composition maps \eqref{eq:BSpartial} assemble into a morphism over $\Hilb^{\vec{\lambda}}$
 \[
 \widetilde\Theta=(\widetilde\Theta_1, \ldots, \widetilde\Theta_k): X_{\vec\lambda}\to
 X^{\lambda_1}_{\Hilb^{\vec\lambda}}\times_{\Hilb^{\vec{\lambda}}} X^{\lambda_1+\lambda_2}_{\Hilb^{\vec\lambda}} \times_{\Hilb^{\vec{\lambda}}} \cdots \times_{\Hilb^{\vec{\lambda}}} X^\lambda_{\Hilb^{\vec\lambda}},
 \]
where the notation $X^{\mu}_{\Hilb^{\vec\lambda}}$ is as in \eqref{eq:GrpullbackHilb}, and the $i$-th component sends a chain $\calP_0\dashrightarrow \cdots \dashrightarrow \calP_k$, with $\calP_0$ trivial, to $(\calP_i, \xi_i\circ \cdots \circ \xi_1)$ of the trivial torsor along $D_1+\ldots+D_i$, which is bounded by $\lambda_1+\ldots +\lambda_i$. In terms of the local model of \S \ref{subsec:convBS} this is the map
$
 (g_1, g_2, \cdots, g_k)\mapsto (g_1, g_1g_2, g_1g_2g_3, \cdots, \prod_{i=1}^k g_i).
$
Let $\calL$ be the restriction of the determinant line bundle of the Beilinson--Drinfeld Grassmannian, as in \cite{DFF}.
We define the line bundle $\calL(\vec{\ell})=\calL(\ell_1, \ldots, \ell_k)$ on $X_{\vec\lambda}$ by
\[
\calL(\vec{\ell})\seq
\widetilde\Theta^*(\calL^{\ell_1-\ell_2} \boxtimes \calL^{\ell_2-\ell_3} \boxtimes \ldots \boxtimes  \calL^{\ell_k}). 
\]
For $k=2$ this is $\calL(\vec\ell)=\Theta_1^*\calL^{\ell_1-\ell_2}\otimes m^*\calL^{\ell_2}$, as in \textup{(X4)}, since the line on the labelled target of $\widetilde\Theta_2=m'$ is pulled back from the target of $m$. 
We refer the interested reader to \cite{D23} for more details regarding these line bundles.

\section{The homogeneous coordinate ring of the global Schubert variety}\label{subsubsec:hcr}
\subsection{The homogeneous coordinate ring}\label{subsec:hcr-ring}

Denote $X^\mu=\overline{\Gr}^{\mu}_{\Hilb^\mu}$ and 
$X_{\vec\lambda}=X^{\lambda_1}\tilde\times\cdots\tilde\times X^{\lambda_k}$ as in Definition~\ref{defn:BSHilb}. 
The base parameter ring of the latter is $R=R_{\vec\lambda}$.
Duals in this subsection are graded duals over the indicated parameter ring.
For a dominant coweight $\mu$, write
\[
  \bbD(\mu)^\vee\seq \bigoplus_{\ell\geq0}
      \bbD(\ell,\mu)^{\vee_{R_\mu}}.
\]
Similar as in Example~\ref{hb:ex:Gr} , trivialising the intermediate torsors shows that $X_{\vec\lambda}$ is flat over $\Hilb^{\vec\lambda}$.
Its fibre over the origin, with its line bundles and canonical section, is the local Schubert convolution of
\S\ref{subsec:convBS}, since the fibre of $X^{\lambda_i}$ over the origin of $\Hilb^{\lambda_i}$ is the reduced Schubert variety $\overline{\Gr}^{\lambda_i}$.

For dominant $\vec\ell$ the higher cohomology of $\calL(\vec\ell)$ vanishes on this fibre \cite[Proposition~1.1]{D23}, hence on every fibre by upper semicontinuity, since dilations contract $\Hilb^{\vec\lambda}$ to the origin.
So the direct image of $\calL(\vec\ell)$ is finite locally free and taking the direct image
commutes with base change.
Over disjoint divisors the family, line bundles and sections factorise equivariantly (see Proposition~\ref{prp:BSresolution} for details).
\begin{thm}\label{thm:DFFD}
\begin{enumerate}[(1)]
\item For a nonzero dominant coweight $\lambda$ and $\ell\ge1$ there is an
isomorphism of $U(\fg[t])\otimes R_\lambda$-modules
\[
 H^0(X^\lambda,\calL^\ell)\cong\bbD(\ell,\lambda)^{\vee_{R_\lambda}} .
\]
\item For $\ell_1\ge\cdots\ge\ell_k\ge0$
there is an isomorphism of $U(\fg[t])\otimes R$-modules
\[
 H^0(X_{\vec\lambda},\calL(\vec\ell))
       \cong\bbD(\vec\ell,\vec\lambda)^{\vee_{R_{\vec\lambda}}} .
\]
\end{enumerate}
\end{thm}
Part~(1) is \cite[Theorem~5.5, Corollary~5.8]{DFF}, applied to a
decomposition of $\lambda$ into fundamental coweights. For the twisted
case see \cite{HY}. We include level
zero by taking the parameter ring with its trivial current action. For
$\mu=0$, $X^0$ is a point and each level is a copy of $\C$. The
following proposition proves (2) and records the normalisation needed for
the ring and convolution comparisons.

Let $R=R_{\vec\lambda}$ and $\sigma_{\vec\lambda}\colon\Hilb^{\vec\lambda}\to X_{\vec\lambda}$. For each
dominant multidegree $\vec\ell$, write
\[
  H_{\vec\ell}=H^0(X_{\vec\lambda},\calL(\vec\ell)),\qquad
  D_{\vec\ell}=\bbD(\vec\ell,\vec\lambda),\qquad
  v_{\vec\ell}=\bigotimes_{i=1}^k v_{\lambda_i,\ell_i}.
\]
For $1\leq i\leq k$, choose a trivialisation
$(\widetilde\Theta_i\circ\sigma_{\vec\lambda})^*\calL\simeq\calO_{\Hilb^{\vec\lambda}}$,
where $\calL$ is the determinant line bundle of
\S\ref{sec:linebundles}. Use the induced tensor-product
trivialisation of $\sigma_{\vec\lambda}^*\calL(\vec\ell)$ for each dominant
multidegree $\vec\ell$. Let $e_{\vec\ell}\in H_{\vec\ell}^{\vee}$ be
given by $e_{\vec\ell}(s)=\sigma_{\vec\lambda}^*s\in R$. 
\begin{prp}\label{prp:schubert-vacuum-sections}
Notations as above, the dual isomorphism
of Theorem~\ref{thm:DFFD}\textup{(2)} is uniquely determined by
\[
  \Phi_{\vec\ell}\colon D_{\vec\ell}\xrightarrow{\sim}H_{\vec\ell}^{\vee},
  \qquad \Phi_{\vec\ell}(v_{\vec\ell})=e_{\vec\ell}.
\]

For dominant $\vec a,\vec b$, let
$
  \mu_{\vec a,\vec b}\colon
  H_{\vec a}\otimes_R H_{\vec b}\longrightarrow H_{\vec a+\vec b}, s\otimes t\longmapsto st,
$
and let $\Delta^{\mathrm{lev}}_{\vec a,\vec b;\vec\lambda}\colon D_{\vec a+\vec b}\to
D_{\vec a}\otimes_R D_{\vec b}$ be the current-algebra map sending
$v_{\vec a+\vec b}$ to $v_{\vec a}\otimes v_{\vec b}$. Then
\[
  \mu_{\vec a,\vec b}^{\vee}\circ\Phi_{\vec a+\vec b}
  =
  (\Phi_{\vec a}\otimes_R\Phi_{\vec b})\circ\Delta^{\mathrm{lev}}_{\vec a,\vec b;\vec\lambda}.
\]
\end{prp}
\begin{proof}
Let $\kappa(0)$ be the residue field
at the origin. By cohomology and base change and
\cite[Proposition~1.1 and Corollary~2.3]{D23},
\[
  H_{\vec\ell}^{\vee}\otimes_R\kappa(0)
  =U(\fg[t])\,e_{\vec\ell}(0).
\]
Since $e_{\vec\ell}$ is homogeneous for loop rotation, graded
Nakayama gives $H_{\vec\ell}^{\vee}=(U(\fg[t])\otimes R)e_{\vec\ell}$.

Over the locus of pairwise disjoint divisors, factorization and
Theorem~\ref{thm:DFFD}\textup{(1)} identify
$\boxtimes_i\bbD(\ell_i,\lambda_i)$ with $H_{\vec\ell}^{\vee}$,
with $v_{\vec\ell}\mapsto e_{\vec\ell}$ after normalisation.
Both modules are $R$-torsion-free, so this identification restricts
to an isomorphism of their $U(\fg[t])\otimes R$-submodules generated by these vectors:
\[
  \Phi_{\vec\ell}\colon
  D_{\vec\ell}=(U(\fg[t])\otimes R) v_{\vec\ell}\xrightarrow{\sim}
  (U(\fg[t])\otimes R) e_{\vec\ell}=H_{\vec\ell}^{\vee}.
\]
Cyclicity gives uniqueness.

Finally, the chosen trivialisations give
$e_{\vec a+\vec b}(st)=e_{\vec a}(s)e_{\vec b}(t)$, hence
\[
  \mu_{\vec a,\vec b}^{\vee}(e_{\vec a+\vec b})
  =e_{\vec a}\otimes e_{\vec b}
  =(\Phi_{\vec a}\otimes_R\Phi_{\vec b})
    \Delta^{\mathrm{lev}}_{\vec a,\vec b;\vec\lambda}(v_{\vec a+\vec b}).
\]
The two $U(\fg[t])\otimes R$-linear maps therefore agree on the generator
$v_{\vec a+\vec b}$ and hence on $D_{\vec a+\vec b}$.
\end{proof}
\begin{cor}\label{cor:GrandDP}
Let $\widehat Q$ be the tripled Dynkin quiver of type $ADE$ and assume the
hypotheses of Theorem~\ref{prp:filtration}. Then
\begin{enumerate}[(1)]
\item for $\ell\ge1$ and $\lambda\ne0$ one has
\[
 H^0(X^\lambda,\calL^\ell)[\hbar]
     \cong (\gr\bfV^\hbar(\ell,\lambda))^{\vee_{R_\lambda^\hbar}};
\]
\item for
$\ell_1\ge\cdots\ge\ell_k\ge0$ such that
$\bbD^\hbar(\vec\ell,\vec\lambda)$ is free over $R_{\vec\lambda}^\hbar$, one has
\[
 H^0(X_{\vec\lambda},\calL(\vec\ell))[\hbar]
     \cong (\gr\bfV^\hbar(\vec\ell,\vec\lambda))^{\vee_{R_{\vec\lambda}^\hbar}} .
\]
\end{enumerate}
Both isomorphisms are equivariant for $U(\fg[t])$ and linear over the
respective parameter rings with $\hbar$ adjoined.
\end{cor}
\begin{proof}
Apply Theorem~\ref{prp:filtration} in the indicated degrees, take graded
duals and use Theorem~\ref{thm:DFFD}.
\end{proof}
\begin{prp}\label{prp:gr-coproduct}
In the setting of Corollary~\ref{cor:GrandDP}\textup{(1)}, let
\[
  \Delta^{\mathrm{lev}}_{a,b;\lambda}\colon \bfV^\hbar(a+b,\lambda)\longrightarrow
  \sigma_{\lambda,b}^*\bfV^\hbar(a,\lambda)
  \otimes_{R_\lambda^\hbar}\bfV^\hbar(b,\lambda)
\]
denote the integral level intertwiners of Remark~\ref{rmk:equalspin} with the prescribed parameter shifts. 
Then
\begin{enumerate}[(1)]
\item $\gr\Delta^{\mathrm{lev}}_{a,b;\lambda}=\Delta_{\bbD}\otimes\C[\hbar]$, where
$\Delta_{\bbD}$ is dual to multiplication of sections
of $\calL^a$ and $\calL^b$ on $X^\lambda$.
\item $S_\lambda=\bigoplus_{\ell \ge0}\bfV^\hbar(\ell,\lambda)^{\vee_{R_\lambda^\hbar}}$ with
the transposed multiplication is a graded $\C[\hbar]$-algebra. Its
special fibre and its Heisenberg associated graded are
\[
 A_\lambda=S_\lambda/\hbar S_\lambda\cong\bbD(\lambda)^\vee
       =\bigoplus_{\ell \ge0}H^0(X^\lambda,\calL^{\ell}),\qquad
 \gr_F S_\lambda\cong\bbD(\lambda)^\vee[\hbar]
\]
as graded algebras with the induced current action.
\end{enumerate}
\end{prp}
\begin{proof}
Modulo $\hbar$ the parameter shifts vanish. The reduced
map $\overline{\Delta}^{\mathrm{lev}}_{a,b;\lambda}$ and the dual of section multiplication
are current-algebra maps with the same value $v_{\lambda,a}\otimes v_{\lambda,b}$ on
$v_{\lambda,a+b}$, by Proposition~\ref{prp:schubert-vacuum-sections}.
Cyclicity gives $\overline{\Delta}^{\mathrm{lev}}_{a,b;\lambda}=\Delta_{\bbD}$, and
Lemma~\ref{lem:hbar-filtration}\textup{(3)} gives
$\gr\Delta^{\mathrm{lev}}_{a,b;\lambda}=\Delta_{\bbD}\otimes\C[\hbar]$.
The finite free graded pieces commute with reduction under duality.
Transposing the level maps therefore gives section multiplication at
$\hbar=0$, with associativity and unit induced by coassociativity and
the counit.
\end{proof}

Under the same hypotheses $S_\lambda$ is left and right
noetherian by Lemma~\ref{dp:lem:lift}, since its special fibre is the
finitely generated section ring of the relatively ample bundle $\calL$
on $X^\lambda$.

\begin{cor}\label{cor:schubert-dominant-reduction}
Let $\vec\lambda=(\lambda_1,\lambda_2)$ and
$\lambda=\lambda_1+\lambda_2$. Assume the hypotheses of
Proposition~\ref{prp:gr-coproduct} for $\lambda_1,\lambda_2,\lambda$
and of Theorem~\ref{prp:filtration}\textup{(2)} in every dominant
bidegree. Equip $S=(\bfV^\hbar(\vec\lambda)^\vee)_{\Lambda^+}$
with the normalised integral braided fusion product of
Proposition~\ref{dp:lem:braided}, and assume
$(\mathrm{Fac}_\hbar)$. 

Then the section-ring condition \textup{(CL)} of the quantization data
in Definition~\ref{hb:def:quantisation} holds. More precisely, there is
an isomorphism
of bigraded $U(\fg[t])$-module algebras
\[
  A=S/\hbar S \cong A^+_{\vec\lambda}
  =\bigoplus_{a\ge b\ge0}H^0(X_{\vec\lambda},\calL(a,b))
\]
under which $\bar\iota_1=\Theta_1^*$ on the first axis and
$\bar\rho_\lambda=m^*$ on the diagonal.
\end{cor}
\begin{proof}
In each dominant bidegree $\vec a$, Theorem~\ref{prp:filtration}\textup{(2)}
and Lemma~\ref{lem:hbar-filtration}\textup{(3)} identify the reduced
vacuum with $v_{\vec a}$, which corresponds to evaluation
$e_{\vec a}$ along $\sigma_{\vec\lambda}$ by Proposition~\ref{prp:schubert-vacuum-sections}.
For dominant $\vec a,\vec b$, the transposes of the reduced fusion
product and of section multiplication both send
$
  e_{\vec a+\vec b}\mapsto e_{\vec a}\otimes e_{\vec b}
$
by normalisation of the braiding and multiplicativity of evaluation,
respectively. Since $e_{\vec a+\vec b}$ is cyclic, the two current
intertwiners agree.

Use the pullback trivialisations on the first axis and the diagonal.
Since $\Theta_1\circ\sigma_{\vec\lambda}=s^{\lambda_1}\circ\operatorname{pr}_1$ and
$m\circ\sigma_{\vec\lambda}=s^\lambda\circ\Sigma$, the transposes of $\Theta_1^*$
and $m^*$ send $e_{(n,0)}$ and $e_{(n,n)}$ to evaluation along
$s^{\lambda_1}$ and $s^\lambda$, respectively, after base change.
The transposes of $\bar\iota_1$ and $\bar\rho_\lambda$ have the same
values by vacuum normalisation. Cyclicity again gives
$\bar\iota_1=\Theta_1^*$ and $\bar\rho_\lambda=m^*$.
\end{proof}

For $\lambda_i=m_i\omega_1^\vee$ at an end vertex of $A_n$
or the vector vertex of $D_n$, the framing and nilpotent in \eqref{eq:YangiantoY}
are unchanged by specialisation at $\hbar=0$:
\[
  w=\Bigl(\sum_i m_i\ell_i\Bigr)e_1,\qquad
  \gamma=\bigoplus_{\ell_i>0}J_{\ell_i}^{\oplus m_i},
\]
where $J_d$ is a Jordan block of size $d$. A torus splitting the framing
into whole Jordan blocks commutes with $\gamma$. This is the splitting
used in Lemma~\ref{lem:Sigma-stab} for unequal levels.
For a level split $a+b$ with $a,b>0$, the vector RTT construction of
\S\ref{hb:subsec:standard} gives the integral inclusion
$W_{a+b}(c)\hookrightarrow W_a(c-b\hbar_Y)\otimes W_b(c)$.

On the geometric side, the splitting torus rescales the entry of
$J_{a+b}$ joining the two blocks and preserves the potential for
$J_a\oplus J_b$. The inverse stable envelope for this split framing
maps the localised standard module for $J_a\oplus J_b$ to the tensor
product of the two block modules. 
Write $\bfV_\gamma$ for the geometric standard module with framing nilpotent
$\gamma$, suppressing the equivariant parameters.
To obtain $\Delta^{\mathrm{lev}}_{a,b;\lambda}$ of
Proposition~\ref{prp:gr-coproduct} in this way,  one may consider the composition
\[
\bfV_{J_{a+b}}
\;\xrightarrow{\ \mathrm{sp}\ }\;
\bfV_{J_a\oplus J_b}
\;\xrightarrow{\ \operatorname{Stab}^{-1}\ }\;
\bfV_{J_a}^{\mathrm{sh}}\otimes \bfV_{J_b},
\]
and show that the composition preserves the integral lattices and satisfies
the compatibilities of Remark~\ref{rmk:equalspin}.
For the localised $Y(\mathfrak{gl}_2)$ construction, see \cite[\S9.8]{COZZ2}.

\subsection{Relation with the work of Baumann, Kamnitzer and Knutson}\label{subsubsec:BKK} \label{rmk:BKK}
Let $\Lambda$ be the preprojective algebra of an $ADE$ quiver $Q$ and
$I(\omega_i)=I_i$ the injective hull of its simple module $S_i$. For
$W=\bigoplus_i W_i$ and $\lambda=\sum_i m_i\omega_i^\vee$, write
\[
  I_W=\bigoplus_i I(\omega_i)\otimes W_i,\qquad
  I(\lambda)=\bigoplus_i I(\omega_i)^{\oplus m_i}.
\]
Following the notation of \S\ref{dnV:setup}, for $A=\Lambda$ or
$\Lambda[t]$ and a finite-dimensional $A$-module $M$, we denote by
$\mathrm{Gr}_A(v,M)$ the quiver Grassmannian parametrizing
$A$-submodules of $M$ of dimension vector $v$ \cite[\S12]{BKK}.
Recall that $L(v,w)=\pi_v^{-1}(0)\subset M(v,w)$ and that, for nilpotent
$\gamma\in\mathfrak{gl}_w$, $L(v,w)^\gamma=L(v,w)\cap\Crit(f_\gamma)$
is the fixed locus of $\exp(\C\gamma)$
(Lemma~\ref{hwgr:lem:critNak}).

\begin{lemma}\label{lem:BKK-Grass}
  \begin{enumerate}
    \item
The variety $L(v,w)$ is isomorphic to $\mathrm{Gr}_\Lambda(v,I_W)$, compatibly with the action of $\GL_w$.
\item  For $(w,\gamma)=(\ell\lambda,\gamma(\ell,\lambda))$ as in Example~\ref{ex:QuiverVar}, the variety $
L(v,\ell\lambda)^{\gamma(\ell,\lambda)}$ is isomorphic to $\mathrm{Gr}_{\Lambda[t]}\bigl(v,I(\lambda)[t]/t^\ell\bigr)$.
\end{enumerate}
\end{lemma}
\begin{proof}
(1) By \cite[Corollary~3.2]{Shi10}, in its dual form (see also \cite[Theorem~4.4, Proposition~5.1]{ST11}). In particular, a point $[x,0,j]$ in $L(v, w)$ goes to the image of the map $V\to I_W$ given by $j$ composed with paths; this map is injective by the stability.

(2) Write $W_i=W_{0,i}\otimes\C[t]/(t^\ell)$ with $\gamma$ acting by $t$, as in \eqref{eq:decompW}, so that $I_W=I(\lambda)\otimes\C[t]/(t^\ell)$. By (1) and its $\GL_w$-equivariance, $L(v,\ell\lambda)^{\gamma(\ell,\lambda)}$ is the variety of $\gamma$-stable $\Lambda$-submodules of $I_W$ of dimension vector $v$, that is, of $\Lambda\otimes\C[t]$-submodules of $I(\lambda)\otimes\C[t]/(t^\ell)$.
\end{proof}
For $\gamma=\gamma(\ell,\lambda)$ the Jacobson--Morozov
cocharacter $q\mapsto q^h$ acts on $I(\lambda)[t]/t^\ell$ by
$t^m\mapsto q^{2m+1-\ell}t^m$. On the quiver Grassmannian the
common scalar $q^{1-\ell}$ acts trivially, so the fixed points are
the chains of submodules of $I(\lambda)$ in \cite[Lemma~12.3]{BKK}.
The $\C^\times_{\mathrm{ctr}}$-action of \eqref{hwgA:eq:action} has as fixed points
the graded $\gamma$-stable submodules.

At level one, $\gamma=0$ and \cite[Theorem~12.9]{BKK} identifies
$\Gamma(\overline{\Gr}^\lambda,\calL)$ with
$H^\bullet(\bigsqcup_v L(v,\lambda))$ as a $\fg[\![t]\!]$-module.
This is the fibre at $0\in\Hilb^\lambda$ of the level-one comparison
in Corollary~\ref{cor:GrandDP}(1) after setting $\hbar=0$.

Let $Z$ be a stable Mirkovi\'c--Vilonen cycle of weight $\nu$ and
$Y\subset\Lambda(\nu)$ an irreducible component with general point $M$.
Following \cite[Definition~12.1, Lemma~12.3]{BKK}, call $(Y,Z)$
\emph{extra-compatible} if, for all $n\in\N$ and
$\mu=\sum_i v_i\alpha_i\in Q_+$,
\begin{equation}\label{eq:extra-comp}
\dim\Gamma(Z,\calL^{\otimes n})_{-\mu}
=\chi\bigl(\mathrm{Gr}_{\Lambda[t]}(v,M[t]/t^n)\bigr).
\end{equation}
Take $M=I(\lambda)$ and $Z=t^{-\lambda}\overline{\Gr}^\lambda$
as in \cite[\S12.4]{BKK}. The weight
$-\mu$ on $Z$ corresponds to the Demazure weight $\ell\iota(\lambda)-\mu$
at level $\ell$, with $\lambda$ viewed as a weight via $\iota$
(\S\ref{sub:globDemazure}). Thus the conjectured identity reads, for
all $\ell\geq1$ and $v\in\N^I$,

\begin{equation}\label{eq:extra-comp-ours}
\dim\Gamma\big(\overline{\Gr}^\lambda,\calL^{\otimes\ell}\big)^\vee_{\ell\iota(\lambda)-\sum_iv_i\alpha_i}=\chi\Big(\mathrm{Gr}_{\Lambda[t]}\bigl(v,I(\lambda)[t]/t^\ell\bigr)\Big)=\chi\big(L(v,\ell\lambda)^{\gamma(\ell,\lambda)}\big),
\end{equation}
where the second equality follows from Lemma~\ref{lem:BKK-Grass}(2).
Extra-compatibility holds at level one by \cite[Corollary~12.10]{BKK}
and at all levels for Schubert varieties in cominuscule flag varieties
by \cite[Theorem~1.9]{BKK}. The sheaf-theoretic refinement is
\cite[Conjectures~12.5 and~12.6]{BKK}. For $M=I(\lambda)$,
Corollary~\ref{cor:GrandDP}(1) gives a current-algebra action on
the dual associated graded of the equivariant standard module.
Dimension reduction identifies the standard module used below with
supported vanishing-cycle cohomology (Lemma~\ref{lem:standard-module-dimred}).

For any $v$, $w$ and nilpotent $\gamma\in\mathfrak{gl}_w$, let $\bfH_{\gamma}(v)\seq H^*_c\big(M(v,w),\varphi_{f_\gamma}\big)^\vee_{L(v,w)}$ be the non-equivariant standard module and $\chi(\bfH_{\gamma}(v))$ its Euler characteristic, as in \S\ref{hwgA:sec:quiver}. Then
\begin{equation}\label{eq:BKK-chi}
\chi(\bfH_{\gamma}(v))=\chi\big(L(v,w)^\gamma\big),
\end{equation}
and so, by Lemma~\ref{lem:BKK-Grass}(2), $\chi(\bfH_{\gamma}(v))=\chi\big(\mathrm{Gr}_{\Lambda[t]}(v,I(\lambda)[t]/t^\ell)\big)$ for $(w,\gamma)=(\ell\lambda,\gamma(\ell,\lambda))$. To see \eqref{eq:BKK-chi}, let $F=M(v,w)^{\C^\times_{\mathrm{ctr}}}$ for the action \eqref{hwgA:eq:action} and $F^\gamma=F\cap\Crit(f_\gamma)$. Then $\chi(\bfH_{\gamma}(v))=\chi(F^\gamma)$ by Proposition~\ref{hwgA:prop:rel}(3). The action \eqref{hwgA:eq:action} commutes with $\GL_w$, so it preserves $L(v,w)^\gamma$, the fixed locus of $\exp(\C\gamma)$ on $L(v,w)$ (Lemma~\ref{hwgr:lem:critNak}), and its fixed locus there is $F^\gamma$, as $F\subseteq L(v,w)$. The Euler characteristic of a complex algebraic variety with an action of $\C^*$ is that of its fixed locus, so $\chi(F^\gamma)=\chi\big(L(v,w)^\gamma\big)$.

The evenness needed here holds for all finite loopless quivers.

\begin{lemma}\label{lem:BKK-even}
Let $Q$ be a finite loopless quiver, $v,w\in\N^I$ and
$\gamma\in\mathfrak{gl}_w$ nilpotent. Then $\bfH_\gamma(v)$ is
concentrated in even degrees, and for every connected closed
subgroup $K\subseteq C_\gamma$ we have
\[
 \rank_{R_K}\bfH_\gamma^K(v)=\dim\bfH_\gamma(v)
 =\chi(\bfH_\gamma(v))=\chi\bigl(L(v,w)^\gamma\bigr).
\]
\end{lemma}
\begin{proof}
The map $\Upsilon_H(v)\colon\bfH_0(v)\to\bfH_\gamma(v)$ is
surjective by Theorem~\ref{thmintro:C} with $K=\{1\}$ and
Corollary~\ref{corimU}(1). Its source is even by Kirwan surjectivity
\cite[Theorem~1.2]{MN18}, as explained in \S\ref{hwgA:sec:quiver}.
The equalities follow from equivariant formality in
Theorem~\ref{thmintro:C}, evenness and \eqref{eq:BKK-chi}.
\end{proof}

\begin{prp}\label{prp:BKK-extra}
Assume the hypotheses of Corollary~\ref{cor:GrandDP}(1).
Let $\lambda$ be a nonzero dominant coweight, $\ell\geq1$ and
$(w,\gamma)=(\ell\lambda,\gamma(\ell,\lambda))$.
\begin{enumerate}
\item For every $v\in\N^I$, the left-hand side of \eqref{eq:extra-comp-ours} is $\dim\bfH_{\gamma}(v)$, and the right-hand side is $\chi(\bfH_{\gamma}(v))$. Hence \eqref{eq:extra-comp-ours} holds at level $\ell$ for all $v$ if and only if $\bfH_{\gamma}(v)$ is concentrated in even degrees for all $v$.
\item The numerical extra-compatibility identity
\eqref{eq:extra-comp-ours} holds for every $v\in\N^I$.
\end{enumerate}
\end{prp}
\begin{proof}
(1) The assertion about the right-hand side follows from
\eqref{eq:BKK-chi} and Lemma~\ref{lem:BKK-Grass}(2).
Specializing Corollary~\ref{cor:GrandDP}(1) at
$0\in\Hilb^{\lambda}$ and $\hbar=0$ identifies the left-hand side
with the rank of $\bfV^\hbar(v,\ell,\lambda)$ over $R_\lambda^\hbar$.
This rank is $\dim\bfH_\gamma(v)$ by
Lemma~\ref{lem:standard-module-dimred} and Theorem~\ref{thmintro:C}.
Equality of the dimension and Euler characteristic is equivalent
to vanishing of the odd part.

(2) Apply Lemma~\ref{lem:BKK-even} to $(w,\gamma)$ and use (1).
\end{proof}

\begin{remark}\label{rmk:BKK-numerical}
Write $\lambda=\sum_{a=1}^N\omega_{i_a}^\vee$. The torus
$(\C^*)^N$ scaling the summands of $I(\lambda)$ has fixed locus
\[
 \mathrm{Gr}_{\Lambda[t]}(v,I(\lambda)[t]/t^\ell)^{(\C^*)^N}
 =
 \bigsqcup_{v^{(1)}+\cdots+v^{(N)}=v}
 \prod_a\mathrm{Gr}_{\Lambda[t]}(v^{(a)},I(\omega_{i_a})[t]/t^\ell)
\]
\cite[\S12]{BKK}. On the section side, freeness and factorization of
$\bbD(\ell,\lambda)$ give the product of the characters of
$D_{\ell,\omega_{i_a}^\vee}$ (proof of Theorem~\ref{prp:filtration}).
By Proposition~\ref{propbyRyo} these are the characters of
$\mathrm{KR}^{(\ell)}_{i_a}$ (see also \cite{FL07}). Taking Euler
characteristics on the fixed locus therefore reduces
\eqref{eq:extra-comp-ours} to the fundamental-coweight identities
\[
  \chi\bigl(\mathrm{Gr}_{\Lambda[t]}(v,I(\omega_i)[t]/t^\ell)\bigr)
  =\dim \mathrm{KR}^{(\ell)}_i\bigl[\ell\omega_i-\textstyle\sum_jv_j\alpha_j\bigr].
\]
In type $ADE$, the module $I(\omega_i)[t]/t^\ell$ is identical to the generic kernel $K^{(i)}_{\ell,r}$ (with $r \ll 0$) in the sense of Hernandez--Leclerc \cite{HL16} upon forgetting the grading (see \cite[Propositions~4.6, 5.1 and Remark~5.2]{FM23} for example).
Taking fixed points under the grading torus
and passing to ordinary characters, the desired identities
follow from \cite[Theorem~4.8 and Remark~4.9]{HL16}.
Under the hypotheses of Corollary~\ref{cor:GrandDP}(1),
Proposition~\ref{prp:BKK-extra}(2) gives an independent proof
in all types $ADE$, together with a current-algebra interpretation
via critical cohomology.
\end{remark}

\section{Comparison of monoidal structures}\label{sec:monoidalcompa}
\subsection{The classical limit of $\circledast$ for global Schubert varieties}

Fix dominant coweights $\lambda_1,\lambda_2$, and set
$\vec\lambda=(\lambda_1,\lambda_2)$ and $\lambda=\lambda_1+\lambda_2$.
Write $X^\mu=\overline{\Gr}^{\mu}_{\Hilb^\mu}$, $X_i=X^{\lambda_i}$. 

Let $X_1\times\Hilb^{\lambda_2}\to \Hilb^{\lambda_2}$ be the projection, and let $H$ be the pullback of the group scheme $\mathbb{G}_{\calO,\Hilb^{\lambda_2}}$ on $\Hilb^{\lambda_2}$. Let $\widetilde{T}\to X_1\times\Hilb^{\lambda_2}$ be the $H$-torsor described as follows. A point of \(X_1\times\operatorname{Hilb}^{\lambda_2}\) gives the \(G\)-torsor \(\mathcal P_1\), and a second divisor \(D_2\). Let \(\widehat C_{D_2}\) be the formal neighbourhood of \(D_2\). Over this point, a point of \(\widetilde T\) is a choice of isomorphism
$
\tau:\widehat C_{D_2}\times G
\xrightarrow{\sim}
\mathcal P_1|_{\widehat C_{D_2}}.
$

Let $\widehat X\seq \widetilde{T}\times_{\Hilb^{\lambda_2}}X_2$. Explicitly, a point of \(\widehat X\) consists of the following data on the curve \(C=\mathbb{A}^1\):
\begin{enumerate}
\item
A divisor \(D_1\in\operatorname{Hilb}^{\lambda_1}\), a \(G\)-torsor \(\mathcal P_1\) on \(C\), and a trivialisation of \(\mathcal P_1\) on \(C\setminus D_1\). These data form the point of \(X_1\).
\item A divisor \(D_2\in\operatorname{Hilb}^{\lambda_2}\) and a trivialisation of \(\mathcal P_1\) on the formal neighbourhood \(\widehat C_{D_2}\). This is the extra choice recorded by \(\widetilde T\).
\item A \(G\)-torsor \(\mathcal Q_2\) on \(C\) and a trivialisation of \(\mathcal Q_2\) on \(C\setminus D_2\). Together with \(D_2\), these data form the point of \(X_2\).
\end{enumerate}
Note that the fibre product over \(\operatorname{Hilb}^{\lambda_2}\) requires that the divisor \(D_2\) in (2) and (3) be the same. Further, we have $X=X_{\vec\lambda}=\widehat{X}/H$. We then have the convolution digram 
\begin{equation}\label{eq:conv-diagram-global}
X_1\times X_2\xleftarrow{\ p\ }\widehat X\xrightarrow{\ q\ }X
\xrightarrow{\ m\ }X^{\lambda}
\end{equation}
where $p$ is the projection and $q$ is the quotient by $H$; so $q$ is a torsor under the pull-back of $H$. The map $p$ is $H$-equivariant, $H$ acting on $X_1\times X_2$ through $X_2$, and it is affine, as $\widetilde{T}$ is affine over $X_1\times\Hilb^{\lambda_2}$. As in \S\ref{hb:subsec:families}, the jets of $G$ along $D_1+D_2$
act on $X_1$ by restriction to $D_1$. This action lifts to $\widetilde T$
and commutes with $H$. The maps $p$, $q$ and $m$ are equivariant for
the jets along $D_1+D_2$. For equivariant $\calF_1\boxtimes\calF_2$, the twisted product $\calF_1\tilde\boxtimes\calF_2=\tilde p^*(\calF_1\boxtimes\calF_2)$ is the descent of $p^*(\calF_1\boxtimes\calF_2)$ along $q$, i.e.\ $q^*(\calF_1\tilde\boxtimes\calF_2)\cong p^*(\calF_1\boxtimes\calF_2)$ as $H$-equivariant sheaves. 
The multiplication map $m\colon X_{\vec\lambda}\to X^\lambda$ is  the convolution
map of Example~\ref{hb:ex:Gr}.

For $\mu\in \{\lambda_1, \lambda_2, \lambda\}$, set
\[
  A_\mu=\bbD(\mu)^\vee,\qquad
  A^+_{\vec\lambda}=\bigoplus_{a_1\geq a_2\geq0}
       \bbD((a_1,a_2),\vec\lambda)^\vee .
\]
Theorem~\ref{thm:DFFD}\textup{(1)} and
Proposition~\ref{prp:schubert-vacuum-sections} identify these algebras
with the homogeneous coordinate rings of $X^\mu$ and
$X=X_{\vec\lambda}=X_1\widetilde\times X_2$, respectively. 
We spell out the twisted tensor product in the current setting. Without a descent datum for $p^*(\calL\boxtimes\calL)$ along $q$ there is in general no ring homomorphism from $A_{\lambda_1}\boxtimes A_{\lambda_2}$ to the sections of the pull-backs $q^*\calL(\vec\ell)$ on $\widehat X$ compatible with $p^*$. We therefore define the twisted tensor product by descent of its input.
\begin{defn}\label{def:schubert-twisted-tensor}
Let $N$ be a finitely generated bigraded integrable module over $\big(U(\fg[t])\otimes U(\fg[t])\big)\ltimes(A_1\boxtimes A_2)$, or a bounded complex of such modules, for instance $N=N_1\boxtimes N_2$ with $N_i\in\operatorname{mod}^{\bullet}_{\mathrm{int}}\big(U(\fg[t])\ltimes A_i\big)$. Let $\calF$ be the sheaf or complex on $X_1\times X_2$ corresponding to $N$
under the Serre equivalence, and let $\tilde p^*\calF$ be the descent of
$p^*\calF$ along $q$. Define the \emph{twisted tensor product}
\[
 \widetilde{\otimes}_{\vec\lambda}(N)=\bigoplus_{\vec a\in\Lambda^+} R\Gamma\big(X,\tilde p^*\calF\otimes\calL(\vec a)\big),
\]
with the action of $A^+_{\vec\lambda}$ by multiplication of sections, and write $N_1\mathbin{\widetilde{\otimes}_{\vec\lambda}}N_2\seq \widetilde{\otimes}_{\vec\lambda}(N_1\boxtimes N_2)$. Its equal-level part is
\begin{equation}\label{eq:schubert-twisted-diagonal}
N_1\mathbin{\widetilde{\otimes}_{\vec\lambda,\mathrm{diag}}}N_2\seq \bigoplus_{n\ge0} (N_1\mathbin{\widetilde{\otimes}_{\vec\lambda}}N_2)_{(n,n)},
\end{equation}
with scalars restricted along $m^*\colon A_\lambda\to A^+_{\vec\lambda,\mathrm{diag}}$ of \eqref{eq:tolambda}.
\end{defn}
For integrable classical inputs $N_1,N_2$, let
$\calF_i\seq \Gamma_{\lambda_i}^{-1}(N_i)$ for $i=1,2$.
Then $N_1\mathbin{\widetilde{\otimes}_{\vec\lambda}}N_2$ represents
$\calF_1\tilde\boxtimes\calF_2$ under the Serre equivalence
$\Gamma_{\vec\lambda}$ of \eqref{hb:eq:Gamma}. Since $(n,n)$ lies on the boundary of $\Lambda^+$, a cone-torsion module can have nonzero terms in every diagonal degree, so \eqref{eq:schubert-twisted-diagonal} uses this derived section representative.

\begin{enumerate}
\item %
Proposition~\ref{prp:conv-twisted}\textup{(1)} gives a natural isomorphism
\[
  N_1\mathbin{\widetilde\otimes_{\vec\lambda,\mathrm{diag}}}N_2
  \cong
  \Gamma_\lambda\!\left(
    Rm_*(\calF_1\tilde\boxtimes\calF_2)
  \right)
\]
modulo level torsion. 
\item \emph{$\hbar$-deformation.}
Fix quantization data for the global Schubert family at
$(\lambda_1,\lambda_2)$ with every lattice in $\mathcal C_{\lambda_2}$ admissible.
Let $M_1,M_2$ be as in Theorem~\ref{hb:thm:comparison-schubert}\textup{(3)}
and set
\[
 \bar M_i\seq M_i\otimes^{\mathbb L}_{\C[\hbar]}\C,\qquad
 \calF_i\seq \Gamma_{\lambda_i}^{-1}(\bar M_i),\qquad i=1,2.
\]
In particular, $\bar M_1$ is represented by a bounded complex of
integrable current modules. If $M_2$ has total level $\sigma$, set
$\delta=2\sigma(\lambda_1\mid\lambda_2)$.
Write $\calF_2^{\rm ad}$ for $\calF_2$ with its adjoint linearisation.
Using this linearisation on the second factor of the twisted tensor
product, we obtain from Theorem~\ref{hb:thm:comparison-schubert}\textup{(3)}
and \textup{(1)} above
\[
\begin{aligned}
  (M_1\circledast M_2)\otimes^{\mathbb L}_{\C[\hbar]}\C
  &\cong \big(\bar M_1\mathbin{\widetilde\otimes_{\vec\lambda,\mathrm{diag}}}\bar M_2\big)\{\delta\}
  \cong \Gamma_\lambda\!\left(
    Rm_*(\calF_1\tilde\boxtimes\calF_2^{\rm ad})
  \right)\{\delta\}.
\end{aligned}
\]
These isomorphisms are natural in the classical quotient. The current
action is induced by the Yangian action, and specialisation keeps
$\gamma$ fixed, including for the nonzero Jordan types treated in
\S\ref{subsubsec:hcr}.
\end{enumerate}
\subsection{Comparison with the tensor product by stable envelopes}\label{subsec:stab-comparison}
By Proposition~\ref{prp:schubert-vacuum-sections} the component $A^+_{\vec\lambda,(k,j)}$ is dual to the lattice
\[
 \bbD((k,j),\vec\lambda)=\bigl(U(\fg[t])\otimes R_{\vec\lambda}\bigr)\cdot(v_{\lambda_1,k}\otimes v_{\lambda_2,j})
 \ \subseteq\ \bbD(k,\lambda_1)\boxtimes\bbD(j,\lambda_2)
\]
generated by the tensor product of the cyclic vectors. It is the classical limit of the lattice $V_{(k,j)}$ of Definition~\ref{hb:def:fusion}, which is the image of a stable envelope under the hypotheses of Lemma~\ref{lem:Sigma-stab}. In this subsection we describe $\widetilde\otimes_{\vec\lambda}$ by lattices of this kind. The jets can act non-trivially on the coefficients of the second factor. As in Definition~\ref{dp:ass:T}, we replace $v_{\lambda_2,j}$ by a lattice which is moved by a change of frame. We use the frames of the adjoint group $G$, as in the definition of $\widetilde T$, and no twist is needed.

\medskip\noindent\emph{The frame along $s^{\lambda_1}$.}
We write $M_U$ for the restriction of an $R_{\vec\lambda}$-module $M$ to the affine open subset $U_{\vec\lambda}\subseteq\Hilb^{\vec\lambda}$ of disjoint divisors. Over $U_{\vec\lambda}$ the trivialisation of $\mathcal P_1$ outside $D_1$ gives a section $\tau$ of $\widetilde T$, and \textup{(X5)} is the identification of $X$ with $X_1\times X_2$ in the frame $\tau$. By \S\ref{sec:globalaff} the section $s^{\lambda_1}$ takes the value
\[
 h=\prod_a\omega_{i_a}^\vee(t-u_a)
\]
at the divisor $D_1$ with points $u_a$ of colors $i_a$. So along $s^{\lambda_1}$ the torsor $\mathcal P_1$ has the frame $\varepsilon=\tau h$. This is a section of $\widetilde T$ over all of $s^{\lambda_1}(\Hilb^{\lambda_1})\times\Hilb^{\lambda_2}$. Over $U_{\vec\lambda}$ the factor $h$ is a section of the jets of $T$ along $D_2$.

\medskip\noindent\emph{The lattices.}
Let $\calF_2\in\Coh_{G(\calO)\rtimes\Gm}(X_2)$ be flat over $\Hilb^{\lambda_2}$, and define
\begin{equation}\label{eq:flat-levels}
 N_2=\bigoplus_{j\ge j_1}N_{2,j},\qquad N_{2,j}=\Gamma(X_2,\calF_2\otimes\calL^j),
\end{equation}
where $j_1\ge0$ is such that $N_{2,j}$ is projective over $R_{\lambda_2}$ for all $j\ge j_1$. For $\calF_2=\calO_{X_2}$ we take $j_1=0$ and get $N_2=A_2$. Every finite graded integrable $U(\fg[t])\ltimes A_2$-module with projective levels is of the form \eqref{eq:flat-levels} in large levels.

The jets of $T$ act on $\calF_2$. On $\calL$ we have only the action of the jets of the maximal torus $T_{\mathrm{sc}}$ of $G_{\mathrm{sc}}$. Let $\chi$ be the character through which they act on the fibre of $\calL$ along $s^{\lambda_2}$. By \textup{(X2)} the jets of the centre act on all of $\calL$ through the restriction of $\chi$. So the jets of $T$ act on $\calL\otimes\chi^{-1}$, and we call this the \emph{normalised action} on $\calL$. Together with the action on $\calF_2$ it gives an action of the jets of $T$ on $N_{2,j}$ and on the dual lattice $N_{2,j}^\vee$. It fixes the vector $v_{\lambda_2,j}\in\bbD(j,\lambda_2)=A_{2,j}^\vee$.

\begin{defn}\label{def:frame-product}
For $k\ge0$ and $j\ge j_1$, define
\[
 F^0_k(N_{2,j}^\vee)=\bigl(U(\fg[t])\otimes R_{\vec\lambda}\bigr)\cdot\bigl(v_{\lambda_1,k}\otimes hN_{2,j}^\vee\bigr)
 \ \subseteq\ \bigl(\bbD(k,\lambda_1)\boxtimes N_{2,j}^\vee\bigr)_U,
\]
where $\fg[t]$ acts diagonally and $h$ acts by the normalised action. Let
\[
 \mathsf T_0(N_2)=\bigoplus_{k\ge j\ge j_1}\mathsf T_0(N_2)_{(k,j)},\qquad
 \mathsf T_0(N_2)_{(k,j)}=F^0_k(N_{2,j}^\vee)^\vee\ \subseteq\ (A_{1,k}\boxtimes N_{2,j})_U .
\]
For a bounded complex $N_1$ of finite graded integrable $U(\fg[t])\ltimes A_1$-modules, define
\begin{equation}\label{eq:thetatensor}
 N_1\otimes_{\vec\lambda}N_2=\mathsf T_0(N_2)\otimes^{\mathbb L}_{A_1}N_1 .
\end{equation}
We apply $\mathsf T_0$ termwise to bounded complexes of modules as in \eqref{eq:flat-levels}.
\end{defn}
Over $U_{\vec\lambda}$ the currents act independently on the two factors, and $v_{\lambda_1,k}$ is cyclic. So $F^0_k(N_{2,j}^\vee)_U$ is the full external product, which gives the second inclusion. Loop rotation changes $h$ by an element of $T(\C)$, so $F^0_k(N_{2,j}^\vee)$ is a graded submodule.

\begin{prp}\label{prp:frame-sections}
Let $k\ge0$ and $j\ge j_1$, and set $\calG=(\calO_{X_1}\tilde\boxtimes\calF_2)\otimes\calL(k,j)$. As subspaces of $(A_{1,k}\boxtimes N_{2,j})_U=\Gamma(X|_{U_{\vec\lambda}},\calG)$ we have
\[
 F^0_k(N_{2,j}^\vee)^\vee=\Gamma(X,\calG).
\]
In particular $\mathsf T_0(A_2)=A^+_{\vec\lambda}$. Multiplication in $(A_1\boxtimes N_2)_U$ makes $\mathsf T_0(N_2)$ a graded $(A^+_{\vec\lambda},A_1)$-bimodule. It is finite over $A^+_{\vec\lambda}$, and its sheaf on $X$ is $\calO_{X_1}\tilde\boxtimes\calF_2$.
\end{prp}
\begin{proof}
The description of $\Gamma(X|_{U_{\vec\lambda}},\calG)$ is \textup{(X5)}, normalised along $s^{\lambda_1}$, $s^{\lambda_2}$ and $s^\lambda$ as in Proposition~\ref{prp:schubert-vacuum-sections}. We view a section $f$ of $\calG$ over $U_{\vec\lambda}$ as a functional on $(\bbD(k,\lambda_1)\boxtimes N_{2,j}^\vee)_U$. The vector $v_{\lambda_1,k}$ is evaluation along $s^{\lambda_1}$.

\emph{The value along $s^{\lambda_1}$.} The map $x\mapsto[\varepsilon,x]$ identifies $X_2\times\Hilb^{\lambda_1}$ with the preimage of $s^{\lambda_1}(\Hilb^{\lambda_1})\times\Hilb^{\lambda_2}$ under $\widetilde\Theta_1$. We show that it pulls $\calG$ back to $\calF_2\otimes\calL^j$, and that the restriction of $f$ is then the functional
\begin{equation}\label{eq:adjoint-frame-value}
 n\longmapsto f(v_{\lambda_1,k}\otimes hn),\qquad n\in N_{2,j}^\vee .
\end{equation}
Over $U_{\vec\lambda}$ this holds because $[\varepsilon,x]=[\tau,hx]$, if we use the action of $h$ to identify $\calF_2\otimes\calL^j$ with its pull-back under $x\mapsto hx$. It remains to extend this identification to $\Hilb^{\vec\lambda}$. For $\calO_{X_1}\tilde\boxtimes\calF_2$ this is clear from its definition by descent, and $\Theta_1^*\calL$ is trivialised along $s^{\lambda_1}$. So it suffices to extend the isomorphism over $U_{\vec\lambda}$ from $\calL$ to the pull-back of $m^*\calL$. It is compatible with the trivialisations along $s^{\lambda_2}$ and $s^\lambda$. The fibres of $X_2$ are integral, so an isomorphism of line bundles over $U_{\vec\lambda}$ extends to $\Hilb^{\vec\lambda}$ after multiplication by a unit of $\Gamma(U_{\vec\lambda},\calO)$. By the trivialisations this unit is constant here.

\emph{The inclusion $\supseteq$.} Let $f$ be regular on $X$. Then \eqref{eq:adjoint-frame-value} has values in $R_{\vec\lambda}$. Since $\Gamma(X,\calG)$ is stable under the currents, $f$ has values in $R_{\vec\lambda}$ on all of $F^0_k(N_{2,j}^\vee)$.

\emph{The inclusion $\subseteq$.} Let $f\in F^0_k(N_{2,j}^\vee)^\vee$. Suppose that $f$ has a pole along a prime divisor $\{\pi=0\}$ of $\Hilb^{\vec\lambda}$ with generic point $\xi$, and let $e\ge1$ be minimal such that $\pi^ef$ is regular over $\xi$. The restriction $g$ of $\pi^ef$ to the fibre $X_\xi$ is non-zero. All derivatives of $f$ under the currents have values in $R_{\vec\lambda}$ on $v_{\lambda_1,k}\otimes hN_{2,j}^\vee$. So by \eqref{eq:adjoint-frame-value}, $g$ and all its derivatives vanish on the fibre of $\widetilde\Theta_1$ over $s^{\lambda_1}(\xi)$, and $g$ vanishes over the orbit of $s^{\lambda_1}(\xi)$ under the jets. By \textup{(X1)} this orbit is dense in $X_{1,\xi}$, which is integral. Since $\calF_2$ is flat over $\Hilb^{\lambda_2}$, the sheaf $\calG$ is flat over $X_1\times\Hilb^{\lambda_2}$. Hence $g=0$, a contradiction. So $f$ is regular outside the preimage of a closed subset of codimension at least two in $\Hilb^{\vec\lambda}$. As $\calG$ is flat over the smooth variety $\Hilb^{\vec\lambda}$, its depth along this preimage is at least two, and $f$ extends to $X$.

For $\calF_2=\calO_{X_2}$ we get $\mathsf T_0(A_2)=A^+_{\vec\lambda}$. The products in the proposition are products of sections. Finiteness over $A^+_{\vec\lambda}$ is shown as for the module $\mathbf G$ in the proof of Proposition~\ref{hb:prp:T-classical}\textup{(4)}.
\end{proof}

\begin{thm}\label{thm:monoidal}
Let $N_1$ be a bounded complex of finite graded integrable $U(\fg[t])\ltimes A_1$-modules, and let $N_2$ be a bounded complex of modules as in \eqref{eq:flat-levels}. Let $\calF_1$ and $\calF_2$ be the associated complexes of sheaves. For $\vec a\in\Lambda^+$ there is an isomorphism
\begin{equation}\label{eq:starandtens2}
 (N_1\mathbin{\widetilde\otimes_{\vec\lambda}}N_2)_{\vec a}\cong\bigl(R\mathrm{Sat}_{\Lambda^+}(N_1\otimes_{\vec\lambda}N_2)\bigr)_{\vec a},
\end{equation}
natural in $N_1$ and $N_2$ and compatible with the action of $A^+_{\vec\lambda}$, the currents and loop rotation. In particular $N_1\mathbin{\widetilde\otimes_{\vec\lambda}}N_2$ and $N_1\otimes_{\vec\lambda}N_2$ are isomorphic modulo cone torsion, and modulo level torsion we have
\[
 \Gamma_\lambda(\calF_1\star\calF_2)\cong\operatorname{Res}_{m^*}\!\left(\bigl(R\mathrm{Sat}_{\Lambda^+}(N_1\otimes_{\vec\lambda}N_2)\bigr)_{\rm diag}\right).
\]
\end{thm}
\begin{proof}
By Proposition~\ref{prp:frame-sections} the bimodule $T^0=\mathsf T_0(N_2)$ satisfies the assumptions of Proposition~\ref{prp:conv-twisted}\textup{(2)}. By the proof of that proposition the sheaf of $N_1\otimes_{\vec\lambda}N_2$ is $\calF_1\tilde\boxtimes\calF_2$. By Lemma~\ref{hb:lem:open}, the right-hand side of \eqref{eq:starandtens2} is $R\Gamma\bigl(X,(\calF_1\tilde\boxtimes\calF_2)\otimes\calL(\vec a)\bigr)$, which is the left-hand side by Definition~\ref{def:schubert-twisted-tensor}. The last isomorphism is \eqref{hb:eq:classical}.
\end{proof}
For instance, let $N_1=A_1\langle s\rangle$, where $s\ge0$ and $\calL^s$ has an adjoint linearisation on $X_1$. Then for $n\ge j_1$ the degree zero cohomology of $(N_1\mathbin{\widetilde\otimes_{\vec\lambda,\mathrm{diag}}}N_2)_n$ is the dual of the lattice generated by $v_{\lambda_1,n+s}\otimes hN_{2,n}^\vee$, by Proposition~\ref{prp:frame-sections}.

The next lemma shows that Theorem~\ref{thm:monoidal} applies to all objects $\calF_1$ and $\calF_2$.
\begin{lmm}\label{lem:flat-resolution}
Let $\mu\in X_*^+(T)$.
\begin{enumerate}
\item Every $G(\calO)\rtimes\Gm$-equivariant coherent sheaf on $\Hilb^\mu$ is a quotient of an equivariant vector bundle.
\item Every object of $D^b\Coh_{G(\calO)\rtimes\Gm}(X^\mu)$ is isomorphic to a bounded complex of equivariant coherent sheaves that are flat over $\Hilb^\mu$.
\end{enumerate}
\end{lmm}
\begin{proof}
(1) Let $W$ be such a sheaf. The jets act on $W$ through the Weil restriction $J=\mathrm R_{D/\Hilb^\mu}(G)$, where $D$ is a multiple of the universal divisor. Let $Q$ be the coordinate ring of $D$, let $G\subseteq\GL(E)$ be a faithful representation, and let $n$ be the rank of the free $R_\mu$-module $E\otimes Q$. Then $J\subseteq\GL_n=\Aut_{R_\mu}(E\otimes Q)$.

We show that $\GL_n/J$ is quasi-affine. The stabiliser of $t\in\End_{R_\mu}(E\otimes Q)$ under conjugation is $\mathrm R_{D/\Hilb^\mu}(\GL(E))$. The orbit of $t$ consists of those endomorphisms of $R_\mu^n$ that satisfy the equation of $D$ and make $R_\mu^n$ a locally free $Q$-module of rank $\dim E$. This is an open subset of an affine scheme. The quotient of the stabiliser by $J$ is $\mathrm R_{D/\Hilb^\mu}(\GL(E)/G)$, which is affine since $G$ is reductive. So $\GL_n/J$ is affine over a quasi-affine scheme, and hence quasi-affine.

Hence the $\GL_n$-equivariant sheaf on $\GL_n/J$ that corresponds to $W$ is generated by finitely many global sections. They lie in a finite-dimensional rational representation $E'$ of $\GL_n$, so $W$ is a quotient of the equivariant bundle $E'\otimes R_\mu$. For loop rotation we replace $\GL_n$ by $\GL_n\times\Gm$.

(2) Let $\calG$ be an equivariant coherent sheaf on $X^\mu$. Choose $j$ such that $\calL^j$ has an adjoint linearisation and $\calG\otimes\calL^j$ is generated by its sections over $\Hilb^\mu$. By (1) these sections are a quotient of an equivariant vector bundle $\calW$ on $\Hilb^\mu$. So $\calG$ is a quotient of $\calL^{-j}\otimes(\Pi^\mu)^*\calW$, which is flat over $\Hilb^\mu$. We repeat this with the kernel. Since $\Hilb^\mu$ is smooth, the kernel is flat over $\Hilb^\mu$ after $\dim\Hilb^\mu$ steps. The same argument applies to bounded complexes.
\end{proof}

\begin{example}\label{ex:twist-counterexample}
The action of $h$ on the coefficients cannot be omitted. Take $G=\PGL_2$ and $\lambda_1=\lambda_2=\omega^\vee$, so that $\Hilb^{\lambda_i}\cong\bbA^1$, with coordinates $u$ and $v$. Let $N_1=A_1$ and $N_2=A_2\otimes\fg$. So $\calF_1=\calO_{X_1}$, and $\calF_2=\calO_{X_2}\otimes\fg$ is the trivial bundle with fibre $\fg$, on which $\mathbb{G}_{\calO,\Hilb^{\lambda_2}}$, and hence $H$, acts non-trivially through
\[
H\xrightarrow{\ \operatorname{ev}\ }G\xrightarrow{\ \operatorname{Ad}\ }\GL(\fg),
\]
where $\operatorname{ev}$ evaluates a jet at the point $D_2\in\Hilb^{\lambda_2}=\bbA^1$. Here $h=\omega^\vee(t-u)$, and it acts on the coefficients $\fg$ through $\Ad(\omega^\vee(v-u))$, with eigenvalues $(v-u)^{\pm1}$ and $1$.

Let $E_{\fg}\seq\widetilde{T}\times^H\fg$ be the vector bundle on $X_1\times\Hilb^{\lambda_2}$ associated with the $H$-torsor $\widetilde{T}$ and the representation $\fg$ of $H$. By Lemma~\ref{lem:twisted-split}\textup{(3)} the sheaf of $N_1\otimes_{\vec\lambda}N_2=\mathsf T_0(N_2)$ is
\[
\calF_1\tilde\boxtimes\calF_2\cong\widetilde\Theta_1^*E_{\fg},\qquad
\widetilde\Theta_1=(\Theta_1,\Pi_2)\colon X\longrightarrow X_1\times\Hilb^{\lambda_2}.
\]
Suppose instead that $h$ acts only on the factor $\bbD(j,\lambda_2)$ of $N_{2,j}^\vee=\bbD(j,\lambda_2)\otimes\fg^\vee$. Then the lattices of Definition~\ref{def:frame-product} become $\bbD((k,j),\vec\lambda)\otimes\fg^\vee$, and we get the module $A^+_{\vec\lambda}\otimes\fg$. This is ordinary extension of scalars. Its sheaf $\calO_X\otimes\fg$ is trivial as a vector bundle. We show that it is not isomorphic to $\widetilde\Theta_1^*E_{\fg}$.

Fix $a\in\bbA^1$, and let $X_{(a,a)}$ be the fibre of $X$ over the point $(a,a)$ of the diagonal of $\Hilb^{\vec\lambda}=\bbA^1\times\bbA^1$. By Proposition~\ref{prp:BSresolution}, it is the convolution variety $\overline{\Gr}^{\omega^\vee}\tilde\times\overline{\Gr}^{\omega^\vee}$ at $a$. Let $z=t-a$ be the local coordinate at $a$, and let $L_0\seq \C[[z]]^2$ be the standard lattice. In the lattice model for $\GL_2$, as in the example after \eqref{eq:funtilde}, $X_{(a,a)}$ consists of the chains of lattices
\[
L_0\supset L_1\supset L_2,\qquad \dim_{\C}(L_0/L_1)=\dim_{\C}(L_1/L_2)=1,\quad zL_{i-1}\subset L_i,
\]
and $\Theta_1\colon X_{(a,a)}\to\overline{\Gr}^{\omega^\vee}\cong\bbP^1$ sends such a chain to $L_1$. For $[x:y]\in\bbP^1$, let $L_{[x:y]}\seq\C[[z]]\cdot(x,y)+zL_0$. The curve
\[
B_a\seq \big\{L_0\supset L_{[x:y]}\supset zL_0\;\big|\;[x:y]\in\bbP^1\big\}\cong\bbP^1
\]
in $X_{(a,a)}$ is the $(-2)$-section of the Hirzebruch surface $X_{(a,a)}\cong F_2$, which $m$ contracts to a point. The map $\Theta_1$ restricts to an isomorphism from $B_a$ onto the fibre $\overline{\Gr}^{\omega^\vee}\cong\bbP^1$ of $X_1$ over $a$, and $\Pi_2$ is constant on $B_a$, with value $a$.

Let $\calE$ be the rank two bundle on $\bbP^1$ with fibre $L_1/zL_1$ at $L_1$. Then $\calE\cong\calO(1)\oplus\calO(-1)$. This is the bundle $\calE$ of the example after \eqref{eq:funtilde}. The fibre of $E_{\fg}$ at $(L_1,a)$ is the space of trace-free endomorphisms of $L_1/zL_1$, so
\[
E_{\fg}|_{\bbP^1\times\{a\}}\cong\End_0(\calE)\cong\calO(2)\oplus\calO\oplus\calO(-2).
\]
As $\widetilde\Theta_1$ maps $B_a$ isomorphically onto $\bbP^1\times\{a\}$, we obtain
\[
(\calF_1\tilde\boxtimes\calF_2)|_{B_a}\cong\calO(2)\oplus\calO\oplus\calO(-2),\qquad
(\calO_X\otimes\fg)|_{B_a}\cong\calO^{\oplus3}.
\]
\end{example}

\begin{rmk}[Relation with $\circledast$]\label{rmk:T0-T}
Let $M_1$ and $M_2$ be as in Theorem~\ref{hb:thm:comparison-schubert}\textup{(3)}, 
 $\overline{M_1\circledast M_2}$ is the equal-level part of $R\mathrm{Sat}_{\Lambda^+}(\bar M_1\otimes_{\vec\lambda}\bar M_2)\{2\sigma(\lambda_1\mid\lambda_2)\}$ modulo level torsion, 
with $M_2$ of total level $\sigma$. %
\end{rmk}

\appendix

\section{Highest weight generation for arbitrary framings}\label{app:hwg}

\noindent
In the first version of this paper we attempted
to extend Nakajima's argument for $\gamma=0$
\cite[Proposition~12.3.2]{Nak99} to arbitrary nilpotent $\gamma$.
There was a gap in our extension.
For framings supported at an end vertex of
$A_n$ or at the vector vertex of $D_n$, we subsequently proved the
stronger restriction statement~\eqref{C2}
(Theorem~\ref{thmintro:D}).
With the help of AI(GPT 6.3 Astra) we found the following
proof for every finite loopless quiver and arbitrary framing.
The argument proves the weaker condition~\eqref{C3}, which suffices
for highest weight generation. It does not establish \eqref{C2} in
general.

\subsection{Outline of the proof}\label{app:hwg:outline}
We use the notation of \S\ref{subsec:intro-hwg} and
\S\ref{hwgA:sec:quiver}. Let $Q$ be a finite loopless quiver,
$w\in\N^I$, $\gamma\in\mathfrak{gl}_w$ nilpotent and
$K\subseteq C_\gamma$ a connected closed subgroup.
Fix $v\in\N^I$. Write $M=M(v,w)$ for the quiver variety and
$L=L(v,w)$ for its central fibre. The framing function $f_\gamma\colon M\to\C$ is
\[
 f_\gamma=\langle\mu_w,\gamma\rangle=\sum_{r\in I}\tr(\gamma_r j_r i_r),
\]
where $i_r\colon W_r\to V_r$ and $j_r\colon V_r\to W_r$ are the framing maps.
Write $M^{(1)}=f_\gamma^{-1}(1)$.

\begin{proof}[Proof of Theorem~\ref{thmintro:C}]
For every $v\in\N^I$ we prove the two vanishings
\begin{align}
 H^{\rm odd}(M,M^{(1)})&=0,\label{app:hwg:relative-vanishing}\\
 H^{\rm odd}(M^{(1)})&=0.\label{app:hwg:fibre-vanishing}
\end{align}
We first show that they imply the theorem.

By Theorem~\ref{sec13:cor:actions}, it suffices to prove \eqref{C3}, i.e.\ the
surjectivity of $\Upsilon_H(v)\colon\bfH_0(v)\to\bfH_\gamma(v)$
for every $v\in\N^I$.
As in \S\ref{hwgA:sec:quiver}, this map is dual to $c$ in the
long exact sequence of Proposition~\ref{hwgA:prop:rel},
\begin{equation}\label{app:hwg:les}
\begin{aligned}
 \cdots\longrightarrow H^{m-1}(M^{(1)})&\longrightarrow
 H^m(L,i_L^*\varphi_{f_\gamma}\Q_M)\xrightarrow{\,c\,} H^m(M)\\
 &\xrightarrow{\,r\,} H^m(M^{(1)})\longrightarrow
 H^{m+1}(L,i_L^*\varphi_{f_\gamma}\Q_M)\longrightarrow\cdots .
\end{aligned}
\end{equation}
The source of $c$ is $H^m(M,M^{(1)})$. For odd $m$ it vanishes by
\eqref{app:hwg:relative-vanishing}. For even $m$ we have
$H^{m-1}(M^{(1)})=0$ by \eqref{app:hwg:fibre-vanishing}, so
$\ker c=0$ by exactness of \eqref{app:hwg:les}. Thus $c$ is injective in
every degree, and dualizing gives \eqref{C3}.
Theorem~\ref{sec13:cor:actions} now gives highest weight generation and
equivariant formality.

We prove the two vanishings in the following order.

\smallskip
\noindent\emph{First part.}
In \S\ref{app:hwg:relative-part} we prove Lemma~\ref{app:hwg:relative-lemma},
which gives the relative vanishing \eqref{app:hwg:relative-vanishing}
as a special case. We consider a stack $\mathfrak X$ of quiver
representations and restrict its vanishing cycles to the nilpotent locus.
We use dimensional reduction and a stratification with even strata to
show that the resulting compactly supported cohomology vanishes in odd
degrees. The Harder--Narasimhan stratification and the Euler class
argument of Atiyah--Bott~\cite{AB83} then give the same vanishing on
the stable locus by identifying its cohomology as a direct summand.

\smallskip
\noindent\emph{Second part.}
In \S\ref{app:hwg:jordan} we prove the fibre vanishing
\eqref{app:hwg:fibre-vanishing} by induction on $\rank\gamma$.
We split a Jordan block of size $\ell\geq2$ into blocks of sizes $1$
and $\ell-1$ and cover $M^{(1)}$ by two open subsets. The
Mayer--Vietoris argument uses Lemma~\ref{app:hwg:relative-lemma} on a
smaller quiver variety, where the framing function may acquire
additional terms.
\end{proof}

\subsection{First part. Vanishing of odd relative cohomology}\label{app:hwg:relative-part}
The induction in \S\ref{app:hwg:jordan} involves two types of functions.
We describe them in \S\ref{app:hwg:functions} and prove the relative
vanishing for both in \S\ref{app:hwg:relative}.

\subsubsection{Jordan blocks and two types of functions}\label{app:hwg:functions}
Choose a Jordan basis $(e_s)_{s\in S_r}$ of each $W_r$ with the $S_r$ pairwise
disjoint. A Jordan block of $\gamma_r$ of size $\ell$ is given by the sequence
$(s_1,\ldots,s_\ell)$ of its labels, with $\gamma_r e_{s_1}=0$ and
$\gamma_r e_{s_j}=e_{s_{j-1}}$ for $j>1$.
We write $s\to t$ if $t$ follows $s$ in a block, i.e.\ if $\gamma_r e_t=e_s$.

\begin{example}\label{app:hwg:jordan-example}
For $W_r=\C^4$ take $S_r=\{1,2,3,4\}$. The block $(1,2,3,4)$
gives $1\to2\to3\to4$, while the two blocks $(1,2)$ and $(3,4)$
give $1\to2$ and $3\to4$ on the same $S_r$.
\end{example}

If $S_r=\{t_1,\ldots,t_{w_r}\}$, the framing maps have matrices
\[
 j_r=\begin{pmatrix}a_{t_1}\\ \vdots\\ a_{t_{w_r}}\end{pmatrix}
 \colon V_r\longrightarrow W_r,\qquad
 i_r=\begin{pmatrix}b_{t_1}&\cdots&b_{t_{w_r}}\end{pmatrix}
 \colon W_r\longrightarrow V_r .
\]
For the basis $(e_s)$ and its dual $(e_s^\vee)$, with
$e_s^\vee(e_t)=\delta_{st}$, the rows and columns are
$a_s=e_s^\vee j_r$ and $b_s=i_r(e_s)$. Thus
\[
 f_\gamma=\sum_{r\in I}\tr(\gamma_r j_r i_r)=\sum_{s\to t}a_tb_s ,
\]
where the last sum runs over all pairs $s\to t$ at all vertices.

For $e:i\to j$ in an orientation $\Omega$, write
$x_e\colon V_i\to V_j$ and $x_{e^*}\colon V_j\to V_i$.
As in \S\ref{subsec:assumptions}, the moment map for $\GL_v$ on the
framed doubled representation space is
\[
 \mu\colon\Rep(\bar Q^{\heartsuit},v,w)\longrightarrow
 \mathfrak g_v^*\cong\bigoplus_{i\in I}\End(V_i),\qquad
 (x,i,j)\longmapsto(\mu_i)_{i\in I}.
\]
Using the trace pairing and the chosen orientation, we have
\[
 \mu_i=\sum_{e:j\to i}x_e x_{e^*}
       -\sum_{e:i\to j}x_{e^*}x_e+\sum_{s\in S_i}b_sa_s .
\]
Reversing an edge replaces $(x_e,x_{e^*})$ by $(x_{e^*},-x_e)$.

We consider the following two types of pairs $(N,P)$,
where $P\colon N\to\C$.
\begin{enumerate}[(I)]
\item $N=M$ and $P=f_\gamma$.
\item Orient all edges at $k\in I$ towards $k$ and choose a block
$D=(s_1,\ldots,s_\ell)$ of $\gamma_k$. For each $e:i\to k$ with
map $x_e\colon V_i\to V_k$, choose a block $(\sigma_e)$
of size one of $\gamma_i$, distinct for parallel arrows. Thus $\gamma_i e_{\sigma_e}=0$
and $e_{\sigma_e}\notin\operatorname{im}\gamma_i$. At the start of a
larger block only the first condition holds.
Let $\calR$ be the set of first indices of the other blocks of $\gamma_k$.
On $N=M\times\bbA^{|\calR|}$ with coordinates $(z_s)_{s\in\calR}$
on the second factor, define
\begin{equation}\label{app:hwg:residual}
 P=f_\gamma+\sum_{e:i\to k}a_{s_1}x_e b_{\sigma_e}
            -\sum_{s\in\calR}z_s a_{s_1}b_s .
\end{equation}
\end{enumerate}

\begin{example}\label{app:hwg:function-example}
Take $Q=(i\xrightarrow{e}k)$, $W_i=\C e_{\sigma_e}$ and $\gamma_i=0$.
For $r=k$ in Example~\ref{app:hwg:jordan-example}, choose $D$ containing
$1$. In \textup{(II)} we obtain
\[
 \begin{array}{ccll}
 D & \calR & N & P \\ \hline
 (1,2,3,4) & \emptyset & M & a_2b_1+a_3b_2+a_4b_3+a_1x_e b_{\sigma_e} \\
 (1,2) & \{3\} & M\times\bbA^1 & a_2b_1+a_4b_3+a_1x_e b_{\sigma_e}-z_3a_1b_3 .
 \end{array}
\]
In \textup{(I)} the two functions on $M$ are $a_2b_1+a_3b_2+a_4b_3$ and $a_2b_1+a_4b_3$.
\end{example}

\begin{lemma}\label{app:hwg:relative-lemma}
In cases \textup{(I)} and \textup{(II)} we have
$H^{\rm odd}(N,P^{-1}(1))=0$.
\end{lemma}

Case \textup{(I)} gives the relative vanishing
\eqref{app:hwg:relative-vanishing}. Case \textup{(II)} arises in the
inductive step of \S\ref{app:hwg:jordan}. When we pass to a smaller
quiver variety, we remove the first two labels of the chosen Jordan
block $(1,\ldots,\ell)$. If $\ell=2$,
the resulting function is again a framing function. If $\ell\geq3$,
the term $a_3b_2$ corresponding to the pair $2\to3$ gives rise to the
additional terms in \eqref{app:hwg:residual}, with $D=(3,\ldots,\ell)$.
See Step~2 of the proof of Lemma~\ref{app:hwg:fibre} for the calculation.

\subsubsection{From the stack to the stable locus}\label{app:hwg:relative}

\begin{proof}[Proof of Lemma~\ref{app:hwg:relative-lemma}]
\emph{Step 1. Reduction to compactly supported cohomology.}
We show that it suffices to prove
\begin{equation}\label{app:hwg:compact}
 H_c^{\rm odd}(N,\varphi_P\Q_N)=0 .
\end{equation}
In (I) set
$\mathrm{wt}(x_e)=\mathrm{wt}(x_{e^*})=\mathrm{wt}(a_s)=\mathrm{wt}(b_s)=2$.
In (II) keep these weights except for
\[
 \begin{aligned}
 & \mathrm{wt}(a_s)=1,&\mathrm{wt}(b_s)&=3 &&(s\in D),\\
 & \mathrm{wt}(a_{\sigma_e})=3,&\mathrm{wt}(b_{\sigma_e})&=1 &&(e:i\to k),\\
 & \mathrm{wt}(z_s)=1 &&&&(s\in\calR).
 \end{aligned}
\]
Thus $\mathrm{wt}(\mu_i)=\mathrm{wt}(P)=4$, and the induced action
contracts the affine base of $N$ to the origin. Let
$N^\circ=P^{-1}(\C\smallsetminus\R_{\leq0})$. The homeomorphism
\[
 (\C\smallsetminus\R_{\leq0})\times P^{-1}(1)
 \xrightarrow{\ \sim\ }N^\circ,\qquad(c,y)\longmapsto c^{1/4}\cdot y
\]
uses the fourth root $c^{1/4}=r^{1/4}e^{\mathrm i\theta/4}$ for
$c=re^{\mathrm i\theta}$ with $r>0$ and $-\pi<\theta<\pi$.
Thus $P(c^{1/4}\cdot y)=c$ and $1^{1/4}\cdot y=y$.
By Lemma~\ref{hwgA:lem:contraction}
and the proof of Proposition~\ref{hwgA:prop:rel}(1),
\[
 H^m(N,P^{-1}(1))\cong H^m(N,N^\circ)
                 \cong H^m(N,\varphi_P\Q_N).
\]
For $N$ nonempty and smooth of dimension $n$, Verdier duality gives,
on the underlying rational vector spaces,
\[
 H^m(N,P^{-1}(1))^\vee\cong
 H_c^{2n-m}(N,\varphi_P\Q_N).
\]
If $m$ is odd then $2n-m$ is odd, so \eqref{app:hwg:compact}
implies $H^m(N,P^{-1}(1))=0$. The empty case is immediate.

\smallskip
\noindent\emph{Step 2. Parity of the stack by dimensional reduction.}
We now prove \eqref{app:hwg:compact}. We first compute the compactly
supported critical cohomology before imposing stability, then pass
to the stable open in Step~3.

Start with the unframed double $\bar Q$ and adjoin a vertex
$\infty$.
Besides $e,e^*$ for $e\in\Omega$, take the arrows
\[
\begin{gathered}
 a_s\colon i\longrightarrow\infty,\qquad
 b_s\colon\infty\longrightarrow i\quad(s\in S_i),\qquad
 \epsilon_i\colon i\longrightarrow i\quad(i\in I),\\
 z_s\colon\infty\longrightarrow\infty\quad(s\in\calR).
\end{gathered}
\]
Here $\calR=\emptyset$ in (I). Denote this quiver by $\widehat Q_\infty$.
We take the dimension vector $(v,1)$, where the last entry is the dimension at
$\infty$. Then the arrows $a_s,b_s$ are the rows of $j_i$ and the
columns of $i_i$ in the framed double $\bar Q^{\heartsuit}$, and the $z_s$ are scalars.
Set
\[
 G=\GL_v\times\GL_1,\qquad
 \mathfrak X=[\Rep(\widehat Q_\infty,(v,1))/G].
\]
The potential is
\[
 \mathsf{W}=\sum_{i\in I}\tr(\epsilon_i\mu_i)+P,
\]
where we use the polynomial expression for $\mu_i$ above and the
formula for $P$ in \textup{(I)} or \textup{(II)} on the full
representation space. In particular, the matrices $\mu_i$ need
not vanish on $\mathfrak X$. The equations $\mu_i=0$ are the
critical equations in the variables $\epsilon_i$. In Step~4 we
reduce along these variables to recover $P$ on $N$.
Each term of $\mathsf{W}$ is the trace of a cyclic word in the arrows of $\widehat Q_\infty$.
In case (I) this $\mathsf{W}$ is $\mathsf{W}^{\heartsuit}_{w,\gamma}$
of Example~\ref{ex:QuiverVar}.

Let $\mathfrak X^{\rm nil}\subseteq\mathfrak X$ be the closed substack
\begin{equation}\label{app:hwg:serre}
 \mathfrak X^{\rm nil}
 =\{x\in\mathfrak X:\epsilon_i\text{ is nilpotent for all }i\in I\}.
\end{equation}
For an open $\mathfrak U\subseteq\mathfrak X$, write
\begin{equation}\label{app:hwg:restricted}
 \mathcal H^m(\mathfrak U)=
 H_c^m\bigl(\mathfrak U\cap\mathfrak X^{\rm nil},
 (\varphi_{\mathsf{W}}\Q_{\mathfrak X})|_{\mathfrak U\cap\mathfrak X^{\rm nil}}\bigr).
\end{equation}
In particular, we take vanishing cycles before restricting to
\eqref{app:hwg:serre}.

In both cases take the cut
\[
 C=\{e^*:e\in\Omega\}\ \cup\ \{b_s:i\in I,\ s\in S_i\}.
\]
In the representation space of $\widehat Q_\infty\smallsetminus C$
let $Z_C$ be the locus where all $\epsilon_i$ are nilpotent and the
coefficients of the cut arrows in $\mathsf{W}$ vanish. Write $a_{\mathrm{next}(s)}=a_t$ if
$s\to t$ and $a_{\mathrm{next}(s)}=0$ at the end of a block.
In (II) recall that $\sigma_e\in S_i$ labels the one-dimensional
Jordan block of $\gamma_i$ chosen for $e:i\to k$. Write
$\Sigma=\{\sigma_e\mid e:i\to k\}$ for the set of these labels.
In addition to nilpotence, the equations of $Z_C$ are
\begin{equation}\label{app:hwg:cut}
\begin{aligned}
 \text{(I)}\quad&
 \begin{cases}
 \epsilon_j x_e=x_e\epsilon_i &(e:i\to j),\\
 a_s\epsilon_i+a_{\mathrm{next}(s)}=0 &(s\in S_i),
 \end{cases}\\[6pt]
 \text{(II)}\quad&
 \begin{cases}
 \epsilon_j x_e=x_e\epsilon_i &(e:i\to j),\\
 a_s\epsilon_i+a_{\mathrm{next}(s)}=0
      &(s\in S_i\smallsetminus(\calR\cup\Sigma)),\\
 a_s\epsilon_k+a_{\mathrm{next}(s)}=z_sa_{s_1} &(s\in\calR),\\
 a_{\sigma_e}\epsilon_i+a_{s_1}x_e=0 &(e:i\to k).
 \end{cases}
\end{aligned}
\end{equation}
With $r=\sum_{e:i\to j}v_iv_j+\sum_i v_iw_i$ the dimension of the cut
variables, dimensional reduction \cite[Theorem~A.1 and Corollaries~A.7, A.9]{D}
gives
\begin{equation}\label{app:hwg:dimred}
 \mathcal H^m(\mathfrak X)\cong H_c^{m-2r}([Z_C/G],\Q)(-r).
\end{equation}

\smallskip
\noindent\emph{The strata of $Z_C$.}
Let $\mathcal N_v=\{(\epsilon_i)_i\in\mathfrak g_v:
\epsilon_i\text{ nilpotent for all }i\}$.
We stratify $Z_C$ by the inverse images of the $\GL_v$-orbits
under the following projections, writing $\epsilon=(\epsilon_i)_i$.
\[
\begin{aligned}
 \text{(I)}\quad &\pi\colon Z_C\longrightarrow\mathcal N_v,
 &&(x,a,\epsilon)\longmapsto\epsilon,\\
 \text{(II)}\quad &\pi\colon Z_C\longrightarrow\mathcal N_v\times V_k^\vee,
 &&(x,a,\epsilon,z)\longmapsto(\epsilon,a_{s_1}).
\end{aligned}
\]
Here $x=(x_e)_{e\in\Omega}$ and $a=(a_s)_s$. In (II) the equations
on the chosen block $D$ give
\[
 a_{s_j}=(-1)^{j-1}a_{s_1}\epsilon_k^{j-1}\quad(1\leq j\leq\ell),
 \qquad a_{s_1}\epsilon_k^\ell=0 .
\]
For each $\xi$ in the image of $\pi$,
the fibre $E_\xi=\pi^{-1}(\xi)$ is a vector space over $\C$
in the coordinates $(x,a)$ in (I) and $(x,(a_s)_{s\notin D},z)$ in (II).

In (I) there are finitely many $\GL_v$-orbits in the image of $\pi$,
indexed by the Jordan types of the $\epsilon_i$.
In (II) there are again finitely many, since on each Jordan block
$A_m=\C[t]/(t^m)$ of $\epsilon_k$ the units $A_m^\times$ act
independently with $m+1$ orbits on the component of $a_{s_1}$
in $A_m^\vee$.

For each orbit $\mathcal O_\xi=\GL_v\cdot\xi$ let
$H_\xi=\operatorname{Stab}_{\GL_v}(\xi)$. Under the change of variables
\[
 G\xrightarrow{\ \sim\ }\GL_v\times\GL_1,\qquad
 ((g_i)_i,t)\longmapsto ((t^{-1}g_i)_i,t),
\]
the second factor acts trivially. Indeed $a_s\mapsto t a_sg_i^{-1}$
and $b_s\mapsto g_i b_s t^{-1}$, and the common scalar cancels on
all other arrows. The strata and their quotients are therefore
\[
 \pi^{-1}(\mathcal O_\xi)\cong\GL_v\times^{H_\xi}E_\xi,\qquad
 [\pi^{-1}(\mathcal O_\xi)/G]\cong[E_\xi/(H_\xi\times\GL_1)].
\]
Here $H_\xi$ is connected.
The quotient stratum is a vector bundle over $B(H_\xi\times\GL_1)$.
The latter has even rational cohomology, so the stratum has even
compact cohomology by duality. Order the orbits so that successive
unions are closed. For each successive pair $Y'\subset Y$ of the
resulting closed substacks of $[Z_C/G]$, the exact sequence
\[
 H_c^m(Y\smallsetminus Y')\longrightarrow H_c^m(Y)
 \longrightarrow H_c^m(Y')
\]
gives $H_c^m(Y)=0$ for odd $m$ by induction, starting with
$Y'=\emptyset$. Taking $Y=[Z_C/G]$ and using
\eqref{app:hwg:dimred}, we obtain
\begin{equation}\label{app:hwg:even-stack}
 H_c^{2j+1}([Z_C/G],\Q)=0,\qquad
 \mathcal H^{2j+1}(\mathfrak X)=0\quad(j\in\Z).
\end{equation}
\smallskip
\noindent\emph{Step 3. Passage to the stable open.}
Pushforwards are derived, and on quotient stacks we use the equivariant
derived category. Let
\[
 p\colon\mathfrak X\longrightarrow\mathcal M
\]
be the morphism to the affine quotient of $\Rep(\widehat Q_\infty,(v,1))$ by $G$.
The potential is invariant, so $\mathsf W=\overline{\mathsf W}\circ p$ for a
function $\overline{\mathsf W}$ on $\mathcal M$. We first show that the
pushforward of $\Q$ from the stable open to $\mathcal M$ is a direct summand of
$p_*\Q_{\mathfrak X}$. This is the argument of
\cite[Propositions~1.9, 13.4 and Theorem~7.14]{AB83}, carried out over $\mathcal M$.
We then apply the vanishing cycles of $\overline{\mathsf W}$.

\smallskip
\noindent\emph{The strata.}
For $x\in\mathfrak X$ let $y\subseteq x$ be the largest subrepresentation
vanishing at $\infty$, namely the sum of all such subrepresentations.
Write $U=\bigoplus_{i\in I}U_i\subseteq V=\bigoplus_{i\in I}V_i$
for the underlying graded vector spaces of $y\subseteq x$ on $I$.
At $\infty$ we have $U_\infty=0$ and $V_\infty=\C$.
For $u\in\N^I$ with $u\leq v$, define
\[
 \mathfrak X_u=\{x\in\mathfrak X:\dim y=(u,0)\},\qquad
 \mathfrak X^{\rm st}=\mathfrak X_0 .
\]
Thus $x\in\mathfrak X^{\rm st}$ if and only if $y=0$. Equivalently,
for every graded subspace $U'\subseteq V$ we have
\[
 U'\subseteq\ker j,\qquad x_e U'_i\subseteq U'_j,\quad
 x_{e^*} U'_j\subseteq U'_i,\quad\epsilon_i U'_i\subseteq U'_i
 \quad\Longrightarrow\quad U'=0 ,
\]
where the inclusions hold for all vertices and arrows $e:i\to j$.
Let $\mathfrak X^{\rm st}_{v-u}$ be the stable open in dimension
$(v-u,1)$ and let $\mathfrak Y_u=[\Rep(\widehat Q_\infty,(u,0))/\GL_u]$.
By maximality of $y$, the quotient $x/y$ is stable. We have a morphism
\begin{equation}\label{app:hwg:qu}
 q_u\colon\mathfrak X_u\longrightarrow
 \mathfrak Y_u\times\mathfrak X^{\rm st}_{v-u},\qquad
 x\longmapsto (y,x/y).
\end{equation}
Write $|u|=\sum_iu_i$. For the slope $|u|/(|u|+q)$ of a dimension vector $(u,q)\neq0$, the
Harder--Narasimhan filtration of $x$ is $0\subseteq y\subseteq x$
with repetitions omitted, since every nonzero subrepresentation of $y$
has slope one and $x/y$ is stable of slope less than one.
Thus the $\mathfrak X_u$ are the Harder--Narasimhan strata, and
$\mathfrak X^{\rm st}$ is the semistable locus.

Let $\mathfrak F_u$ be the stack of pairs $y'\subseteq x$, where
$x\in\mathfrak X$ and $y'$ is a subrepresentation of dimension $(u,0)$.
The morphism
$\mathfrak F_u\to\mathfrak X$ is proper, since $\mathfrak F_u$ is closed in a bundle
of products of Grassmannians over $\mathfrak X$. For $n\geq0$, set
\[
 \mathfrak O_n=\bigsqcup_{|u|\leq n}\mathfrak X_u,\qquad
 \mathfrak O_0=\mathfrak X^{\rm st},\qquad
 \mathfrak O_{|v|}=\mathfrak X .
\]
The complement of $\mathfrak O_n$ is the union of the images of
$\mathfrak F_{u'}$ with $|u'|>n$. Hence $\mathfrak O_n$ is open.
Let $|u|=n$. Over $\mathfrak O_n$ a pair $y'\subseteq x$ in
$\mathfrak F_u$ satisfies $y'\subseteq y$. Since $\dim_{\C}U\leq n$,
we have $y'=y$. The tangent space to the fibre is $\operatorname{Hom}(y,x/y)$,
where $\operatorname{Hom}$ and $\operatorname{Ext}^1$ are taken in the
category of representations of $\widehat Q_\infty$. It is zero, since
the image of a morphism $y\to x/y$ vanishes at $\infty$ and $x/y$ is stable.
Therefore
$\mathfrak F_u|_{\mathfrak O_n}\to\mathfrak O_n$ is a proper monomorphism, i.e.\ a
closed immersion, with image $\mathfrak X_u$. In particular, the $\mathfrak X_u$
with $|u|=n$ are disjoint and closed in $\mathfrak O_n$, with complement
$\mathfrak O_{n-1}$.

Fix a graded subspace $U\subseteq V$ of dimension vector $u$ and let
$P_u\subseteq G$ be its stabilizer. Let $R_u$ be the space of representations
$x$ preserving $U$ with stable quotient $x/y$, where $y$ is the
subrepresentation on $U$. Then $\mathfrak X_u\cong[R_u/P_u]$ is smooth.
Passing to the diagonal blocks makes $R_u$ an affine space bundle over the
corresponding product, and the kernel of $P_u\to\GL_u\times\GL_{v-u}\times\GL_1$
is unipotent. Consequently,
\begin{equation}\label{app:hwg:qu-coh}
 \Q\xrightarrow{\ \sim\ }q_{u*}\Q .
\end{equation}

\smallskip
\noindent\emph{The normal bundle.}
The tangent complex of $\mathfrak X$ at $x$ is given by
$\operatorname{Hom}(x,x)$ and $\operatorname{Ext}^1(x,x)$, and that of
$\mathfrak X_u$ by the part preserving $U$. The quotient is the complex
\[
 \bigoplus_{i\in I}\operatorname{Hom}_{\C}(U_i,V_i/U_i)\longrightarrow
 \bigoplus_{h\colon i\to j}\operatorname{Hom}_{\C}(U_i,V_j/U_j),
\]
where $h$ runs over the arrows of $\widehat Q_\infty$. Its cohomology is
$\operatorname{Hom}(y,x/y)=0$ and $\operatorname{Ext}^1(y,x/y)$.
Hence the normal bundle $\mathsf N_u$ of $\mathfrak X_u$ in $\mathfrak O_n$
has fibre $\operatorname{Ext}^1(y,x/y)$ at $x$. The loops $\epsilon_i$ cancel the first term,
the arrows $a_s$ contribute $u_i$ each, and the arrows $b_s,z_s$ do not contribute.
Its rank is therefore
\begin{equation}\label{app:hwg:codim}
 d_u=\sum_{i\in I}w_iu_i
 +\sum_{e:i\to j}\bigl(u_i(v_j-u_j)+u_j(v_i-u_i)\bigr).
\end{equation}

\smallskip
\noindent\emph{The Euler class.}
Let $u\neq0$ and choose $i\in I$ with $u_i\neq0$. We also denote by $U_i$
the tautological bundle at $i$ on $\mathfrak Y_u$.
The scalars $\C^\times\subseteq\GL_u$ act trivially on
$\Rep(\widehat Q_\infty,(u,0))$. Set
\[
 \mathfrak Y'_u=[\Rep(\widehat Q_\infty,(u,0))/(\GL_u/\C^\times)],\qquad
 \tau=\tfrac1{u_i}c_1(\det U_i)\in H^2(\mathfrak Y_u;\Q).
\]
The morphism $\rho\colon\mathfrak Y_u\to\mathfrak Y'_u$ has fibre $B\C^\times$, and
$\tau$ restricts to the generator of $H^*(B\C^\times;\Q)$ given by the standard
character. Therefore the powers of $\tau$ give
\begin{equation}\label{app:hwg:gerbe}
 \bigoplus_{\nu\geq0}\Q_{\mathfrak Y'_u}[-2\nu]
 \xrightarrow{\ \sim\ }\rho_*\Q_{\mathfrak Y_u}.
\end{equation}
In particular,
$H^*(\mathfrak X_u;\Q)=H^*(\mathfrak Y'_u\times\mathfrak X^{\rm st}_{v-u};\Q)[\tau]$
by \eqref{app:hwg:qu-coh}.

The class of $\mathsf N_u$ in $K$-theory is pulled back along $q_u$. Its terms
are $\pm U_i^\vee\otimes(V_j/U_j)$, on which the above scalars have weight $-1$. On a
fibre $B\C^\times$ the class is thus $d_u$ times this character. Hence the Euler class
$\mathrm{eu}_u=c_{d_u}(\mathsf N_u)$ is
\begin{equation}\label{app:hwg:euler}
 \mathrm{eu}_u=(-1)^{d_u}\tau^{d_u}+\sum_{\nu<d_u}\alpha_\nu\tau^\nu,\qquad
 \alpha_\nu\in H^{2(d_u-\nu)}
 \bigl(\mathfrak Y'_u\times\mathfrak X^{\rm st}_{v-u};\Q\bigr).
\end{equation}
In other words, $\mathrm{eu}_u$ is monic in $\tau$ up to sign.

\smallskip
\noindent\emph{The splitting.}
For $u\ne0$, write
\[
 B_u=\mathfrak Y'_u\times\mathfrak X^{\rm st}_{v-u},\qquad
 r_u=(\rho\times\mathrm{id})q_u\colon\mathfrak X_u\longrightarrow B_u,
 \qquad K_u=r_{u*}\Q_{\mathfrak X_u}.
\]
We first split multiplication by $\mathrm{eu}_u$ over $B_u$. Consider
\begin{equation}\label{app:hwg:mult}
 K_u[-2d_u]\oplus\bigoplus_{0\leq\nu<d_u}\Q_{B_u}[-2\nu]
 \longrightarrow K_u
\end{equation}
given by multiplication by $\mathrm{eu}_u$ on the first summand and by
the classes $\tau^\nu$ on the others. By \eqref{app:hwg:qu-coh} and
\eqref{app:hwg:gerbe}, the cohomology of each stalk of $K_u$ is
$\Q[\tau]$. The coefficients $\alpha_\nu$ in \eqref{app:hwg:euler} have
positive degree on $B_u$, so on each stalk \eqref{app:hwg:mult} gives
the decomposition
\[
 \Q[\tau]=(-\tau)^{d_u}\Q[\tau]\oplus
 \bigoplus_{0\leq\nu<d_u}\Q\tau^\nu .
\]
Thus \eqref{app:hwg:mult} is an isomorphism in $D^+(B_u)$.
Its inverse followed by projection to the first summand gives the
desired left inverse.

Write $p_u$ and $p_n$ for the restrictions of $p$ to $\mathfrak X_u$
and $\mathfrak O_n$, respectively. Since $x$ and $y\oplus(x/y)$
have the same invariants, $p_u$ factors through $r_u$ by direct sum
on the affine quotients. Pushing the left inverse forward along
$B_u\to\mathcal M$ therefore splits multiplication by $\mathrm{eu}_u$
on $p_{u*}\Q_{\mathfrak X_u}$.

For $n\geq1$ the localization triangle for the disjoint closed strata
$\mathfrak X_u\subseteq\mathfrak O_n$ with $|u|=n$ gives, after
pushforward to $\mathcal M$,
\[
 \bigoplus_{|u|=n}p_{u*}\Q_{\mathfrak X_u}[-2d_u]\longrightarrow
 p_{n*}\Q_{\mathfrak O_n}\longrightarrow
 p_{n-1,*}\Q_{\mathfrak O_{n-1}}\xrightarrow{\,+1\,} .
\]
The first map is the sum of the Gysin maps. By the self-intersection
formula, its composite with restriction to the strata is the direct
sum of the multiplications by $\mathrm{eu}_u$. Hence the first map has
a left inverse and the triangle splits. Iterating gives
\begin{equation}\label{app:hwg:split}
 p_*\Q_{\mathfrak X}\cong
 p^{\rm st}_*\Q_{\mathfrak X^{\rm st}}\ \oplus
 \bigoplus_{0\neq u\leq v}p_{u*}\Q_{\mathfrak X_u}[-2d_u],
\end{equation}
where $p^{\rm st}$ is the restriction of $p$ to $\mathfrak X^{\rm st}$.
In particular, the restriction
$r\colon p_*\Q_{\mathfrak X}\to p^{\rm st}_*\Q_{\mathfrak X^{\rm st}}$
has a section $s$.

\smallskip
\noindent\emph{Vanishing cycles.}
Write $\Phi=\varphi_{\overline{\mathsf W}}$ on $D^+(\mathcal M)$.
For $f\colon\mathfrak U\to\mathcal M$ equal to $p$ or $p^{\rm st}$,
there is a natural comparison morphism
\[
 \alpha_f\colon\Phi f_*\Q_{\mathfrak U}\longrightarrow
 f_*\varphi_{\mathsf W}\Q_{\mathfrak U}.
\]
Indeed, write $R\Gamma_A$ for the derived functor of local sections
with support in $A=\overline{\mathsf W}^{-1}(\R_{\leq0})$. The localization
triangle gives $R\Gamma_A f_*\cong f_*R\Gamma_{f^{-1}(A)}$.
The base change morphism for the inclusion of the zero fibre then
gives $\alpha_f$.

The map $\alpha_{p^{\rm st}}$ is an isomorphism. Indeed, splitting off
the common scalar gives $\mathfrak X^{\rm st}\cong X^{\rm st}\times B\GL_1$,
where the GIT quotient $X^{\rm st}$ is projective over $\mathcal M$.
Proper base change applies to $X^{\rm st}\to\mathcal M$. The factor
$B\GL_1$ contributes shifts $[-2\nu]$ for $\nu\geq0$, which we may
treat degree by degree since $\Phi$ preserves lower bounds.

Let $r_\varphi$ denote restriction from $p_*\varphi_{\mathsf W}\Q_{\mathfrak X}$
to $p^{\rm st}_*\varphi_{\mathsf W}\Q_{\mathfrak X^{\rm st}}$.
By naturality, $r_\varphi\alpha_p=\alpha_{p^{\rm st}}\Phi(r)$.
Thus $r_\varphi$ has a section given by
\begin{equation}\label{app:hwg:commute}
 s_\varphi=\alpha_p\,\Phi(s)\,\alpha_{p^{\rm st}}^{-1},
 \qquad
 r_\varphi s_\varphi
 =\alpha_{p^{\rm st}}\,\Phi(rs)\,\alpha_{p^{\rm st}}^{-1}
 =\mathrm{id}.
\end{equation}

\smallskip
\noindent\emph{Conclusion.}
The coefficients of the characteristic polynomials of the $\epsilon_i$ are functions
on $\mathcal M$. Let $\iota\colon\mathcal M^{\rm nil}\to\mathcal M$ be the closed
subscheme where all but the leading coefficients vanish, so that
$\mathfrak X^{\rm nil}=p^{-1}(\mathcal M^{\rm nil})$ as in \eqref{app:hwg:serre}. Let
$\delta=\dim\mathfrak X$. The same argument gives
\eqref{app:hwg:commute} for $-\mathsf W$. For an open
$\mathfrak U\subseteq\mathfrak X$, Verdier duality and base change give,
on the underlying rational vector spaces,
\[
 \mathcal H^m(\mathfrak U)^\vee\cong
 H^{2\delta-m}\bigl(\mathcal M^{\rm nil},
 \iota^!(p|_{\mathfrak U})_*\varphi_{-\mathsf W}\Q_{\mathfrak U}\bigr).
\]
We take $\mathfrak U=\mathfrak X$ and $\mathfrak U=\mathfrak X^{\rm st}$. The shift
is the same for both. Thus $\mathcal H^m(\mathfrak X^{\rm st})^\vee$ is a direct
summand of $\mathcal H^m(\mathfrak X)^\vee$ for every $m$. By
\eqref{app:hwg:even-stack} we obtain
\begin{equation}\label{app:hwg:even-st}
 \mathcal H^{2j+1}(\mathfrak X^{\rm st})=0\qquad (j\in\Z).
\end{equation}

\smallskip
\noindent\emph{Step 4. Recovery of \eqref{app:hwg:compact}.}
On $\Crit(\mathsf W)$, \eqref{app:hwg:cut} holds and $\partial_{x_e}\mathsf W=0$ gives
\[
 \epsilon_i x_{e^*}-x_{e^*}\epsilon_j=
 \begin{cases}b_{\sigma_e}a_{s_1}&\text{in (II) for }e:i\to j=k,\\
 0&\text{otherwise}.\end{cases}
\]
For the largest $\bar Q$-subrepresentation $U\subseteq\ker j$,
these equations make $U+\epsilon U$ a subrepresentation in $\ker j$.
Thus $\epsilon U\subseteq U$, so stability on $\Crit(\mathsf W)$
is equivalent to costability for $\bar Q$.

Let $T_i=\operatorname{im}\epsilon_i^d\subseteq V_i$ for
$d\geq\max_i v_i$. Then $\epsilon_iT_i=T_i$ and $x_eT_i\subseteq T_j$.
Reading the row equations in \eqref{app:hwg:cut} backwards along
each block gives $T=\bigoplus_i T_i\subseteq\ker j$. In (II) start
with $D$, so $a_{s_1}T_k=a_{s_1}x_eT_i=0$ for $e:i\to k$.
The reverse-arrow equation now gives
$x_{e^*}T_j=\epsilon_i^d x_{e^*}T_j\subseteq T_i$.
Hence $T=0$ by stability.

Thus the stable critical locus lies in $\mathfrak X^{\rm nil}$,
so in \eqref{app:hwg:restricted} we may use the costable open
with unrestricted $\epsilon$. Set $b_0=\dim\GL_v$. Splitting off
the trivial $\GL_1$ factor and reducing along $\epsilon$ as in
Lemma~\ref{lem:standard-module-dimred} gives
\begin{equation}\label{app:hwg:reduce-back}
 \mathcal H^m(\mathfrak X^{\rm st})\cong
 \bigoplus_{p+j=m} H_c^p(B\GL_1,\Q)\otimes
 H_c^{j-2b_0}(N,\varphi_P\Q_N)(-b_0).
\end{equation}
Indeed, freeness of the $\GL_v$-action makes $\mu$ transverse to zero.
In local coordinates $(y,\mu)$ write
$P(y,\mu)-P(y,0)=\langle R,\mu\rangle$ with $R$ valued in
$\mathfrak g_v$. Translating $\epsilon$ by $R$ reduces
\eqref{app:hwg:reduce-back} by Thom--Sebastiani to linear
dimensional reduction for $\langle\epsilon,\mu\rangle$.

Since $H_c^*(B\GL_1,\Q)$ is nonzero and concentrated in even
degrees, \eqref{app:hwg:even-st} and \eqref{app:hwg:reduce-back}
imply \eqref{app:hwg:compact}. Step~1 now proves the lemma.
\end{proof}

\begin{rmk}\label{app:hwg:DM}
For Step~3, taking total
perverse cohomology in \eqref{app:hwg:split} gives the decomposition of
Davison--Meinhardt \cite[Theorem~4.12, (66)]{DM20} for zero potential,
after passing to rational sheaves and adjusting the shifts.
For $\mathsf W$, scaling the cut arrows gives weight one, and the
representations with nilpotent $\epsilon_i$ form a Serre subcategory.
Thus their wall-crossing formula \cite[Corollary~4.13]{DM20} also gives
$\mathcal H^*(\mathfrak X^{\rm st})^\vee$ as the summand of
$\mathcal H^*(\mathfrak X)^\vee$ corresponding to the one-step
Harder--Narasimhan filtration.
Here the Euler class splits restriction in $D^+(\mathcal M)$ before
we apply vanishing cycles. By \eqref{app:hwg:commute} we need the
comparison morphism to be an isomorphism only on the stable locus
(cf.\ \cite[Proposition~4.3]{DM20}).
\end{rmk}

\subsection{Second part. Induction on the size of the Jordan blocks}\label{app:hwg:jordan}
We now prove \eqref{app:hwg:fibre-vanishing}.
Fix a block $(1,\ldots,\ell)$ of $\gamma_k$
with $\ell\geq2$. On $M$, define $g=a_2b_1$ and
$h=f_\gamma-g=\sum_{s\to t}'a_tb_s$, where the sum runs over
all pairs $s\to t$ at all vertices except $1\to2$. Set
\[
 B_g=g^{-1}(1),\qquad B_h=h^{-1}(1),\qquad Z=B_g\cap B_h .
\]

\begin{lemma}\label{app:hwg:fibre}
We have $H^{\rm odd}(B_g)=H^{\rm odd}(B_g,Z)=0$.
\end{lemma}

We first deduce \eqref{app:hwg:fibre-vanishing} from the lemma, and then prove the lemma.

\begin{proof}[Proof of \eqref{app:hwg:fibre-vanishing}]
\emph{Induction on the size of the Jordan blocks.}
We argue by induction on the sizes of the Jordan blocks of $\gamma$, more precisely on
\[
 \sum_D(|D|-1)=\sum_{r\in I}\rank\gamma_r=\rank\gamma ,
\]
where $|D|$ is the size of $D$ and the sum runs over all blocks at all vertices.

If all blocks have size one, then $f_\gamma=0$ and
$M^{(1)}=f_\gamma^{-1}(1)=\emptyset$.

Suppose that there is a block of size at least two, and assume that
$H^{\rm odd}(f_{\gamma'}^{-1}(1))=0$ for every nilpotent
$\gamma'\in\mathfrak{gl}_w$ of smaller rank.
Choose a block $(1,\ldots,\ell)$ of $\gamma_k$ with $\ell\geq2$
as in Lemma~\ref{app:hwg:fibre}. We split it into blocks of sizes $1$ and $\ell-1$.
For this, replace
$\gamma_k e_2=e_1$ by $\gamma^-_k e_2=0$ and keep the images of
all other basis vectors unchanged. Since $e_1e_2^\vee$ sends $e_2$
to $e_1$ and all other basis vectors of $W_k$ to zero, we obtain
\[
 \gamma^-_k=\gamma_k-e_1 e_2^\vee,\qquad
 \gamma^-_i=\gamma_i\ (i\ne k),\qquad
 (1,\ldots,\ell)\ \longmapsto\ (1),\ (2,\ldots,\ell).
\]
Then $\rank\gamma^-=\rank\gamma-1$ and
$h=f_\gamma-g=f_{\gamma^-}$. Hence
\[
 H^{\rm odd}(B_h)=H^{\rm odd}(f_{\gamma^-}^{-1}(1))=0
\]
by induction, while Lemma~\ref{app:hwg:fibre} gives
$H^{\rm odd}(B_g)=H^{\rm odd}(B_g,Z)=0$. We now show that these
three vanishings imply
\[
 H^{\rm odd}(M^{(1)})=H^{\rm odd}\bigl((g+h)^{-1}(1)\bigr)=0 .
\]

\smallskip
\noindent\emph{The framing action.}
Let the two-dimensional torus $\mathbb T=(\C^\times)^2$ act on $M$.
For $(c,d)\in\mathbb T$ denote the corresponding automorphism by
$T(c,d)\colon M\to M$. It fixes the doubled arrows and acts on
the framing maps by
\[
 (a_s,b_s)\longmapsto(\chi_s a_s,\chi_s^{-1}b_s),\qquad
 \chi_s=
 \begin{cases}
  1 & s=1\text{ in the chosen block},\\
  c\,d^{s-2} & 2\leq s\leq\ell\text{ in that block},\\
  d^{j-1} & s\text{ is the }j\text{th index of any other block}.
 \end{cases}
\]
This is a change of basis in the framing spaces. Each term $a_tb_s$
has character $\chi_t/\chi_s$, which is $c$ for $1\to2$ and $d$
for every other pair $s\to t$. Thus the regular functions
$g,h\in\Gamma(M,\mathcal O_M)$ satisfy
\[
 (g,h)(T(c,d)x)=(c\,g(x),d\,h(x))\qquad(x\in M).
\]

\smallskip
\noindent\emph{An open cover of the fibre.}
Recall that we have functions $g=a_2b_1$ and $h=f_{\gamma^-}=f_\gamma-g$ on $M$.
In the classical topology write $M^{(1)}=U\cup V$, where
\[
 U=\{x\in M^{(1)}:\operatorname{Re}g(x)<1\},\qquad
 V=\{x\in M^{(1)}:\operatorname{Re}h(x)<1\}.
\]
These sets cover $M^{(1)}$ since $g+h=1$ there.
With the notation of Lemma~\ref{app:hwg:fibre}, we have homeomorphisms
\begin{align*}
 &U\cong B_h,\\
 &V\cong B_g,\\
 &U\cap V \cong Z\times\{t\in\C:0<\operatorname{Re}t<1\}.
\end{align*}
For $t\in\C$ define $\rho(t)=1/(1+\max(0,\operatorname{Re}t))$
and $\psi(t)=\rho(t)t$.
The first two homeomorphisms, written in the reverse direction, are
\begin{equation}\label{app:hwg:opens}
 \begin{aligned}
  B_h&\xrightarrow{\ \sim\ } U,&
  x&\longmapsto T\bigl(\rho(g(x)),1-\psi(g(x))\bigr)x,\\
  B_g&\xrightarrow{\ \sim\ } V,&
  x&\longmapsto T\bigl(1-\psi(h(x)),\rho(h(x))\bigr)x .
 \end{aligned}
\end{equation}
For $x\in U\cap V$ both $g(x)$ and $h(x)=1-g(x)$ belong to
$\{t\in\C:0<\operatorname{Re}t<1\}\subset\C^\times$.
The third homeomorphism sends $x$ to
$\bigl(T(g(x)^{-1},h(x)^{-1})x,g(x)\bigr)$.
Both maps in \eqref{app:hwg:opens} restrict on $Z$ to
$z\mapsto T(1/2,1/2)z$, the section at $t=1/2$. Since the strip
is contractible, the restriction maps $H^*(U)\to H^*(U\cap V)$
and $H^*(V)\to H^*(U\cap V)$ identify with
$H^*(B_h)\to H^*(Z)$ and $H^*(B_g)\to H^*(Z)$, respectively.

The first two homeomorphisms give
\[
 H^{\rm odd}(U)\cong H^{\rm odd}(B_h)=0,\qquad
 H^{\rm odd}(V)\cong H^{\rm odd}(B_g)=0 .
\]
Here $H^{\rm odd}(B_h)=0$ by induction since $h=f_{\gamma^-}$ and
$\rank\gamma^-<\rank\gamma$, while $H^{\rm odd}(B_g)=0$ by
Lemma~\ref{app:hwg:fibre}.

\smallskip
\noindent\emph{Mayer--Vietoris.}
Under these identifications the Mayer--Vietoris sequence becomes
\[
 H^{2j}(B_h)\oplus H^{2j}(B_g)
 \xrightarrow{\ \delta\ } H^{2j}(Z)
 \longrightarrow H^{2j+1}(M^{(1)})\longrightarrow 0 ,
 \qquad \delta(\alpha,\beta)=\alpha|_Z-\beta|_Z .
\]
By Lemma~\ref{app:hwg:fibre}, the exact sequence of the pair
$(B_g,Z)$ gives
\[
 H^{2j}(B_g)\longrightarrow H^{2j}(Z)
 \longrightarrow H^{2j+1}(B_g,Z)=0 .
\]
Thus any $\eta\in H^{2j}(Z)$ lifts to a class $\beta\in H^{2j}(B_g)$,
and $\delta(0,-\beta)=\eta$. Surjectivity of $\delta$ gives
$H^{2j+1}(M^{(1)})=0$ for all $j$. This
completes the induction and proves \eqref{app:hwg:fibre-vanishing}.
\end{proof}

\begin{proof}[Proof of Lemma~\ref{app:hwg:fibre}]
If $v_k=0$, then $B_g=Z=\emptyset$ and both assertions follow.
Assume $v_k>0$ and orient all edges at $k$ towards $k$.

\smallskip
\noindent\emph{Step 1. We prove $H^{\rm odd}(B_g)=0$.}
Set
\[
 v'=v-e_k,\qquad w'=w-2e_k+\sum_{e:i\to k}e_i,\qquad M'=M(v',w'),
\]
where $e_i$ denotes the $i$th coordinate vector of $\Z^I$.
We claim that there is an isomorphism of algebraic varieties
\begin{equation}\label{app:hwg:product}
 B_g\cong M'\times\bbA^{2w_k-3}.
\end{equation}
The claim implies the vanishing $H^{\rm odd}(B_g)=0$.
Since $M'$ is a smooth Nakajima quiver variety, its tautological
Chern classes generate $H^*(M')$ by \cite[Theorem~1.2]{MN18}. Thus
\[
 H^{\rm odd}(B_g)\cong H^{\rm odd}(M')=0 .
\]

We now prove the claim \eqref{app:hwg:product}. Choose a nonzero
vector $d\in V_k$ and a complement $V'_k$ to $\C d$. Write
$\lambda\colon V_k\to\C$ and $p\colon V_k\to V'_k$ for the projections
given by $\lambda(cd+y)=c$ and $p(cd+y)=y$ for $y\in V'_k$. Define
\begin{equation}\label{app:hwg:slice}
 \begin{aligned}
 X&=\{(x,i,j)\in\mu^{-1}(0):(x,i,j)\text{ is costable},\ a_2b_1=1\},\\
 X_0&=\{(x,i,j)\in X:(a_2,b_1)=(\lambda,d)\}.
 \end{aligned}
\end{equation}
Then
\begin{equation}\label{app:hwg:quotient}
 B_g\cong X/\GL_v\cong X_0/\GL_{v'} .
\end{equation}
Indeed, $V_k=\C b_1\oplus\ker a_2$. Taking $b_1$ followed by a
local frame of $\ker a_2$ puts the pair $(a_2,b_1)$ in the form
$(\lambda,d)$, whose stabilizer in $\GL(V_k)$ is $\GL(V'_k)$.

Set $S=S_k\smallsetminus\{1,2\}$ and denote by $\sigma_e$ the
new framing index at $i$ for each $e:i\to k$. On $X_0$ the block
decompositions relative to $V_k=\C d\oplus V'_k$ are
\begin{equation}\label{app:hwg:coordinates}
\begin{gathered}
 b_1=\binom{1}{0},\quad a_2=(1,0),\quad
 b_2=\binom{u}{B_2},\quad a_1=(z_1,A_1),\\
 b_s=\binom{r_s}{B_s},\quad a_s=(z_s,A_s)\quad(s\in S),\\
 x_e=\binom{a_{\sigma_e}}{x'_e},\quad
 x_{e^*}=(-b_{\sigma_e},x'_{e^*})\quad(e:i\to k).
\end{gathered}
\end{equation}
Here $u,z_1,r_s,z_s$ are scalars, $B_2,B_s\in V'_k$ and
$A_1,A_s\in(V'_k)^\vee$. 
Let $(x',i',j')$ have the arrows $x'_e,x'_{e^*}$ in
\eqref{app:hwg:coordinates}, the framing rows and columns
$(A_s,B_s)_{s\in S}$ at $k$, and the additional pairs
$(a_{\sigma_e},b_{\sigma_e})$ at $i$ for $e:i\to k$.
Leave all other data unchanged. Using \eqref{app:hwg:quotient},
define
\[
 \begin{aligned}
 B_g&\longrightarrow M'\times\bbA^{2w_k-3},\\
 [x,i,j]&\longmapsto
 \bigl([x',i',j'],u,(z_s,r_s)_{s\in S}\bigr).
 \end{aligned}
\]

To see that the map is well defined, first consider the moment
equations. At $i$ the term
$-x_{e^*}x_e=-x'_{e^*}x'_e+b_{\sigma_e}a_{\sigma_e}$ supplies the
new framing. At $k$ the lower right block of $\mu_k=0$ is the
moment equation for $M'$, and the other three blocks give
\begin{equation}\label{app:hwg:blocks}
\begin{aligned}
 B_2&=\sum_e x'_eb_{\sigma_e}-\sum_{s\in S}B_sz_s,\qquad
 A_1=-\sum_e a_{\sigma_e}x'_{e^*}-\sum_{s\in S}r_sA_s,\\
 z_1&=\sum_e a_{\sigma_e}b_{\sigma_e}-u-\sum_{s\in S}r_sz_s .
\end{aligned}
\end{equation}
Next we check that
\begin{equation}\label{app:hwg:costability}
 (x,i,j)\text{ is costable}\quad\Longleftrightarrow\quad
 (x',i',j')\text{ is costable}.
\end{equation}
If a $\bar Q$-subrepresentation $U$ lies in $\ker j$, then
$U_k\subseteq V'_k$ and $a_{\sigma_e}U_i=0$ for $e:i\to k$
by \eqref{app:hwg:coordinates}. Thus $U$ is a subrepresentation
in $\ker j'$. Conversely, any such subrepresentation satisfies
$A_1U_k=0$ by \eqref{app:hwg:blocks}, since
$x'_{e^*}U_k\subseteq U_i$ and $A_sU_k=0$ for $s\in S$.
It therefore defines a subrepresentation in $\ker j$.
This proves \eqref{app:hwg:costability}.

Finally, the assignment $(x,i,j)\mapsto(x',i',j')$ on $X_0$ is
$\GL_{v'}$-equivariant, and the $1+2|S|=2w_k-3$ scalars
$u,(z_s,r_s)_{s\in S}$ are invariant.
The map is therefore well defined on $X_0/\GL_{v'}$.
Equation~\eqref{app:hwg:blocks} determines $B_2,A_1,z_1$
polynomially, proving the Claim \eqref{app:hwg:product}.

\smallskip
\noindent\emph{Step 2. We prove $H^{\rm odd}(B_g,Z)=0$.}
Delete $1,2$ from the chosen block and give each new framing index
$\sigma_e$ a block of size one. Let $f'$ be the resulting framing
function on $M'$. Let $\calE$ be the set of pairs $s\to t$ with
$s,t\in S$, and $\calR$ the set of first indices of the blocks at
$k$ other than the chosen block.

For $\ell=2$ take $(N,P)=(M',f')$ as in \textup{(I)}.
For $\ell\geq3$ take \textup{(II)} with $D=(3,\ldots,\ell)$, so
\[
 N=M'\times\bbA^{|\calR|},\qquad
 P=f'+\sum_{e:i\to k}A_3x'_eb_{\sigma_e}
       -\sum_{s\in\calR}z_sA_3B_s .
\]

We claim that in the coordinates of \eqref{app:hwg:product},
translated over $M'$ when $\ell\geq3$,
\begin{equation}\label{app:hwg:h-form}
 h|_{B_g}=
 \begin{cases}
 P+\displaystyle\sum_{(s\to t)\in\calE}z_t r_s
    &\ell=2,\\[6pt]
 P+z_3\widetilde u+\displaystyle\sum_{(s\to t)\in\calE}z_t\widetilde r_s
    &\ell\geq3 .
 \end{cases}
\end{equation}
For $\ell\geq3$ the translations are
\[
 \widetilde u=u-A_3B_3,\qquad
 \widetilde r_s=r_s-A_3B_t\quad(s\to t\text{ in }\calE).
\]
They are defined over $M'$ since the regular functions $A_3B_t$ are $\GL_{v'}$-invariant.

By the claim, $B_g\cong N\times\bbA^{2b}\times\bbA^c$, where
$(x_j,y_j)_{j=1}^b$ are the disjoint pairs in \eqref{app:hwg:h-form}
and $\bbA^c$ accounts for the unused coordinates. Thus
\[
 h|_{B_g}=\pi_N^*P+\pi_{2b}^*q_b,\qquad
 q_b(x,y)=\sum_{j=1}^b x_jy_j ,
\]
where $\pi_N$ and $\pi_{2b}$ are the projections to $N$ and
$\bbA^{2b}$, respectively. Let $Y=N\times\bbA^{2b}$ and
$F=P\boxplus q_b$. Then $Z\cong F^{-1}(1)\times\bbA^c$ and
$\iota^{-1}(F^{-1}(1))=P^{-1}(1)$ for the zero section
$\iota\colon N\hookrightarrow Y$. We omit $\bbA^c$ by homotopy
invariance.

When $b=0$, we have $Y=N$ and $F=P$. In general, assigning
weight two to $x_j,y_j$ gives $F$ weight four. The comparison
with vanishing cycles in Step~1 of the proof of
Lemma~\ref{app:hwg:relative-lemma} therefore applies to $F$ and $P$.
For $q\colon\bbA^2\to\C$, $(x,y)\mapsto xy$, and
$\iota_0\colon\{0\}\hookrightarrow\bbA^2$, we have
\[
 \varphi_q\Q_{\bbA^2}\cong(\iota_0)_*\Q[-2],\qquad
 H^m\bigl((\varphi_q\Q_{\bbA^2})_0\bigr)
 \cong\widetilde H^{m-1}(\C^\times,\Q)
 \cong\begin{cases}\Q&m=2,\\0&m\ne2.\end{cases}
\]
Indeed, the origin is the only critical point and the Milnor
fibre there is homotopy equivalent to $\C^\times$.

Applying Thom--Sebastiani to the $b$ products gives
\[
 \varphi_F\Q_Y\cong\iota_*(\varphi_P\Q_N)[-2b].
\]
Taking cohomology and using the comparison for $F$ and $P$, we obtain
\[
 \begin{aligned}
 H^m(B_g,Z)&\cong H^m(Y,F^{-1}(1))
             \cong H^m(Y,\varphi_F\Q_Y)\\
            &\cong H^{m-2b}(N,\varphi_P\Q_N)
             \cong H^{m-2b}(N,P^{-1}(1)).
 \end{aligned}
\]
Since the shift is even, Lemma~\ref{app:hwg:relative-lemma} gives
$H^{\rm odd}(B_g,Z)=0$.

We now prove \eqref{app:hwg:h-form}. By \eqref{app:hwg:coordinates},
$a_tb_s=A_tB_s+z_t r_s$ for $s\to t$ in $\calE$.
The pairs at the other vertices are unchanged, proving the case $\ell=2$.

For $\ell\geq3$ the only remaining pair is $2\to3$. By
\eqref{app:hwg:blocks},
\[
 a_3b_2=z_3u+\sum_{e:i\to k} A_3x'_eb_{\sigma_e}
                  -\sum_{s\in S}z_sA_3B_s .
\]
Each $t\in S\smallsetminus(\{3\}\cup\calR)$ has a unique
predecessor $s$ in $S$. Thus $-z_t A_3B_t$ combines with $z_t r_s$
to give $z_t\widetilde r_s$, while $z_3u-z_3A_3B_3=z_3\widetilde u$.
The terms indexed by $\calR$ belong to $P$ by \eqref{app:hwg:residual}.
This proves \eqref{app:hwg:h-form} and the lemma.
\end{proof}

Together, \eqref{app:hwg:relative-vanishing} and
\eqref{app:hwg:fibre-vanishing} prove Theorem~\ref{thmintro:C}
by the argument in \S\ref{app:hwg:outline}.

\section{Failure of sheaf-level purity for \texorpdfstring{$f_\gamma$}{f-gamma}: an example}\label{app:purity-example}
In this appendix we give an explicit example, in type $A_1$, in which the vanishing cycle sheaf of the potential $f_\gamma=\langle\mu_w,\gamma\rangle$ of the standard modules (\S\ref{subsec:triple} and Example~\ref{ex:QuiverVar}) is not pure, whereas the corresponding standard module is pure. The main statement is Proposition~\ref{prop:purity-example}.

\subsection{Main statement}\label{subsec:purity-main}

Let $f\colon X\to\C$ be a regular function on a smooth variety, $Z=f^{-1}(0)$, and let $\varphi_f$ and $\psi_f$ be the vanishing and nearby cycle functors of \S\ref{subsec:van}. With the normalization used there, $\varphi_f$ and $\psi_f[-1]$ take perverse sheaves on $X$ to perverse sheaves on $X$ supported on $Z$. Let
\[
\widetilde{X}^*\seq\{(x,s)\in X\times \C\colon f(x)=e^s\},\qquad\rho\colon\widetilde{X}^*\to X\smallsetminus Z,\quad\rho(x,s)=x.
\]
Thus $\rho$ is the pull-back along $f\colon X\smallsetminus Z\to\C^*$ of the universal cover $\exp\colon\C\to\C^*$.
The deck transformation $(x,s)\mapsto(x,s+2\pi i)$ of $\widetilde{X}^*$ induces the monodromy automorphisms of $\psi_f$ and of $\varphi_f$, both denoted by $T_{\mathrm{mon}}$. 

Let $\calF$ be a perverse sheaf on a complex variety $Y$, and let $\sigma$ be an automorphism of $\calF$. For $c\in\Q$, the \emph{generalized eigenspace} of $\sigma$ for the eigenvalue $c$ is the subobject $\ker(\sigma-c)^n$ of $\calF$, for $n\gg0$. As every perverse sheaf has finite length, it is a direct summand of $\calF$, with complement $\operatorname{im}(\sigma-c)^n$ (Fitting's lemma), and both summands are stable under $\sigma$. The generalized eigenspace for the eigenvalue $1$ is called the \emph{unipotent part} $\calF_1$ of $\calF$. On $\calF_1$ the endomorphism $\sigma-1$ is nilpotent, so $\sigma=\exp(N)$ for a unique nilpotent endomorphism $N$ of $\calF_1$, namely $N=\log\sigma=\sum_{k\geq1}(-1)^{k+1}(\sigma-1)^k/k$. It is called the \emph{logarithm} of $\sigma$.
We apply this to the perverse sheaf $\varphi_f(\mathrm{IC}_X)$ on $X$, which is supported on $Z$, and to its monodromy $\sigma=T_{\mathrm{mon}}$. We write $\varphi_{f,1}(\mathrm{IC}_X)$ for the unipotent part of $\varphi_f(\mathrm{IC}_X)$, and $N$ for the logarithm of $T_{\mathrm{mon}}$ on it. We also write
\[
\varphi_f^{\mathrm{inv}}(\mathrm{IC}_X)\seq\ker\big(T_{\mathrm{mon}}-1\colon\varphi_f(\mathrm{IC}_X)\to\varphi_f(\mathrm{IC}_X)\big)
\]
for the part on which the monodromy is trivial. As $T_{\mathrm{mon}}-1$ is invertible on the complement of $\varphi_{f,1}(\mathrm{IC}_X)$, and $T_{\mathrm{mon}}-1=\exp(N)-1=N\,(1+N/2+N^2/6+\cdots)$ on $\varphi_{f,1}(\mathrm{IC}_X)$ with the second factor invertible, we have $\varphi_f^{\mathrm{inv}}(\mathrm{IC}_X)=\ker N\subseteq\varphi_{f,1}(\mathrm{IC}_X)$.

We use Saito's theory of mixed Hodge modules \cite{Sai88}. The perverse sheaf $\mathrm{IC}_X$ underlies a pure Hodge module $\mathrm{IC}^H_X$ of weight $\dim X$. The perverse sheaf $\varphi_{f,1}(\mathrm{IC}_X)$ underlies a mixed Hodge module $\varphi_{f,1}\mathrm{IC}^H_X$, and the logarithm $N$ of $T_{\mathrm{mon}}$ on $\varphi_{f,1}(\mathrm{IC}_X)$ underlies a morphism of mixed Hodge modules $\varphi_{f,1}\mathrm{IC}^H_X\to\varphi_{f,1}\mathrm{IC}^H_X(-1)$, where $(-1)$ denotes the Tate twist. In particular, $\varphi_f^{\mathrm{inv}}(\mathrm{IC}_X)=\ker N$ underlies a mixed Hodge module. These are the mixed Hodge module structures used below.
A mixed Hodge module $M$ is \emph{pure of weight $k$} if $\operatorname{Gr}^W_jM=0$ for $j\neq k$; pure Hodge modules are semisimple \cite{Sai88}. We call a perverse sheaf with a given mixed Hodge module structure \emph{pure} if this mixed Hodge module is pure of some weight. A graded vector space $H=\bigoplus_kH^k$ with mixed Hodge structures on the $H^k$, such as the cohomology of a variety, is called \emph{pure} if each $H^k$ is pure of weight $k$. For example, if $Y$ is smooth and projective, then $H^*(Y)$ is pure, and so is the Borel--Moore homology $H^{BM}_*(Y)$, with $H^{BM}_k(Y)\cong H^{2\dim Y-k}(Y)(\dim Y)$ placed in degree $-k$.
The weight filtration of $\varphi_{f,1}(\mathrm{IC}_X)$ is the monodromy filtration of $N$ centered at $\dim X$ \cite{Sai88}, \cite[Theorem~3(b)]{DS}, that is, $W_k=M_{k-\dim X}$, where $M_\bullet$ is the monodromy filtration of $N$ centered at $0$ (see also the proof of Lemma~\ref{lem:node}(3) below). Hence $\varphi_{f,1}(\mathrm{IC}_X)$ is pure if and only if $N=0$. 

For a vector space $W=\C^3$ let us denote the standard basis by $e_1,e_2,e_3$, and let $\gamma\in\mathfrak{gl}(W)$ be a nilpotent of Jordan type $(2,1)$, that is, $\gamma e_2=e_1$ and $\gamma e_1=\gamma e_3=0$. In matrix form, $\gamma= \begin{bmatrix}
0& 1 & 0 \\
0& 0 & 0 \\
0& 0 & 0
\end{bmatrix}$.
Let $X=T^*\bbP(W)$ be the cotangent bundle of the projective space $\bbP(W)$ and let $f\seq f_\gamma=\langle\mu_w,\gamma\rangle$ be the function on $X$ defined in \S\ref{subsec:triple}. Up to sign, this is the function $(y,p)\mapsto\langle p,\xi_\gamma(y)\rangle$, where $y\in \bbP(W)$, $p\in T^*_y\bbP(W)$, and $\xi_\gamma$ is the vector field on $\bbP(W)$ corresponding to $\gamma$. As $X$ is smooth, $\mathrm{IC}_X=\Q_X[4]$.

Let $N$ denote the logarithm of the monodromy on the perverse sheaf $\varphi_{f,1}(\mathrm{IC}_X)$.

\begin{prop}\label{prop:purity-example}
\begin{enumerate}
\item The logarithm $N$ is non-zero on $\varphi_{f,1}(\mathrm{IC}_X)$. Neither $\varphi_{f,1}(\mathrm{IC}_X)$ nor $\varphi_f^{\mathrm{inv}}(\mathrm{IC}_X)$ is pure.

\item Let $H^*_c(X,\varphi_f)^\vee_{\bbP(W)}$ be the dual of the compactly supported cohomology of $\varphi_f(\Q_X)$ restricted to the zero section $\bbP(W)$. For $f=0$ this would be the Borel--Moore homology of $\bbP(W)$; in \eqref{eq:support} it is called the critical cohomology with support in $\bbP(W)$. It is isomorphic, up to a uniform degree shift and Tate twist, to the Borel--Moore homology $H^{BM}_*(\bbP(\ker\gamma))$. It is pure, and $T_{\mathrm{mon}}=1$ on it.
\end{enumerate}
\end{prop}
The proof of Proposition~\ref{prop:purity-example} will be given in  \S\ref{proofAppB}. It uses the following local form of $f$ and the results of \S\ref{subsec:node}.

The $\gamma$-stable line $\langle e_1\rangle$ considered as a point in the projective space $\bbP(W)$ has an open neighborhood isomorphic to
$$\bbA^2=\{[1: a_2: a_3]\mid a_2, a_3\in \bbA^1\} \subset \bbP(W),$$
and consisting of the lines $y=\langle e_1+a_2e_2+a_3e_3\rangle$. A covector $p=(p_1, p_2, p_3)\in W^\vee$ lies in the cotangent space $T^*_y\bbP(W)\subseteq W^\vee$ if and only if it vanishes on $y$, i.e.\ $p_1=-(a_2p_2+a_3p_3)$. So $(a_2,a_3,p_2,p_3)$ are coordinates on $X$ in this open neighborhood.
The moment map $\mu_{w}\colon T^*\bbP(W)\to \mathfrak{gl}(W)$ is given by
\[
(y, p)\mapsto \begin{bmatrix}
p_1& p_2 & p_3 \\
a_2p_1& a_2p_2 & a_2p_3 \\
a_3p_1& a_3p_2 & a_3p_3
\end{bmatrix}.
\]
The above-defined function $f$ can be written as  $f=\tr(\mu_w\gamma)$, therefore
\[
f=a_2p_1=-a_2\,(a_2p_2+a_3p_3),
\]
and, in this chart, $\Crit(f)=\{a_2=0,\ a_3p_3=0\}$. In the coordinates $(a_2,a_3,p_2,p_3)$ of the chart $\bbA^4$, this is the union of the two coordinate planes $\{a_2=a_3=0\}$ and $\{a_2=p_3=0\}$, that is, of the $2$-dimensional linear subspaces spanned by the $p_2$- and $p_3$-axes, and by the $a_3$- and $p_2$-axes, respectively. They meet along the $p_2$-axis $\ell=\{a_2=a_3=p_3=0\}$.

Fix a point $x_0\in\ell$ with $p_2(x_0)=c\neq0$. On the open subset $\{p_2\neq0\}$ of the chart, completing the square in $a_2$ gives
\[
f=-p_2\Big(a_2+\frac{a_3p_3}{2p_2}\Big)^2+\frac{(a_3p_3)^2}{4p_2}.
\]
Choose a branch of $\sqrt{p_2}$ on a neighborhood of $x_0$ in $\{p_2\neq0\}$, and set
\[
u\seq \sqrt{p_2}\,\Big(a_2+\frac{a_3p_3}{2p_2}\Big),\qquad z\seq a_3,\qquad w\seq \frac{p_3}{2\sqrt{p_2}},\qquad \eta\seq p_2-c.
\]
The Jacobian  of the change of coordinates $(a_2,a_3,p_3,p_2)\mapsto(u,z,w,\eta)$ is equal to $\frac12$ at $x_0$. So $(u,z,w,\eta)$ are local analytic coordinates near $x_0$. In these coordinates $f=-u^2+(zw)^2$, the line $\ell$ becomes the $\eta$-axis $\{u=z=w=0\}$, and $\Crit(f)=\{u=0,\ zw=0\}$.
Near $x_0$, the Thom--Sebastiani isomorphism, which is compatible with the monodromy, gives the decomposition
$$\varphi_f(\Q_X[4])\cong\varphi_{-u^2}(\Q_{\C}[1])\boxtimes\varphi_{(zw)^2}(\Q_{\C^2}[2])\boxtimes\Q_{\C_\eta}[1]. $$
Here:
\begin{itemize}
\item $\varphi_{-u^2}(\Q_{\C}[1])\cong\Q_0$ is the skyscraper sheaf at the origin of the $u$-line, with $T_{\mathrm{mon}}=-1$. It is pure. %
\item $\Q_{\C_\eta}[1]$ is the constant perverse sheaf on the $\eta$-line $\C_\eta$, on which $f$ does not depend. Thus it  is $\varphi_0(\Q_{\C_\eta}[1])$, as $\varphi_0=\id$ (\S\ref{subsec:van}), and $T_{\mathrm{mon}}=1$ on it. It is pure, of weight $1$.
\item $\varphi_{(zw)^2}(\Q_{\C^2}[2])\cong\Q_0\oplus P$ is computed in the proof of Proposition~\ref{prop:purity-example}, where $P$ is the nearby cycle sheaf of $zw$ (see Lemma~\ref{lem:node}). It is not pure. 
\end{itemize}

\begin{example}\label{rmk:purity-example}
For $\dim W=3$ and $\gamma$ of Jordan type $(3)$, i.e.\ $\gamma e_3=e_2$, $\gamma e_2=e_1$ and $\gamma e_1=0$, the same chart around $\langle e_1\rangle=\ker\gamma$ gives
$$f=p_2(a_3-a_2^2)-p_3a_2a_3\qquad\text{and}\qquad\Crit(f)=\{a_2=a_3=p_2=0\}.$$

Then $\Crit(f)$ is the $p_3$-axis. On an open subset where \(p_3\ne0\), choose a holomorphic branch of \((-p_3)^{1/3}\), and let
\[
x=a_3-a_2^2,\qquad y=p_2-p_3a_2,\qquad a=(-p_3)^{1/3}a_2 .
\]
Then $f=xy+a^3$, and $(x,y,a,p_3)$ are local coordinates. In these coordinates the punctured critical line is $\{x=y=a=0,\ p_3\neq0\}$. 

Near a point of the punctured critical line, the Thom--Sebastiani isomorphism, which is compatible with the monodromy, gives
\[
\varphi_f(\Q_X[4])\cong\varphi_{xy}(\Q_{\C^2}[2])\boxtimes\varphi_{a^3}(\Q_{\C}[1])\boxtimes\Q_{\C_{p_3}}[1],
\]
and the monodromy $T_{\mathrm{mon}}$ of the sheaf of vanishing cycles $\varphi_f(\Q_X[4])$ is the tensor product of the monodromies of the three factors. By Lemma~\ref{lem:node}(1) below, $\varphi_{xy}(\Q_{\C^2}[2])\cong\Q_0$, with trivial monodromy. The Milnor fiber $\{a^3=\delta\}$ of $a^3$ at the origin consists of three points, which the monodromy permutes cyclically. The stalk at the origin of $\varphi_{a^3}(\Q_{\C}[1])$ is the reduced cohomology $\widetilde H^0(\{a^3=\delta\};\Q)$, the quotient of the permutation representation on $\Q^3$ by the constant functions. So the eigenvalues of the monodromy of $\varphi_{a^3}(\Q_{\C}[1])$ are $\zeta_3$ and $\zeta_3^2$, where $\zeta_3$ is a primitive cube root of unity. On the third factor the monodromy is trivial. Hence, near the point, the eigenvalues of the monodromy $T_{\mathrm{mon}}$ of $\varphi_f(\Q_X[4])$ are $\zeta_3$ and $\zeta_3^2$, and $1$ is not an eigenvalue.
So $\varphi_{f,1}(\mathrm{IC}_X)$ vanishes on the punctured critical line, that is, $\varphi_{f,1}(\mathrm{IC}_X)$ is supported at the origin.

At the origin, $f$ is quasi-homogeneous, with positive weights $1,2,2,1$ with respect to coordinates $a_2,a_3,p_2,p_3$, so $T_{\mathrm{mon}}$ has finite order on the stalk. A unipotent automorphism of finite order is the identity. Hence $N=0$, and $\varphi_{f,1}(\mathrm{IC}_X)$ is pure in this case.
\end{example}

\subsection{Nearby cycles of $g=zw$ and the Picard--Lefschetz formula}\label{subsec:node}
In the setting of \S\ref{subsec:purity-main}, we have morphisms of functors \cite[\S8.6]{KaSc}, \cite{Max}
\[
\mathrm{can}_\psi\colon\psi_f[-1]\to\varphi_f,\qquad\mathrm{var}\colon\varphi_f\to\psi_f[-1],
\]
which commute with $T_{\mathrm{mon}}$ and satisfy $\mathrm{var}\circ\mathrm{can}_\psi=T_{\mathrm{mon}}-1$ on $\psi_f[-1]$ and $\mathrm{can}_\psi\circ\mathrm{var}=T_{\mathrm{mon}}-1$ on $\varphi_f$. They fit into distinguished triangles
\begin{equation}\label{eq:can-var}
i_Z^*[-1]\to\psi_f[-1]\xrightarrow{\mathrm{can}_\psi}\varphi_f\to i_Z^*,\qquad
i_Z^!\to\varphi_f\xrightarrow{\mathrm{var}}\psi_f[-1]\to i_Z^![1],
\end{equation}
in which $T_{\mathrm{mon}}$ acts trivially on $i_Z^*$ and on $i_Z^!$. Here $i_{Z*}$ and Tate twists are omitted. The first triangle is obtained from the Milnor triangle of \S\ref{subsec:van} by shifting it by $[-1]$ and rotating it. Here \emph{rotating} a distinguished triangle $A\to B\to C\to A[1]$ means passing to the distinguished triangle $B\to C\to A[1]\to B[1]$, as in the rotation axiom of triangulated categories. The last arrow of the first triangle is the map $can$ of \eqref{eqn:Milnor}, and $\mathrm{can}_\psi$ is the third arrow of the Milnor triangle, shifted by $[-1]$.
\begin{lemma}\label{lem:node}
Let $g=zw$ on $\C^2$, and let $Z=L_z\cup L_w$ be the union of the two coordinate axes. Let $P\seq \psi_g(\Q_{\C^2}[2])[-1]$ be the nearby cycle sheaf of $g$, and $T_{\mathrm{mon},g}$ the monodromy, on $P$ and on $\varphi_g(\Q_{\C^2}[2])$.
\begin{enumerate}
\item $\varphi_g(\Q_{\C^2}[2])\cong\Q_0$, and $T_{\mathrm{mon},g}$ is the identity on $\varphi_g(\Q_{\C^2}[2])$.  
\item There are exact sequences of perverse sheaves
\[
0\to\Q_Z[1]\to P\xrightarrow{\mathrm{can}_\psi}\varphi_g(\Q_{\C^2}[2])\to0,\qquad
0\to\Q_0\to\Q_Z[1]\to\Q_{L_z}[1]\oplus\Q_{L_w}[1]\to0.
\]
\item On $P$, one has $(T_{\mathrm{mon},g}-1)^2=0$, and $T_{\mathrm{mon},g}\neq1$. Hence $T_{\mathrm{mon},g}$ is unipotent, and its logarithm $N_g=T_{\mathrm{mon},g}-1$ satisfies $N_g\neq0$ and $N_g^2=0$. Moreover, $0\subset \Q_0\subset \Q_Z[1] \subset P$, with $\Q_0\subset\Q_Z[1]$ as in (2), is the monodromy filtration of $N_g$. 
\item $N_g$ is the composite
$
P\surj\Q_0\xrightarrow{\ \nu\ }\Q_Z[1]\inj P,
$
where $\nu$ is a generator of $\Hom(\Q_0,\Q_Z[1])=H^1_{\{0\}}(Z,\Q)\cong\Q$. In particular, $N_g$ induces zero on all stalk cohomology groups. %
\end{enumerate}
\end{lemma}
\begin{proof}
(1) As $\Crit(g)=\{0\}$, the perverse sheaf $\varphi_g(\Q_{\C^2}[2])$ is supported at the origin. For $0<|\delta|\ll\varepsilon\ll1$, the Milnor fiber of $g$ at the origin is $F_g=B_\varepsilon(0)\cap\{zw=\delta\}$, which is homotopy equivalent to $S^1$. Consequently, for the reduced cohomology we have
\[
\widetilde H^j(F_g;\Q)=
\begin{cases}
\Q,&j=1,\\
0,&j\ne1.
\end{cases}
\]
As
$
\mathcal H^k\bigl(\varphi_g(\Q_{\mathbb C^2}[2])\bigr)_0
=\widetilde H^{k+1}(F_g;\Q), 
$ which is $\Q$ for $k=0$ and zero otherwise, we get $\varphi_g(\Q_{\C^2}[2])\cong\Q_0$.

Along the loop $\delta_{\theta}=e^{2\pi i \theta}\delta$, $0\leq \theta\leq 1$, the maps $(z,w)\mapsto(e^{2\pi i\theta}z,w)$ carry $F_g$ to the Milnor fiber over $\delta_\theta$. For $\theta=1$ this is the identity map of $F_g$. So the monodromy is the identity on $H^*(F_g)$, hence on the skyscraper sheaf $\varphi_g(\Q_{\C^2}[2])$. 

(2) The exact sequence of sheaves $0\to\Q_Z\to\Q_{L_z}\oplus\Q_{L_w}\to\Q_0\to0$ gives a distinguished triangle $\Q_Z\to\Q_{L_z}\oplus\Q_{L_w}\to\Q_0\to\Q_Z[1]$. Rotating it twice, in the sense explained before the lemma, gives the distinguished triangle $\Q_0\to\Q_Z[1]\to\Q_{L_z}[1]\oplus\Q_{L_w}[1]\to\Q_0[1]$.
As $\Q_0$ and $\Q_{L_z}[1]\oplus\Q_{L_w}[1]$ are perverse, so is $\Q_Z[1]$, and the second sequence is exact. Now apply \eqref{eq:can-var} to $\Q_{\C^2}[2]$. As $i_Z^*\Q_{\C^2}[1]=\Q_Z[1]$, $P$ and $\varphi_g(\Q_{\C^2}[2])$ are perverse, the first triangle is a short exact sequence of perverse sheaves.

(3) As $\Q_{\C^2}[2]$ is Verdier self-dual up to a Tate twist, $i_Z^!\Q_{\C^2}[3]\cong\mathrm D_Z(i_Z^*\Q_{\C^2}[1])=\mathrm D_Z(\Q_Z[1])$ is perverse. So the second triangle of \eqref{eq:can-var} is a short exact sequence of perverse sheaves
\[
0\to\varphi_g(\Q_{\C^2}[2])\xrightarrow{\mathrm{var}}P\to\mathrm D_Z(\Q_Z[1])\to0,
\]
and $\mathrm{var}$ is injective. By (2), $\mathrm{can}_\psi$ is surjective with kernel $\Q_Z[1]$. 
Hence $T_{\mathrm{mon},g}-1=\mathrm{var}\circ\mathrm{can}_\psi$ has kernel $\Q_Z[1]$ and image $\mathrm{var}(\varphi_g(\Q_{\C^2}[2]))\cong\Q_0$, which is non-zero; so $T_{\mathrm{mon},g}\neq1$. Moreover,
\[
(T_{\mathrm{mon},g}-1)^2=\mathrm{var}\circ(\mathrm{can}_\psi\circ\mathrm{var})\circ\mathrm{can}_\psi=0,
\]
because $\mathrm{can}_\psi\circ\mathrm{var}=T_{\mathrm{mon},g}-1$ vanishes on $\varphi_g(\Q_{\C^2}[2])$ by (1). Hence $T_{\mathrm{mon},g}=1+(T_{\mathrm{mon},g}-1)$ is unipotent, and its logarithm is $N_g=\log\big(1+(T_{\mathrm{mon},g}-1)\big)=T_{\mathrm{mon},g}-1$. So $N_g\neq0$, $N_g^2=0$, $\ker N_g=\Q_Z[1]$, and $\im N_g\cong\Q_0$ is contained in $\ker N_g$. 
We claim that $\im N_g$ is the subobject $\Q_0$ of $\Q_Z[1]$ in the second sequence of (2). As $\Q_0$ is simple, it suffices to show that $\Hom(\Q_0,\Q_Z[1])\cong\Q$, then all non-zero morphisms $\Q_0\to\Q_Z[1]$ have the same image. 
Let $i\colon \{0\}\inj Z$, so that $\Q_0=i_*\Q_{\{0\}}$, where $\Q_{\{0\}}$ is $\Q$ placed in degree $0$. The adjunction between $i_*$ and $i^!$ gives
$$\Hom(\Q_0,\Q_Z[1])
\cong \Hom_{D^b_c(\{0\})}(\Q_{\{0\}}, i^{!} \Q_{Z}[1])\cong H^1(i^!\Q_{Z}) \cong H^1(U, U\setminus \{0\}; \Q).$$
Here $D^b_c(\{0\})$ is the bounded derived category of finite-dimensional $\Q$-vector spaces, and $U$ is a small contractible neighborhood of $0$ in $Z$; the last isomorphism holds because $i^!\Q_Z$ computes the cohomology of $Z$ with supports in $\{0\}$.
Using $H^0(U)=\Q, 
H^0(U\setminus\{0\})=\Q^2,
H^1(U)=0$, the long exact sequence of the pair gives
$\Hom(\Q_0,\Q_Z[1])\cong \Q$. So $\Q_Z[1]$ has exactly one subobject isomorphic to $\Q_0$, and it is $\im N_g$. 

Recall that the monodromy filtration of $N_g$ centered at \(0\) is the unique increasing filtration \(M_\bullet\) of $P$ satisfying
\[
N_g(M_k)\subseteq M_{k-2},
\qquad
N_g^r\colon\operatorname{Gr}^M_rP\xrightarrow{\sim}
\operatorname{Gr}^M_{-r}P
\quad(r\geq0).
\]
Since \(N_g^2=0\), this filtration is
\[
0=M_{-2}\subset
M_{-1}=\operatorname{im}N_g
\subset
M_0=\ker N_g
\subset
M_1=P, 
\]
with successive quotients
$
\Q_0, 
\Q_{L_z}[1]\oplus\Q_{L_w}[1], \Q_0.
$

(4) By (3), $N_g$ factors as $P\xrightarrow{\mathrm{can}_\psi}\varphi_g(\Q_{\C^2}[2])\cong\Q_0\to\Q_Z[1]\inj P$, and the middle arrow is non-zero. It is a morphism from a sheaf placed in degree $0$ to a sheaf placed in degree $-1$, that is, a class in $\Ext^1(\Q_0,\Q_Z)$. Such a morphism induces zero on the stalks of the cohomology sheaves.
\end{proof}

\begin{rmk}\label{rmk:PL}  
Lemma~\ref{lem:node} is the sheaf-theoretic form (for $n=2$) of the classical Picard--Lefschetz theory of the non-degenerate quadratic form $q=x_1^2+\dots+x_n^2$ on $\C^n$; see \cite[Ch.~1, \S1.3]{AGV} and \cite[Exp.~XIII, 2.4, and Exp.~XIV, \S3]{SGA7II}. Let $Z=Z(q)$ be the hypersurface of zeros of $q$, and $P_q\seq \psi_q(\Q_{\C^n}[n])[-1]$. Then $\varphi_q(\Q_{\C^n}[n])\cong\Q_0$, on which $T_{\mathrm{mon}}$ acts by $(-1)^n$. In this case $\ker(\mathrm{can}_\psi)=i_Z^*(\Q_{\C^n}[n])[-1]=\Q_Z[n-1]$, which is perverse because $Z$ is a hypersurface. So:
\begin{itemize}
\item if $n$ is even, then $T_{\mathrm{mon}}=1$ on $\varphi_q$, but $T_{\mathrm{mon}}\neq1$ on $P_q$, since $T_{\mathrm{mon}}-1=\mathrm{var}\circ\mathrm{can}_\psi\neq0$ and $(T_{\mathrm{mon}}-1)^2=0$. 
\item if $n$ is odd, then $T_{\mathrm{mon}}=-1$ on $\varphi_q$, and $(T_{\mathrm{mon}}+1)(T_{\mathrm{mon}}-1)=\mathrm{var}\circ(T_{\mathrm{mon}}+1)\circ\mathrm{can}_\psi=0$ on $P_q$. So $T_{\mathrm{mon}}$ is semisimple on $P_q$, of order two, and $P_q=\ker(T_{\mathrm{mon}}-1)\oplus\ker(T_{\mathrm{mon}}+1)\cong\Q_Z[n-1]\oplus\Q_0$.
\end{itemize}
In Proposition~\ref{prop:purity-example}, $n=2$ is even, and this is why $N_g\neq0$ on the summand $P$. 
\end{rmk}

\subsection{Proof of Proposition \ref{prop:purity-example}}
\label{proofAppB}
\begin{proof}
(1) We use the local coordinates $(u,z,w,\eta)$ of \S\ref{subsec:purity-main}, near the point $x_0\in\ell$ chosen there, with $p_2(x_0)\neq0$. Let $g=zw$ and $h=g^2$ on $\C^2$, and let $Z=Z(g)=Z(h)$ be their common zero locus. Let $P=\psi_g(\Q_{\C^2}[2])[-1]$ be the nearby cycle sheaf of $g$, with its monodromy $T_{\mathrm{mon},g}$, as in Lemma~\ref{lem:node}.

\emph{Step 1: the nearby cycles of $h$.} Let $\widetilde{X}^*_h$ and $\widetilde{X}^*_g$ be the pull-backs along $h$ and $g$ of the universal cover $\exp\colon\C\to\C^*$, as in \S\ref{subsec:purity-main}. As $h=g^2$,
\[
\widetilde{X}^*_h=\{(x,s)\colon h(x)=e^s\}=\{(x,s)\colon g(x)=e^{s/2}\}\ \sqcup\ \{(x,s)\colon g(x)=-e^{s/2}\},
\]
and each of the two pieces is isomorphic to $\widetilde{X}^*_g=\{(x,s')\colon g(x)=e^{s'}\}$ over $\C^2\smallsetminus Z$, by $s'=s/2$ on the first piece and by $s'=s/2+\pi i$ on the second. 
Hence $\psi_h(\Q_{\C^2}[2])[-1]\cong P\oplus P$. 
Identify both pieces with $\widetilde{X}^*_g$ in this way. Then the deck transformation $(x,s)\mapsto(x,s+2\pi i)$ of $\widetilde{X}^*_h$ maps the first piece to the second one by the deck transformation $(x,s')\mapsto(x,s'+2\pi i)$ of $\widetilde{X}^*_g$, and the second piece to the first one by the identity map of $\widetilde{X}^*_g$. Indeed, if $(x,s)$ lies in the first piece, with $s'=s/2$, then $(x,s+2\pi i)$ lies in the second piece, where its coordinate is $(s+2\pi i)/2+\pi i=s'+2\pi i$. If $(x,s)$ lies in the second piece, with $s'=s/2+\pi i$, then $(x,s+2\pi i)$ lies in the first piece, where its coordinate is $(s+2\pi i)/2=s'$.
So $T_{\mathrm{mon},h}(a,b)=(T_{\mathrm{mon},g}b,a)$ for local sections $(a,b)$ of $P\oplus P$. In  matrix notation we have
\[
T_{\mathrm{mon},h}=
\begin{pmatrix}
0&T_{\mathrm{mon},g}\\
1&0
\end{pmatrix},
\qquad
T_{\mathrm{mon},h}^2=
\begin{pmatrix}
T_{\mathrm{mon},g}&0\\
0&T_{\mathrm{mon},g}
\end{pmatrix}.
\]
\emph{Step 2: the eigenspaces of $T_{\mathrm{mon},h}$.} By Lemma~\ref{lem:node}(3), $T_{\mathrm{mon},g}=\exp(N_g)$ on $P$, with $N_g=T_{\mathrm{mon},g}-1\neq0$ and $N_g^2=0$. Let $S\seq \exp(N_g/2)=1+N_g/2$, acting diagonally on $P\oplus P$, so that $S^2=T_{\mathrm{mon},g}$. Then $S$ commutes with $T_{\mathrm{mon},h}$, and $T_{\mathrm{mon},h}^2=S^2$. Hence $(T_{\mathrm{mon},h}-S)(T_{\mathrm{mon},h}+S)=0$. As $(T_{\mathrm{mon},h}+S)-(T_{\mathrm{mon},h}-S)=2S$ is invertible, this gives
\[
P\oplus P=P_+\oplus P_-,\qquad P_+\seq\ker(T_{\mathrm{mon},h}-S),\qquad P_-\seq\ker(T_{\mathrm{mon},h}+S).
\]
Thus $\psi_h(\Q_{\C^2}[2])[-1]\cong P_+\oplus P_-$ with $P_\pm\cong P$, where $T_{\mathrm{mon},h}$ acts on $P_+$ by $S=\exp(N_g/2)$ and on $P_-$ by $-S=-\exp(N_g/2)$. So $P_+$ is the unipotent part, and $P_-$ the generalized $(-1)$-eigenspace, of $T_{\mathrm{mon},h}$.

\emph{Step 3: the Milnor triangle for $h$.}
Using $i_Z^*\Q_{\C^2}[1]=\Q_Z[1]$, the first triangle of \eqref{eq:can-var} for $h$ and $\Q_{\C^2}[2]$ gives a short exact sequence of perverse sheaves
\[
0\longrightarrow\Q_Z[1] \xrightarrow{\ \alpha\ } P_+\oplus P_-\xrightarrow{\ \mathrm{can}_\psi\ }\varphi_h(\Q_{\C^2}[2])\longrightarrow0,
\]
where $\alpha$ and $\mathrm{can}_\psi$ are the first two arrows of the first triangle of \eqref{eq:can-var}, for $h$ in place of $f$.
We claim that $\alpha$ identifies $\Q_Z[1]$ with the subobject $\ker N_g$ of $P_+\cong P$. Indeed:
\begin{itemize}
\item As $T_{\mathrm{mon},h}$ acts trivially on $i_Z^*$, we have $T_{\mathrm{mon},h}\circ\alpha=\alpha$, i.e.\ $\im\alpha\subseteq\ker(T_{\mathrm{mon},h}-1)$.
\item On $P_+$, we have $T_{\mathrm{mon},h}-1=S-1=N_g/2$; on $P_-$, we have $T_{\mathrm{mon},h}-1=-S-1=-(2+N_g/2)$, which is invertible. Hence $\ker(T_{\mathrm{mon},h}-1)=\ker N_g\subseteq P_+$.
\item So $\alpha$ is a monomorphism from $\Q_Z[1]$ to $\ker N_g$, which is isomorphic to $\Q_Z[1]$ by Lemma~\ref{lem:node}(3). As perverse sheaves have finite length, a monomorphism between objects of the same length is an isomorphism. So $\im\alpha=\ker N_g$.
\end{itemize}

Hence
\[
\varphi_h(\Q_{\C^2}[2])\cong (P_+/\ker N_g) \oplus\ P_-\cong\Q_0\oplus P,
\]
where $P_+/\ker N_g\cong P/\ker N_g\cong\Q_0$ by Lemma~\ref{lem:node}(3). On $\Q_0$, the map  $T_{\mathrm{mon},h}$ is induced by $S=1+N_g/2$, which is the identity on $P/\ker N_g$ because $N_g(P)\subseteq\ker N_g$; on $P\cong P_-$, we have $T_{\mathrm{mon},h}=-\exp(N_g/2)$. In particular, the generalized $(-1)$-eigenspace of $T_{\mathrm{mon},h}$ on $\varphi_h(\Q_{\C^2}[2])$ is $P$, with $T_{\mathrm{mon},h}$ acting by $-\exp(N_g/2)$.

\emph{Step 4:} By the Thom--Sebastiani decomposition of \S\ref{subsec:purity-main}, near $x_0$,
\[
\varphi_f(\Q_X[4])\cong\Q_0\boxtimes(\Q_0\oplus P)\boxtimes\Q_{\C_\eta}[1],
\]
i.e.\ it is a perverse sheaf supported on $\{u=0\}$. The monodromy is the tensor product of the monodromies of the factors. So $T_{\mathrm{mon}}=-1$ on the first summand $\Q_0\boxtimes\Q_0\boxtimes\Q_{\C_\eta}[1]$, and $T_{\mathrm{mon}}=(-1)\cdot\big(-\exp(N_g/2)\big)=\exp(N_g/2)$ on the second summand $\Q_0\boxtimes P\boxtimes\Q_{\C_\eta}[1]$. Hence, near $x_0$, the second summand is the unipotent part $\varphi_{f,1}(\mathrm{IC}_X)$ of $\varphi_f(\mathrm{IC}_X)=\varphi_f(\Q_X[4])$. As $\Q_0$ is the skyscraper sheaf at the origin of the $u$-line, this summand is the pushforward of the perverse sheaf $P\boxtimes\Q_{\C_\eta}[1]$ on the hyperplane $\{u=0\}$, which has coordinates $(z,w,\eta)$. So, near $x_0$, $\varphi_{f,1}(\mathrm{IC}_X)$ is $P\boxtimes\Q_{\C_\eta}[1]$, pushed forward from $\{u=0\}\cong\C^2\times\C_\eta$, and the logarithm of $T_{\mathrm{mon}}$ on it is $N=(N_g/2)\boxtimes\id$. It is non-zero, since $N_g\neq0$.
By \cite{Sai88} (see \S\ref{subsec:purity-main}), the weight filtration of $\varphi_{f,1}(\mathrm{IC}_X)$ is the monodromy filtration of $N$ centered at the weight $\dim X=4$ of $\mathrm{IC}_X$. Since $N\neq0$, the sheaf $\varphi_{f,1}(\mathrm{IC}_X)$ is not pure. 

More precisely, the monodromy filtration of $N$ is $M_\bullet\boxtimes\Q_{\C_\eta}[1]$, with $M_\bullet$ the monodromy filtration of $N_g$ in Lemma~\ref{lem:node}(3), so the weight filtration is $W_k=M_{k-4}\boxtimes\Q_{\C_\eta}[1]$. Thus we have
\[
0\subset W_3=\im N\subset W_4=\ker N\subset W_5=\varphi_{f,1}(\mathrm{IC}_X),
\]
with $\im N=\Q_0\boxtimes\Q_{\C_\eta}[1]$ and $\ker N=\Q_Z[1]\boxtimes\Q_{\C_\eta}[1]$. Morphisms of mixed Hodge modules are strict for the weight filtrations, so the weight filtration of the subobject $\varphi_f^{\mathrm{inv}}(\mathrm{IC}_X)=\ker N$ is $W_k(\ker N)=\ker N\cap W_k$. Its graded pieces are
\begin{align*}
\operatorname{Gr}_3^W(\ker N)&=\im N\cong\Q_0\boxtimes\Q_{\C_\eta}[1],\\
\operatorname{Gr}_4^W(\ker N)&=\ker N/\im N\cong\big(\Q_{L_z}[1]\oplus\Q_{L_w}[1]\big)\boxtimes\Q_{\C_\eta}[1],
\end{align*}
by Lemma~\ref{lem:node}(2). Both are non-zero, so $\ker N$ is not pure either.

(2) Set $B=\bbP(W)$ and let $i\colon B\to X=T^*B$ be the zero section.
Fibre dilation scales $f(y,p)=\langle p,\xi_\gamma(y)\rangle$ with weight one.
The moment map to the affine nilpotent orbit closure is proper, its fibre over zero is $B$,
and dilation contracts the image to zero. Thus Proposition~\ref{hwgA:prop:rel}(2) applies.
Since $\gamma$ is nilpotent, its stable lines are precisely the lines in $\ker\gamma$.
Thus the zero set of $\xi_\gamma$ is $Z_\gamma=\bbP(\ker\gamma)\cong\bbP^1$.
Over $B\setminus Z_\gamma\cong\bbA^2$, the equation $\langle p,\xi_\gamma(y)\rangle=1$
defines an affine-line bundle. Consequently $f^{-1}(1)$ has only $H^0=\Q$,
and restriction from $H^0(X)$ is an isomorphism.
The Milnor sequence \eqref{hwgA:eq:les} therefore identifies
$H^k(B,i^*\varphi_f\Q_X)$ with $H^k(B)$ for $k=2,4$ and gives zero in every
other degree. In these two degrees the identification is the canonical map
to constant-coefficient cohomology, hence respects mixed Hodge structures and monodromy.
Since $B$ is proper, dualising gives the duals of $\Q(-1)$ and $\Q(-2)$,
with trivial monodromy. These are the two Borel--Moore groups of $Z_\gamma\cong\bbP^1$
up to a common degree shift and Tate twist.
\end{proof}
\begin{rmk}\label{rmk:second-argument}
The following alternative argument for $N\neq0$ in Proposition~\ref{prop:purity-example}(1) does not use nearby cycles. In the coordinates $(u,z,w,\eta)$ of \S\ref{subsec:purity-main}, we have $f=f_0(u,z,w)\seq-u^2+(zw)^2$ does not depend on $\eta$. So $\varphi_f(\Q_X[4])\cong\mathcal V\boxtimes\Q_{\C_\eta}[1]$, where $\mathcal V=\varphi_{f_0}(\Q_{\C^3}[3])$ is a perverse sheaf on $\C^3$ supported on $\Crit(f_0)=L_z\cup L_w$; here $L_{z}=\{u=w=0\}$ is the $z$-axis, and $L_{w}=\{u=z=0\}$ the $w$-axis. 

On the open set $\{z\neq0\}$, the functions $(u,z,zw)$ form the coordinate system, and $f_0$ is a non-degenerate quadratic form in $u$ and $zw$. Hence $\mathcal V|_{L_z\smallsetminus\{0\}}$ is the constant sheaf $\Q[1]$, with $T_{\mathrm{mon}}=1$. Similarly for $L_w$.

As $f_0$ is quasi-homogeneous with positive weights $(2,1,1)$, its Milnor fiber at the origin is $F_0=\{u^2=(zw)^2-\delta\}$, for $\delta\neq0$. Let $C=\{(s,u)\colon u^2=s^2-\delta\}$. It is a conic isomorphic to $\C^*$. Consider the map $\rho\colon F_0\to C$, $(u,z,w)\mapsto(zw,u)$. The fiber of $\rho$ over the point \((s,u)\in C\) is
\[
\rho^{-1}(s,u)=\{(z,w):zw=s\}\cong
\begin{cases}
\C^*,&s\ne0,\\
\{zw=0\},&s=0.
\end{cases}
\]
Over $\C^*$, the map $(z,w)\mapsto zw$ is a trivial fibration with fiber $\C^*$. 
The points of $C$ with $s=0$ are $p_{\pm}=(0, \pm\sqrt{-\delta})$. Near each of them, $s$ is a local coordinate on $C$. Let $D_{\pm}\subset C$ be small discs $\{|s|<r\}$ around $p_\pm$. Then
$
\rho^{-1}(D_{\pm})\cong\{(z,w):|zw|<r\},
$
which is a star-shaped domain, hence contractible. Using $
(R^k\rho_*\Q)_p
=\varinjlim_{D\ni p}H^k(\rho^{-1}(D),\Q)
$, we get
\[
R^0\rho_*\Q\cong\Q_C,\qquad
R^1\rho_*\Q\cong j_!\Q_U,\qquad
R^k\rho_*\Q=0\quad(k\ge2), 
\]
where $U=C\setminus \{p_+,p_-\}$, and $j\colon U\to C$ is the inclusion. 
Consider the Leray spectral sequence $
E_2^{p,q}=H^p(C,R^q\rho_*\Q)
\Longrightarrow H^{p+q}(F_0,\Q)$. It degenerates at $E_2$, as $H^p(C,-)=0$ for $p\geq2$, and
$$H^k(C,R^1\rho_*\Q)\cong H^k(C,\{p_+,p_-\}; \Q) \cong
\begin{cases}
\Q^2,&k=1,\\
0,&k\ne1.
\end{cases}$$  We deduce that
$H^1(F_0)\cong H^1(C)=\Q$ and $H^2(F_0)\cong\Q^2$. Hence 
$$\mathcal H^{-1}(\mathcal V)_0\cong\Q\qquad\text{and}\qquad\mathcal H^0(\mathcal V)_0\cong\Q^2.$$

Suppose that $N=0$ on $\varphi_{f_0,1}(\Q_{\C^3}[3])$. Then this perverse sheaf is pure by \cite[Theorem~3(b)]{DS} (see \S\ref{subsec:purity-main}), hence semisimple. As its restrictions to $L_z\smallsetminus\{0\}$ and $L_w\smallsetminus\{0\}$ are the constant sheaves $\Q[1]$, it then contains $\Q_{L_z}[1]\oplus\Q_{L_w}[1]$ as a direct summand. So $\mathcal H^{-1}(\mathcal V)_0$ has dimension at least $2$, which is a contradiction. 

Hence $N\neq0$ on $\varphi_{f_0,1}(\Q_{\C^3}[3])$. The computation of the stalks agrees with the proof of Proposition~\ref{prop:purity-example}(1), where $\mathcal V\cong\Q_0\oplus P$ on $\{u=0\}\cong\C^2$, with $T_{\mathrm{mon}}=-1$ on $\Q_0$ and $T_{\mathrm{mon}}=\exp(N_g/2)$ on $P$. Indeed, the stalk of $P$ at the origin is $H^{*+1}(\C^*)$, of rank one in degrees $-1$ and $0$.
\end{rmk}

{\bf The authors:}

R.~Fujita-
{Research Institute for Mathematical Sciences, Kyoto University, Oiwake, Kitashirakawa, Sakyo, Kyoto, 606-8502, Japan}, 
{rfujita@kurims.kyoto-u.ac.jp}

Y.~Soibelman-
{Department of Mathematics, Kansas State University, Manhattan, KS 66506, USA},
{soibel@math.ksu.edu}

Y.~Yang- {School of Mathematics and Statistics, The University of Melbourne, 813 Swanston Street, Parkville VIC 3010, Australia},
{yaping.yang1@unimelb.edu.au}

 G.~Zhao-
{School of Mathematics and Statistics, The University of Melbourne, 813 Swanston Street, Parkville VIC 3010, Australia},
{gufangz@unimelb.edu.au}

\end{document}